\documentclass[11pt]{article}
\usepackage{graphicx} 
\usepackage[margin=1in]{geometry}
\usepackage{amsmath}
\usepackage{amsthm}
\usepackage{amssymb}
\usepackage{wasysym}
\usepackage{bbm}
\usepackage{tikz-cd}
\usepackage[noadjust]{cite}
\usepackage{hyperref}
\usepackage{authblk}
\usepackage{tikz}
\usepackage{tikz}
\usetikzlibrary{backgrounds}
\usetikzlibrary{arrows}
\usetikzlibrary{shapes,shapes.geometric,shapes.misc}

\tikzstyle{tikzfig}=[baseline=-0.25em,scale=0.5]

\pgfkeys{/tikz/tikzit fill/.initial=0}
\pgfkeys{/tikz/tikzit draw/.initial=0}
\pgfkeys{/tikz/tikzit shape/.initial=0}
\pgfkeys{/tikz/tikzit category/.initial=0}

\pgfdeclarelayer{edgelayer}
\pgfdeclarelayer{nodelayer}
\pgfsetlayers{background,edgelayer,nodelayer,main}

\tikzstyle{none}=[inner sep=0mm]

\tikzstyle{every loop}=[]

\makeatletter
\newbox\diagramBox
\newcommand{\insertDiagram}[4]{%
  \begingroup
  \dimen@=0pt
  \ifmmode\else\space\dimen@=\fontdimen2\font\fi
  \leavevmode
  \setbox\diagramBox=\hbox to \dimexpr #2sp-2\dimen@\relax{%
    \kern-\dimen@\kern-12pt\lower\dimexpr #4sp+12pt\relax\hbox{%
      \includegraphics[page=#1]{diagrams.pdf}}\hss}%
  \ht\diagramBox=#3sp\relax
  \dp\diagramBox=#4sp\relax
  \box\diagramBox
  \ifmmode\else\space\fi
  \endgroup
}
\newcommand{\diagramMode}{\ifmmode m\else t\fi}
\newcommand{\tikzfig}[1]{%
  \relax
  \ifcsname diagram@#1/\f@family/\f@series/\f@shape/\f@size/\diagramMode\endcsname
    \csname diagram@#1/\f@family/\f@series/\f@shape/\f@size/\diagramMode\endcsname
  \else
    \PackageError{diagram-index}{Drawing #1 missing for this font or mode}{Regenerate the diagrams from the current TikZ sources.}%
  \fi
}

\newcommand{\registerDiagram}[5]{%
  \expandafter\def\csname diagram@#1\endcsname{\insertDiagram{#2}{#3}{#4}{#5}}}

\registerDiagram{Figures/skein/ReidIIN/ReidIIN/cmr/m/it/10.95/m}{1}{4964148}{1546674}{1179894}
\registerDiagram{Figures/skein/ReidIIN/ReidIIN0/cmr/m/it/10.95/m}{2}{4964148}{1546674}{1179894}
\registerDiagram{Figures/skein/NNred/NNreduction/cmr/m/it/10.95/m}{3}{5523586}{2106083}{1739303}
\registerDiagram{Figures/skein/NNred/NNreduction1/cmr/m/it/10.95/m}{4}{5523586}{2106083}{1739303}
\registerDiagram{Figures/skein/flower/flower1/cmr/m/it/10.95/m}{5}{4218288}{2292534}{1925754}
\registerDiagram{Figures/skein/flower/flower2/cmr/m/it/10.95/m}{6}{4218288}{2292534}{1925754}
\registerDiagram{Figures/skein/flower/flowerN1/cmr/m/it/10.95/m}{7}{4218288}{2292534}{1925754}
\registerDiagram{Figures/skein/flower/flowerN2/cmr/m/it/10.95/m}{8}{4218288}{2292534}{1925754}
\registerDiagram{Figures/skein/bubble/bubble_pop11/cmr/m/it/10.95/m}{9}{5150684}{2758732}{2391952}
\registerDiagram{Figures/skein/bubble/bubble_pop12/cmr/m/it/10.95/m}{10}{5150684}{2758732}{2391952}
\registerDiagram{Figures/skein/bubble/bubble_pop21/cmr/m/it/10.95/m}{11}{5150684}{2758732}{2391952}
\registerDiagram{Figures/skein/bubble/bubble_pop22/cmr/m/it/10.95/m}{12}{5150684}{2758732}{2391952}
\registerDiagram{Figures/colors/colorN/cmr/m/n/10.95/m}{13}{1864678}{1111744}{752934}
\registerDiagram{Figures/colors/colorM/cmr/m/n/10.95/m}{14}{1864678}{1111744}{752934}
\registerDiagram{Figures/PA/TL/TLobNM/cmr/m/n/10.95/m}{15}{4207720}{2283265}{2954439}
\registerDiagram{Figures/PA/TL/TLobMN/cmr/m/n/10.95/m}{16}{4207720}{2283265}{2954439}
\registerDiagram{Figures/PA/TL/TLobNMN/cmr/m/n/10.95/m}{17}{6072398}{2283265}{2828167}
\registerDiagram{Figures/PA/TL/TLobMNM/cmr/m/n/10.95/m}{18}{6072398}{2283265}{2828167}
\registerDiagram{Figures/PA/TL/TLe1/cmr/m/n/10.95/m}{19}{5699326}{1723827}{1365017}
\registerDiagram{Figures/PA/TL/TLe2/cmr/m/n/10.95/m}{20}{5699326}{1723827}{1365017}
\registerDiagram{Figures/PA/TL/TLe3/cmr/m/n/10.95/m}{21}{5699326}{1723827}{1365017}
\registerDiagram{Figures/PA/TL/TLe1e2e1/cmr/m/n/10.95/m}{22}{5699326}{1723827}{1365017}
\registerDiagram{Figures/PA/TL/TLe1e3/cmr/m/n/10.95/m}{23}{5699326}{1723827}{1365017}
\registerDiagram{Figures/PA/TL/TLe13/cmr/m/n/10.95/m}{24}{5699326}{1723827}{1365017}
\registerDiagram{Figures/PA/TL/TLe1e1/cmr/m/n/10.95/m}{25}{5699326}{1723827}{1365017}
\registerDiagram{Figures/PA/subfactor/id/cmr/m/n/10.95/m}{26}{3781786}{1617235}{1258425}
\registerDiagram{Figures/PA/TL/tangle_action0/cmr/m/n/10.95/m}{27}{11657838}{4356172}{3775639}
\registerDiagram{Figures/PA/TL/tangle_action1_1/cmr/m/n/10.95/m}{28}{8721046}{4356172}{3775639}
\registerDiagram{Figures/PA/TL/tangle_action2/cmr/m/n/10.95/m}{29}{3686618}{1151065}{792255}
\registerDiagram{Figures/PA/subfactor/mult/cmr/m/n/10.95/m}{30}{3781786}{2083405}{1724595}
\registerDiagram{Figures/PA/subfactor/comult/cmr/m/n/10.95/m}{31}{5646464}{1817095}{1458285}
\registerDiagram{Figures/PA/subfactor/trace/cmr/m/n/10.95/m}{32}{3994752}{1896939}{1538129}
\registerDiagram{Figures/PA/subfactor/trace2/cmr/m/n/10.95/m}{33}{3994752}{1896939}{1538129}
\registerDiagram{Figures/PA/subfactor/sesquilinear/cmr/m/n/10.95/m}{34}{3994752}{2549574}{2190764}
\registerDiagram{Figures/colors/colorP/cmr/m/n/10.95/m}{35}{1864678}{1111744}{752934}
\registerDiagram{Figures/colors/colorQ/cmr/m/n/10.95/m}{36}{1864678}{1111744}{752934}
\registerDiagram{Figures/colors/colorPorQ/cmr/m/n/10.95/m}{37}{1943320}{1151065}{792255}
\registerDiagram{Figures/FC/FCobNP/cmr/m/n/10.95/m}{38}{2715998}{1537404}{1178594}
\registerDiagram{Figures/FC/FCobPM/cmr/m/n/10.95/m}{39}{2715998}{1537404}{1178594}
\registerDiagram{Figures/FC/FCobNQ/cmr/m/n/10.95/m}{40}{2715998}{1537404}{1178594}
\registerDiagram{Figures/FC/FCobQM/cmr/m/n/10.95/m}{41}{2715998}{1537404}{1178594}
\registerDiagram{Figures/Jones_projections/p1/cmr/m/n/10.95/m}{42}{4475160}{2283236}{1924426}
\registerDiagram{Figures/Jones_projections/e1P/cmr/m/n/10.95/m}{43}{4475160}{2283236}{1924426}
\registerDiagram{Figures/Jones_projections/q1Q/cmr/m/n/10.95/m}{44}{4475160}{2283236}{1924426}
\registerDiagram{Figures/Jones_projections/e1Q/cmr/m/n/10.95/m}{45}{4475160}{2283236}{1924426}
\registerDiagram{Figures/crossings/crossingNM/cmr/m/n/10.95/m}{46}{3088844}{1723827}{1365017}
\registerDiagram{Figures/skein/ReidIIA/ReidIIPA_1/cmr/m/n/10.95/m}{47}{2715942}{2656166}{2297356}
\registerDiagram{Figures/skein/ReidIIA/ReidIIPA_2/cmr/m/n/10.95/m}{48}{2715942}{2656166}{2297356}
\registerDiagram{Figures/skein/ReidIIA/ReidIIQA_1/cmr/m/n/10.95/m}{49}{2715942}{2656166}{2297356}
\registerDiagram{Figures/skein/ReidIIA/ReidIIQA_2/cmr/m/n/10.95/m}{50}{2715942}{2656166}{2297356}
\registerDiagram{Figures/Jones_projections/q1/cmr/m/n/10.95/m}{51}{4475160}{2283236}{1924426}
\registerDiagram{Figures/Jones_projections/e1QP/cmr/m/n/10.95/m}{52}{4475160}{2283236}{1924426}
\registerDiagram{Figures/Jones_projections/p2/cmr/m/n/10.95/m}{53}{4475160}{2283236}{1924426}
\registerDiagram{Figures/Jones_projections/q2/cmr/m/n/10.95/m}{54}{4475160}{2283236}{1924426}
\registerDiagram{Figures/Jones_projections/e2/cmr/m/n/10.95/m}{55}{4475160}{2283236}{1924426}
\registerDiagram{Figures/crossings/crossingNN/cmr/m/n/10.95/m}{56}{3088844}{1723827}{1365017}
\registerDiagram{Figures/crossings/crossingNN0/cmr/m/n/10.95/m}{57}{3088844}{1723827}{1365017}
\registerDiagram{Figures/crossings/crossingNN2/cmr/m/n/10.95/m}{58}{3088844}{1723827}{1365017}
\registerDiagram{Figures/skein/loop/loop_in_N/cmr/m/n/10.95/m}{59}{1943320}{1151065}{792255}
\registerDiagram{Figures/skein/loop/loop_out_N/cmr/m/n/10.95/m}{60}{1864678}{1111744}{752934}
\registerDiagram{Figures/skein/loop/loop_in_M/cmr/m/n/10.95/m}{61}{1943320}{1151065}{792255}
\registerDiagram{Figures/skein/loop/loop_out_M/cmr/m/n/10.95/m}{62}{1864678}{1111744}{752934}
\registerDiagram{Figures/skein/ReidIIN/pq2/cmr/m/n/10.95/m}{63}{4475160}{2283236}{1924426}
\registerDiagram{Figures/skein/2bigons/2bigon/cmr/m/it/10.95/m}{64}{4218346}{2292563}{1925783}
\registerDiagram{Figures/skein/2bigons/2bigon_hor/cmr/m/it/10.95/m}{65}{4218346}{2292563}{1925783}
\registerDiagram{Figures/skein/2bigons/2bigon_ver/cmr/m/it/10.95/m}{66}{4218346}{2292563}{1925783}
\registerDiagram{Figures/skein/2bigons/pqp/cmr/m/n/10.95/m}{67}{4475160}{2283236}{1924426}
\registerDiagram{Figures/skein/eigenvalue/eigen0/cmr/m/n/10.95/m}{68}{5448844}{2903827}{2545017}
\registerDiagram{Figures/skein/eigenvalue/eigen11/cmr/m/n/10.95/m}{69}{2316222}{2456306}{2097496}
\registerDiagram{Figures/skein/eigenvalue/eigen21/cmr/m/n/10.95/m}{70}{3062082}{964586}{605776}
\registerDiagram{Figures/skein/eigenvalue/eigen22/cmr/m/n/10.95/m}{71}{2465402}{666246}{307436}
\registerDiagram{Figures/skein/ReidIIB/ReidIIB1/cmr/m/it/10.95/m}{72}{4964148}{1546674}{1179894}
\registerDiagram{Figures/skein/ReidIIB/ReidIIB2/cmr/m/it/10.95/m}{73}{4964148}{1546674}{1179894}
\registerDiagram{Figures/skein/vanish/vanishing/cmr/m/it/10.95/m}{74}{4964148}{1546674}{1179894}
\registerDiagram{Figures/skein/ReidIIlike/ReidIIlike/cmr/m/it/10.95/m}{75}{4964148}{1546674}{1179894}
\registerDiagram{Figures/crossings/crossingNN_no_PQ/cmr/m/it/10.95/m}{76}{3099470}{1733125}{1366345}
\registerDiagram{Figures/skein/ReidI/ReidI/cmr/m/it/10.95/m}{77}{6045522}{2161951}{1179894}
\registerDiagram{Figures/skein/ReidI/ReidI0/cmr/m/it/10.95/m}{78}{4964148}{2048040}{1179894}
\registerDiagram{Figures/skein/NNred/NNreduction_AA/cmr/m/n/10.95/m}{79}{4999297}{2456306}{2097496}
\registerDiagram{Figures/skein/NNred/NNreduction_AA1/cmr/m/n/10.95/m}{80}{4999297}{2456306}{2097496}
\registerDiagram{Figures/skein/NNred/NNreduction_BA/cmr/m/n/10.95/m}{81}{4999297}{2456306}{2097496}
\registerDiagram{Figures/skein/NNred/NNreduction_BB/cmr/m/n/10.95/m}{82}{4999297}{2456306}{2097496}
\registerDiagram{Figures/skein/condReid/condReidII10/cmr/m/it/10.95/m}{83}{9532677}{2385802}{2019022}
\registerDiagram{Figures/skein/condReid/condReidII11/cmr/m/it/10.95/m}{84}{9532677}{2385802}{2019022}
\registerDiagram{Figures/skein/condReid/condReidII20/cmr/m/it/10.95/m}{85}{9532677}{2385802}{2019022}
\registerDiagram{Figures/skein/condReid/condReidII21/cmr/m/it/10.95/m}{86}{9532677}{2385802}{2019022}
\registerDiagram{Figures/skein/condReid/condReidII10/cmr/m/n/10.95/m}{87}{9522051}{2376504}{2017694}
\registerDiagram{Figures/skein/condReid/condReidII11/cmr/m/n/10.95/m}{88}{9522051}{2376504}{2017694}
\registerDiagram{Figures/skein/condReid/condReidII12/cmr/m/n/10.95/m}{89}{9522051}{2376504}{2017694}
\registerDiagram{Figures/skein/condReid/condReidII13/cmr/m/n/10.95/m}{90}{9522051}{2376504}{2017694}
\registerDiagram{Figures/skein/condReid/condReidII14/cmr/m/n/10.95/m}{91}{9522051}{2376504}{2017694}
\registerDiagram{Figures/Jones_projections/eP1Q1/cmr/m/it/10.95/m}{92}{4475160}{2292534}{1925754}
\registerDiagram{Figures/Jones_projections/eQ1P1/cmr/m/it/10.95/m}{93}{4475160}{2292534}{1925754}
\registerDiagram{Figures/Jones_projections/eP1Q1/cmr/m/n/10.95/m}{94}{4475160}{2283236}{1924426}
\registerDiagram{Figures/skein/epqeqp/eP1Q1eQ1P1/cmr/m/it/10.95/m}{95}{4475160}{2292534}{1925754}
\registerDiagram{Figures/skein/epqeqp/eQ1P1eP1Q1/cmr/m/it/10.95/m}{96}{4475160}{2292534}{1925754}
\registerDiagram{Figures/skein/epqeqp/eP1Q1eQ1P1_comp/cmr/m/it/10.95/m}{97}{4475160}{2292534}{1925754}
\registerDiagram{Figures/skein/epqeqp/eQ1P1eP1Q1_comp/cmr/m/it/10.95/m}{98}{4475160}{2292534}{1925754}
\registerDiagram{Figures/skein/flower/flower3/cmr/m/n/10.95/m}{99}{4475160}{2283236}{1924426}
\registerDiagram{Figures/skein/flower/flower4/cmr/m/n/10.95/m}{100}{4475160}{2283236}{1924426}
\registerDiagram{Figures/skein/flower/flower_AA0/cmr/m/n/10.95/m}{101}{4514481}{3202166}{2843356}
\registerDiagram{Figures/skein/flower/flower_AA1/cmr/m/n/10.95/m}{102}{4475160}{2416985}{2058175}
\registerDiagram{Figures/skein/flower/flower_AA2/cmr/m/n/10.95/m}{103}{4475160}{2416985}{2058175}
\registerDiagram{Figures/skein/flower/flower_BA0/cmr/m/n/10.95/m}{104}{4553802}{3202166}{2843356}
\registerDiagram{Figures/skein/flower/flower_BA1/cmr/m/n/10.95/m}{105}{4553802}{3202166}{2843356}
\registerDiagram{Figures/skein/flower/flower_BA2/cmr/m/n/10.95/m}{106}{4553802}{3202166}{2843356}
\registerDiagram{Figures/skein/flower/flower_BA31/cmr/m/n/10.95/m}{107}{4007802}{2416985}{2843356}
\registerDiagram{Figures/skein/flower/flower_BA41/cmr/m/n/10.95/m}{108}{4007802}{2416985}{2097496}
\registerDiagram{Figures/skein/epqeqp/eP1Q1eQ1P1_AA0/cmr/m/n/10.95/m}{109}{4514481}{3202166}{2843356}
\registerDiagram{Figures/skein/epqeqp/eP1Q1eQ1P1_AA1/cmr/m/n/10.95/m}{110}{4514481}{3202166}{2843356}
\registerDiagram{Figures/skein/epqeqp/eP1Q1eQ1P1_AA2/cmr/m/n/10.95/m}{111}{4514481}{3202166}{2843356}
\registerDiagram{Figures/skein/epqeqp/eP1Q1eQ1P1_AA31/cmr/m/n/10.95/m}{112}{4007802}{3202166}{2843356}
\registerDiagram{Figures/skein/epqeqp/eP1Q1eQ1P1_AA41/cmr/m/n/10.95/m}{113}{4007802}{3202166}{2843356}
\registerDiagram{Figures/skein/epqeqp/eP1Q1eQ1P1_AA5/cmr/m/n/10.95/m}{114}{3744721}{2416985}{2058175}
\registerDiagram{Figures/skein/epqeqp/eP1Q1eQ1P1_BA0/cmr/m/n/10.95/m}{115}{4553802}{3202166}{2843356}
\registerDiagram{Figures/skein/epqeqp/eP1Q1eQ1P1_BA1/cmr/m/n/10.95/m}{116}{4553802}{3202166}{2843356}
\registerDiagram{Figures/skein/epqeqp/eP1Q1eQ1P1_BA2/cmr/m/n/10.95/m}{117}{4553802}{3202166}{2843356}
\registerDiagram{Figures/skein/epqeqp/eP1Q1eQ1P1_BA3/cmr/m/n/10.95/m}{118}{4553802}{3202166}{2843356}
\registerDiagram{Figures/Pauli/pauli/cmr/m/n/10.95/m}{119}{4475160}{2283236}{1924426}
\registerDiagram{Figures/Pauli/pauli_reflected/cmr/m/n/10.95/m}{120}{4475160}{2283236}{1924426}
\registerDiagram{Figures/Pauli/pauli_unitary0/cmr/m/n/10.95/m}{121}{4207720}{2749434}{2390624}
\registerDiagram{Figures/Pauli/pauli_unitary1/cmr/m/n/10.95/m}{122}{4207720}{2749434}{2390624}
\registerDiagram{Figures/Pauli/pauli_unitary2/cmr/m/n/10.95/m}{123}{4207720}{2749434}{2390624}
\registerDiagram{Figures/Pauli/pauli1/cmr/m/n/10.95/m}{124}{2797018}{2283265}{1924455}
\registerDiagram{Figures/Pauli/NMstring0/cmr/m/n/10.95/m}{125}{1864678}{1350925}{992115}
\registerDiagram{Figures/Pauli/NMstring1/cmr/m/n/10.95/m}{126}{1864678}{1350925}{992115}
\registerDiagram{Figures/Pauli/pauli_cap1/cmr/m/it/10.95/m}{127}{2797018}{2292563}{1459613}
\registerDiagram{Figures/Pauli/pauli_cap0/cmr/m/it/10.95/m}{128}{2797018}{2292563}{1459613}
\registerDiagram{Figures/Pauli/pauli_cap2/cmr/m/it/10.95/m}{129}{5594036}{2292563}{1459613}
\registerDiagram{Figures/Pauli/pauli_cap11/cmr/m/it/10.95/m}{130}{5594036}{2292563}{1459613}
\registerDiagram{Figures/Pauli/pauli_cap1_0/cmr/m/n/10.95/m}{131}{4207720}{2083405}{2390624}
\registerDiagram{Figures/Pauli/pauli_cap1_11/cmr/m/n/10.95/m}{132}{4207720}{2083405}{2390624}
\registerDiagram{Figures/Pauli/pauli_cap1_2/cmr/m/n/10.95/m}{133}{4207720}{2044084}{2390624}
\registerDiagram{Figures/Pauli/pauli_cap2_0/cmr/m/n/10.95/m}{134}{8310008}{2283265}{2390624}
\registerDiagram{Figures/Pauli/pauli_cap2_1/cmr/m/n/10.95/m}{135}{8310008}{2283265}{2390624}
\registerDiagram{Figures/Pauli/pauli_cap2_2/cmr/m/n/10.95/m}{136}{8310008}{2283265}{2390624}
\registerDiagram{Figures/Pauli/pauli_cap2_3/cmr/m/n/10.95/m}{137}{8310008}{2050180}{1924455}
\registerDiagram{Figures/Pauli/pauli_cap2_4/cmr/m/n/10.95/m}{138}{8310008}{2050180}{1924455}
\registerDiagram{Figures/Pauli/pauli_cap2_5/cmr/m/n/10.95/m}{139}{7831646}{1817095}{1924455}
\registerDiagram{Figures/Pauli/pauli_conj0/cmr/m/n/10.95/m}{140}{8869416}{4516061}{4721473}
\registerDiagram{Figures/Pauli/pauli_conj1/cmr/m/n/10.95/m}{141}{8869416}{4516061}{4721473}
\registerDiagram{Figures/Pauli/pauli_p0/cmr/m/n/10.95/m}{142}{4207720}{2749434}{2390624}
\registerDiagram{Figures/Pauli/pauli_p11/cmr/m/n/10.95/m}{143}{4207720}{2749434}{2390624}
\registerDiagram{Figures/Pauli/pauli_qp/cmr/m/n/10.95/m}{144}{4207720}{2749434}{2390624}
\registerDiagram{Figures/Pauli/pauli_q0/cmr/m/n/10.95/m}{145}{4207720}{2749434}{2390624}
\registerDiagram{Figures/Pauli/pauli_q1/cmr/m/n/10.95/m}{146}{4207720}{2749434}{2390624}
\registerDiagram{Figures/Pauli/pauli_q21/cmr/m/n/10.95/m}{147}{4207720}{2749434}{2390624}
\registerDiagram{Figures/skein/bubble/bubble_proj1/cmr/m/it/10.95/m}{148}{7458716}{2292563}{1925783}
\registerDiagram{Figures/skein/bubble/bubble_proj2/cmr/m/it/10.95/m}{149}{7458716}{2292563}{1925783}
\registerDiagram{Figures/skein/bubble/bubble_comm1/cmr/m/it/10.95/m}{150}{5594036}{2292563}{1925783}
\registerDiagram{Figures/skein/bubble/bubble_comm2/cmr/m/it/10.95/m}{151}{5594036}{2292563}{1925783}
\registerDiagram{Figures/skein/bubble/bubble_comm3/cmr/m/it/10.95/m}{152}{5594036}{2292563}{1925783}
\registerDiagram{Figures/skein/bubble/bubble_comm4/cmr/m/it/10.95/m}{153}{5594036}{2292563}{1925783}
\registerDiagram{Figures/skein/bubble/bubble_idem0/cmr/m/it/10.95/m}{154}{5594036}{2292563}{1925783}
\registerDiagram{Figures/skein/bubble/bubble_idem1/cmr/m/it/10.95/m}{155}{5594036}{2292563}{1925783}
\registerDiagram{Figures/skein/bubble/bubble_idem0/cmr/m/n/10.95/m}{156}{5594036}{2283265}{1924455}
\registerDiagram{Figures/skein/bubble/bubble_idem2/cmr/m/n/10.95/m}{157}{5594036}{2283265}{1924455}
\registerDiagram{Figures/skein/bubble/bubble_idem1/cmr/m/n/10.95/m}{158}{5594036}{2283265}{1924455}
\registerDiagram{Figures/skein/bubble/bubble_tr0/cmr/m/it/10.95/m}{159}{7947704}{3485899}{3119119}
\registerDiagram{Figures/skein/bubble/bubble_tr0/cmr/m/n/10.95/m}{160}{7937078}{3481914}{3123104}
\registerDiagram{Figures/skein/bubble/bubble_tr1/cmr/m/n/10.95/m}{161}{7937078}{3481914}{3123104}
\registerDiagram{Figures/skein/bubble/bubble_tr2/cmr/m/n/10.95/m}{162}{7937078}{3481914}{3123104}
\registerDiagram{Figures/skein/bubble/bubble_tr31/cmr/m/n/10.95/m}{163}{4194325}{3481914}{3123104}
\registerDiagram{Figures/skein/bubble/bubble_tr32/cmr/m/n/10.95/m}{164}{4194325}{3481914}{3123104}
\registerDiagram{Figures/skein/bubble/bubble_2norm01/cmr/m/it/10.95/m}{165}{6250695}{4697872}{4331092}
\registerDiagram{Figures/skein/bubble/bubble_2norm02/cmr/m/it/10.95/m}{166}{6250695}{4697872}{4331092}
\registerDiagram{Figures/skein/bubble/bubble_2norm01/cmr/m/n/10.95/m}{167}{6245382}{4693887}{4335077}
\registerDiagram{Figures/skein/bubble/bubble_2norm00/cmr/m/n/10.95/m}{168}{6245382}{4693887}{4335077}
\registerDiagram{Figures/skein/bubble/bubble_2norm02/cmr/m/n/10.95/m}{169}{6245382}{4693887}{4335077}
\registerDiagram{Figures/skein/bubble/bubble_2norm1/cmr/m/n/10.95/m}{170}{6245382}{4693887}{4335077}
\registerDiagram{Figures/skein/bubble/bubble_2norm2/cmr/m/n/10.95/m}{171}{6245382}{4693887}{4335077}
\registerDiagram{Figures/skein/bubble/bubble_2norm3/cmr/m/n/10.95/m}{172}{7084582}{3481914}{3123104}
\registerDiagram{Figures/skein/bubble/bubble_2norm4/cmr/m/n/10.95/m}{173}{7084582}{3481914}{3123104}
\registerDiagram{Figures/skein/bubble/bubble_2norm5/cmr/m/n/10.95/m}{174}{7004737}{3481914}{3123104}
\registerDiagram{Figures/skein/bubble/bubble_2norm61/cmr/m/n/10.95/m}{175}{7004737}{3481914}{3123104}
\registerDiagram{Figures/skein/bubble/bubble_2norm62/cmr/m/n/10.95/m}{176}{7004737}{3481914}{3123104}
\registerDiagram{Figures/skein/bubble/bubble_pop13/cmr/m/it/10.95/m}{177}{5150684}{2758732}{2391952}
\registerDiagram{Figures/skein/bubble/bubble_pop14/cmr/m/it/10.95/m}{178}{5150684}{2758732}{2391952}
\registerDiagram{Figures/skein/bubble/bubble_idem3/cmr/m/n/10.95/m}{179}{5594036}{2283265}{1924455}
\registerDiagram{Figures/skein/bubble/bubble/cmr/m/n/10.95/m}{180}{5140058}{2749434}{2390624}
\registerDiagram{Figures/skein/bubble/abab/cmr/m/n/10.95/m}{181}{6445242}{4320957}{3962147}
\registerDiagram{Figures/skein/bubble/cc/cmr/m/n/10.95/m}{182}{6245382}{4693887}{4335077}
\registerDiagram{Figures/skein/loop/loop_in_N/cmr/m/it/10.95/m}{183}{1943320}{1155050}{788270}
\registerDiagram{Figures/colors/colorPorQ/cmr/m/it/10.95/m}{184}{1943320}{1155050}{788270}
\registerDiagram{Figures/skein/loop/loop_out_N/cmr/m/it/10.95/m}{185}{1864678}{1115729}{748949}
\registerDiagram{Figures/colors/colorN/cmr/m/it/10.95/m}{186}{1864678}{1115729}{748949}
\registerDiagram{Figures/skein/loop/loop_in_M/cmr/m/it/10.95/m}{187}{1943320}{1155050}{788270}
\registerDiagram{Figures/skein/loop/loop_out_M/cmr/m/it/10.95/m}{188}{1864678}{1115729}{748949}
\registerDiagram{Figures/colors/colorM/cmr/m/it/10.95/m}{189}{1864678}{1115729}{748949}
\registerDiagram{Figures/skein/ReidIIA/ReidIIA_1/cmr/m/it/10.95/m}{190}{4964148}{1546674}{1179894}
\registerDiagram{Figures/skein/ReidIIA/ReidIIA_2/cmr/m/it/10.95/m}{191}{4964148}{1546674}{1179894}
\registerDiagram{Figures/crossings/crossingNN0_no_PQ/cmr/m/it/10.95/m}{192}{3099470}{1733125}{1366345}
\registerDiagram{Figures/crossings/crossingNN2_no_PQ/cmr/m/it/10.95/m}{193}{3099470}{1733125}{1366345}
\registerDiagram{Figures/skein/ReidI/ReidI/cmr/m/n/10.95/m}{194}{6045522}{2157966}{1178566}
\registerDiagram{Figures/skein/vanish/vanishing/cmr/m/n/10.95/m}{195}{4953522}{1537376}{1178566}
\registerDiagram{Figures/skein/flower/flower1/cmr/m/n/10.95/m}{196}{4207662}{2283236}{1924426}
\registerDiagram{Figures/skein/blow_up/blow_up0/cmr/m/it/10.95/m}{197}{5545918}{2956349}{2589569}
\registerDiagram{Figures/skein/blow_up/blow_up1/cmr/m/it/10.95/m}{198}{5545918}{2956349}{2589569}
\registerDiagram{Figures/skein/blow_up/blow_up0/cmr/m/n/10.95/m}{199}{5535292}{2947051}{2588241}
\registerDiagram{Figures/skein/blow_up/blow_up2/cmr/m/n/10.95/m}{200}{5535292}{2947051}{2588241}
\registerDiagram{Figures/skein/blow_up/blow_up1/cmr/m/n/10.95/m}{201}{5535292}{2947051}{2588241}
\registerDiagram{Figures/skein/gen_flower/gen_flower0/cmr/m/it/10.95/m}{202}{5545918}{2956349}{2589569}
\registerDiagram{Figures/skein/gen_flower/gen_flower1/cmr/m/it/10.95/m}{203}{5545918}{2956349}{2589569}
\registerDiagram{Figures/skein/gen_flower/gen_flower_ubd0/cmr/m/it/10.95/m}{204}{6712740}{3539760}{3172980}
\registerDiagram{Figures/skein/gen_flower/gen_flower_ubd1/cmr/m/it/10.95/m}{205}{6712740}{3539760}{3172980}
\registerDiagram{Figures/skein/gen_flower/gen_flower0/cmr/m/n/10.95/m}{206}{5535292}{2947051}{2588241}
\registerDiagram{Figures/skein/gen_flower/gen_flower2/cmr/m/n/10.95/m}{207}{7307812}{2947051}{2598357}
\registerDiagram{Figures/skein/gen_flower/gen_flower3/cmr/m/n/10.95/m}{208}{5535292}{2947051}{2588241}
\registerDiagram{Figures/skein/gen_flower/gen_flower4/cmr/m/n/10.95/m}{209}{5535292}{2947051}{2588241}
\registerDiagram{Figures/skein/gen_flower/gen_flower1/cmr/m/n/10.95/m}{210}{5535292}{2947051}{2588241}
\registerDiagram{Figures/skein/gen_flower/crossing_bigons/cmr/m/n/10.95/t}{211}{8415376}{1910306}{1551496}
\registerDiagram{Figures/skein/half_flower/half_flower1/cmr/m/it/10.95/m}{212}{5545918}{2956349}{2589569}
\registerDiagram{Figures/skein/half_flower/half_flower2/cmr/m/it/10.95/m}{213}{5545918}{2956349}{2589569}
\registerDiagram{Figures/skein/transport/transport0/cmr/m/it/10.95/m}{214}{6455868}{2292534}{1925754}
\registerDiagram{Figures/skein/transport/transport1/cmr/m/it/10.95/m}{215}{6455868}{2292534}{1925754}
\registerDiagram{Figures/skein/transport/transport0/cmr/m/n/10.95/m}{216}{6445242}{2283236}{1924426}
\registerDiagram{Figures/skein/transport/transport2/cmr/m/n/10.95/m}{217}{6445242}{2283236}{1924426}
\registerDiagram{Figures/skein/transport/transport1/cmr/m/n/10.95/m}{218}{6445242}{2283236}{1924426}
\registerDiagram{Figures/skein/splitting1/splitting100/cmr/m/it/10.95/m}{219}{3099470}{3038366}{2997896}
\registerDiagram{Figures/skein/splitting1/splitting11/cmr/m/it/10.95/m}{220}{5383641}{3038366}{2997896}
\registerDiagram{Figures/skein/splitting1/splitting120/cmr/m/it/10.95/m}{221}{3099470}{3038366}{2997896}
\registerDiagram{Figures/skein/splitting1/splitting11/cmr/m/n/10.95/m}{222}{5373015}{3029068}{2996568}
\registerDiagram{Figures/skein/splitting1/splitting13/cmr/m/n/10.95/m}{223}{5373015}{3029068}{2996568}
\registerDiagram{Figures/skein/splitting1/splitting14/cmr/m/n/10.95/m}{224}{5373015}{3029068}{2996568}
\registerDiagram{Figures/skein/splitting1/splitting15/cmr/m/n/10.95/m}{225}{5373015}{3029068}{2996568}
\registerDiagram{Figures/skein/splitting1/splitting161/cmr/m/n/10.95/m}{226}{5373015}{3029068}{2996568}
\registerDiagram{Figures/skein/splitting1/splitting162/cmr/m/n/10.95/m}{227}{5373015}{3029068}{2996568}
\registerDiagram{Figures/skein/splitting1/splitting171/cmr/m/n/10.95/m}{228}{5373015}{3029068}{2996568}
\registerDiagram{Figures/skein/splitting1/splitting172/cmr/m/n/10.95/m}{229}{5373015}{3029068}{2996568}
\registerDiagram{Figures/skein/splitting1/splitting18/cmr/m/n/10.95/m}{230}{5373015}{3029068}{2996568}
\registerDiagram{Figures/skein/splitting1/splitting180/cmr/m/n/10.95/m}{231}{3088844}{3029068}{2996568}
\registerDiagram{Figures/skein/splitting1/splitting191/cmr/m/n/10.95/m}{232}{3088844}{3029068}{2996568}
\registerDiagram{Figures/skein/splitting1/splitting192/cmr/m/n/10.95/m}{233}{3088844}{3029068}{2996568}
\registerDiagram{Figures/skein/splitting1/splitting100/cmr/m/n/10.95/m}{234}{3088844}{3029068}{2996568}
\registerDiagram{Figures/skein/splitting1/splitting120/cmr/m/n/10.95/m}{235}{3088844}{3029068}{2996568}
\registerDiagram{Figures/skein/splitting2/splitting20/cmr/m/it/10.95/m}{236}{5057331}{4343607}{2997896}
\registerDiagram{Figures/skein/splitting2/splitting211/cmr/m/it/10.95/m}{237}{6688882}{4343607}{2997896}
\registerDiagram{Figures/skein/splitting2/splitting212/cmr/m/it/10.95/m}{238}{5057331}{4343607}{2997896}
\registerDiagram{Figures/skein/splitting2/splitting20/cmr/m/n/10.95/m}{239}{5046705}{4334309}{2996568}
\registerDiagram{Figures/skein/splitting2/splitting221/cmr/m/n/10.95/m}{240}{5046705}{4334309}{2996568}
\registerDiagram{Figures/skein/splitting2/splitting222/cmr/m/n/10.95/m}{241}{5046705}{4334309}{2996568}
\registerDiagram{Figures/skein/splitting2/splitting231/cmr/m/n/10.95/m}{242}{6678256}{4334309}{2996568}
\registerDiagram{Figures/skein/splitting2/splitting232/cmr/m/n/10.95/m}{243}{5046705}{4334309}{2996568}
\registerDiagram{Figures/skein/splitting2/splitting211/cmr/m/n/10.95/m}{244}{6678256}{4334309}{2996568}
\registerDiagram{Figures/skein/splitting2/splitting212/cmr/m/n/10.95/m}{245}{5046705}{4334309}{2996568}
\registerDiagram{Figures/tanglegp/orientation/orN_pos/cmr/m/n/10.95/t}{246}{3753792}{1577914}{1219104}
\registerDiagram{Figures/tanglegp/orientation/orN_neg/cmr/m/n/10.95/t}{247}{3753792}{1577914}{1219104}
\registerDiagram{Figures/tanglegp/orientation/orM_pos/cmr/m/n/10.95/t}{248}{3753792}{1577914}{1219104}
\registerDiagram{Figures/tanglegp/orientation/orM_neg/cmr/m/n/10.95/t}{249}{3753792}{1577914}{1219104}
\registerDiagram{Figures/tanglegp/cross/NM1/cmr/m/n/10.95/t}{250}{4686132}{2283265}{1924455}
\registerDiagram{Figures/tanglegp/cross/NM2/cmr/m/n/10.95/t}{251}{4686132}{2283265}{1924455}
\registerDiagram{Figures/tanglegp/cross/NN/cmr/m/n/10.95/t}{252}{4686132}{2283265}{1924455}
\registerDiagram{Figures/tanglegp/cycle/bubble_pos/cmr/m/n/10.95/t}{253}{7032706}{4010025}{3089850}
\registerDiagram{Figures/tanglegp/cycle/bubble_neg/cmr/m/n/10.95/t}{254}{7032706}{4010025}{3089850}
\registerDiagram{Figures/tanglegp/cycle/vanisher_pos/cmr/m/n/10.95/t}{255}{7483150}{2749434}{1924455}
\registerDiagram{Figures/tanglegp/cycle/garden_pos/cmr/m/n/10.95/t}{256}{13077187}{2749434}{1924455}
\registerDiagram{Figures/tr_alg/NNN/NNNa0/cmr/m/n/10.95/m}{257}{8469696}{3481914}{1924455}
\registerDiagram{Figures/tr_alg/NNN/NNNa1/cmr/m/n/10.95/m}{258}{8469696}{3481914}{1924455}
\registerDiagram{Figures/tr_alg/NNN/NNNbc0/cmr/m/n/10.95/m}{259}{8469696}{3532397}{1924455}
\registerDiagram{Figures/tr_alg/NNN/NNNbc1/cmr/m/n/10.95/m}{260}{8469696}{3532397}{1924455}
\registerDiagram{Figures/skein/gen_bubble/genbubM0/cmr/m/it/10.95/m}{261}{6564920}{4024636}{3091178}
\registerDiagram{Figures/skein/gen_bubble/genbubM1/cmr/m/it/10.95/m}{262}{6549136}{3457958}{3091178}
\registerDiagram{Figures/skein/gen_bubble/genbubN0/cmr/m/it/10.95/m}{263}{6564920}{4024636}{3091178}
\registerDiagram{Figures/skein/gen_bubble/genbubN1/cmr/m/it/10.95/m}{264}{6549136}{3457958}{3091178}
\registerDiagram{Figures/skein/gen_vanish/genvan0/cmr/m/it/10.95/m}{265}{7015364}{2758732}{1925783}
\registerDiagram{Figures/skein/gen_bubble/genbubM001/cmr/m/n/10.95/m}{266}{5306884}{3310696}{2390624}
\registerDiagram{Figures/skein/gen_bubble/genbubM002/cmr/m/n/10.95/m}{267}{5179226}{2749434}{2390624}
\registerDiagram{Figures/skein/gen_bubble/genbubM003/cmr/m/n/10.95/m}{268}{5179226}{2749434}{2390624}
\registerDiagram{Figures/skein/gen_bubble/genbubM004/cmr/m/n/10.95/m}{269}{5179226}{2749434}{2390624}
\registerDiagram{Figures/skein/gen_bubble/genbubM005/cmr/m/n/10.95/m}{270}{5140058}{2749434}{2390624}
\registerDiagram{Figures/skein/gen_bubble/genbubM006/cmr/m/n/10.95/m}{271}{5140058}{2749434}{2390624}
\registerDiagram{Figures/skein/gen_bubble/genbubM007/cmr/m/n/10.95/m}{272}{5179226}{2749434}{2390624}
\registerDiagram{Figures/skein/gen_bubble/genbubM008/cmr/m/n/10.95/m}{273}{5179226}{2749434}{2390624}
\registerDiagram{Figures/skein/gen_bubble/genbubM009/cmr/m/n/10.95/m}{274}{5179226}{2749434}{2390624}
\registerDiagram{Figures/skein/gen_bubble/genbubM0010/cmr/m/n/10.95/m}{275}{5306884}{2749434}{2390624}
\registerDiagram{Figures/skein/gen_vanish/genvan0/cmr/m/n/10.95/m}{276}{7004738}{2749434}{1924455}
\registerDiagram{Figures/skein/gen_vanish/genvan1/cmr/m/n/10.95/m}{277}{7004738}{2749434}{1924455}
\registerDiagram{Figures/tr_alg/enlarging_garden/gar0/cmr/m/n/10.95/m}{278}{4839448}{2749434}{1458285}
\registerDiagram{Figures/tr_alg/enlarging_garden/gar1/cmr/m/n/10.95/m}{279}{4673889}{2749434}{1458285}
\registerDiagram{Figures/tr_alg/enlarging_garden/gar2/cmr/m/n/10.95/m}{280}{4673889}{2749434}{1458285}
\registerDiagram{Figures/tr_alg/pop/popM10/cmr/m/n/10.95/m}{281}{4050448}{3402026}{6026657}
\registerDiagram{Figures/tr_alg/pop/popM111/cmr/m/n/10.95/m}{282}{6072313}{3402026}{6026657}
\registerDiagram{Figures/tr_alg/pop/popM112/cmr/m/n/10.95/m}{283}{3461803}{3402026}{6026657}
\registerDiagram{Figures/tr_alg/pop/popM121/cmr/m/n/10.95/m}{284}{6072313}{3402026}{6026657}
\registerDiagram{Figures/tr_alg/pop/popM122/cmr/m/n/10.95/m}{285}{4007803}{3402026}{6026657}
\registerDiagram{Figures/tr_alg/pop/popM13/cmr/m/n/10.95/m}{286}{4007803}{3402026}{6026657}
\registerDiagram{Figures/tr_alg/irred/irredNM/cmr/m/it/10.95/m}{287}{3808000}{2292563}{1925783}
\registerDiagram{Figures/tr_alg/irred/irredN/cmr/m/it/10.95/m}{288}{4218346}{2292563}{1925783}
\registerDiagram{Figures/tr_alg/irred/irredM/cmr/m/it/10.95/m}{289}{4013173}{2292563}{1925783}
\registerDiagram{Figures/tr_alg/irred/irredNM/cmr/m/n/10.95/m}{290}{3808000}{2283265}{1924455}
\registerDiagram{Figures/tr_alg/irred/irredNM1/cmr/m/n/10.95/m}{291}{3808000}{2283265}{1924455}
\registerDiagram{Figures/tr_alg/irred/irredNM2/cmr/m/n/10.95/m}{292}{4274169}{2283265}{1924455}
\registerDiagram{Figures/example/gpa_graph/cmr/m/n/10.95/m}{293}{14217954}{5905262}{5546452}
\registerDiagram{Figures/example/gpa_graph2/cmr/m/n/10.95/m}{294}{14217954}{5905262}{5546452}
\registerDiagram{Figures/Jones_projections/eQ1P1/cmr/m/n/10.95/m}{295}{4475160}{2283236}{1924426}
\registerDiagram{Figures/skein/bubble/bubble_proj1/cmr/m/n/10.95/m}{296}{7458716}{2283265}{1924455}
\registerDiagram{Figures/skein/bubble/bubble_proj2/cmr/m/n/10.95/m}{297}{7458716}{2283265}{1924455}
\registerDiagram{Figures/crossings/crossingNN_no_PQ/cmr/m/n/10.95/m}{298}{3088844}{1723827}{1365017}
\registerDiagram{Figures/pargp/const/NNremoval/cmr/m/n/10.95/m}{299}{3088844}{1723827}{1365017}
\registerDiagram{Figures/pargp/ex/pargp_diag/cmr/m/n/10.95/m}{300}{11188073}{3681774}{3322964}
\registerDiagram{Figures/pargp/ex/pargp_no_PQ/cmr/m/n/10.95/m}{301}{11188073}{3681774}{3322964}
\registerDiagram{Figures/pargp/ex/pargp_no_crossing/cmr/m/n/10.95/m}{302}{11188073}{3681774}{3322964}
\registerDiagram{Figures/pargp/ex/pargp_vertex/cmr/m/n/10.95/m}{303}{11188073}{4396526}{4037716}
\registerDiagram{Figures/pargp/ex/pargp_edge/cmr/m/n/10.95/m}{304}{11188073}{4396526}{4037716}
\registerDiagram{Figures/pargp/ex/pargp_final/cmr/m/n/10.95/m}{305}{11188073}{4396526}{4037716}
\registerDiagram{Figures/pargp/triQ/polyQ/cmr/m/n/10.95/m}{306}{5699468}{2926581}{2204159}
\registerDiagram{Figures/pargp/triQ/tridiQ/cmr/m/n/10.95/m}{307}{5699468}{2926581}{2204159}
\registerDiagram{Figures/pargp/triQ/triQ/cmr/m/n/10.95/m}{308}{5699468}{2926581}{2204159}
\registerDiagram{Figures/pargp/gp_diag/gp_P/cmr/m/n/10.95/m}{309}{2100622}{1350925}{525945}
\registerDiagram{Figures/pargp/gp_diag/diag_P/cmr/m/n/10.95/m}{310}{2566792}{1350925}{926844}
\registerDiagram{Figures/pargp/gp_diag/gp_int/cmr/m/n/10.95/m}{311}{478362}{884755}{525945}
\registerDiagram{Figures/pargp/gp_diag/diag_int/cmr/m/n/10.95/m}{312}{3275380}{884755}{525945}
\registerDiagram{Figures/pargp/gp_diag/gp_M/cmr/m/n/10.95/m}{313}{2343040}{1350925}{992115}
\registerDiagram{Figures/pargp/gp_diag/diag_M1/cmr/m/n/10.95/m}{314}{4271156}{2314983}{1956173}
\registerDiagram{Figures/pargp/gp_diag/diag_M2/cmr/m/n/10.95/m}{315}{4271156}{2314983}{1956173}
\registerDiagram{Figures/part/moves/II0n/II0n0/cmr/m/it/10.95/m}{316}{9478751}{2945183}{2578403}
\registerDiagram{Figures/part/moves/II0n/II0n41/cmr/m/it/10.95/m}{317}{3391117}{2945183}{2578403}
\registerDiagram{Figures/part/moves/II0n/II0n42/cmr/m/it/10.95/m}{318}{3391117}{2945183}{2578403}
\registerDiagram{Figures/part/moves/II0n/II0n00/cmr/m/n/10.95/m}{319}{3412018}{2935885}{2577075}
\registerDiagram{Figures/part/moves/II0n/II0n1/cmr/m/n/10.95/m}{320}{3412018}{2935885}{2577075}
\registerDiagram{Figures/part/moves/II0n/II0n2/cmr/m/n/10.95/m}{321}{3385804}{2935885}{2577075}
\registerDiagram{Figures/part/moves/II0n/II0n31/cmr/m/n/10.95/m}{322}{3385804}{2935885}{2577075}
\registerDiagram{Figures/part/moves/II0n/II0n32/cmr/m/n/10.95/m}{323}{3385804}{2935885}{2577075}
\registerDiagram{Figures/part/moves/II0n/II0n41/cmr/m/n/10.95/m}{324}{3385804}{2935885}{2577075}
\registerDiagram{Figures/part/moves/II0n/II0n42/cmr/m/n/10.95/m}{325}{3385804}{2935885}{2577075}
\registerDiagram{Figures/part/moves/IImn/IImn0/cmr/m/it/10.95/m}{326}{8788577}{3613906}{3247126}
\registerDiagram{Figures/part/moves/IImn/IImn2/cmr/m/it/10.95/m}{327}{3845386}{2945183}{2578403}
\registerDiagram{Figures/part/moves/IImn/IImn00/cmr/m/n/10.95/m}{328}{3834760}{2935885}{2577075}
\registerDiagram{Figures/part/moves/IImn/IImn1/cmr/m/n/10.95/m}{329}{3834760}{2935885}{2577075}
\registerDiagram{Figures/part/moves/IImn/IImn2/cmr/m/n/10.95/m}{330}{3834760}{2935885}{2577075}
\registerDiagram{Figures/part/moves/IIIlem1/IIIlem1_1_0/cmr/m/it/10.95/m}{331}{4281782}{2945226}{1957501}
\registerDiagram{Figures/part/moves/IIIlem1/IIIlem1_1_1/cmr/m/it/10.95/m}{332}{4281782}{2945226}{1957501}
\registerDiagram{Figures/part/moves/IIIlem1/IIIlem1_2_0/cmr/m/it/10.95/m}{333}{4281782}{2945226}{1957501}
\registerDiagram{Figures/part/moves/IIIlem1/IIIlem1_2_1/cmr/m/it/10.95/m}{334}{4281782}{2945226}{1957501}
\registerDiagram{Figures/part/moves/III0n/III0n_0/cmr/m/it/10.95/m}{335}{5076095}{2684143}{2317363}
\registerDiagram{Figures/part/moves/III0n/III0n_1/cmr/m/it/10.95/m}{336}{5076095}{2684143}{2317363}
\registerDiagram{Figures/part/moves/III0n/III0n_2/cmr/m/it/10.95/m}{337}{5076095}{2684143}{2317363}
\registerDiagram{Figures/part/moves/III0n/III0n_3/cmr/m/it/10.95/m}{338}{5076095}{2684143}{2317363}
\registerDiagram{Figures/part/moves/III0n/III0n_0/cmr/m/n/10.95/m}{339}{5065469}{2674845}{2316035}
\registerDiagram{Figures/part/moves/III0n/III0n_4/cmr/m/n/10.95/m}{340}{5065469}{2674845}{2316035}
\registerDiagram{Figures/part/moves/III0n/III0n_5/cmr/m/n/10.95/m}{341}{5065469}{2674845}{2316035}
\registerDiagram{Figures/part/moves/III0n/III0n_6/cmr/m/n/10.95/m}{342}{5065469}{2674845}{2316035}
\registerDiagram{Figures/part/moves/III0n/III0n_7/cmr/m/n/10.95/m}{343}{5065469}{2674845}{2316035}
\registerDiagram{Figures/part/moves/III0n/III0n_1/cmr/m/n/10.95/m}{344}{5065469}{2674845}{2316035}
\registerDiagram{Figures/part/moves/III0n/III0n_2/cmr/m/n/10.95/m}{345}{5065469}{2674845}{2316035}
\registerDiagram{Figures/part/moves/III0n/III0n_3/cmr/m/n/10.95/m}{346}{5065469}{2674845}{2316035}
\registerDiagram{Figures/part/moves/IIIlem2/IIIlem2_0/cmr/m/it/10.95/m}{347}{6800930}{3583855}{3217075}
\registerDiagram{Figures/part/moves/IIIlem2/IIIlem2_1/cmr/m/it/10.95/m}{348}{6800930}{3583855}{3217075}
\registerDiagram{Figures/part/moves/IIIlem2/IIIlem2_2/cmr/m/it/10.95/m}{349}{6800930}{3583855}{3217075}
\registerDiagram{Figures/part/moves/IIIlem2/IIIlem2_0/cmr/m/n/10.95/m}{350}{6790304}{3574557}{3215747}
\registerDiagram{Figures/part/moves/IIIlem2/IIIlem2_3/cmr/m/n/10.95/m}{351}{6790304}{3574557}{3215747}
\registerDiagram{Figures/part/moves/IIIlem2/IIIlem2_4/cmr/m/n/10.95/m}{352}{6790304}{3574557}{3215747}
\registerDiagram{Figures/part/moves/IIIlem2/IIIlem2_1/cmr/m/n/10.95/m}{353}{6790304}{3574557}{3215747}
\registerDiagram{Figures/part/moves/IIIlem2/IIIlem2_5/cmr/m/n/10.95/m}{354}{6790304}{3574557}{3215747}
\registerDiagram{Figures/part/moves/IIIlem2/IIIlem2_6/cmr/m/n/10.95/m}{355}{6790304}{3574557}{3215747}
\registerDiagram{Figures/part/moves/IIIlem2/IIIlem2_2/cmr/m/n/10.95/m}{356}{6790304}{3574557}{3215747}
\registerDiagram{Figures/part/moves/IIIcor/IIIcor_0/cmr/m/it/10.95/m}{357}{6800930}{3583855}{3217075}
\registerDiagram{Figures/part/moves/IIIcor/IIIcor_1/cmr/m/it/10.95/m}{358}{6800930}{3583855}{3217075}
\registerDiagram{Figures/part/moves/IIIcor/IIIcor_0/cmr/m/n/10.95/m}{359}{6790304}{3574557}{3215747}
\registerDiagram{Figures/part/moves/IIIcor/IIIcor_1/cmr/m/n/10.95/m}{360}{6790304}{3574557}{3215747}
\registerDiagram{Figures/part/moves/IIIcor/IIIcor_2/cmr/m/n/10.95/m}{361}{6790304}{3574557}{3215747}
\registerDiagram{Figures/part/moves/III1n_1/III11_21/cmr/m/it/10.95/m}{362}{5150684}{2758732}{2391952}
\registerDiagram{Figures/part/moves/III1n_1/III11_11/cmr/m/it/10.95/m}{363}{5150684}{2758732}{2391952}
\registerDiagram{Figures/part/moves/III1n_1/III11_22/cmr/m/it/10.95/m}{364}{5150684}{2758732}{2391952}
\registerDiagram{Figures/part/moves/III1n_1/III11_12/cmr/m/it/10.95/m}{365}{5150684}{2758732}{2391952}
\registerDiagram{Figures/part/moves/III1n_1/III1n_1_4/cmr/m/it/10.95/m}{366}{6800930}{3583855}{3217075}
\registerDiagram{Figures/part/moves/III1n_1/III1n_1_0/cmr/m/it/10.95/m}{367}{6800930}{3583855}{3217075}
\registerDiagram{Figures/part/moves/III1n_1/III1n_1_6/cmr/m/it/10.95/m}{368}{6800930}{3583855}{3217075}
\registerDiagram{Figures/part/moves/III1n_1/III1n_1_4/cmr/m/n/10.95/m}{369}{6790304}{3574557}{3215747}
\registerDiagram{Figures/part/moves/III1n_1/III1n_1_1/cmr/m/n/10.95/m}{370}{6790304}{3574557}{3215747}
\registerDiagram{Figures/part/moves/III1n_1/III1n_1_0/cmr/m/n/10.95/m}{371}{6790304}{3574557}{3215747}
\registerDiagram{Figures/part/moves/III1n_1/III1n_1_2/cmr/m/n/10.95/m}{372}{6790304}{3574557}{3215747}
\registerDiagram{Figures/part/moves/III1n_1/III1n_1_3/cmr/m/n/10.95/m}{373}{6790304}{3574557}{3215747}
\registerDiagram{Figures/part/moves/III1n_1/III1n_1_5/cmr/m/n/10.95/m}{374}{6790304}{3574557}{3215747}
\registerDiagram{Figures/part/moves/III1n_1/III1n_1_6/cmr/m/n/10.95/m}{375}{6790304}{3574557}{3215747}
\registerDiagram{Figures/part/moves/IIIkn_k/IIIkn_k_0/cmr/m/it/10.95/m}{376}{6800930}{3583855}{3217075}
\registerDiagram{Figures/part/moves/IIIkn_k/IIIkn_k_2/cmr/m/it/10.95/m}{377}{6800930}{3583855}{3217075}
\registerDiagram{Figures/part/moves/IIIkn_k/IIIkn_k_0/cmr/m/n/10.95/m}{378}{6790304}{3574557}{3215747}
\registerDiagram{Figures/part/moves/IIIkn_k/IIIkn_k_1/cmr/m/n/10.95/m}{379}{6790304}{3574557}{3215747}
\registerDiagram{Figures/part/moves/IIIkn_k/IIIkn_k_2/cmr/m/n/10.95/m}{380}{6790304}{3574557}{3215747}
\registerDiagram{Figures/part/moves/IIIkn_k/IIIkn_k_3/cmr/m/n/10.95/m}{381}{6790304}{3574557}{3215747}
\registerDiagram{Figures/part/moves/split/split_cross0/cmr/m/it/10.95/m}{382}{8693450}{4012542}{2671614}
\registerDiagram{Figures/part/moves/split/split_cross4/cmr/m/it/10.95/m}{383}{8693450}{2665464}{2671614}
\registerDiagram{Figures/part/moves/split/split_cross0/cmr/m/n/10.95/m}{384}{8682824}{4003244}{2670286}
\registerDiagram{Figures/part/moves/split/split_cross1/cmr/m/n/10.95/m}{385}{8682824}{2656166}{2670286}
\registerDiagram{Figures/part/moves/split/split_cross2/cmr/m/n/10.95/m}{386}{8682824}{2656166}{2670286}
\registerDiagram{Figures/part/moves/split/split_cross3/cmr/m/n/10.95/m}{387}{8682824}{2656166}{2670286}
\registerDiagram{Figures/part/moves/split/split_cross4/cmr/m/n/10.95/m}{388}{8682824}{2656166}{2670286}
\registerDiagram{Figures/part/moves/whirl/whirl0/cmr/m/it/10.95/m}{389}{5794002}{3080391}{2713611}
\registerDiagram{Figures/part/moves/whirl/whirl1/cmr/m/it/10.95/m}{390}{5794002}{3080391}{2713611}
\registerDiagram{Figures/part/moves/whirl/whirl2/cmr/m/it/10.95/m}{391}{5794002}{3080391}{2713611}
\registerDiagram{Figures/part/moves/whirl/whirl3/cmr/m/it/10.95/m}{392}{5794002}{3080391}{2713611}
\registerDiagram{Figures/part/moves/whirl/whirl4/cmr/m/it/10.95/m}{393}{5794002}{3080391}{2713611}
\registerDiagram{Figures/pargp/Reid/vertex/vertP/cmr/m/n/10.95/m}{394}{2100622}{1350925}{525945}
\registerDiagram{Figures/pargp/Reid/vertex/vertM0/cmr/m/n/10.95/m}{395}{2343040}{1350925}{992115}
\registerDiagram{Figures/pargp/Reid/vertex/vertM1/cmr/m/n/10.95/m}{396}{2343040}{1350925}{992115}
\registerDiagram{Figures/pargp/Reid/vertex/vertM2/cmr/m/n/10.95/m}{397}{2343040}{1350925}{992115}
\registerDiagram{Figures/pargp/Reid/clps/clps1/cmr/m/n/10.95/m}{398}{5322102}{1350925}{992115}
\registerDiagram{Figures/pargp/Reid/clps/clps2/cmr/m/n/10.95/m}{399}{5322102}{1350925}{992115}
\registerDiagram{Figures/pargp/Reid/deg1/deg120/cmr/m/it/10.95/m}{400}{3286006}{1360223}{993443}
\registerDiagram{Figures/pargp/Reid/deg1/deg121/cmr/m/it/10.95/m}{401}{3286006}{1360223}{993443}
\registerDiagram{Figures/pargp/Reid/deg1/deg10/cmr/m/it/10.95/m}{402}{3286006}{1360223}{993443}
\registerDiagram{Figures/pargp/Reid/deg1/deg11/cmr/m/it/10.95/m}{403}{3286006}{1360223}{993443}
\registerDiagram{Figures/pargp/Reid/In/In/cmr/m/it/10.95/m}{404}{4218346}{2292563}{1925783}
\registerDiagram{Figures/pargp/Reid/CycRmv/cyc0/cmr/m/it/10.95/m}{405}{9128022}{4418238}{3099026}
\registerDiagram{Figures/pargp/Reid/CycRmv/cyc1/cmr/m/it/10.95/m}{406}{9128022}{4418238}{3099026}
\registerDiagram{Figures/pargp/Reid/IImn/pReidII1/cmr/m/it/10.95/m}{407}{10654314}{1826393}{1459613}
\registerDiagram{Figures/pargp/Reid/IImn/pReidII2/cmr/m/it/10.95/m}{408}{10654314}{1826393}{1459613}
\registerDiagram{Figures/pargp/Reid/IIImn/pReidIII1/cmr/m/it/10.95/m}{409}{4218346}{2292563}{2710893}
\registerDiagram{Figures/pargp/Reid/IIImn/pReidIII2/cmr/m/it/10.95/m}{410}{5605258}{2292563}{2710893}
\registerDiagram{Figures/pargp/Reid/split/split0/cmr/m/it/10.95/m}{411}{4218346}{2292563}{1925783}
\registerDiagram{Figures/pargp/Reid/split/split1/cmr/m/it/10.95/m}{412}{4218346}{2292563}{1925783}
\registerDiagram{Figures/pargp/Reid/split/split2/cmr/m/it/10.95/m}{413}{4218346}{2292563}{1925783}
\registerDiagram{Figures/pargp/Reid/split/split3/cmr/m/it/10.95/m}{414}{4218346}{2292563}{1925783}
\registerDiagram{Figures/pargp/Reid/split/split4/cmr/m/it/10.95/m}{415}{4218346}{2292563}{1925783}
\registerDiagram{Figures/pargp/Reid/split/split20/cmr/m/it/10.95/m}{416}{4218346}{427884}{61104}
\registerDiagram{Figures/pargp/Reid/split/split21/cmr/m/it/10.95/m}{417}{4218346}{427884}{61104}
\registerDiagram{Figures/pargp/Reid/In/InEx00/cmr/m/n/10.95/m}{418}{8060031}{3547469}{3766702}
\registerDiagram{Figures/pargp/Reid/In/InEx0/cmr/m/n/10.95/m}{419}{8060031}{3547469}{3766702}
\registerDiagram{Figures/pargp/Reid/In/InEx10/cmr/m/n/10.95/m}{420}{8060031}{3547469}{3766702}
\registerDiagram{Figures/pargp/Reid/In/InEx1/cmr/m/n/10.95/m}{421}{8060031}{3547469}{3766702}
\registerDiagram{Figures/pargp/Reid/In/InEx2/cmr/m/n/10.95/m}{422}{8060031}{3547469}{3766702}
\registerDiagram{Figures/pargp/Reid/CycRmv/cycEx00/cmr/m/n/10.95/m}{423}{8060031}{3548882}{3766702}
\registerDiagram{Figures/pargp/Reid/CycRmv/cycEx0/cmr/m/n/10.95/m}{424}{8060031}{3548882}{3766702}
\registerDiagram{Figures/pargp/Reid/CycRmv/cycEx10/cmr/m/n/10.95/m}{425}{8060031}{3548882}{3766702}
\registerDiagram{Figures/pargp/Reid/CycRmv/cycEx1/cmr/m/n/10.95/m}{426}{8060031}{3548882}{3766702}
\registerDiagram{Figures/pargp/Reid/CycRmv/cycEx2/cmr/m/n/10.95/m}{427}{8060031}{3548882}{3766702}
\registerDiagram{Figures/pargp/vert_transfer/transfer10/cmr/m/it/10.95/m}{428}{7214702}{1826393}{1459613}
\registerDiagram{Figures/pargp/vert_transfer/transfer11/cmr/m/it/10.95/m}{429}{7214702}{1892624}{1525844}
\registerDiagram{Figures/pargp/vert_transfer/transfer20/cmr/m/it/10.95/m}{430}{7115033}{1826393}{1459613}
\registerDiagram{Figures/pargp/vert_transfer/transfer21/cmr/m/it/10.95/m}{431}{7115033}{1892624}{1525844}
\registerDiagram{Figures/pargp/vert_transfer/transfer30/cmr/m/it/10.95/m}{432}{7015364}{1826393}{1459613}
\registerDiagram{Figures/pargp/vert_transfer/transfer31/cmr/m/it/10.95/m}{433}{7015364}{1892624}{1525844}
\registerDiagram{Figures/pargp/deform/deform0/cmr/m/n/10.95/m}{434}{11346109}{3930356}{2643827}
\registerDiagram{Figures/pargp/deform/deform1/cmr/m/n/10.95/m}{435}{11346109}{3930356}{2643827}
\registerDiagram{Figures/pargp/deform/deform2/cmr/m/n/10.95/m}{436}{11346109}{3930356}{2643827}
\registerDiagram{Figures/pargp/deform/deform3/cmr/m/n/10.95/m}{437}{11346109}{3930356}{2643827}
\registerDiagram{Figures/pargp/deform/deform4/cmr/m/n/10.95/m}{438}{11346109}{3930356}{2643827}
\registerDiagram{Figures/pargp/deform/deform5/cmr/m/n/10.95/m}{439}{11457870}{3930356}{2643827}
\registerDiagram{Figures/pargp/deform/deform6/cmr/m/n/10.95/m}{440}{11346109}{3930356}{2643827}
\registerDiagram{Figures/part/alg/ex_part1/cmr/m/n/10/m}{441}{11367980}{2900828}{2643494}
\registerDiagram{Figures/part/alg/ex_part2/cmr/m/n/10/m}{442}{11367980}{2900828}{2643494}
\registerDiagram{Figures/part/alg/ex_part12/cmr/m/n/10/m}{443}{11367980}{4765507}{4508173}
\registerDiagram{Figures/part/alg/ex_part3/cmr/m/n/10/m}{444}{11367980}{2900828}{2643494}
\registerDiagram{Figures/part/alg/gen/pii/cmr/m/n/10.95/m}{445}{9414060}{2556263}{2367143}
\registerDiagram{Figures/part/alg/gen/pii_half/cmr/m/n/10.95/m}{446}{10812614}{2556263}{2367143}
\registerDiagram{Figures/part/alg/gen/sigmai/cmr/m/n/10.95/m}{447}{10812614}{2556263}{2367143}
\registerDiagram{Figures/part/alg/jp_plus0/cmr/m/n/10.95/m}{448}{478362}{1584010}{1225200}
\registerDiagram{Figures/part/alg/jp_plus1/cmr/m/n/10.95/m}{449}{2343040}{1584010}{1225200}
\registerDiagram{Figures/part/alg/jp_minus0/cmr/m/n/10.95/m}{450}{2343040}{1584010}{1225200}
\registerDiagram{Figures/part/alg/transposition2/cmr/m/n/10.95/m}{451}{2797018}{1584010}{1225200}
\registerDiagram{Figures/part/alg/transposition0/cmr/m/n/10.95/m}{452}{2343040}{1584010}{1225200}
\registerDiagram{Figures/part/alg/transposition1/cmr/m/n/10.95/m}{453}{2797018}{1584010}{1225200}
\registerDiagram{Figures/part/trace/tr_part0/cmr/m/n/10.95/m}{454}{5140058}{3215604}{2856794}
\registerDiagram{Figures/part/trace/tr_part/cmr/m/n/10.95/m}{455}{5393261}{3215604}{2856794}
\registerDiagram{Figures/part/trace/tr_pa/cmr/m/n/10.95/m}{456}{5993180}{3402069}{3043259}
\registerDiagram{Figures/part/trace/tr_pa0/cmr/m/n/10.95/m}{457}{5993180}{3402069}{3043259}
\registerDiagram{Figures/part/genBell/isometry/cmr/m/it/10.95/m}{458}{3729358}{1360223}{993443}
\registerDiagram{Figures/part/genBell/projection31/cmr/m/it/10.95/m}{459}{3729358}{2292563}{1925783}
\registerDiagram{Figures/part/genBell/projection32/cmr/m/it/10.95/m}{460}{3729358}{2292563}{1925783}
\registerDiagram{Figures/part/genBell/isometry1/cmr/m/n/10.95/m}{461}{3729358}{2283265}{1924455}
\registerDiagram{Figures/part/genBell/isometry2/cmr/m/n/10.95/m}{462}{3729358}{2283265}{1924455}
\registerDiagram{Figures/part/genBell/isometry3/cmr/m/n/10.95/m}{463}{3729358}{2283265}{1924455}
\registerDiagram{Figures/part/genBell/projection1/cmr/m/n/10.95/m}{464}{3729358}{2283265}{1924455}
\registerDiagram{Figures/part/genBell/projection21/cmr/m/n/10.95/m}{465}{3729358}{2283265}{1924455}
\registerDiagram{Figures/part/genBell/projection22/cmr/m/n/10.95/m}{466}{3729358}{2283265}{1924455}
\registerDiagram{Figures/part/genBell/projection31/cmr/m/n/10.95/m}{467}{3729358}{2283265}{1924455}
\registerDiagram{Figures/part/genBell/projection32/cmr/m/n/10.95/m}{468}{3729358}{2283265}{1924455}
\registerDiagram{Figures/pargp/Reid/genBell/genBell0/cmr/m/n/10.95/m}{469}{11693564}{3681774}{3322964}
\registerDiagram{Figures/pargp/Reid/genBell/genBell1/cmr/m/n/10.95/m}{470}{11693564}{3681774}{3322964}
\registerDiagram{Figures/FC/NPMPN/cmr/m/n/10.95/t}{471}{4686074}{1164446}{805636}
\registerDiagram{Figures/FC/NPNPN/cmr/m/n/10.95/t}{472}{4686074}{1164446}{805636}
\registerDiagram{Figures/FC/NPN/cmr/m/n/10.95/t}{473}{3194354}{1164446}{805636}
\makeatother

\usepackage{mathdots}
\usepackage{enumerate}
\usepackage{comment}
\usepackage{stmaryrd}
\usepackage[normalem]{ulem}
\usepackage[toc,page]{appendix}
\usepackage{multirow}
\usepackage{parskip}
\usepackage{placeins}
\usepackage[shortlabels]{enumitem}
\tikzset{
  symbol/.style={
    draw=none,
    every to/.append style={
      edge node={node [sloped, allow upside down, auto=false]{$#1$}}}
  }
}

\newtheorem{thm}{Theorem}[section]
\newtheorem{prop}[thm]{Proposition}
\newtheorem{lem}[thm]{Lemma}
\newtheorem{cor}[thm]{Corollary}

\newtheorem{thmalpha}{Theorem}

\theoremstyle{remark}

\theoremstyle{definition}
\newtheorem{ex}[thm]{Example}
\newtheorem{defn}[thm]{Definition}

\newtheorem{rmk}[thm]{Remark}

\DeclareMathOperator{\Int}{int}
\DeclareMathOperator{\ext}{ext}
\DeclareMathOperator{\tr}{tr}
\DeclareMathOperator{\Tr}{Tr}

\DeclareMathOperator{\End}{End}
\DeclareMathOperator{\id}{id}

\DeclareMathOperator{\spa}{span}
\DeclareMathOperator{\im}{Im}
\DeclareMathOperator{\sgn}{sgn}

\DeclareMathOperator{\length}{length}
\DeclareMathOperator{\coef}{coef}
\DeclareMathOperator{\Aut}{Aut}
\DeclareMathOperator{\Rep}{\mathsf{Rep}}
\DeclareMathOperator{\bdy}{\partial_{\text{data}}}
\DeclareMathOperator{\Aff}{Aff}
\DeclareMathOperator{\GL}{GL}

\pgfdeclarelayer{nodelayer}
\pgfdeclarelayer{edgelayer}
\pgfdeclarelayer{textlayer}
\pgfsetlayers{nodelayer,main,edgelayer,textlayer}

\newcommand{\thesis}{paper}

\usetikzlibrary{decorations.markings}
\usetikzlibrary{decorations.pathreplacing}

\allowdisplaybreaks

\title{Quantum Symmetries Associated to Two Intermediate Subfactors}
\author{Dietmar Bisch, Junhwi Lim}
\date{}

\AtEndDocument{%
  \par
  \noindent
  \medskip
  \begingroup
  \raggedright
    \textsc{Department of Mathematics, Vanderbilt University, Nashville, TN 37240, USA}\\
    \textit{E-mail address}: \texttt{dietmar.bisch@vanderbilt.edu}\\
    \medskip
    \textsc{Mathematical Sciences Institute, The Australian National University, Canberra, ACT 2601, Australia}\\
    \textit{E-mail address}: \texttt{junhwi.lim@anu.edu.au}
  \endgroup
  }
\begin{document}

\maketitle

\begin{abstract}
Jones showed in his groundbreaking work on subfactors that the 
Temperley-Lieb-Jones algebras constitute the basic
quantum symmetries of every subfactor with finite index 
\cite{MR696688}. If the subfactor has an intermediate subfactor, 
there are always additional quantum symmetries that were discovered 
in \cite{MR1437496} and given the name Fuss-Catalan algebras.
These are tensor-categorical
symmetries that have an algebraic-topological description as planar
algebras \cite{MR4374438}. We undertake here a systematic study of
planar algebras that arise when {\it two}
intermediate subfactors in general position are present.
More precisely, we find a presentation of planar algebras arising 
from a class of 
cocommuting squares including infinitely many group-subgroup inclusions. 
Using a novel evaluation algorithm, we establish evaluability and 
sphericality of our planar algebras. 
We show that the dimensions of the $n$-box spaces are given by generalized 
Bell numbers \cite{MR1994571,MR1977771} that originally 
appear in the boson normal ordering problem. To this end, we
introduce a set partition valued invariant of bimodule intertwiners 
and establish an isomorphism between partition algebras and certain planar 
subalgebras. Finally, we prove that the associated tensor categories are 
equivalent to the
representation categories of symmetric groups without assuming that the categories are braided.
\end{abstract}

\tableofcontents

\section{Introduction} \label{CH1_Introduction}

Finite index subfactors $N$ of a $\rm{II}_1$ factor $M$ naturally
represent symmetries of $M$ that generalize classical group symmetries
given by (outer) automorphisms of $M$. Moreover, subfactors give rise to
interesting tensor categories of subfactor representations that 
go beyond those encoded by groups and their representation theory. These
{\it generalized} or {\it quantum symmetries} have led to many 
fruitful connections of the theory of subfactors with other seemingly 
distant branches of mathematics, such as low dimensional topology, 
mathematical physics, and tensor categories. The quantum symmetries 
encoded by a subfactor $N\subset M$ have two equivalent pictorial 
descriptions, namely as Jones' planar algebra and as the graphical calculus 
for strictly pivotal $2$-categories \cite{MR4374438, MR4419534}. They
turn out to be very powerful tools to analyze the structure of subfactors 
and to advance their classification. In the pictorial language, 
computations can often be simplified as a complicated formula
is replaced by a single diagram. 

It is natural to ask what what the minimal structure is that one should
expect for the quantum symmetries (or planar algebras) arising from
subfactors. Jones showed that for an arbitrary finite index subfactor 
$N\subset M$, its planar algebra must contain the Temperley-Lieb-Jones 
algebras as subalgebras \cite{MR696688}. Bisch and Jones showed that when 
an intermediate subfactor $N\subset P\subset M$ is present, the planar 
algebra always contains what they called the Fuss-Catalan algebras in 
\cite{MR1437496}. They extended their result in the same paper to a chain 
$N\subset P^{(1)}\subset P^{(2)}\subset \cdots \subset P^{(n)}\subset M$ 
of intermediate subfactors. However, determining the quantum symmetries
of a subfactor that contains {\it two} intermediate subfactors 
$N\subset P,Q\subset M$ {\it in general position} is much harder and wide open. 
Unlike in the case when precisely {\it one} intermediae subfactor is
present, the answer will depend on the planar algebras of all four 
inclusions $N\subset P$, $P\subset M$, $N\subset Q$ and $Q\subset M$. 
The simplest situation to consider is when $N\subset P,Q\subset M$ 
forms a symmetric commuting square, and the associated planar algebra 
satisfies a relation reminiscent of the Reidemeister type II move in 
knot theory \cite{MR4374438}.

Recall that a \textit{commuting square} is a quadrilateral 
$N\subset P,Q\subset M$ of $\rm{II}_1$ factors such that the angle 
between $P$ and $Q$ is $\frac{\pi}{2}$ \cite{MR703810,MR1338739}. 
However, for noncommuting quadrilaterals the intermediate subfactors 
$P$ and $Q$ attain angles other than $\frac{\pi}{2}$. Thus, understanding 
the structure of noncommuting quadrilaterals $N\subset P,Q\subset M$ is 
crucial for understanding the entire lattice structure of intermediate
subfactors of a subfactor $N\subset M$ in general. 

Noncommuting quadrilaterals have been studied by several authors.
Grossman and Jones showed that there are only two noncommuting quadrilaterals whose elementary inclusions $N\subset P$, $P\subset M$, $N\subset Q$ and $Q\subset M$ have minimal symmetries, namely are given by the Temperley-Lieb-Jones planar algebra \cite{MR2257402}: The group-subgroup quadrilateral $N=M^{S_3}\subset P,Q\subset M$ where $P$ and $Q$ are the fixed point subalgebras under the action of $\mathbb{Z}/2\mathbb{Z}$ generated by the transpositions $(1 \ 2)$ and $(2 \ 3)$, respectively, and a self-dual quadrilateral $N\subset P,Q\subset M$ with $[M:N]=(2+\sqrt{2})^2$ whose planar algebra is the same as that coming from a GHJ subfactor \cite{MR999799}. Grossman and Izumi showed that there are exactly seven noncommuting quadrilaterals whose elementary inclusions have index $\le 4$ \cite{MR2418197}. 
In addition to these examples, they also discovered several other noncommuting quadrilaterals such that at least one of the inclusion has index greater than $4$. One interesting example is a cocommuting quadrilateral with $P\subset M$ and $Q\subset M$ being the Haagerup subfactor introduced in \cite{MR1686551}. Asaeda and Grossman showed the existence of a cocommuting square with $P\subset M$ and $Q\subset M$ being the Asaeda-Haagerup subfactor in \cite{MR1686551} and $N\subset P$ and $N\subset Q$ being what they call the AH+1 subfactor \cite{MR2812458}. Grossman showed that there is a quadrilateral such that $P\subset M$ and $Q\subset M$ are the AH+1 subfactors and $N\subset P$ and $N\subset Q$ are what he calls AH+2 subfactors \cite{MR3635670}. Bakshi and Guin constructed examples of integer index quadrilaterals given by pairs of spin model subfactors and their intersection \cite{MR4929087}.

Identifying the planar algebra of a quadrilateral of $\rm{II}_1$ factors is a particularly challenging problem for several reasons. First, there is no universal structure of the planar algebra. For instance, consider $H\le G$ an inclusion of finite groups and $K$ a conjugate of $H$ such that $H\cap K=\{1\}$ and $\langle H,K \rangle=G$. Then for $H= \mathbb{Z}/6\mathbb{Z}\le (\mathbb{Z}/7\mathbb{Z})\rtimes (\mathbb{Z}/6\mathbb{Z})=G$ and $H= \mathbb{Z}/3\mathbb{Z}\le (\mathbb{Z}/7\mathbb{Z})\rtimes (\mathbb{Z}/3\mathbb{Z})=G$, the planar algebras for the quadrilaterals $M^{G}\subset M^{H},M^{K}\subset M$ satisfy different skein relations. Thus, to study the planar algebras of quadrilaterals of subfactors, one has to fix a class of subfactors with certain properties and try to identify a presentation of the associated planar algebras.

Second, it is difficult to find natural conditions to impose on quadrilaterals. To find such conditions, one could look at a class of examples, see which properties hold in general and then check whether they induce a complete set of relations for a planar algebra. Unfortunately, the number of known examples is not large enough to detect patterns that the planar algebras share.

Lastly, the dimension of the planar algebra associated to a quadrilateral is too large. Table \ref{dimension data} shows the dimensions of $n$-box spaces of the planar algebras for various classes of subfactors with generic indices. In the case investigated in this paper, the $4$-box space has dimension $1657$. To understand the structure of the entire planar algebra, we computed thousands of elements of the possible $4$-box space using MATLAB. Then we extracted skein relations from linearly dependent subsets, and excluded redundant elements to obtain the $1657$ basis elements.
This work was inevitable, since there is a skein relation that can only be found in the $4$-box space, and the precise dimension of this space was required to work out a conjecture for the (combinatorial) structure of the entire planar algebra based on OEIS \cite{OEIS_A020556,OEIS_A182930}.

\begin{table}[h]
\begin{center}
\begin{tabular}{|c | c|| c| c| c| c|} 
 \hline
 \textbf{Inclusion} &\textbf{Planar Algebra} & \textbf{1-box}& \textbf{2-box}& \textbf{3-box}& \textbf{4-box}\\ [0.5ex] 
 \hline
 \hline
Subfactor &Temperley-Lieb-Jones&1&2&5&14\\
\hline
Intermediate subfactor&Fuss-Catalan-Bisch-Jones&1&3&12&55\\
 \hline
Symmetric &Reidemeister&\multirow{ 2}{*}{1}&\multirow{ 2}{*}{4}&\multirow{ 2}{*}{25}&\multirow{ 2}{*}{196}\\
commuting square&type II move holds&&&&\\
 \hline
Quadrilateral &\multirow{ 2}{*}{$\widetilde{\mathcal{M}}$ in this {\thesis}}&\multirow{ 2}{*}{1}&\multirow{ 2}{*}{7}&\multirow{ 2}{*}{87}&\multirow{ 2}{*}{\textbf{1657}}\\
satisfying \ref{index condition_intro}-\ref{commuting condition 2_intro}&&&&&\\
\hline
 
\end{tabular}
\end{center}
\caption{Dimension data for planar algebras}
\label{dimension data}
\end{table}

Motivated by examples induced from finite group actions, we studied irreducible quadrilaterals $N\subset P,Q\subset M$ satisfying the following natural conditions: (See Section \ref{CH4_PBA cocomm} for notation.)
\begin{enumerate}[label=\textbf{(C\arabic*)},midpenalty=10000]
    \item $[P:N]=[Q:N]=[M:P]+1=[M:Q]+1$. \label{index condition_intro}
    \item $p_2q_2=e_2$. 
    \label{cocommuting square_intro}
    \item $p_1q_1p_1=\lambda p_1+(1-\lambda)e_1$ and $q_1p_1q_1=\lambda q_1+(1-\lambda)e_1$ for some $\lambda\in(0,1)$,\label{lin comb Jones_intro}
    \item $[e_{P_1Q_1},e_{Q_1P_1}]=0$, 
    \label{commuting condition 1_intro}
    \item $[e_{Mp_1q_1p_0p_2q_1M},e_{Mq_1p_0p_2q_1p_1M}]=0$, 
    \label{commuting condition 2_intro}
\end{enumerate}
Examples of such quadrilaterals with arbitrary integer indices are provided in Section \ref{CH6_Examples}. These include group-subgroup quadrilaterals of the form $M^{\Aff(\mathbb{F})}\subset M^{\GL(\mathbb{F})},M^K\subset M$ where $\mathbb{F}$ is a finite field and $K$ is a conjugate of the general linear group $\GL(\mathbb{F})$ in the affine group $\Aff(\mathbb{F})$. The above conditions have the following diagrammatic expressions:
\begin{thmalpha}[Theorem \ref{fundamental relations}]\label{fundamental relations alpha}
    Let $N\subset P,Q\subset M$ be an irreducible quadrilateral satisfying \ref{index condition_intro}. Then $N\subset P,Q\subset M$ satisfies \ref{cocommuting square_intro}-\ref{commuting condition 2_intro} if and only if the following skein relations hold:
    \begin{align*}
    \text{1) }& \tikzfig{Figures/skein/ReidIIN/ReidIIN}=\frac{\alpha}{\beta}\tikzfig{Figures/skein/ReidIIN/ReidIIN0}
    &\text{2) }& \tikzfig{Figures/skein/NNred/NNreduction}=\tikzfig{Figures/skein/NNred/NNreduction1}\\
    \text{3) }&
    \tikzfig{Figures/skein/flower/flower1}=\tikzfig{Figures/skein/flower/flower2}
    &\text{4) }&
    \tikzfig{Figures/skein/flower/flowerN1}=\tikzfig{Figures/skein/flower/flowerN2}\\
    \text{5) }& \tikzfig{Figures/skein/bubble/bubble_pop11}=\beta \cdot \tikzfig{Figures/skein/bubble/bubble_pop12}
    &
    \text{6) }& \tikzfig{Figures/skein/bubble/bubble_pop21}=\alpha \cdot \tikzfig{Figures/skein/bubble/bubble_pop22}
    \end{align*}
    where $\alpha=[P:N]^{1/2}=[Q:N]^{1/2}$ and $\beta=[M:P]^{1/2}=[M:Q]^{1/2}$.
\end{thmalpha}
For the definition of colors, strings,  and crossings, see Section \ref{CH4_PBA cocomm}.
It is natural to ask whether the above relations constitute a complete presentation of the planar algebra associated to a quadrilateral. This paper is dedicated to the proof of the following theorem:

\begin{thmalpha}[Theorem \ref{C* condition}]\label{quadrilateral PA_alpha}
    Let $\widetilde{\mathcal{M}}$ be the planar algebra generated by a unitary element satisfying the skein relations in Theorem \ref{fundamental relations alpha} together with appropriate loop parameters. Then the quotient $\mathcal{M}$ of $\widetilde{\mathcal{M}}$ by the ideal of elements $x$ with $\Tr(x^*x)=0$ is a planar algebra of a quadrilateral if and only if $\alpha^2\in\mathbb{N}_{\ge3}$.
\end{thmalpha}

To show this, there are four conditions to verify: 1) Any closed diagrams can be reduced to a scalar and do not depend on the type or the order of the relations applied; 2) The planar algebra is spherical; 3) Every vector space of the planar algebra is finite dimensional; 4) The trace is positive and faithful. 

Condition 1) can be viewed as a $2$-dimensional analogue of the word problem in group theory. This is required since closed diagrams represent trace values of operators. There is no known universal algorithm for verifying this. Under some assumptions, certain techniques such as the \textit{jellyfish algorithm} \cite{MR2979509}, the \textit{exchange relations} \cite{MR1262294,MR1950890,MR1988536} or the \textit{Yang-Baxter relations} \cite{YBrel} can be applied. None of these approaches are used in our proof, because there is no natural choice of generators to apply the jellyfish algorithm, the exchange relations do not solely imply the condition, and the Yang-Baxter relations do not hold. Instead, we introduce a novel algorithm for the proof. The key idea is either to reduce the regions that represent the factor $M$ into smaller pieces until they disappear or to show that the diagram is $0$ when this is not possible. The algorithm is described in graph theoretical language for clarity.
The proof of consistency of applying our skein relations uses the existence of infinitely many examples and that rational functions are uniquely determined by their value at infinitely many points.  

Condition 2) is equivalent to extremality of the subfactor $N\subset M$ \cite[Theorem 4.2.1]{MR4374438}. This is implied by irreducibility of the subfactor. Irreducibility is obtained as a byproduct of the proof of Condition 1).

Condition 3) is equivalent to finite dimensionality of higher relative commutants of the subfactor. This is automatic if Condition 1) and 4) hold. Indeed, the bound for the dimension can be expressed in terms of the dimension of the corresponding bimodule \cite[Lemma 3.2]{MR1444286}, \cite[Proposition 2.2.8]{MR3204665}. We actually compute the exact dimensions by proving the following theorem:
\begin{thmalpha}[Corollary \ref{partition algebra isomorphism}]\label{partitioin algebra_intro}
    The planar subalgebra $\widetilde{\mathcal{P}}$ of $\widetilde{\mathcal{M}}$ associated to $N\subset P$ is isomorphic to the partition algebra. 
\end{thmalpha}
\textit{Partition algebras} are vector spaces of formal linear combinations of set partitions with a certain multiplication. They arise naturally in algebraic combinatorics \cite{MR2143201}, statistical mechanics \cite{MR1103994,MR1265453,MR1399030,MR1768036,MR1317365}, and tensor categories \cite{MR2348906,MR2737787,MR3242743}.
As a direct consequence of Theorem \ref{partitioin algebra_intro}, the dimension of the $n$-box space of $\widetilde{\mathcal{P}}$ is the $n$-th Bell number. For the proof, we introduce a set partition invariant and a Laurent polynomial invariant for diagrams and use the partition algebra presentation of Halverson and Ram \cite{MR2143201}. As a corollary, we obtain that the dimension of the $n$-box space of $\widetilde{\mathcal{M}}$ is the generalized Bell numbers $B_{2,2}(n)$ in the sense of Blasiak, Penson and Solomon  \cite{MR1977771,MR1994571}. These numbers were originally studied as the solutions to the boson normal ordering problem. Their combinatorial interpretation is given in \cite{MR3141626}.

Condition 4) must hold, since the trace of a $\rm{II}_1$ factor is positive and faithful. We show that this holds if and only if $\alpha^2\in \mathbb{N}_{\ge3}$. The if-part is proved by the construction of examples. The only if-part is proved by constructing a projection with a negative trace. Thanks to Theorem \ref{partitioin algebra_intro}, we can find this projection in the partition algebra.

Surprisingly, the computation not only identifies the tensor category that corresponds to $\widetilde{\mathcal{M}}$, but also gives rise to the Deligne category $\underline{\Rep}(S_t)$ \cite{MR2348906,MR2737787,MR3242743} from the subfactor context. More precisely, without assuming that the category is braided, we show the following theorem:
\begin{thmalpha}[Corollary \ref{RepSn}, \ref{fixed point algebra}]\label{Deligne_intro}
    The tensor category corresponding to the planar algebra $\widetilde{\mathcal{M}}$ is the Deligne category $\underline{\Rep}(S_t)$ with $t=\alpha^2$. If $n:=\alpha^2\in\mathbb{N}_{\ge3}$, then the tensor category corresponding to the quotient planar algebra $\mathcal{M}$ is the representation category $\Rep(S_n)$ of the symmetric group $S_n$, and  $\mathcal{M}$ is the quadrilateral planar algebra of $M^{S_n}\subset M^{S_{n-1}}, M^{S_{n-1}^{(n-1\ n)}}\subset M^{S_{n-1}}$.
\end{thmalpha}

In Section \ref{CH2_Subfactors}, we collect some facts about finite index 
subfactors and fix the notation. In Section \ref{CH3_PA}, we recall 
what we need about planar algebras and explain their categorical 
interpretation. In Section \ref{CH4_PBA cocomm}, we prove Theorem \ref{fundamental relations alpha}. 
Sections \ref{CH5_PBA Alg}-\ref{CH6_Partition} are dedicated to proving Theorem \ref{quadrilateral PA_alpha}. In Section \ref{CH5_PBA Alg}, we generalize the skein relations in Theorem \ref{fundamental relations alpha} and use them to establish an algorithm that reduces any closed diagram to a scalar. Moreover, we show irreducibility. In Section \ref{CH6_Examples}, we provide examples of quadrilaterals with arbitrary integer indices satisfying \ref{index condition_intro}-\ref{commuting condition 2_intro}. Using these examples, we show that the scalar obtained from a closed diagram is consistent regardless of the type and order of skein relations applied to it. In Section \ref{CH6_Partition}, we prove Theorem \ref{partitioin algebra_intro}, use it to compute the dimension of the box 
spaces and show positivity of the planar algebras, and conclude by 
proving Theorem \ref{Deligne_intro}.

\medskip

\textbf{AI Statement.} This paper constitutes part of the second author's
PhD thesis at Vanderbilt University which was completed in May 2026. No 
LLM's were used in this work.

\textbf{Acknowledgements.} The second author would like to thank Jineon Baek, 
Anna Marie Bohmann, Pinhas Grossman, Yixuan Huang, Corey Jones, Zhengwei Liu, 
Dan Margalit, Dave Penneys, Emily Peters, Christoph Schweigert, Noah Snyder, 
Feng Xu, and Makoto Yamashita for helpful comments and conversations. The 
authors would like to acknowledge partial support by US ARO grant 
W911NF-23-1-0026.


\section{Subfactors}\label{CH2_Subfactors}

In this section, we recall some basic facts about subfactors and fix the
notation. See \cite{MR696688, MR860811, MR965748, MR1424954} for more
details. A \textit{subfactor} is a unital inclusion of
$\rm{II}_1$ factors $N\subset M$, and we will assume that the  
\textit{Jones index} $[M:N]$ is finite \cite{MR696688}. We denote by 
$L^2(M)$ the GNS Hilbert space associated to $M$ and the unique 
normalized trace $\tr$ on $M$. 
The \textit{Jones projection} $e_1$ for $N\subset M$ is the orthogonal projection $e_1:L^2(M)\twoheadrightarrow L^2(N)$. It implements the trace-preserving conditional expectation from $M$ to $N$. The von Neumann algebra $M_1=\langle M,e_1\rangle$ generated by $M$ and $e_1$ in $\mathcal{B}(L^2(M))$ is called the \textit{basic construction} of the subfactor $N\subset M$, denoted by $N\subset M\stackrel{e_1}{\subset} M_1$ \cite{MR696688}. If $[M:N]<\infty$ then $M_1$ is also $\rm{II}_1$ factor with $[M_1:M]=[M:N]$. 
Moreover, we have $M_1=Me_1M$. The action of $M_1$ on $L^2(M)$ is given by 
$$
x\cdot \hat{y}=[M:N]E_{M}^{M_1}(xye_1)
$$
where $x\in M_1$, $\hat{y}$ is the image of $y\in M$ in $L^2(M)$, and $E_M^{M_1}$ is the unique trace-preserving conditional expectation from $M_1$ to $M$. The \textit{downward basic construction} is a $\rm{II}_1$ subfactor $N_1\subset N$ such that $N_1\subset N\subset M$ is isomorphic to the basic construction \cite[Corollary 3.1.9]{MR696688}. Such an $N_1$ exists and is unique up to conjugation by a unitary in $N$.

By iterating the basic construction for a finite index $\rm{II}_1$ subfactor $N\subset M$, we obtain the \textit{Jones tower} of $\rm{II}_1$ factors
$$
N\ \subset \ M\ \stackrel{e_1}{\subset}\ M_1\ \stackrel{e_2}{\subset}\  M_2\ \stackrel{e_3}{\subset}\ \cdots
$$
where $e_i$ is the Jones projection for the inclusion $M_{i-2}\subset M_{i-1}$. 
The inclusions $N\subset M_k\subset M_{2k+1}$ and $M\subset M_k\subset M_{2k}$ are isomorphic to the basic constructions with the Jones projections given by
\begin{align*}
    &[M:N]^{\frac{k(k+1)}{2}}(e_{k+1}e_k\cdots e_1)(e_{k+2}e_{k+1}\cdots e_2)\cdots (e_{2k+1}e_{2k}\cdots e_{k+1}),\\
    &[M:N]^{\frac{k(k-1)}{2}}(e_{k+1}e_k\cdots e_2)(e_{k+2}e_{k+1}\cdots e_3)\cdots (e_{2k}e_{2k-1}\cdots e_{k+1}),
\end{align*}
respectively \cite[Theorem 2.6]{MR965748}.
The Jones projections $e_i$ satisfy the following relations \cite[Theorem 4.3.1]{MR696688}:
\begin{align}
    e_i^2=&e_i=e_i^*,&
    e_ie_{i\pm1}e_i&=\frac{1}{[M:N]}e_i,&
    e_ie_j&=e_je_i\ \ \text{ if }|j-i|\ge2.\label{TLJ}
\end{align}
The elements $[M:N]^{1/2}e_i$ satisfy the relations of the Temperley-Lieb algebra $TL_n([M:N]^{1/2})$ \cite{MR498284}.
The algebras $M_i'\cap M_j$ for $-1\le i\le j$ are called \textit{higher relative commutants} with the convention $M_{-1}=N$ and $M_0=M$. The higher relative commutants are multimatrix algebras.
If $N'\cap M=\mathbb{C}1$, we say that a subfactor $N\subset M$ is \textit{irreducible}. If the restrictions of the unique normalized traces on $N'\cap \mathcal{B}(L^2(M))$ and $M$ to $N'\cap M$ coincide, we say that $N\subset M$ is \textit{extremal}. 
The \textit{standard invariant} of a finite index $\rm{II}_1$ subfactor $N\subset M$ is the array of higher relative commutants
$$
\begin{tikzcd}
\mathbb{C}1=N'\cap N\arrow[r,symbol=\subset]&N'\cap M\arrow[r,symbol=\subset]&N'\cap M_1\arrow[r,symbol=\subset]&N'\cap M_2\arrow[r,symbol=\subset]&\cdots\\ 
&\mathbb{C}1=M'\cap M\arrow[r,symbol=\subset]\arrow[u,symbol=\subset]&M'\cap M_1\arrow[r,symbol=\subset]\arrow[u,symbol=\subset]&M'\cap M_2\arrow[r,symbol=\subset]\arrow[u,symbol=\subset]&\cdots
\end{tikzcd}.
$$
We do not need to include other higher relative commutants to define the standard invariant, since for all $-1\le i < j$ there is a canonical isomorphism from $M_i'\cap M_j$ to $M_{i+2}'\cap M_{j+2}$ that maps $M_{i}'\cap M_{j-1}$ and $M_{i+1}'\cap M_{j}$ to $M_{i+2}'\cap M_{j+1}$ and $M_{i+3}'\cap M_{j+2}$, respectively \cite[1.5. Proposition]{MR860811}. 


\medskip
The left and the right multiplications induce $N-N$, $N-M$, $M-N$, $M-M$ bimodule structures on the GNS Hilbert space $L^2(M)$ denoted by ${}_NL^2(M)_N$, ${}_NL^2(M)_M$, ${}_ML^2(M)_N$ and ${}_ML^2(M)_M$. For finite index subfactors $N\subset M$, we have that 
\begin{align*}
    N'\cap M_{2k-1}&\cong \End(({}_NL^2(M)\otimes_M L^2(M)_N)^{\otimes_N k}), 
    \\N'\cap M_{2k}&\cong \End(({}_NL^2(M)\otimes_M L^2(M)_N)^{\otimes_N k}\otimes_N L^2(M)_M),\\
    M'\cap M_{2k}&\cong \End(({}_ML^2(M)\otimes_N L^2(M)_M)^{\otimes_N k}),
    \\M'\cap M_{2k+1}&\cong \End(({}_ML^2(M)\otimes_N L^2(M)_M)^{\otimes_N k}\otimes_M L^2(M)_N). 
\end{align*}
where the tensor products $\otimes_N$ and $\otimes_M$ are the \textit{Connes relative tensor products}. The bimodule ${}_NL^2(M)_M$ together with the dual bimodule ${}_ML^2(M)_N$ generates a $2$-category $\mathcal{C}$ with objects $N$ and $M$, the $1$-morphism categories of $N-N$, $N-M$, $M-N$, and $M-M$ bimodules obtained as the relative tensor product of ${}_NL^2(M)_M$ and ${}_ML^2(M)_N$, and $2$-morphism spaces of bimodule intertwiners. The $2$-category $\mathcal{C}$ admits a pivotal structure such that the induced right and left normalized trace coincide with the tracial states induced by those of $M$ and $N'$, and $\mathcal{C}$ is strictly pivotal \cite{MR4374438}.
The standard invariant and the pivotal $2$-category are equivalent invariants for finite index subfactors.

There is a graphical calculus for the Jones projections originally introduced by Kauffman \cite{MR958895}. First, we represent the factors $N$ and $M$ as colored region and the $N-M$ bimodule ${}_NL^2(M)_M$ and its dual $M-N$ bimodule ${}_ML^2(M)_N$ as follows: 
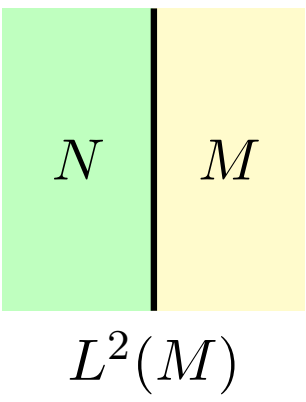
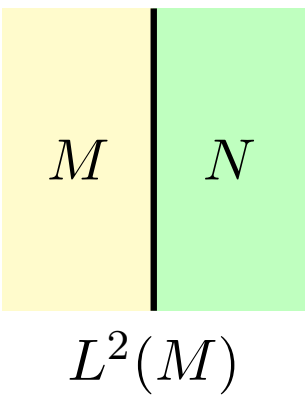
\begin{align*}
    N&=\tikzfig{Figures/colors/colorN},&
    M&=\tikzfig{Figures/colors/colorM},&{}_N L^2(M)_M&=\tikzfig{Figures/PA/TL/TLobNM},& {}_M L^2(M)_N&=\tikzfig{Figures/PA/TL/TLobMN},
\end{align*}
Whenever we take the relative tensor product, we concatenate the diagrams for the bimodules horizontally. For instance, we have
\begin{align*}
    {}_N L^2(M)\otimes_M L^2(M)_N&=\tikzfig{Figures/PA/TL/TLobNMN},&{}_M L^2(M)\otimes_N L^2(M)_M&=\tikzfig{Figures/PA/TL/TLobMNM}.
\end{align*}
The diagrams for the Jones projections are given by the following:
\begin{align*}
    \delta e_1&=\tikzfig{Figures/PA/TL/TLe1},&
    \delta e_2&=\tikzfig{Figures/PA/TL/TLe2},&
    \delta e_3&=\tikzfig{Figures/PA/TL/TLe3}.
\end{align*}
where $\delta=[M:N]^{1/2}$. These are regarded as bimodule intertwiners. One can see their domain and codomain, by reading the coloring patterns in a thin neighborhood of the bottom and the top edges, respectively.
Whenever we take the product, say $xy$, we stack the diagram of $x$ at the top of the diagram of $y$. If this creates loops, we multiply a scalar factor of $\delta$ for each loop and delete the loop. Isotopy of a diagram does not change the element that it represents. With these conventions, it is easy to verify \eqref{TLJ}:
\begin{align*}
    e_1e_2e_1=\frac{1}{\delta^3}&\tikzfig{Figures/PA/TL/TLe1e2e1}=\frac{1}{\delta^3}\tikzfig{Figures/PA/TL/TLe1}=\frac{1}{\delta^2}e_1.\\
    e_1e_3=\frac{1}{\delta^2}&\tikzfig{Figures/PA/TL/TLe1e3} =\frac{1}{\delta^2}\ \tikzfig{Figures/PA/TL/TLe13}=e_3e_1.\\
    e_1^2=\frac{1}{\delta ^2}&\tikzfig{Figures/PA/TL/TLe1e1}= \frac{\delta }{\delta^2}\ \tikzfig{Figures/PA/TL/TLe1}=e_1.
\end{align*}


\section{Planar Algebras}\label{CH3_PA}
\subsection{Planar Algebras}
Jones introduced the notion of a \textit{planar algebra} as a diagrammatic description of the standard invariant of a subfactor $N\subset M$ \cite{MR4374438}. It is known that planar algebras are equivalent to a strictly pivotal $2$-categories. Jones also introduced the notion of a \textit{subfactor planar algebra} which is equivalent to strictly pivotal, spherical C*-2-category with two objects, representing the factors $N$ and $M$, generated by a single $1$-morphism from $N$ to $M$ representing the bimodule ${}_NL^2(M)_M$. While the definition of pivotal 2-categories puts emphasis on $2$-morphism and their horizontal and vertical compositions, the definition of planar algebras identifies the $2$-morphisms up to the Frobenius reciprocity, and compositions are replaced by the action of planar operads, called \textit{tangles}. For the reader's convenience, we recall the terminologies and notations used in planar algebras. See also \cite{Jo11,Jo19}.


\begin{defn}
    A \textit{(vanilla) planar tangle} $T$ consists of the following data:
    \begin{enumerate}
        \item A smooth disk $D_T$, i.e. an image of a closed unit ball (resp. an interval or a circle) in $\mathbb{R}^2$.
        \item A finite collection $\mathfrak{D}(T)$ of disjoint smooth disks in the interior of $D_T$.
        \item A finite number of \textit{marked points} on the boundaries of the disks in $\mathfrak{D}(T)\cup\{D_T\}$.
        \item A finite collection $\mathfrak{S}(T)$ of disjoint smooth curves in $D_T$, called \textit{strings}, which do not intersect in the interior of any $D\in\mathfrak{D}(T)$. The boundary points of the strings and the marked points of $D_T$ and $D\in\mathfrak{D}(T)$ coincide. The strings meet the boundaries of the disks transversally.
    \end{enumerate}
    The connected components of $\Int D_T\setminus (\bigcup_{D\in\mathfrak{D}(T)}D\cup\bigcup_{s\in\mathfrak{S}(T)} s) $ are called the \textit{regions} of $T$. The set of regions of $T$ is denoted by $\mathfrak{R}(T)$. The connected components of $\partial  D\setminus \{\text{marked points of }D\}$ are called the \textit{intervals} of $D$.
    Each $D\in\mathfrak{D}(T)\cup\{D_T\}$ has a unique interval called the \textit{marked interval}. It is marked with $\star$ in a diagram. If $D$ has $n_D$ marked points, then we label them from $1$ to $n_D$ in clockwise order starting from the first one after the marked interval. If $n_{D_T}=n$, we call $T$ an \textit{planar $n$-tangle}. 
\end{defn}

The smooth disks will often be drawn as rectangles with rounded corners, as they are diffeomorphic. In this case, the left side of the rectangle will always be regarded as the marked interval, and the $\star$ mark for the marked interval will be omitted.

\begin{defn}
    Let $T_1$ and $T_2$ be planar tangles such that $D_{T_2}=D$ for some $D\in\mathfrak{D}(T_1)$ and the marked points of $D_{T_2}$ and $D$ coincide. Then $T_1\circ_D T_2$ is the planar tangle obtained by gluing $T_1$ and $T_2$, removing the boundary of $D_{T_2}$, and smoothening the strings that share endpoints.
\end{defn}

\begin{defn}
    A planar tangle $T$ is called \textit{shaded} if each of its regions is either unshaded ($+$) or shaded ($-$) in a way that any two adjacent regions have different shadings. i.e. there is a function from $\mathfrak{R}(T)$ to $\{+,-\}$ in a way that any two regions whose boundaries intersect are assigned with different signs.
\end{defn}

In most of the literature, the unshaded regions are left as white and the shaded regions are colored in gray in the diagram. For consistency with the quadrilateral planar algebra, which we will introduce later, we color the unshaded regions in green and the shaded regions in yellow.

For a planar tangle $T$ and a disk $D\in\mathfrak{D}(T)\cup\{D_T\}$ define the \textit{boundary data} $\bdy D$ as the number $n_D$ of marked point of $D$. If a planar tangle $T$ is shaded, all disks have an even number of marked points. For each $D\in \mathfrak{D}(T)\cup\{D_T\}$, define the \textit{boundary data} $\bdy D\in\mathbb{Z}_{\ge0}\times\{+,-\}$ by
$$
\bdy D=(n_D,\pm)
$$
where $2n_D$ is the number of marked points of $D$ and the second entry is the shading of the region whose boundary intersects with the marked interval of $D$.

\begin{defn}\label{shaded planar algebra}
    A \textit{shaded planar algebra} $\mathcal{P}$ is a collection $\{\mathcal{P}_{n,\sgn}:n\in\mathbb{Z}_{\ge 0}, \sgn\in\{+,-\}\}$ of $\mathbb{C}$-vector spaces together with linear maps
    $$
    Z_T:\bigotimes_{D\in\mathfrak{D}(T)}\mathcal{P}_{\bdy D}\rightarrow \mathcal{P}_{\bdy D_T}
    $$
    for each tangle $T$ satisfying the following:
    \begin{enumerate}
        \item If $\theta$ is an orientation preserving diffeomorphism of $\mathbb{R}^2$ and $f=\bigotimes_{D\in\mathfrak{D}(T)}f_{D}$,
        then 
        $$
        Z_{\theta(T)}(f^\theta)=Z_T(f)
        $$
        where $f^\theta =\bigotimes_{\theta(D)\in\mathfrak{D}(\theta(T))}f_D$.
        \item For $T=\tikzfig{Figures/PA/subfactor/id}$ we have $Z_T=\id_{\mathcal{P}_{\bdy D_T}}$ where the white and gray regions can be either green and yellow, or vice versa.
        \item(Naturality) 
                $$
        Z_{T_1\circ T_2}=Z_{T_1}\circ Z_{T_2}
        $$
        where $Z_{T_1}\circ Z_{T_2}$ is defined as follows: Let $f=\bigotimes_{D\in \mathfrak{D}(T_1\circ T_2)}f_D$ where $\mathfrak{D}(T_1\circ T_2)=(\mathfrak{D}(T_1)\setminus\{D_{T_2}\})\cup \mathfrak{D}(T_2)$ and $f_D\in \mathcal{P}_{\bdy D}$. Define $\tilde{f}=\bigotimes_{D\in\mathfrak{D}(T_1)}\tilde{f}_D\in \bigotimes_{D\in\mathfrak{D}(T_1)}\mathcal{P}_{\bdy D}$ by
        $$
        \tilde{f}_D=\left\{\begin{array}{ll}
             f_D,&  D\ne D_{T_2},\\
             Z_{T_2}(\bigotimes_{D'\in\mathfrak{D}(T_2)}f_{D'}),& D=D_{T_2}.
        \end{array}\right.
        $$
    \end{enumerate}
    If $\mathfrak{D}(T)=\varnothing$ for a tangle $T$, we understand $Z_T$ as a map from $\mathbb{C}$ to $\mathcal{P}_{\bdy D_T}$. Hence, we can identify $Z_T$ with the element $Z(T)=Z_T(1)\in \mathcal{P}_{\bdy D_T}$.
\end{defn}

\begin{figure}[h]
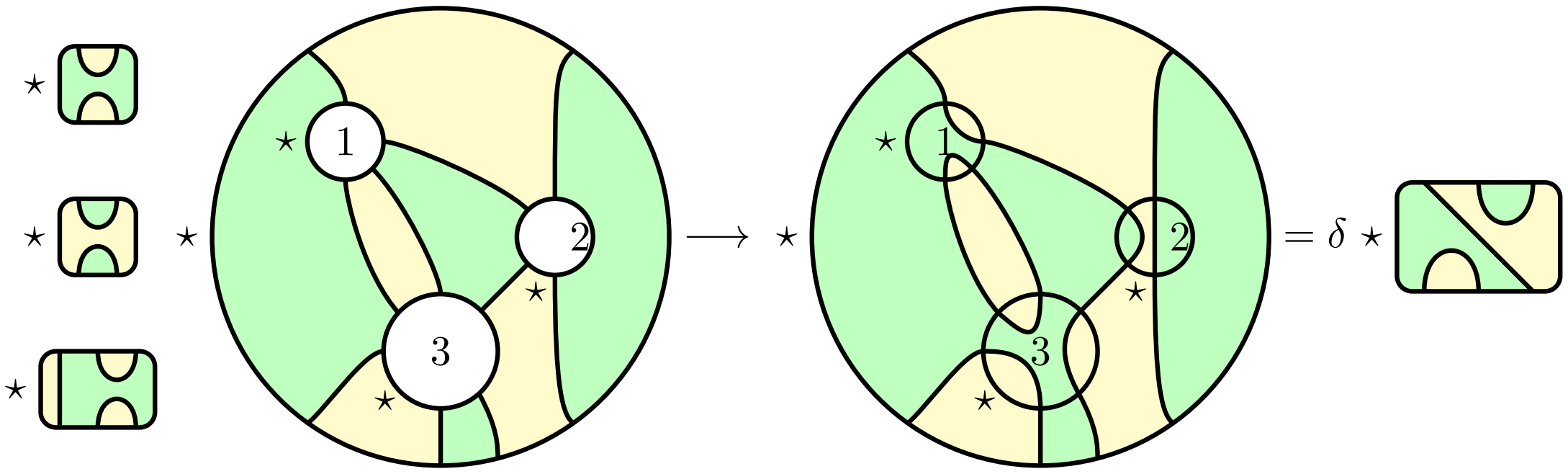

    \centering
    \begin{align*}
        \tikzfig{Figures/PA/TL/tangle_action0}&\longrightarrow
        \tikzfig{Figures/PA/TL/tangle_action1_1}=\delta\tikzfig{Figures/PA/TL/tangle_action2}
\end{align*}
    \caption{An example of a tangle action with the loop parameter $\delta$}
\end{figure}

\begin{ex}
    The following are examples of tangle actions. The white and gray regions can be either green and yellow, or vice versa. 
    \begin{description}
        \item[Multiplication:] Let $x,y\in \mathcal{P}_{n,\pm}$. Then the product $xy$ of $x$ and $y$ is given by
        $$
        xy=\tikzfig{Figures/PA/subfactor/mult}\ .
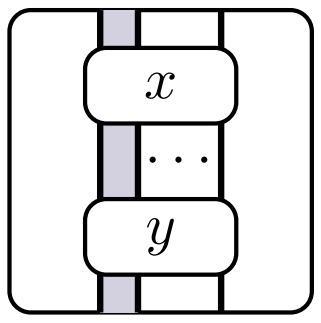
        $$
        \item[Convolution:] Let $x,y\in \mathcal{P}_{2,\pm}$. Then the convolution $x*y$ of $x$ and $y$ is given by
        $$
        x*y=\tikzfig{Figures/PA/subfactor/comult}\ .
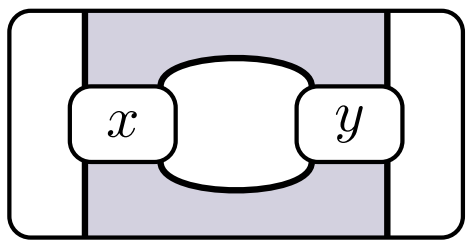
        $$
        \item[Trace:] Let $x\in\mathcal{P}_{n,\pm}$. Then the (diagrammatic) trace $\Tr(x)$ is given by
        $$
        \Tr(x)=\tikzfig{Figures/PA/subfactor/trace}\ \left(=\tikzfig{Figures/PA/subfactor/trace2}\hspace{30pt}\text{ if $N\subset M$ is extremal}\right)\ .
        $$
    \end{description}
\end{ex}

\begin{defn}\label{*-planar algebra}
    A (shaded) planar algebra $\mathcal{P}$ is a \textit{planar $*$-algebra} if each $\mathcal{P}_{n,\pm}$ possesses an antilinear involution $*:\mathcal{P}_{n,\pm}\rightarrow \mathcal{P}_{n,\pm}$ such that for any orientation reversing diffeomorphisim $\theta$ of $\mathbb{R}^2$, 
    $$
    Z_{\theta(T)}(f^\theta)^*=Z_T(f^*).
    $$
    where $f=\bigotimes_{D\in\mathfrak{D}(T)}f_{D}$ and $f^\theta=\bigotimes_{\theta(D)\in\mathfrak{D}(\theta(T))}f_{D}$. A planar $*$-algebra is called a \textit{C*-planar algebra} if there is a norm making each $\mathcal{P}_{n,\pm}$ a C*-algebra.
\end{defn}

\begin{defn}
    Let $T$ be a tangle with $\mathfrak{D}(T)=\varnothing$ and $\mathfrak{S}(T)$ consists of a unique closed loop. If $T$ as a planar algebra element is a scalar multiple of an empty tangle, then the scalar value is called the \textit{loop parameter}.
    A planar algebra is \textit{evaluable} if $\dim \mathcal{P}_{0,\pm}=1$. 
    An evaluable planar $*$-algebra is \textit{positive definite} if the sesquilinear form given by
    $$
    (x,y)\mapsto\tikzfig{Figures/PA/subfactor/sesquilinear}
    $$
    is positive definite for all $x,y\in \mathcal{P}_{n,\pm}$.
    An evaluable planar algebra is called \textit{spherical} if $Z_T$ for any $0$-tangle $T$ depends only on the isotopy class of $T$ in the $2$-sphere, which is the one-point compactification of $\mathbb{R}^2$.
    A planar algebra is said to be \textit{finite dimensional} if $\mathcal{P}_{n,\pm}$ is finite dimensional for every $(n,\pm)$.
    A \textit{positive} planar algebra is a positive definite finite dimensional planar $*$-algebra.
    A \textit{subfactor planar algebra} is a spherical positive (shaded) planar algebra.
\end{defn}

\begin{rmk}
    The notion of \textit{vanilla planar algebra} and its properties (other than being a subfactor planar algebra) are defined similarly, with the boundary data being nonnegative integers.
\end{rmk}

\begin{table}[h]
\centering
\begin{tabular}{|c | c|} 
 \hline
 planar algebra & strictly pivotal $2$-category \\ [0.5ex] 
 \hline\hline
 \multirow{ 2}{*}{shaded planar algebra} & strictly pivotal $2$-category with two objects $N,M$ \\
 &generated by the $1$-morphism ${}_NM_M$ and its dual\\ [1ex]
 \hline
 \multirow{ 2}{*}{vanilla planar algebra} & strictly pivotal monoidal category\\
 & generated by the self-dual object ${}_NM_N$\\[1ex]
 \hline
 loop parameters & the (left and right) dimensions of the generating $1$-morphisms \\[1ex]
 \hline
 evaluable & the unit $1$-morphisms are simple \\[1ex]
 \hline
 spherical & spherical (and evaluable)\\[1ex]
 \hline
 finite-dimensional & the $2$-morphism spaces are finite-dimensional \\[1ex]
 \hline
 C*-planar algebra & a planar algebra that is a C*-$2$-category \\[1ex]
 \hline
 subfactor planar algebra & spherical shaded C*-planar algebra \\ [1ex] 
 \hline
\end{tabular}
\caption{Dictionary of planar algebras and $2$-categories}
\label{PA dictionary}
\end{table}

\begin{thm}[\cite{MR4374438}]\label{sbfrtopa}
    Let $N\subset M$ be an extremal $\rm{II}_1$ subfactor with $\delta=[M:N]^{1/2}<\infty$. Let $\mathcal{P}_{n,+}=N'\cap M_{n-1}$ and $\mathcal{P}_{n,-}=M'\cap M_n$. Then $\mathcal{P}=\{\mathcal{P}_{n,\pm}\}$ has a subfactor planar algebra structure.
\end{thm}





\section{Planar Algebras Associated to Cocommuting Squares}\label{CH4_PBA cocomm}

\subsection{Motivation}
An inclusion 
\begin{equation*}
\begin{tikzcd}
    P\arrow[r,symbol=\subset]&M\\
    N\arrow[u,symbol=\subset]\arrow[r,symbol=\subset]&Q\arrow[u,symbol=\subset]
\end{tikzcd}
\end{equation*}
of a finite index subfactor $N\subset M$ together with two intermediate subfactor $P$ and $Q$ with $P\ne Q$ is called a \textit{quadrilateral}, if $P\cap Q=N$ and $\langle P,Q\rangle=M$ \cite[Definition 3.2]{MR1338739}. A quadrilateral is said to be \textit{irreducible} if $N'\cap M=\mathbb{C}1$.
Let $N\subset P,Q\subset M$ be a quadrilateral. 
Consider the basic constructions $N\subset M\stackrel{e_1}{\subset}M_1$, $P\subset M\stackrel{p_1}{\subset}P_1$, and $Q\subset M\stackrel{q_1}{\subset}Q_1$. By replacing $N, P, Q, M$ by $M, P_1, Q_1, M_1$, we obtain the basic construction $M\subset M_1\stackrel{e_2}{\subset}M_2$, $P_1\subset M_1\stackrel{p_2}{\subset}P_2$, and $Q_1\subset M_1\stackrel{q_2}{\subset}Q_2$. Iterating the basic construction yields the following \textit{Jones tower} of the quadrilateral $N\subset P,Q\subset M$.

$$
\begin{tikzcd}
    &P\arrow[rd,symbol=\subset]&&P_1\arrow[rd,symbol=\subset]&&P_2\arrow[rd,symbol=\subset]&&{}\\
    N\arrow[ru,symbol=\subset]\arrow[rd,symbol=\subset]\arrow[rr,symbol=\subset]&&M\arrow[ru,symbol=\subset,"p_1"]\arrow[rd,symbol=\subset,"q_1"]\arrow[rr,symbol=\subset,"e_1"]&&M_1\arrow[ru,symbol=\subset,"p_2"]\arrow[rd,symbol=\subset,"q_2"]\arrow[rr,symbol=\subset,"e_2"]&&M_2\arrow[ru,symbol=\subset,"p_3"]\arrow[rd,symbol=\subset,"q_3"]\arrow[r,symbol=\subset,"e_3"]&\cdots\\
    &Q\arrow[ru,symbol=\subset]&&Q_1\arrow[ru,symbol=\subset]&&Q_2\arrow[ru,symbol=\subset]&&{}
\end{tikzcd}
$$
A quadrilateral $N\subset P,Q\subset M$ is called a \textit{commuting square} if $E_P^ME_Q^M=E_N^M$ (equivalently, $E_Q^ME_P^M=E_N^M$) where $E_A^B$ is the unique trace-preserving conditional expectation from $B$ to $A$. A quadrilateral $N\subset P,Q\subset M$ is called a \textit{cocommuting square} if $M\subset P_1, Q_1\subset M_1$ is a commuting square.

A particularly interesting class of quadrilaterals arises from finite group actions. From group actions, we obtain countably many examples of irreducible quadrilaterals
$N\subset P,Q,\subset M$ satisfying the following conditions (See Section \ref{group examples}.): 
\begin{enumerate}[label=\textbf{(C\arabic*)}]
    \item $[P:N]=[Q:N]=[M:P]+1=[M:Q]+1$. \label{index condition}
    \item $p_2q_2=e_2$. i.e. the quadrilateral $N\subset P,Q\subset M$ is a \textit{cocommuting square}. \label{cocommuting square}
    \item $p_1q_1p_1=\lambda p_1+(1-\lambda)e_1$ and $q_1p_1q_1=\lambda q_1+(1-\lambda)e_1$ for some $\lambda\in(0,1)$,\label{lin comb Jones}
    \item $[e_{P_1Q_1},e_{Q_1P_1}]=0$, where $e_{P_1Q_1}$ and $e_{Q_1P_1}$ are projections from $L^2(M_1)$ onto $\overline{\spa}P_1Q_1$ and $\overline{\spa}Q_1P_1$, respectively.\label{commuting condition 1}
    \item $[e_{Mp_1q_1p_0p_2q_1M},e_{Mq_1p_0p_2q_1p_1M}]=0$, where $e_{Mp_1q_1p_0p_2q_1M},e_{Mq_1p_0p_2q_1p_1M}$ are projections from $L^2(M_2)$ onto $\overline{\spa}Mp_1q_1p_0p_2q_1M$ and $\overline{\spa}Mq_1p_0p_2q_1p_1M$, respectively. Here, $p_0$ is the Jones projection for the downward basic construction of $N\subset P$. \label{commuting condition 2}
\end{enumerate}
The rest of the {\thesis} is devoted to identifying the planar algebra associated to irreducible quadrilaterals satisfying Conditions \ref{index condition}-\ref{commuting condition 2}.

Condition \ref{index condition} is natural to impose for the following reasons:
\begin{enumerate}[1)]
    \item Grossman and Izumi showed that Condition \ref{index condition} holds for an irreducible cocommuting square $N\subset P,Q\subset M$ if $N\subset P$ is $3$-transitive and $N\subset Q$ is $2$-supertransitive \cite[Corollary 3.3]{MR2418197}. More generally, they showed that $[M:P]+1\le [P:N]$ if both $N\subset P$ and $N\subset Q$ are $2$-supertransitive. Thus, Condition \ref{index condition} can also be regarded as the extreme case of this inequality.
    \item All known cocommuting squares of small index (that are not commuting) satisfy Condition \ref{index condition} (\cite[Theorem 4.18]{MR2257402}, \cite[Theorem 5.3-5.7, 6.1]{MR2418197}, \cite[Theorem 4.6]{MR2812458}, \cite[Corollary 4.3.4]{MR3635670}).
\end{enumerate}

Condition \ref{lin comb Jones} follows naturally from $2$-supertransitivity of $N\subset P$ and $N\subset Q$. Indeed, $p_1 (N' \cap M ) p_1\cong N' \cap \langle P, e_N^P \rangle = \spa\{ 1, e_N^P \} $ where $e_N^P$ is the Jones projection for $N \subset P$. Under this isomorphism, $1$ and $e_N^P$ are mapped to $p_1$ and $e_1$, respectively. A similar implication holds after switching $P$ and $Q$. Thus, we have Condition \ref{lin comb Jones} with $\lambda\in[0,1)$.

When $\lambda=0$ the quadrilateral becomes a \textit{commuting square}, which, under Condition \ref{cocommuting square}, would necessarily be a \textit{symmetric commuting square}. The structure of symmetric commuting squares is the easiest among the quadrilaterals as the Jones projections commute. By requiring $\lambda\ne0$ we rule out the possibility and endow noncommutativity to the quadrilateral.

Note that we could have assumed that the coefficients of $p_1$ and $q_1$ are different in Condition \ref{lin comb Jones}. However, since $p_1q_1p_1=(p_1q_1)(q_1p_1)$ and $q_1p_1q_1=(q_1p_1)(p_1q_1)$, their spectra are the same, and this forces the coefficients to be equal. Moreover, this implies that
\begin{align}
    [M:P]^{-1}&=\tr(p_1)=\frac{1}{\lambda}\tr(p_1q_1p_1)-\frac{1-\lambda}{\lambda}\tr(e_1)\nonumber\\
    &=\frac{1}{\lambda}\tr(q_1p_1q_1)-\frac{1-\lambda}{\lambda}\tr(e_1)=\tr(q_1)=[M:Q]^{-1}.\label{same index}
\end{align}
Hence, we have $[M:P]=[M:Q]$ and $[P:N]=\frac{[M:N]}{[M:P]}=\frac{[M:N]}{[M:Q]}=[Q:N]$.

Conditions \ref{commuting condition 1} and \ref{commuting condition 2} provide some commutativity to the quadrilateral. These conditions prevent the planar algebras associated to quadrilaterals from being too large.

\textit{Throughout this section, we set }
$$
\alpha^2=[P:N]=[Q:N],\ \ \ \beta^2=[M:P]=[M:Q]
$$
\textit{unless otherwise stated.}

\subsection{Diagrammatic Description of Tangles}
We introduce diagrammatic expressions for the Jones projections $p_i$, $q_i$ and $e_i$. 
Throughout, we fix the coloring of the regions and strings as follows:






\begin{align*}
    N&=\tikzfig{Figures/colors/colorN}\ ,& 
    P&=\tikzfig{Figures/colors/colorP}\ ,& 
    Q&=\tikzfig{Figures/colors/colorQ}\ ,& 
    M&=\tikzfig{Figures/colors/colorM}\ ,& 
    (P\text{ or }Q)&=\tikzfig{Figures/colors/colorPorQ}\ ,
\end{align*}
\begin{align*}
    {}_NL^2(P)_P&=\tikzfig{Figures/FC/FCobNP}\ ,& 
    {}_PL^2(M)_M&=\tikzfig{Figures/FC/FCobPM}\ ,& 
    {}_NL^2(Q)_Q&=\tikzfig{Figures/FC/FCobNQ}\ ,& 
    {}_QL^2(M)_M&=\tikzfig{Figures/FC/FCobQM}\ .
\end{align*}
The dual bimodules are given by horizontal reflection and the relative tensor product is given by horizontal concatenation as in Section \ref{CH2_Subfactors}.
For the chains $N\subset P\subset M$ and $N\subset Q\subset M$, we have the following Fuss-Catalan diagrams for the Jones projections from $L^2(M)$ onto $L^2(P)$, $L^2(Q)$, and $L^2(N)$ \cite{MR1437496}:
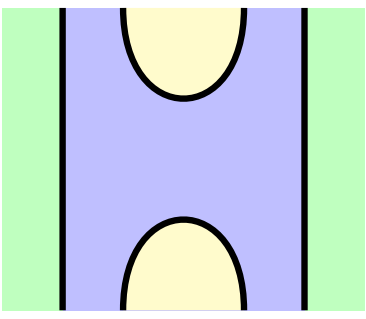
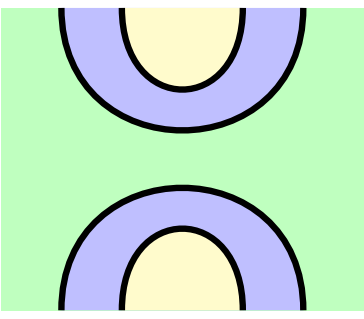
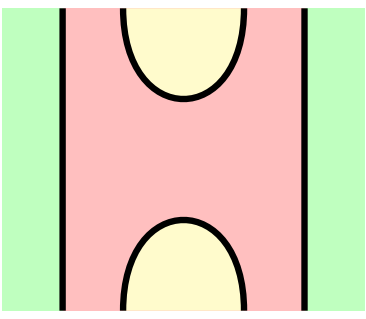
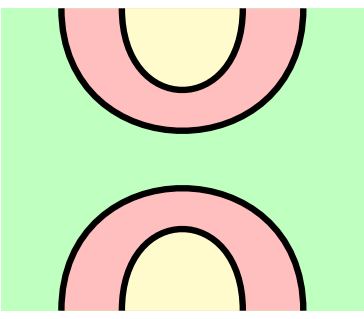
\begin{align}
    \beta p_1&=\tikzfig{Figures/Jones_projections/p1}\ ,
    &\alpha\beta e_1&=\tikzfig{Figures/Jones_projections/e1P}\label{p1ande1},\\
    \beta q_1&=\tikzfig{Figures/Jones_projections/q1Q}\ ,
    &\alpha\beta e_1&=\tikzfig{Figures/Jones_projections/e1Q}.\label{q1ande1}
\end{align}
The domain and the codomain of the above intertwiners can be read from the colorings of the bottom and the top edges, respectively. 
Thus, the diagrams in \eqref{p1ande1} and \eqref{q1ande1} are regarded as $N-N$ intertwiners of ${}_NL^2(P)\otimes_PL^2(M)\otimes_M L^2(M)\otimes_P L^2(P)_N$ and ${}_NL^2(Q)\otimes_QL^2(M)\otimes_M L^2(M)\otimes_Q L^2(Q)_N$, respectively. Note that the algebras of $N-N$ intertwiners of these two bimodules are isomorphic to $N'\cap M_1$. The composition of intertwiners is given by vertical concatenation. This operation is only allowed when the domain of the first intertwiner matches the codomain of the second. 

One can form a C*-$2$-category $\mathcal{C}$ by setting factors $N$,$P$,$Q$ and $M$ as objects, relative tensor products of bimodules ${}_NL^2(P)_P$, ${}_PL^2(M)_M$, ${}_NL^2(Q)_Q$, ${}_QL^2(M)_M$ and their duals as $1$-morphisms, and bimodule intertwiners as $2$-morphisms. It is straightforward from Theorem \ref{sbfrtopa} that $\mathcal{M}$ is strictly pivotal. Note that the diagrams in \eqref{p1ande1} and \eqref{q1ande1} coincide with those from the graphical calculus for $\mathcal{C}$ given in \cite{MR4419534} up to constants. 

The domain of $p_1$ in \eqref{p1ande1} and the codomain of $q_1$ in \eqref{q1ande1} are isomorphic, but not equal, as the bottom colorings of $p_1$ and the top colorings of $q_1$ do not match. Therefore, their composition in $\mathcal{C}$ is not defined, nor is the concatenation of their diagrams in graphical calculus. 
To allow compositions of such intertwiners, we introduce a unitary $u:{}_NL^2(P)\otimes_P L^2(M)_M\rightarrow {}_N L^2(Q)\otimes_Q L^2(M)_M$ and use the following diagram to express $u$:
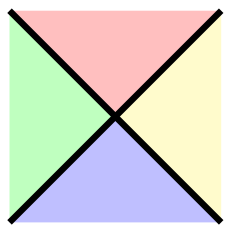
\begin{equation}\label{NMcrossing}
    u=\tikzfig{Figures/crossings/crossingNM}.
\end{equation}
We call the crossing in \eqref{NMcrossing} the \textit{$N-M$ crossing}. Since the $N-M$ crossing is a unitary, we have the following skein relation:
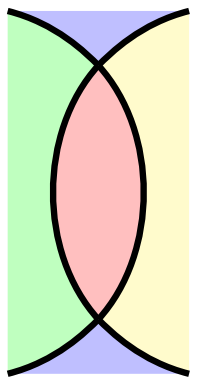
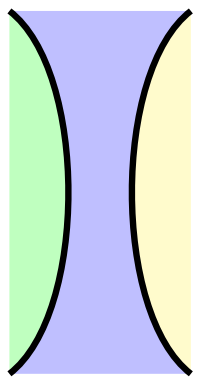
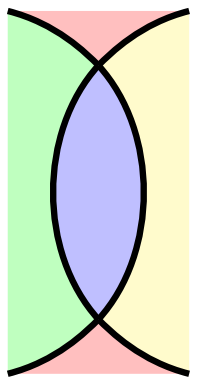
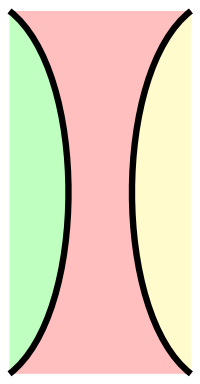
\begin{align}
    u^*u&=\tikzfig{Figures/skein/ReidIIA/ReidIIPA_1}= \tikzfig{Figures/skein/ReidIIA/ReidIIPA_2}=1,&
    uu^*&=\tikzfig{Figures/skein/ReidIIA/ReidIIQA_1}= \tikzfig{Figures/skein/ReidIIA/ReidIIQA_2}=1. \label{PQtypeReidIIA0}
\end{align}
Now, we can regard the diagrams in \eqref{q1ande1} as endomorphisms of ${}_NL^2(P)\otimes_PL^2(M)\otimes_M L^2(M)\otimes_P L^2(P)_N$ by conjugating them with copies of $N-M$ crossings:
$$
\beta q_1=\tikzfig{Figures/Jones_projections/q1},\ \ \ \ \  \alpha\beta e_1=\tikzfig{Figures/Jones_projections/e1QP}=\tikzfig{Figures/Jones_projections/e1P}.
$$
The last identity follows from \eqref{PQtypeReidIIA0}. Similarly, we have
\begin{align}
    \alpha p_2&=\tikzfig{Figures/Jones_projections/p2}\ ,&\alpha q_2&=\tikzfig{Figures/Jones_projections/q2}\ ,&\alpha\beta e_2&=\tikzfig{Figures/Jones_projections/e2}\label{p2q2ande2}.
\end{align}
The discussion so far motivates the following definition.
\begin{defn}
    A \textit{four-colored tangle} $T$ is a planar tangle such that any pair of adjacent regions are colored by $(N,P)$, $(N,Q)$, $(P,M)$, or $(Q,M)$. The \textit{boundary data} $\bdy D$ of a disk $D\in\mathfrak{D}(T)\cup\{D_T\}$ is a finite sequence $\chi$ of colors $N,P,Q,M$ of the intervals of $T$ read clockwise from the marked interval and ending at the color of the marked interval. In such a sequence, any consecutive pair is $NP$, $NQ$, $PM$, $QM$, or their reverses.
    
    A \textit{four-colored planar $*$-algebra} $\mathcal{M}$ is a strictly pivotal $*$-$2$-category that satisfies the following:
    \begin{itemize}
        \item There are exactly four objects $N,P,Q,M$;
        \item The $1$-morphisms are given by the concatenations of  ${}_NP_P\ (=NP)$, ${}_NQ_Q\ (=NQ)$, ${}_PM_M\ (=PM)$, ${}_QM_M\ (=QM)$ and their duals;
        \item There is a unitary 2-morphism called the \textit{$N-M$ crossing} from ${}_NP\otimes_PM_M$ to ${}_NQ\otimes_QM_M$.
    \end{itemize}
    Given a $1$-morphism $\chi$ of $\mathcal{M}$ with the same domain and the codomain $\chi_0$, (which can also be written as a finite sequence of $N,P,Q,M$) the \textit{$\chi$-box space} $\mathcal{M}_{\chi}$ is the $2$-morphism space $\mathcal{M}(\mathbbm{1}_{\chi_0}\Rightarrow \chi)$ where $\mathbbm{1}_{\chi_0}$ is the unit $1$-morphism of the $1$-morphism category $\mathcal{M}(\chi_0\rightarrow \chi_0)$. 
    If $\chi$ is $(NPMP)^nN$ and $(MPNP)^nM$ for some nonnegative integer $n$, then we call $\mathcal{M}_{\chi}$ \textit{a positive and negative $n$-box space} and denote $\mathcal{M}_{n,\pm}$, respectively. The vector spaces $\mathcal{M}_{n,\pm}$ have a canonical shaded $*$-planar algebra structure induced form $\mathcal{M}$. We denote this shaded planar algebra as $\mathcal{M}^{N\subset M}$.    
    Let $\chi_1$ and $\chi_2$ be $1$-morphisms of $\mathcal{M}$ with the same domain and the codomain. Then the pivotal structure of $\mathcal{M}$ induces a canonical isomorphism between $\mathcal{M}_{\chi_1\overline{\chi}_2}$ and $\mathcal{M}(\chi_2\Rightarrow \chi_1)$. For any such decomposition $\chi=\chi_1\overline{\chi}_2$ we identify these two $2$-morphism spaces $\mathcal{M}_{\chi}$ and $\mathcal{M}(\chi_2\Rightarrow \chi_1)$, by a slight abuse of notation. The \textit{tangle action} for $\mathcal{M}$ is induced by the graphical calculus of horizontal and vertical composition of $\mathcal{M}_{\chi}$'s with the identity, evaluation and coevaluation. The tangle action satisfies the axioms in Definition \ref{shaded planar algebra}.

    The properties of four-colored planar algebras are defined as in Table \ref{PA dictionary}. A spherical (hence, evaluable) four-colored C*-planar algebra $\mathcal{M}$ such that $p_1\wedge q_1=e_1$ and $p_2\wedge q_2 =e_2$ as projections in the C*-algebras $\mathcal{M}_{2,\pm}$, respectively, 
    is called a \textit{quadrilateral planar algebra}. This ends the definition.
\end{defn}
We introduce another crossing defined by
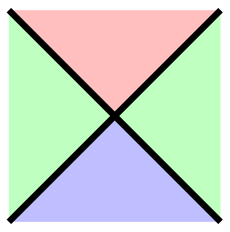
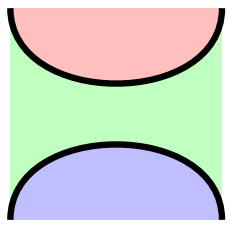
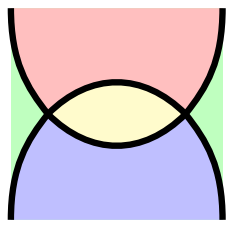
\begin{equation}
    \tikzfig{Figures/crossings/crossingNN}=\alpha\cdot \tikzfig{Figures/crossings/crossingNN0}-\beta\cdot \tikzfig{Figures/crossings/crossingNN2}\label{NNcrossing}\ .
\end{equation}
We call the diagram on the left-hand side as the \textit{$N-N$ crossing}. The use of $N-N$ crossing allows us to obtain simple skein relations. 

Given a planar algebra $\mathcal{P}$ with a fixed set of generators, an element that can be obtained by applying tangle actions and adjoints to generators is called a \textit{$\mathcal{P}$-diagram}. In other words, it is a morphism that is obatined by applying horizontal and vertical composition and the dagger operation to the generators, evaluation, coevaluation, and identities. Recall that a planar algebra is a strictly pivotal $2$-category that the coherence isomorphisms are all identity morphisms. Hence, we are implicitly allowing coherence isomorphisms as inputs when we form a diagram. However, the use of addition or scalar multiplication is not allowed.

The planar algebra of our interest is the quadrilateral planar algebra $\mathcal{M}$ generated by the $N-M$ and $N-N$ crossings. 
Thus, the elements we obtain by composing planar tangle actions and these generators are called the \textit{$\mathcal{M}$-diagrams}. From the diagrams for $N-M$ and $N-N$ crossing, we see that a pair of regions colored by either $P$ or $Q$ share a vertex if and only if they are of the different colors. Thus, one can usually recover the colorings of entire $P$ or $Q$-regions of a diagram from the alternating pattern. If the $P/Q$-colorings are clear from the context, or if it does not matter how we assign the $P$ and $Q$-coloring, then we just leave the $P$ and $Q$-regions of the diagram uncolored.

\subsection{Skein Relations}
In this section, we reformulate Conditions \ref{index condition}-\ref{commuting condition 2} as skein relations. Under Condition \ref{index condition}, we have the following loop parameters:
\begin{align}
        \tikzfig{Figures/skein/loop/loop_in_N}&=\alpha\cdot\tikzfig{Figures/colors/colorPorQ},
        &\tikzfig{Figures/skein/loop/loop_out_N}&=\alpha\cdot\tikzfig{Figures/colors/colorN},
        &\tikzfig{Figures/skein/loop/loop_in_M}&=\beta\cdot\tikzfig{Figures/colors/colorPorQ},
        &\tikzfig{Figures/skein/loop/loop_out_M}=&\beta\cdot\tikzfig{Figures/colors/colorM}.\label{loop0}
    \end{align}
\subsubsection{The Relations for the Quadrilaterals Satisfying Conditions \ref{index condition}-\ref{lin comb Jones}}
In this subsection, we reformulate Conditions \ref{index condition}-\ref{lin comb Jones} as skein relations.

\begin{prop}\label{NReidIIprop0}
    Let $N\subset P,Q\subset M$ be a quadrilateral of $\rm{II}_1$ factors such that $[P:N]=[Q:N]$ and $[M:P]=[M:Q]$. Set $\alpha=[M:P]^{1/2}$ and $\beta=[P:N]^{1/2}$. Then $N\subset P,Q\subset M$ is a cocommuting square if and only if
    \begin{equation}
        \tikzfig{Figures/skein/ReidIIN/ReidIIN}=\frac{\alpha}{\beta}\cdot \tikzfig{Figures/skein/ReidIIN/ReidIIN0}\label{NReidII0}.
    \end{equation}
\end{prop}
\begin{proof}
    The cocommuting square condition is equivalent to $p_2q_2=e_2$, which has the expression 
    \begin{equation}
        \tikzfig{Figures/skein/ReidIIN/pq2}=\frac{\alpha}{\beta} \cdot \tikzfig{Figures/Jones_projections/e2}\ \label{NReidII1}
    \end{equation}
    by \eqref{p2q2ande2}. Relation \eqref{NReidII1} can be obtained from \eqref{NReidII0} by adding caps and $N-M$ crossings. Relation \eqref{NReidII0} can be obtained from \eqref{NReidII1} first by attaching two $N-M$ crossing at the bottom and by applying \eqref{PQtypeReidIIA0}, and then by completing the top and the bottom cap to a loop and divide by a factor of $\alpha$ for each loop.
\end{proof}

\begin{lem}\label{2bigonlem}
    Let $N\subset P,Q\subset M$ be a quadrilateral of $\rm{II}_1$ factors and $\lambda\in(0,1)$. Then $p_1q_1p_1=(1-\lambda)e_1+\lambda p_1$ and $q_1p_1q_1=(1-\lambda)e_1+\lambda q_1$ if and only if 
    \begin{equation}
        \tikzfig{Figures/skein/2bigons/2bigon} = \frac{(1-\lambda)\beta^2}{\alpha}\cdot\tikzfig{Figures/skein/2bigons/2bigon_hor} + \lambda\beta^2\cdot\tikzfig{Figures/skein/2bigons/2bigon_ver}\ . \label{2bigon0} 
    \end{equation}
\end{lem}
\begin{proof}
    The equation $p_1q_1p_1=(1-\lambda)e_1+\lambda p_1$ is equivalent to 
    \begin{equation}
        \tikzfig{Figures/skein/2bigons/pqp} = \frac{(1-\lambda)\beta^2}{\alpha}\cdot\tikzfig{Figures/Jones_projections/e1P} + \lambda\beta^2\cdot\tikzfig{Figures/Jones_projections/p1}\ . \label{pqp}
    \end{equation}
    The common caps at the top and bottom in \eqref{pqp} can be removed by completing the caps to loops and dividing by the factor $\beta$ for each loop. In this way, we obtain \eqref{2bigon0}. The caps can be added to \eqref{2bigon0} to obtain \eqref{pqp}. The proof for the equivalence of $q_1p_1q_1=(1-\lambda)e_1+\lambda q_1$ and \eqref{2bigon0} with the corresponding colorings is similar. The only additional step is to remove the $N-M$ crossings using \eqref{PQtypeReidIIA0}.
\end{proof}

\begin{prop}\label{eigenprop}
    Let $N\subset P,Q\subset M$ be a cocommuting square of $\rm{II}_1$ factors such that $[P:N]=[M:P]+1$ and $p_1q_1p_1=(1-\lambda)e_1+\lambda p_1$ and $q_1p_1q_1=(1-\lambda)e_1+\lambda q_1$ for some $\lambda\in(0,1)$. Then $\lambda=\frac{1}{\beta^4}$.
\end{prop}
\begin{proof}
    Note that $[M:P]=[M:Q]$ and $[P:N]=[Q:N]$ by \eqref{same index}. We reduce the same diagram to scalars in two different ways and obtain an equation for $\lambda$.
    \begin{align}
        \tikzfig{Figures/skein/eigenvalue/eigen0}&=\frac{\alpha^2}{\beta^2}\cdot \tikzfig{Figures/skein/eigenvalue/eigen11}=\alpha^2.\label{eigen1}\\
        \tikzfig{Figures/skein/eigenvalue/eigen0}&=\frac{(1-\lambda)\beta^2}{\alpha}\cdot \tikzfig{Figures/skein/eigenvalue/eigen21}+\lambda\beta^2\cdot \tikzfig{Figures/skein/eigenvalue/eigen22}=(1-\lambda)\beta^2+\lambda\alpha^2\beta^2.\label{eigen2}
    \end{align}
    In the first identity of \eqref{eigen1}, we used Proposition \ref{NReidIIprop0} twice. In the first identity of \eqref{eigen2}, we used Lemma \ref{2bigonlem}.
    From these identities, we obtain
    $\lambda=\frac{\alpha^2-\beta^2}{(\alpha^2-1)\beta^2}=\frac{1}{\beta^4}$.
    \end{proof}
Throughout the paper, we will use $\frac{1}{\beta^4}$ for $\lambda$ in the identities $p_1q_1p_1=(1-\lambda)e_1+\lambda p_1$ and $q_1p_1q_1=(1-\lambda)e_1+\lambda q_1$, due to Proposition \ref{eigenprop}, 

\begin{cor}\label{cocommcor0}
    Let $N\subset P,Q\subset M$ be a quadrilateral of $\rm{II}_1$ factors such that $[P:N]=[M:P]+1$ and let $\alpha=[P:N]^{1/2}$ and $\beta=[M:P]^{1/2}$. Then $N\subset P,Q\subset M$ is a cocommuting square satisfying $p_1q_1p_1=\left(1-\frac{1}{\beta^4}\right)e_1+\frac{1}{\beta^4} p_1$ and $q_1p_1q_1=\left(1-\frac{1}{\beta^4}\right)e_1+\frac{1}{\beta^4} q_1$ if and only if 
    \begin{align}
        &\tikzfig{Figures/skein/2bigons/2bigon} = \frac{\alpha(\beta^2-1)}{\beta^2}\cdot\tikzfig{Figures/skein/2bigons/2bigon_hor} + \frac{1}{\beta^2}\cdot\tikzfig{Figures/skein/2bigons/2bigon_ver}\ ,\label{2bigon}\\
        &\tikzfig{Figures/skein/ReidIIN/ReidIIN}=\frac{\alpha}{\beta}\cdot \tikzfig{Figures/skein/ReidIIN/ReidIIN0}.\label{NReidII00}
    \end{align}
\end{cor}

\begin{lem}\label{ReidIIBlem}
    Under the assumption $\alpha^2=\beta^2+1$, the identity \eqref{2bigon} in Corollary \ref{cocommcor0} is equivalent to
    \begin{align}
        \tikzfig{Figures/skein/ReidIIB/ReidIIB1}&=\tikzfig{Figures/skein/ReidIIB/ReidIIB2}.\label{ReidIIB0}
    \end{align}
\end{lem}
\begin{proof}
    This is immediate from \eqref{NNcrossing} and \eqref{PQtypeReidIIA0}.
\end{proof}

\begin{prop}\label{12gons}
    \begin{enumerate}
        \item The identity \eqref{NReidII00} has the following consequences:
        \begin{align}
            &\tikzfig{Figures/skein/vanish/vanishing}=0,\label{vanishing0}\\
            &\tikzfig{Figures/skein/ReidIIlike/ReidIIlike}=\alpha\cdot \tikzfig{Figures/crossings/crossingNN_no_PQ}\ .\label{ReidIIlike0}
        \end{align}
        \item Under the condition $\alpha^2=\beta^2+1$ we have
        \begin{align}
            \tikzfig{Figures/skein/ReidI/ReidI}=\tikzfig{Figures/skein/ReidI/ReidI0}\ .\label{ReidI0}
        \end{align}
    \end{enumerate}
\end{prop}
\begin{proof}
    Identity \eqref{vanishing0} follows from \eqref{NNcrossing} and \eqref{NReidII00}. Identity \eqref{ReidIIlike0} is an immediate consequence of \eqref{NNcrossing} and \eqref{vanishing0}. Identity \eqref{ReidI0} follows from \eqref{NNcrossing} and \eqref{PQtypeReidIIA0}.
\end{proof}

\begin{lem}\label{NNredlem}
    Suppose a quadrilateral planar algebra satisfies \eqref{NReidII00} and $\alpha^2=\beta^2+1$. Then \eqref{ReidIIB0} is equivalent to 
    \begin{equation}
        \tikzfig{Figures/skein/NNred/NNreduction}=\tikzfig{Figures/skein/NNred/NNreduction1}.\label{NNred0}
    \end{equation}
\end{lem}
\begin{proof}
    Suppose \eqref{ReidIIB0} holds. Let $a$ and $b$ be the left- and right-hand sides of \eqref{NNred0}, respectively. We claim that $\Tr((a-b)^*(a-b))=0$. To compute $\Tr((a-b)^*(a-b))$, we compute $\Tr(a^*a)$, $\Tr(b^*a)(=\overline{\Tr(a^*b)})$, and $\Tr(b^*b)$, independently.
    \begin{align*}
        \Tr(a^*a)=\tikzfig{Figures/skein/NNred/NNreduction_AA} = \alpha\cdot \tikzfig{Figures/skein/NNred/NNreduction_AA1}=\alpha^3
    \end{align*}
    where we used \eqref{ReidIIB0} in both the first and second identities.
    \begin{align*}
        \Tr(b^*a)=\tikzfig{Figures/skein/NNred/NNreduction_BA}=\alpha\cdot\tikzfig{Figures/skein/NNred/NNreduction_AA1}=\alpha^3
    \end{align*}
    where we used \eqref{ReidIIlike0} in the second identity and \eqref{ReidIIB0} in the third.
    \begin{align*}
        \Tr(b^*b)=\tikzfig{Figures/skein/NNred/NNreduction_BB}=\alpha\cdot\tikzfig{Figures/skein/NNred/NNreduction_AA1}=\alpha^3.
    \end{align*}
    Here, we used \eqref{ReidIIB0} in the third identity. Thus, 
    $$
    \Tr((a-b)^*(a-b))=\Tr(a^*a)-\Tr(b^*a)-\Tr(a^*b)+\Tr(b^*b)=\alpha^3-\alpha^3-\alpha^3+\alpha^3=0.
    $$

    To prove the reverse implication, we cap the bottom uncolored region in \eqref{NNred0} and apply \eqref{ReidI0} to the right-hand side. 
\end{proof}

\begin{cor}\label{NNred_equiv}
    Let $N\subset P,Q\subset M$ be a quadrilateral of $\rm{II}_1$ factors such that $[P:N]=[M:P]+1$ and let $\alpha=[P:N]^{1/2}$ and $\beta=[M:P]^{1/2}$. Then the following are equivalent:
    \begin{enumerate}
        \item $N\subset P,Q\subset M$ is a cocommuting square satisfying 
        $$
        p_1q_1p_1=\left(1-\frac{1}{\beta^4}\right)e_1+\frac{1}{\beta^4} p_1\ \ \ \text{ and }\ \ \ q_1p_1q_1=\left(1-\frac{1}{\beta^4}\right)e_1+\frac{1}{\beta^4} q_1.
        $$
        \item The quadrilateral planar algebra of $N\subset P,Q\subset M$ satisfies the skein relations \eqref{2bigon} and \eqref{NReidII00}.
        \item The quadrilateral planar algebra of $N\subset P,Q\subset M$ satisfies the skein relations \eqref{NReidII00} and \eqref{ReidIIB0}.
        \item The quadrilateral planar algebra of $N\subset P,Q\subset M$ satisfies the skein relations \eqref{NReidII00} and \eqref{NNred0}.
    \end{enumerate} 
\end{cor}
\begin{proof}
    The equivalences of 1 and 2,  2 and 3, and 3 and 4 are given in Corollary \ref{cocommcor0}, Lemma \ref{ReidIIBlem}, and Lemma \ref{NNredlem}, respectively.
\end{proof}

The following lemma will be useful when we prove other skein relations.
\begin{lem}\label{conditional ReidII}
    Suppose \eqref{NReidII00} and \eqref{NNred0} hold. Then we have the following:
    \begin{enumerate}
        \item $$
        \tikzfig{Figures/skein/condReid/condReidII10}=\frac{\alpha}{\beta}\cdot\tikzfig{Figures/skein/condReid/condReidII11}.
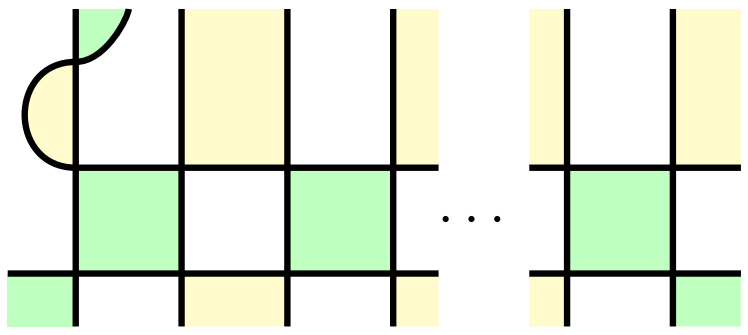
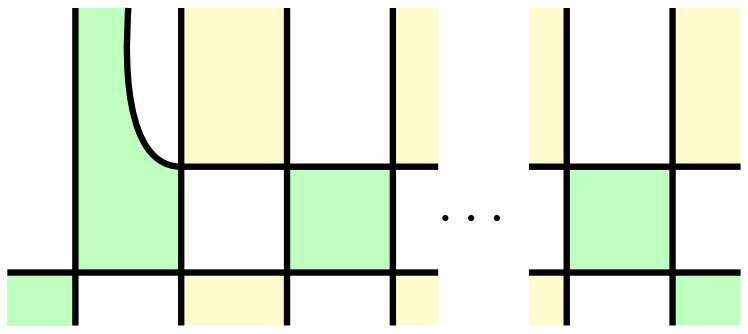
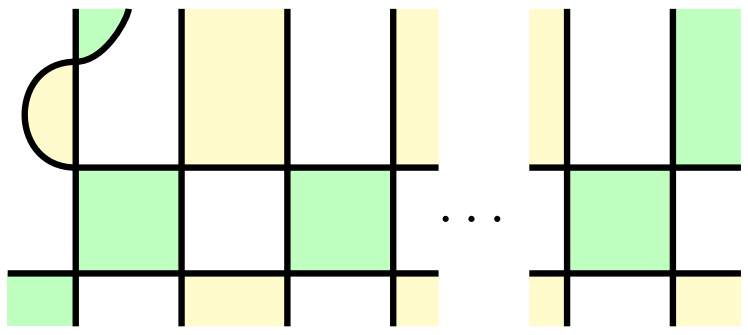
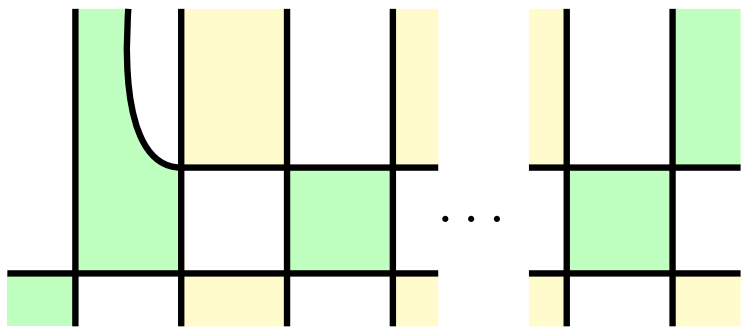
        $$
        \item $$
        \tikzfig{Figures/skein/condReid/condReidII20}=\frac{\alpha}{\beta}\cdot\tikzfig{Figures/skein/condReid/condReidII21}.
        $$
    \end{enumerate}  
\end{lem}
\begin{proof}
    We only prove 1. The proof for 2 is similar. By \eqref{NNcrossing} we have
    \begin{align*}
        &\tikzfig{Figures/skein/condReid/condReidII10}\\
        &=\frac{\alpha}{\beta}\cdot\tikzfig{Figures/skein/condReid/condReidII11}-\frac{1}{\beta}\cdot\tikzfig{Figures/skein/condReid/condReidII12}\ .
    \end{align*}
    Thus, it suffices to show that the second term in the right-hand side is $0$.
    \begin{align*}
        &\tikzfig{Figures/skein/condReid/condReidII12}=\tikzfig{Figures/skein/condReid/condReidII13}\\
        &=\left(\frac{\alpha}{\beta}\right)^n\tikzfig{Figures/skein/condReid/condReidII14}=0.
    \end{align*}
    Here we used \eqref{NNred0} in the first identity, and \eqref{PQtypeReidIIA0} and \eqref{NReidII00} in the second, and $n$ is the number of square $N$-regions in the middle row of the second part. Then we used \eqref{vanishing0}.
\end{proof}

\begin{defn}
    An \textit{$N-N-N$ type string} is a string whose endpoints are both $N-N$ crossings. This is illustrated on the left-hand side of \eqref{NNred0}. 
    A diagram without a loop, a monogon, a bigon, or an $N-N-N$ type string is said to be \textit{primarily reduced}.
\end{defn}

\begin{lem}\label{prim_red}
    Let $T$ be a diagram in a four-colored planar $*$-algebra generated by the $N-M$ crossing \eqref{NMcrossing} and $N-N$ crossing \eqref{NNcrossing} satisfying $\alpha^2=\beta^2+1$, \eqref{NReidII00} and \eqref{NNred0}.
    Then $T$ can be expressed as a linear combination of primarily reduced diagrams.
\end{lem}
\begin{proof}
    We first remove all the loops in $T$ and multiply $T$ by corresponding scalar. 
    If $T$ has a monogon, then we apply \eqref{ReidI0}. If $T$ has a bigon, we apply the Reidemeister II moves \eqref{PQtypeReidIIA0}, \eqref{ReidIIB0}, and \eqref{NReidII00}, vanishing relation \eqref{vanishing0}, or the definition of $N-N$ crossing \eqref{NNcrossing}, or \eqref{ReidIIlike0}. If $T$ has an $N-N-N$ string we apply \eqref{NNred0}.    
    We repeat this until all the terms in the linear combination of diagrams become primarily reduced.
    Note that all of these operations reduce the number of strings in the diagram. Hence, this process must terminate.
\end{proof}

\subsubsection{The Relations for the Irreducible Quadrilaterals Satisfying Conditions \ref{index condition}-\ref{commuting condition 1}}
In this subsection, we prove the skein relations for cocommuting squares satisfying Conditions \ref{index condition}-\ref{commuting condition 1}.

The following theorem is due to Landau, and its proof can be found in \cite[Theorem 3.10]{MR2257402}.
\begin{thm}[Landau]\label{landau}
    Let $N\subset P,Q\subset M$ be an irreducible quadrilateral of $\rm{II}_1$ factors. If $p_1$ and $q_1$ are Jones projections onto $P$ and $Q$, then we have
    $$
    p_1*q_1=[M:N]^{1/2}\tr(p_1q_1)e_{PQ}
    $$
    where $p_1*q_1$ is the convolution, and $e_{PQ}$ is the projection from $L^2(M)$ onto $\overline{\spa} PQ$.
\end{thm}

\begin{lem}
    Let $N\subset P,Q\subset M$ be an irreducible cocommuting square of $\rm{II}_1$ factors satisfying $[P:N]=[Q:N]$. Set $\alpha=[P:N]^{1/2}$ and $\beta=[M:P]^{1/2}$ and  $e_{P_1Q_1}$ and $e_{Q_1P_1}$ the projections from $L^2(M_1)$ onto $\overline{\spa}P_1Q_1$ and $\overline{\spa} Q_1P_1$, respectively. Then 
    \begin{align}\label{epq diagram}
    \frac{\alpha}{\beta}e_{P_1Q_1}&=\tikzfig{Figures/Jones_projections/eP1Q1} \ ,
    &\frac{\alpha}{\beta} e_{Q_1P_1}&= \tikzfig{Figures/Jones_projections/eQ1P1}\ .
    \end{align}
\end{lem}
\begin{proof}
    By Theorem \ref{landau}, we have
    $$
    p_2*q_2=[M:N]^{1/2}\tr(p_2q_2)e_{P_1Q_1}=[M:N]^{1/2}\tr(e_2)e_{P_1Q_1}=\frac{1}{\alpha\beta}e_{P_1Q_1}.
    $$
    Therefore,
    $$
    \frac{\alpha}{\beta}e_{P_1Q_1}=(\alpha p_2) * (\alpha q_2)=\tikzfig{Figures/Jones_projections/eP1Q1}
    $$
    Switching the role of $p_2$ and $q_2$ yields the second identity of \eqref{epq diagram}.
\end{proof}

\begin{prop}
    Let $N\subset P,Q\subset M$ be an irreducible cocommuting square of $\rm{II}_1$ factors satisfying $[P:N]=[M:P]+1$ and
    $p_1q_1p_1=\left(1-\frac{1}{\beta^4}\right)e_1+\frac{1}{\beta^4} p_1$ and $q_1p_1q_1=\left(1-\frac{1}{\beta^4}\right)e_1+\frac{1}{\beta^4} q_1$ where $\beta=[M:P]^{1/2}$.
    Set $\alpha=[P:N]^{1/2}$ and $e_{P_1Q_1}$ and $e_{Q_1P_1}$ the projections from $L^2(M_1)$ onto $\overline{\spa}P_1Q_1$ and $\overline{\spa} Q_1P_1$, respectively. Then the following are equivalent:
    \begin{enumerate}
        \item $[e_{P_1Q_1},e_{Q_1P_1}]=0$,\label{epqeqp1}
        \item 
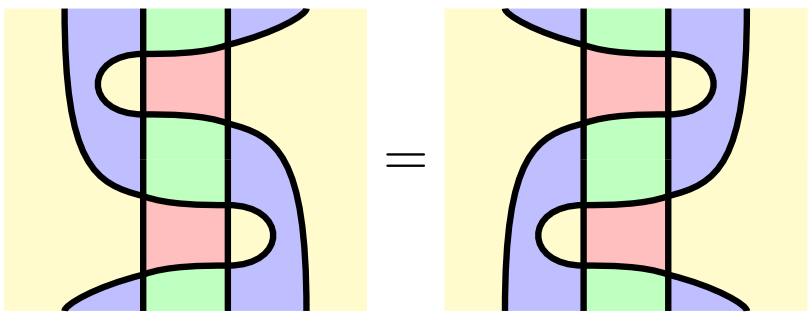
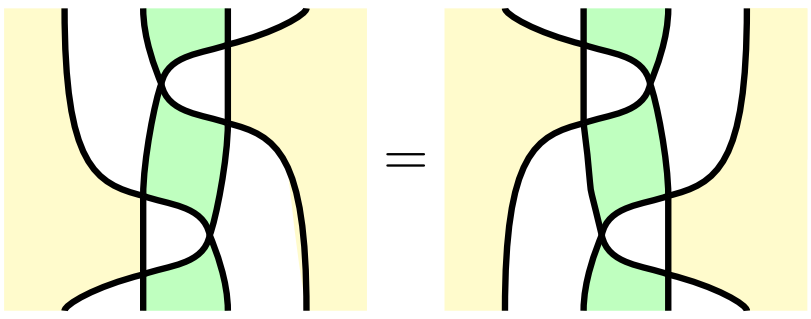
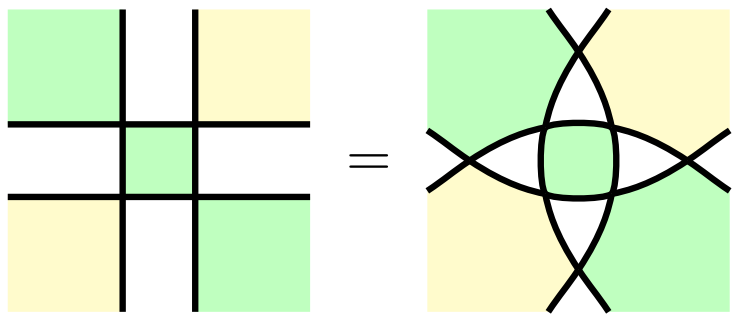
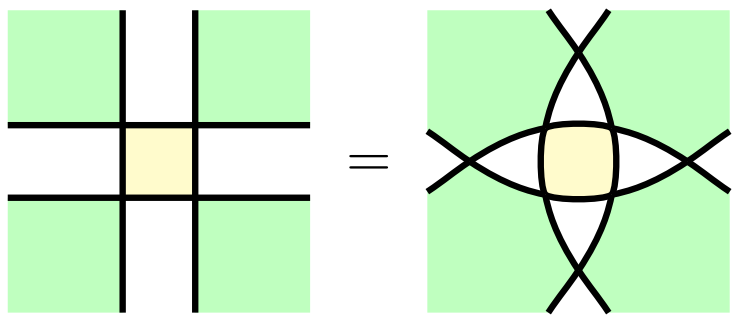
\label{epqeqp2}
        \begin{equation}\label{epqeqp}
            \tikzfig{Figures/skein/epqeqp/eP1Q1eQ1P1}=\tikzfig{Figures/skein/epqeqp/eQ1P1eP1Q1}
        \end{equation}
        \item \label{epqeqp3}
        \begin{equation}\label{epqeqp_comp}
        \tikzfig{Figures/skein/epqeqp/eP1Q1eQ1P1_comp}=\tikzfig{Figures/skein/epqeqp/eQ1P1eP1Q1_comp}
        \end{equation}
        \item \label{epqeqp5}
        \begin{equation}\label{flowerN0}
            \tikzfig{Figures/skein/flower/flowerN1}=\tikzfig{Figures/skein/flower/flowerN2}
        \end{equation}
        \item \label{epqeqp4}
        \begin{equation}\label{flower0}
            \tikzfig{Figures/skein/flower/flower1}=\tikzfig{Figures/skein/flower/flower2}
        \end{equation}
    \end{enumerate}
\end{prop}
\begin{proof}
    (\ref{epqeqp1} $\Leftrightarrow$ \ref{epqeqp2}) The equivalence of $[e_{P_1Q_1},e_{Q_1P_1}]=0$ and the relation \eqref{epqeqp} is trivial by \eqref{epq diagram}.

    (\ref{epqeqp2} $\Leftrightarrow$ \ref{epqeqp3}) The equivalence of \eqref{epqeqp} and \eqref{epqeqp_comp} follows from \eqref{NNcrossing} and \eqref{PQtypeReidIIA0}. If the uncolored regions in \eqref{epqeqp_comp} whose closures intersect the boundary of the diagram are all colored by $Q$, then four copies of the $N-M$ crossing must be attached along the boundary of \eqref{epqeqp_comp} at the beginning. 
    
    (\ref{epqeqp3} $\Leftrightarrow$ \ref{epqeqp5}) Attaching the $N-M$ crossings to the top right and the bottom left of \eqref{epqeqp_comp} and applying \eqref{PQtypeReidIIA0} yields \eqref{flowerN0}. Conversely, attaching the $N-M$ crossings to the top and bottom of \eqref{flowerN0} yields \eqref{epqeqp_comp}.
    
    (\ref{epqeqp5} $\Rightarrow$ \ref{epqeqp4}) Suppose \eqref{flowerN0} holds.
    By attaching $N-N$ crossings to the top and bottom of both sides of \eqref{flower0}, applying \eqref{ReidIIB0} to the right-hand side, and then rotating both sides $45^\circ$ clockwise, we obtain the following equivalent identity:
    \begin{equation}
        \tikzfig{Figures/skein/flower/flower3}=\tikzfig{Figures/skein/flower/flower4}\label{flower1}
    \end{equation}
    Let $a$ be the left-hand side of \eqref{flower1}. Then the right-hand side is equal to $a^*$. Thus, it suffices to show that $\Tr((a-a^*)^*(a-a^*))=0$. To obtain this identity, we compute $\Tr(a^*a)$ ($=\Tr(aa^*)$) and $\Tr(a^2)$ (=$\overline{\Tr((a^*)^2)}$).
    \begin{align*}
        \Tr(a^*a)=\tikzfig{Figures/skein/flower/flower_AA0}=\frac{\alpha^2}{\beta}\cdot\tikzfig{Figures/skein/flower/flower_AA1}=\alpha^2\cdot\tikzfig{Figures/skein/flower/flower_AA2}=\alpha^4.
    \end{align*}
    Here, we used \eqref{ReidIIB0} and \eqref{NReidII00} twice in the second identity and  \eqref{PQtypeReidIIA0} twice in the third identity.
    \begin{align*}
        &\Tr(a^2)=\tikzfig{Figures/skein/flower/flower_BA0}=\tikzfig{Figures/skein/flower/flower_BA1}=\alpha^2\cdot\tikzfig{Figures/skein/flower/flower_BA2}\\
        &=\frac{\alpha^3}{\beta}\cdot\tikzfig{Figures/skein/flower/flower_BA31}
        =\frac{\alpha^3}{\beta}\cdot\tikzfig{Figures/skein/flower/flower_BA41}
        =\alpha^4.
    \end{align*}
    In the second identity, we used \eqref{flowerN0} to the middle $4$-gon colored by $N$. In the third identity, we used \eqref{ReidIIlike0} to the two $N$-bigons. In the fourth identity, we used Lemma \ref{conditional ReidII} to the top $M$-bigon.
    In the fifth, we used \eqref{ReidI0} to remove the monogons.
    In the last identity, we used \eqref{PQtypeReidIIA0} and then replaced the loops by scalars. Now we have
    $$
    \Tr((a-a^*)^*(a-a^*))=\Tr(a^*a)-\Tr(a^2)-\Tr((a^*)^2)+\Tr(aa^*)=\alpha^4-\alpha^4-\alpha^4+\alpha^4=0.
    $$

    (\ref{epqeqp4} $\Rightarrow$ \ref{epqeqp3}) Suppose that \eqref{flower0} holds. Let $b$ be the left-hand side of \eqref{epqeqp_comp}. Then the right-hand side of \eqref{epqeqp_comp} is $b^*$. Thus, \eqref{epqeqp_comp} is equivalent to $\Tr((b-b^*)^*(b-b^*))=0$. To prove this, we compute $\Tr(b^*b)$ ($=\Tr(bb^*)$) and $\Tr(b^2)$ ($=\Tr((b^*)^2)$).
    \begin{align*}
        &\Tr(b^*b)=\tikzfig{Figures/skein/epqeqp/eP1Q1eQ1P1_AA0}=\tikzfig{Figures/skein/epqeqp/eP1Q1eQ1P1_AA1}=\alpha\cdot\tikzfig{Figures/skein/epqeqp/eP1Q1eQ1P1_AA2}\\
        &=\frac{\alpha^2}{\beta}\cdot\tikzfig{Figures/skein/epqeqp/eP1Q1eQ1P1_AA31}
        =\frac{\alpha^2}{\beta}\cdot\tikzfig{Figures/skein/epqeqp/eP1Q1eQ1P1_AA41}
        =\alpha^2\cdot\tikzfig{Figures/skein/epqeqp/eP1Q1eQ1P1_AA5}
        =\alpha^4.
    \end{align*}
    Here we used \eqref{PQtypeReidIIA0} in the second identity, \eqref{ReidIIlike0} in the third, Lemma \ref{conditional ReidII} in the fourth, \eqref{ReidI0} in the fifth, \eqref{PQtypeReidIIA0} in the sixth, and \eqref{ReidIIB0} to the seventh. Next, we compute $\Tr(b^2)$.
    \begin{align*}
        &\Tr(b^2)=\tikzfig{Figures/skein/epqeqp/eP1Q1eQ1P1_BA0}=\tikzfig{Figures/skein/epqeqp/eP1Q1eQ1P1_BA1}=\frac{\alpha^2}{\beta}\cdot\tikzfig{Figures/skein/epqeqp/eP1Q1eQ1P1_BA2}
        =\frac{\alpha^3}{\beta}\cdot\tikzfig{Figures/skein/epqeqp/eP1Q1eQ1P1_BA3}=\alpha^4.
    \end{align*}
    Here we applied \eqref{flower0} to an $M$-$4$-gon in the second identity, \eqref{NReidII00} to the third and fourth, and \eqref{PQtypeReidIIA0} to the last. Therefore, we have
    \[
    \Tr((b-b^*)^*(b-b^*))=\Tr(b^*b)-\Tr(b^2)-\Tr((b^*)^2)+\Tr(bb^*)=\alpha^4-\alpha^4-\alpha^4+\alpha^4=0.\qedhere
    \]  
\end{proof}

\begin{rmk}
    The equivalence \ref{epqeqp1} $\Leftrightarrow$ \ref{epqeqp2} $\Leftrightarrow$ \ref{epqeqp3}  $\Leftrightarrow$ \ref{epqeqp5} does not require $[P:N]=[M:P]+1$, $p_1q_1p_1=\left(1-\frac{1}{\beta^4}\right)e_1+\frac{1}{\beta^4} p_1$ and $q_1p_1q_1=\left(1-\frac{1}{\beta^4}\right)e_1+\frac{1}{\beta^4} q_1$, nor faithfulness of the trace. These conditions are used only in the equivalence of \ref{epqeqp4} with the other relations.
\end{rmk}

\subsubsection{Symmetry of the Conditions}

In this section, we show Conditions \ref{index condition}-\ref{commuting condition 2} are symmetric in $P$ and $Q$. We introduce an element of the planar algebra called the \textit{Pauli element} and use it to construct a subfactor planar algebra automorphism. 

\begin{defn}
    Let $\widetilde{\mathcal{M}}$ be a four-colored planar $*$-algebra generated by an $N-M$ crossing \eqref{NMcrossing} that satisfies the relations $\alpha^2=\beta^2+1$, \eqref{PQtypeReidIIA0}, \eqref{NReidII00}, \eqref{NNred0}, \eqref{flowerN0} and \eqref{flower0}. The \textit{Pauli element} $X$ is an element of $\widetilde{\mathcal{M}}_{2,+}$ given by
    $$
    X=\frac{\beta}{\alpha}\cdot\tikzfig{Figures/Pauli/pauli}=\frac{\beta}{\alpha}\cdot\tikzfig{Figures/Pauli/pauli_reflected} 
    $$
    where the $N-N$ crossing is defined as in \eqref{NNcrossing}.
\end{defn}
\begin{prop}\label{pauli prop}
    The Pauli element is self-adjoint, unitary, and traceless.
\end{prop}
\begin{proof}
    Self-adjointness follows from \eqref{epqeqp_comp}. By self-adjointness, unitarity of $X$ is equivalent to $X^2=1$. We have
    \begin{align*}
        X^2=\frac{\beta^2}{\alpha^2}\cdot\tikzfig{Figures/Pauli/pauli_unitary0}=\frac{\beta^2}{\alpha^2}\cdot\tikzfig{Figures/Pauli/pauli_unitary1}=\tikzfig{Figures/Pauli/pauli_unitary2}\ .
    \end{align*}
    Here, we applied \eqref{flower0} to the middle $M$-quadrilateral in the second identity and \eqref{NReidII00} and \eqref{PQtypeReidIIA0} in the third identity. The fact that $\Tr(X)=0$ follows from \eqref{vanishing0}.
\end{proof}

We will use the following diagram to express the Pauli element $X$, regarding it as an element in the shaded planar subalgebra $\widetilde{\mathcal{M}}^{N\subset M}$:
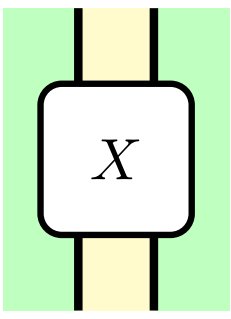
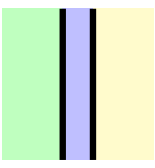
$$
X=\tikzfig{Figures/Pauli/pauli1}\ \ \  \text{ where }\ \ \ \tikzfig{Figures/Pauli/NMstring0}=\tikzfig{Figures/Pauli/NMstring1}.
$$
Note that in the above diagram, an $N$-region and an $M$-region share the boundary. This does not obey the pattern of $N-M$ and $N-N$ crossings. However, for simplicity, we will use the diagrammatic expression above, only in this subsection. 

\begin{prop}\label{pauli cap lemma}
    The Pauli element $X$ satisfies the following identities.
    $$
    \tikzfig{Figures/Pauli/pauli_cap1}=\tikzfig{Figures/Pauli/pauli_cap0}\ ,\ \ \  \tikzfig{Figures/Pauli/pauli_cap2}=\tikzfig{Figures/Pauli/pauli_cap11}\ .
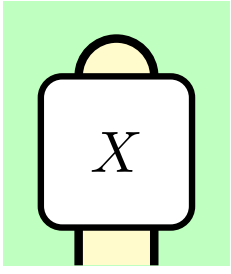
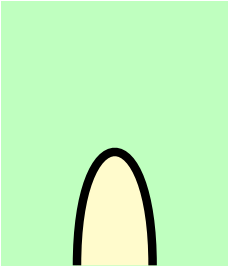
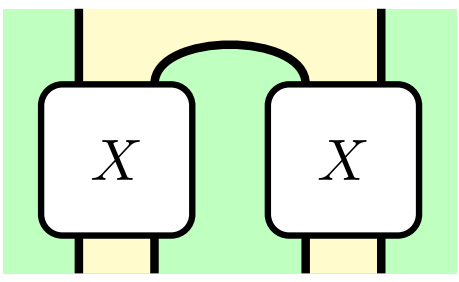
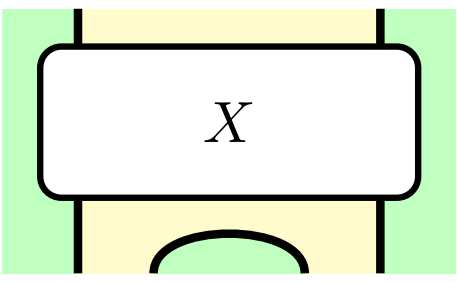
    $$
\end{prop}
\begin{proof}
    We first prove the first identity.
    \begin{align*}
        \tikzfig{Figures/Pauli/pauli_cap1_0}=\frac{\alpha}{\beta}\cdot\tikzfig{Figures/Pauli/pauli_cap1_11}
        =\frac{\alpha}{\beta}\cdot\tikzfig{Figures/Pauli/pauli_cap1_2}.
    \end{align*}
    In the first identity, we used Lemma \ref{conditional ReidII}. In the second identity, we used \eqref{ReidI0} and \eqref{PQtypeReidIIA0}. Multiplying everything by $\frac{\beta}{\alpha}$ gives the desired identity.

    Next, we show the second identity.
    \begin{align*}
        &\tikzfig{Figures/Pauli/pauli_cap2_0}= \tikzfig{Figures/Pauli/pauli_cap2_1}= \tikzfig{Figures/Pauli/pauli_cap2_2}\\
        &=\tikzfig{Figures/Pauli/pauli_cap2_3}=\tikzfig{Figures/Pauli/pauli_cap2_4}=\frac{\alpha}{\beta}\cdot\tikzfig{Figures/Pauli/pauli_cap2_5}
    \end{align*}
    where we used \eqref{PQtypeReidIIA0} in the first identity, \eqref{NNred0} in the second, \eqref{epqeqp_comp} in the third, \eqref{NNred0} in the fourth, and \eqref{NReidII00} in the last. Multiplying $\left(\frac{\beta}{\alpha}\right)^2$ everywhere yields the desired identity.
\end{proof}

\begin{defn}
    The \textit{Pauli conjugation} $\widetilde{\mathcal{M}}^{N\subset M}\rightarrow \widetilde{\mathcal{M}}^{N\subset M}$ is a linear map defined as
    $$
    \tikzfig{Figures/Pauli/pauli_conj0}\ \ \longmapsto\ \ 
    \tikzfig{Figures/Pauli/pauli_conj1}\ .
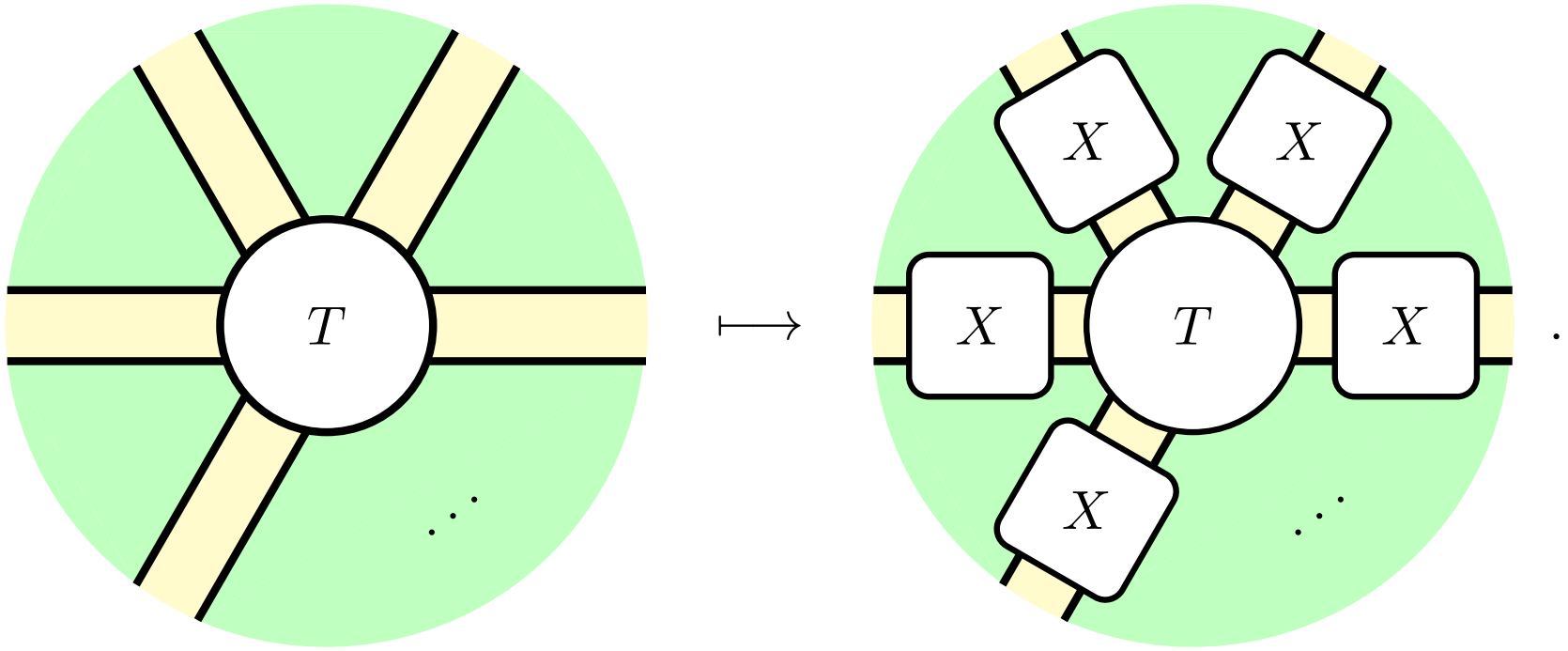
    $$
\end{defn}
\begin{thm}\label{pauli conj}
    The Pauli conjugation is a shaded planar algebra automorphism on $\widetilde{\mathcal{M}}^{N\subset M}$ that interchanges $p_1$ and $q_1$. Thus, the $P/Q$-colorings in the skein relations of the four-colored planar $*$-algebra $\widetilde{\mathcal{M}}$ can always be interchanged.
\end{thm}
\begin{proof}
    By Propositions \ref{pauli prop} and \ref{pauli cap lemma}, the Pauli conjugation and the action of generating tangles in \cite[Theorem 3.3]{MR2047470} commute. Thus, the Pauli conjugation is a planar algebra homomorphism. Moreover, the Pauli conjugation is an involution by Proposition \ref{pauli prop}. Hence, it is an automorphism.

    It remains to show that the Pauli conjugation interchanges $p_1$ and $q_1$. We claim $X(\beta p_1)=(\beta q_1)X$. First, we simplify the left-hand side:
    \begin{align*}
        \frac{\beta}{\alpha}\cdot\tikzfig{Figures/Pauli/pauli_p0}=\tikzfig{Figures/Pauli/pauli_p11}
        =\tikzfig{Figures/Pauli/pauli_qp}
    \end{align*}
    where we used Lemma \ref{conditional ReidII} in the first identity and \eqref{ReidI0} in the second identity.
    Next, we simplify the right-hand side:
    \begin{align*}
        \frac{\beta}{\alpha}\cdot\tikzfig{Figures/Pauli/pauli_q0}=\frac{\beta}{\alpha}\cdot\tikzfig{Figures/Pauli/pauli_q1}=\tikzfig{Figures/Pauli/pauli_q21}
        =\tikzfig{Figures/Pauli/pauli_qp}
    \end{align*}
    where we used \eqref{PQtypeReidIIA0} in the first identity, Lemma \ref{conditional ReidII} in the second, and  \eqref{ReidI0} and \eqref{PQtypeReidIIA0} in the last. 
\end{proof}

\subsubsection{The Relations for the Irreducible Quadrilaterals Satisfying \ref{index condition}-\ref{commuting condition 2}}

In this subsection, we establish the skein relation for the quadrilaterals satisfying \ref{index condition}-\ref{commuting condition 2}.

\begin{lem}\label{bubble proj lem}
    Let $N\subset P,Q\subset M$ be an irreducible cocommuting square with $[P:N]=[Q:N]$. Set $\alpha=[P:N]^{1/2}$, $\beta=[M:P]^{1/2}$ and let $e_{Mp_1q_1p_0p_2q_1M}$ and $e_{Mq_1p_0p_2q_1p_1M}$ be projections from $L^2(M_2)$ onto $\overline{\spa}Mp_1q_1p_0p_2q_1M$ and $\overline{\spa}Mq_1p_0p_2q_1p_1M$, respectively. Then 
    \begin{align*}
        e_{Mp_1q_1p_0p_2q_1M}&=\beta^2p_3e_{P_1Q_1}q_4p_3,
        &e_{Mq_1p_0p_2q_1p_1M}&=\beta^2p_3q_2e_{Q_3P_3}p_3.
    \end{align*}
\end{lem}
\begin{proof}
    First, we show that $\beta^2 p_3e_{P_1Q_1}q_4p_3$ is a projection. Self-adjointness follows from $[e_{P_1Q_1},q_4]=0$. We check that it is an idempotent:
    \begin{align*}
        (\beta^2 p_3e_{P_1Q_1}q_4p_3)^2&=\beta^4p_3e_{P_1Q_1}q_4p_3^2e_{P_1Q_1}q_4p_3=\beta^4 p_3e_{P_1Q_1}q_4p_3q_4e_{P_1Q_1}p_3\\
        &=\beta^2 p_3e_{P_1Q_1}q_4e_{P_1Q_1}p_3=\beta^2 p_3e_{P_1Q_1}q_4p_3.
    \end{align*}
    In the third identity, we used $q_4p_3q_4=\frac{1}{\beta^2}q_4$, which can be verified using \eqref{NReidII00}.
    Next, we check the range. Any element of $M_2$ is a finite linear combination of elements of the form $ae_1e_0e_2e_1b$ where $a,b\in M$. Here, $e_0$ is the Jones projection for the downward basic construction $N_{1}\subset N\stackrel{e_0}\subset M$. Let $p_0$ be the Jones projection for the downward basic construction $P_{-1}\subset N\stackrel{p_0}\subset P$. We use the formula for the representation of $M_4$ on $L^2(M_2)$ to identify the range \cite[Proposition 2.2]{MR1424954}.
    \begin{align*}
        &\alpha^4\beta^4E_{M_2}((\beta^2 p_3e_{P_1Q_1}q_4p_3)(ae_1e_0e_2e_1b)(\alpha^2\beta^2 e_3e_2e_4e_3))=\alpha^6\beta^8aE_{M_2}(p_3e_{P_1Q_1}q_4(p_3e_1e_0)e_2e_1e_3e_2e_4e_3)b\\
        &=\alpha^6\beta^8aE_{M_2}(p_3e_{P_1Q_1}q_4e_1e_0(p_3e_2e_3)e_1e_2e_4e_3)b=\alpha^6\beta^6aE_{M_2}(p_3e_{P_1Q_1}(q_4e_1e_0p_2)e_3(e_1e_2e_4)e_3)b\\
        &=\alpha^6\beta^6aE_{M_2}(p_3e_{P_1Q_1}e_1e_0p_2(q_4e_3e_4)e_1e_2e_3)b=\alpha^4\beta^6aE_{M_2}(p_3e_{P_1Q_1}e_1e_0p_2q_3(e_4)e_1e_2e_3)b\\
        &=\alpha^2\beta^4 aE_{M_2}(p_3e_{P_1Q_1}e_1e_0p_2(q_3e_1)e_2e_3)b=\alpha^2\beta^4 aE_{M_2}(p_3e_{P_1Q_1}e_1e_0p_2e_1(q_3e_2e_3))b\\
        &=\alpha^2\beta^2aE_{M_2}(p_3e_{P_1Q_1}e_1e_0(p_2e_1q_2)e_3)b=\beta^4aE_{M_2}(p_3e_{P_1Q_1}(e_1e_0p_1)e_2q_1e_3)b\\
        &=\beta^2aE_{M_2}(p_3e_{P_1Q_1}e_1(p_0e_2)q_1e_3)b=\beta^2aE_{M_2}(p_3(e_{P_1Q_1}e_1e_2)p_0q_1e_3)b=\frac{\beta^4}{\alpha^2}aE_{M_2}((p_3p_1q_1)e_2(p_0q_1e_3))b\\
        &=\frac{\beta^4}{\alpha^2}aE_{M_2}(p_1q_1(p_3e_2e_3)p_0q_1)b=\frac{\beta^2}{\alpha^2}aE_{M_2}(p_1q_1p_2e_3p_0q_1)b=\frac{1}{\alpha^4}ap_1q_1p_2p_0q_1b\in Mp_1q_1p_0p_2q_1M.
    \end{align*}
    All identities can be verified using the graphical calculus. 
    Thus, $e_{Mp_1q_1p_0p_2q_1M}=\beta^2p_3e_{P_1Q_1}q_4p_3$, since $a,b$ are arbitrary. The proof for $e_{Mq_1p_0p_2q_1p_1M}=\beta^2p_3q_2e_{Q_3P_3}p_3$ is similar.
\end{proof}
\begin{cor}\label{bub proj cor}
Let $N\subset P,Q\subset M$ be an irreducible cocommuting square with $[P:N]=[Q:N]$. Set $\alpha=[P:N]^{1/2}$, $\beta=[M:P]^{1/2}$. Then 
\begin{align*}
    \frac{\alpha^2}{\beta}e_{Mp_1q_1p_0p_2q_1M}=&\tikzfig{Figures/skein/bubble/bubble_proj1}\\
    \frac{\alpha^2}{\beta}e_{Mq_1p_0p_2q_1p_1M}=&\tikzfig{Figures/skein/bubble/bubble_proj2}.
\end{align*}  
\end{cor}

\begin{cor} \label{bubcommcor}
    Let $N\subset P,Q\subset M$ be an irreducible cocommuting square of $\rm{II}_1$ factors satisfying $[P:N]=[M:P]+1$,
    $p_1q_1p_1=\left(1-\frac{1}{\beta^4}\right)e_1+\frac{1}{\beta^4} p_1$ and $q_1p_1q_1=\left(1-\frac{1}{\beta^4}\right)e_1+\frac{1}{\beta^4} q_1$, and $[e_{P_1Q_1},e_{Q_1P_1}]=0$. Then the following are equivalent.
    \begin{enumerate}
        \item \label{bubcomm1} $[e_{Mp_1q_1p_0p_2q_1M},e_{Mq_1p_0p_2q_1p_1M}]=0$.
        \item \label{bubcomm2}
        \begin{equation}\label{bubcommeq2}
            \tikzfig{Figures/skein/bubble/bubble_comm1}=\tikzfig{Figures/skein/bubble/bubble_comm2}\ .
        \end{equation}
        \item \label{bubcomm3}
        \begin{equation}\label{bubcommeq3}
            \tikzfig{Figures/skein/bubble/bubble_comm3}=\tikzfig{Figures/skein/bubble/bubble_comm4}\ .
        \end{equation}
        \item $\beta^4p_1q_2p_3q_3p_2q_1p_1q_2p_3=p_1e_{Q_1P_1}q_3p_2q_1e_{P_1Q_1}p_3$. \label{bubcomm4}
    \end{enumerate}
\end{cor}
\begin{proof}
    (\ref{bubcomm1} $\Rightarrow $ \ref{bubcomm2}) This follows by Corollary \ref{bub proj cor}. After composing two diagrams, we may remove the loops and caps.

    (\ref{bubcomm2} $\Rightarrow $ \ref{bubcomm1}) This is trivial.

    (\ref{bubcomm2} $\Leftrightarrow $ \ref{bubcomm3}) By Theorem \ref{pauli conj} we may assume that the $P/Q$-colorings of the boundary segments of \eqref{bubcommeq3} match those of \eqref{bubcommeq2}. We start with \eqref{bubcommeq3}. First, we apply \eqref{NNcrossing} to both sides. Next, we use \eqref{PQtypeReidIIA0} to remove the $Q$-bigons. Lastly, we apply \eqref{epqeqp} on one of the sides. Canceling common terms yields \ref{bubcomm2}.

    (\ref{bubcomm2} $\Leftrightarrow $ \ref{bubcomm4}) This can be verified by drawing the diagrams for Part \ref{bubcomm4}. The strings without crossing can be removed from the diagrams for Part \ref{bubcomm4} by completing them into loops and then replacing them by scalars. Homotoping the resulting diagrams gives \eqref{bubcommeq2}.
\end{proof}

\begin{lem}\label{bub idem}
    Suppose \eqref{PQtypeReidIIA0} and \eqref{NReidII00} hold. Then we have
    $$
    \tikzfig{Figures/skein/bubble/bubble_idem0}= \frac{\alpha^2}{\beta}\cdot  \tikzfig{Figures/skein/bubble/bubble_idem1}\ .
    $$
\end{lem}
\begin{proof}
    We have
    \begin{align*}
        \tikzfig{Figures/skein/bubble/bubble_idem0}=\frac{\alpha}{\beta}\cdot\tikzfig{Figures/skein/bubble/bubble_idem2}= \frac{\alpha^2}{\beta}\cdot  \tikzfig{Figures/skein/bubble/bubble_idem1}\ .
    \end{align*}
    We used \eqref{PQtypeReidIIA0} and \eqref{NReidII00} in the first identity and \eqref{ReidIIlike0} in the second.
\end{proof}

\begin{lem}\label{trace12}
    Suppose \eqref{PQtypeReidIIA0}, \eqref{NReidII00} and \eqref{NNred0} hold. Then we have
    $$
    \tikzfig{Figures/skein/bubble/bubble_tr0}=\frac{\alpha^4(\beta^2-1)}{\beta^2}.
    $$    
\end{lem}
\begin{proof}
    We have
    \begin{align*}
        &\tikzfig{Figures/skein/bubble/bubble_tr0}=\frac{\alpha}{\beta}\cdot \tikzfig{Figures/skein/bubble/bubble_tr1}=\frac{\alpha}{\beta}\cdot \tikzfig{Figures/skein/bubble/bubble_tr2}\\
        &=\frac{\alpha^2}{\beta}\left( \frac{\alpha(\beta^2-1)}{\beta^2}\cdot \tikzfig{Figures/skein/bubble/bubble_tr31}+ \frac{1}{\beta^2}\tikzfig{Figures/skein/bubble/bubble_tr32}\right)=\frac{\alpha^4(\beta^2-1)}{\beta^2}
    \end{align*}
    where we used Lemma \ref{conditional ReidII} and \eqref{PQtypeReidIIA0} in the first identity, \eqref{ReidI0} and \eqref{PQtypeReidIIA0} in the second, \eqref{2bigon} in the third, and \eqref{ReidI0} and \eqref{vanishing0} in the last.
\end{proof}

\begin{lem}\label{bub 2norm}
Suppose \eqref{PQtypeReidIIA0}, \eqref{NReidII00}, \eqref{NNred0} and \eqref{flower0} hold. Then we have
\begin{align*}
    \tikzfig{Figures/skein/bubble/bubble_2norm01}&=\frac{\alpha^8(\beta^2-1)}{\beta^5},
    & \tikzfig{Figures/skein/bubble/bubble_2norm02}&=\frac{\alpha^7(\beta^2-1)}{\beta^4}.
\end{align*}
\end{lem}
\begin{proof}
    By Lemma \ref{conditional ReidII} and \eqref{PQtypeReidIIA0} we have
    \begin{align*}
        \frac{\beta}{\alpha}\cdot\tikzfig{Figures/skein/bubble/bubble_2norm01}=\tikzfig{Figures/skein/bubble/bubble_2norm00}=\tikzfig{Figures/skein/bubble/bubble_2norm02}.
    \end{align*}
    Thus, to prove both identities, it suffices to show that the middle diagram is equal to $\frac{\alpha^7(\beta^2-1)}{\beta^4}$.
    \begin{align*}
        &\tikzfig{Figures/skein/bubble/bubble_2norm00}=\frac{\alpha}{\beta}\cdot \tikzfig{Figures/skein/bubble/bubble_2norm1}=\frac{\alpha}{\beta}\cdot \tikzfig{Figures/skein/bubble/bubble_2norm2}\\
        &=\frac{\alpha^3}{\beta^2}\cdot \tikzfig{Figures/skein/bubble/bubble_2norm3}=\frac{\alpha^3}{\beta^2}\cdot \tikzfig{Figures/skein/bubble/bubble_2norm4}=\frac{\alpha^4}{\beta^3}\cdot \tikzfig{Figures/skein/bubble/bubble_2norm5}\\
        &=\frac{\alpha^4}{\beta^3}\left( \frac{\alpha}{\beta}\cdot\tikzfig{Figures/skein/bubble/bubble_2norm61}-\frac{1}{\beta}\cdot \tikzfig{Figures/skein/bubble/bubble_2norm62}\right)\\
        &=\frac{\alpha^4}{\beta^3}\left(\alpha^3\beta-\frac{\alpha^3}{\beta}\right)=\frac{\alpha^7(\beta^2-1)}{\beta^4}
    \end{align*}
    where we used Lemma \ref{conditional ReidII} in the first identity, \eqref{ReidIIB0} in the second, \eqref{NReidII00} in the third, \eqref{flower1} in the fourth, Lemma \ref{conditional ReidII} and \eqref{ReidI0} in the fifth, \eqref{NNcrossing} in the sixth, and \eqref{ReidI0}, \eqref{PQtypeReidIIA0} and \eqref{NReidII00} to the first term of the seventh identity, and \eqref{ReidIIB0}, \eqref{PQtypeReidIIA0} and \eqref{NReidII00} to the second term.
\end{proof}

\begin{prop}
    Let $N\subset P,Q\subset M$ be an irreducible cocommuting square of $\rm{II}_1$ factors satisfying $[P:N]=[M:P]+1$,
    $p_1q_1p_1=\left(1-\frac{1}{\beta^4}\right)e_1+\frac{1}{\beta^4} p_1$ and $q_1p_1q_1=\left(1-\frac{1}{\beta^4}\right)e_1+\frac{1}{\beta^4} q_1$, and $[e_{P_1Q_1},e_{Q_1P_1}]=0$. Then the following are equivalent.
    \begin{enumerate}
        \item \label{bubble0} $[e_{Mp_1q_1p_0p_2q_1M},e_{Mq_1p_0p_2q_1p_1M}]=0$.
        \item \label{bubble1}
        \begin{equation}
            \tikzfig{Figures/skein/bubble/bubble_pop11}=\beta\cdot\tikzfig{Figures/skein/bubble/bubble_pop12}.
        \end{equation}
        \item \label{bubble2}
        \begin{equation}
            \tikzfig{Figures/skein/bubble/bubble_pop13}=\beta\cdot\tikzfig{Figures/skein/bubble/bubble_pop14}.
        \end{equation}
        \item \label{bubble3}
        \begin{equation}
            \tikzfig{Figures/skein/bubble/bubble_pop21}=\alpha\cdot\tikzfig{Figures/skein/bubble/bubble_pop22}.
        \end{equation}
    \end{enumerate}
\end{prop}
\begin{proof}
    The equivalence of Parts \ref{bubble1} and \ref{bubble2} follows from \eqref{flower1}. We show the equivalence of Parts \ref{bubble0}, \ref{bubble1} and \ref{bubble3}.  
    Let 
    $$
    a=\tikzfig{Figures/skein/bubble/bubble_idem1}\ ,\ \ \ b=\tikzfig{Figures/skein/bubble/bubble_idem3}\ ,\ \ \ c=\tikzfig{Figures/skein/bubble/bubble}.
    $$
    Note that $a$, $b$ and $c$ are self-adjoint. 
    By Corollary \ref{bubcommcor}, Part \ref{bubble0} is equivalent to $ab=ba$. Since the trace of the planar algebra $\mathcal{P}$ of $N\subset P,Q,\subset M$ is faithful, we have
    $$
    ab=ba \Leftrightarrow \Tr((ab-ba)^*(ab-ba))=0.
    $$
    Observe that 
    \begin{align*}
        &\Tr((ab-ba)^*(ab-ba))=\Tr(ba^2b)-\Tr(abab)-\Tr(baba)+\Tr(ab^2a)\\
        &=2\Tr(a^2b^2)-2\Tr(abab)=2\frac{\alpha^4}{\beta^2}\Tr(ab)-2\Tr(abab)=2\frac{\alpha^8(\beta^2-1)}{\beta^4}-2\Tr(abab).
    \end{align*}
    We used Lemma \ref{bub idem} in the third identity and Lemma \ref{trace12} in the last identity. Therefore, Part \ref{bubble0} is equivalent to 
    $$
    \Tr(abab)=\frac{\alpha^8(\beta^2-1)}{\beta^4}.
    $$
    Similarly, by applying Lemma \ref{bub 2norm}, one can show that Parts \ref{bubble1} and \ref{bubble3} are equivalent to 
    $$
    \Tr(c^2)=\frac{\alpha^8(\beta^2-1)}{\beta^4}.
    $$ 
    This gives the equivalence of Parts \ref{bubble1}
    and \ref{bubble3}. The equivalence of \ref{bubble0} and \ref{bubble1} follows if $\Tr(abab)=\Tr(c^2)$. Indeed, we have
    $$
    \Tr(abab)=\tikzfig{Figures/skein/bubble/abab}= \tikzfig{Figures/skein/bubble/cc}=\Tr(c^2).
    $$
    The second identity holds since the diagram on the left-hand side is isotopic to one on the right-hand side. To make it easy to keep track of the isotopy, we labeled the $M$-regions with numbers. The third identity follows from \eqref{flower1}.
\end{proof}

We summarize the results of the current section.
\begin{thm}\label{fundamental relations}
A quadrilateral $N\subset P,Q\subset M$ satisfying \ref{index condition} also satisfies Conditions \ref{cocommuting square}-\ref{commuting condition 2} if and only if its quadrilateral planar algebra satisfies the skein relations below. (There are two ways to color the uncolored regions in each skein relation by $P$ and $Q$, and each identity means the relation holds for both choices of coloring.) 
\begin{enumerate}
    \item Loop parameters
    \begin{align}
        \tikzfig{Figures/skein/loop/loop_in_N}&=\alpha\cdot\tikzfig{Figures/colors/colorPorQ},
        &\tikzfig{Figures/skein/loop/loop_out_N}&=\alpha\cdot\tikzfig{Figures/colors/colorN},
        &\tikzfig{Figures/skein/loop/loop_in_M}&=\beta\cdot\tikzfig{Figures/colors/colorPorQ},
        &\tikzfig{Figures/skein/loop/loop_out_M}=&\beta\cdot\tikzfig{Figures/colors/colorM},\label{loop}
    \end{align}
    \item $P/Q$-type Reidemeister II-A move
    \begin{equation}
        \tikzfig{Figures/skein/ReidIIA/ReidIIA_1}=\tikzfig{Figures/skein/ReidIIA/ReidIIA_2},\label{PQReidIIA}
    \end{equation}
    \item $N$-type Reidemeister II move
    \begin{equation}
        \tikzfig{Figures/skein/ReidIIN/ReidIIN}=\frac{\alpha}{\beta}\cdot \tikzfig{Figures/skein/ReidIIN/ReidIIN0},\label{NReidII}
    \end{equation}
    \item $N-N$ reduction
    \begin{equation}
        \tikzfig{Figures/skein/NNred/NNreduction}=\tikzfig{Figures/skein/NNred/NNreduction1},\label{NNreduction}
    \end{equation}
    \item Flower relations
    \begin{align}
        \tikzfig{Figures/skein/flower/flower1}&=\tikzfig{Figures/skein/flower/flower2},
        &\tikzfig{Figures/skein/flower/flowerN1}&=\tikzfig{Figures/skein/flower/flowerN2},\label{flower_basic}
    \end{align}
    \item Popping relations
    \begin{align}
        \tikzfig{Figures/skein/bubble/bubble_pop11}&=\beta\cdot\tikzfig{Figures/skein/bubble/bubble_pop12},
        &       \tikzfig{Figures/skein/bubble/bubble_pop21}&=\alpha\cdot\tikzfig{Figures/skein/bubble/bubble_pop22}\label{popping}
    \end{align}
\end{enumerate}
where we define
\begin{enumerate}
    \setcounter{enumi}{6}
    \item $N-N$ crossing
    \begin{equation}
        \tikzfig{Figures/crossings/crossingNN_no_PQ}=\alpha\cdot \tikzfig{Figures/crossings/crossingNN0_no_PQ}-\beta\cdot \tikzfig{Figures/crossings/crossingNN2_no_PQ}.\label{NNcrossing1}
    \end{equation}
\end{enumerate}
Moreover, such a quadrilateral planar algebra satisfies the following:
\begin{enumerate}
    \setcounter{enumi}{7}
    \item Reidemeister I move
            \begin{equation}
                \tikzfig{Figures/skein/ReidI/ReidI}=\tikzfig{Figures/skein/ReidI/ReidI0},\label{ReidI}
            \end{equation} 
    \item $P/Q$-type Reidemeister II-B
    \begin{equation}
        \tikzfig{Figures/skein/ReidIIB/ReidIIB1}=\tikzfig{Figures/skein/ReidIIB/ReidIIB2},\label{PQReidIIB}
    \end{equation}
    \item Collapsing relation
    \begin{equation}
        \tikzfig{Figures/skein/ReidIIlike/ReidIIlike}=\alpha\cdot \tikzfig{Figures/crossings/crossingNN_no_PQ}\label{ReidIIlike}
    \end{equation}
    \item Vanishing relation
            \begin{equation}
                \tikzfig{Figures/skein/vanish/vanishing}=0.\label{vanishing}
            \end{equation} 
\end{enumerate}
\end{thm}
The relations in Theorem \ref{fundamental relations} will be called the \textit{fundamental relations}. 

\section{Planar Algebras Subject to the Fundamental Skein Relations}\label{CH5_PBA Alg}

Let $\widetilde{\mathcal{M}}$ be the four-colored $*$-planar algebra generated by the $N-M$ crossing \eqref{NMcrossing} and the $N-N$ crossing \eqref{NNcrossing} subject to the fundamental relations in Theorem \ref{fundamental relations}. Unlike the quadrilateral planar algebra $\mathcal{M}$ in the previous section, we do not require $\widetilde{\mathcal{M}}$ to be positive, i.e. it is not necessarily a C*-$2$-category.

In this section, we prove that any closed $\widetilde{\mathcal{M}}$-diagram is a scalar multiple of an empty diagram. A diagram is said to be \textit{closed} if its boundary does not intersect any string. To prove this, we generalize the $P/Q$-type Reidemeister II-B move \eqref{PQReidIIB} and the first flower relation \eqref{flower_basic} in Section \ref{consequences}. Then by using these results we prove generalizations of the popping relations \eqref{popping} and the vanishing relation \eqref{vanishing} and the fact that closed diagrams are scalars at the same time in Section \ref{trace algorithm}. The proof is expressed in terms of \textit{tangle graphs} introduced in Section \ref{tangle graph}. \textit{Throughout, $\alpha\in (-\infty,-1)\cup (1,\infty)$ and $\beta\in \mathbb{R}\setminus\{0\}$ satisfy $\alpha^2=\beta^2+1$.}

\subsection{Consequences of the Skein Relations}\label{consequences}
A region of a diagram is said to be \textit{bounded} if its closure does not intersect the boundary of the diagram, and it is said to be \textit{unbounded} otherwise. A simply connected bounded region in a diagram is called a  \textit{(bounded) $\chi$-$n$-gon} or a \textit{$n$-gonal $\chi$-region} for $\chi\in\{N,P,Q,M\}$ if it is colored by $\chi$ and its boundary consists of $n$ strings and $n$ crossings. The loops are not regarded as a polygon. The crossings and strings in the boundary of a polygonal region are called the \textit{vertices} and the \textit{edges}. If the unbounded region becomes a polygon in the one-point compactification (the sphere), then we call it an \textit{unbounded polygon}.
\begin{figure}[h]
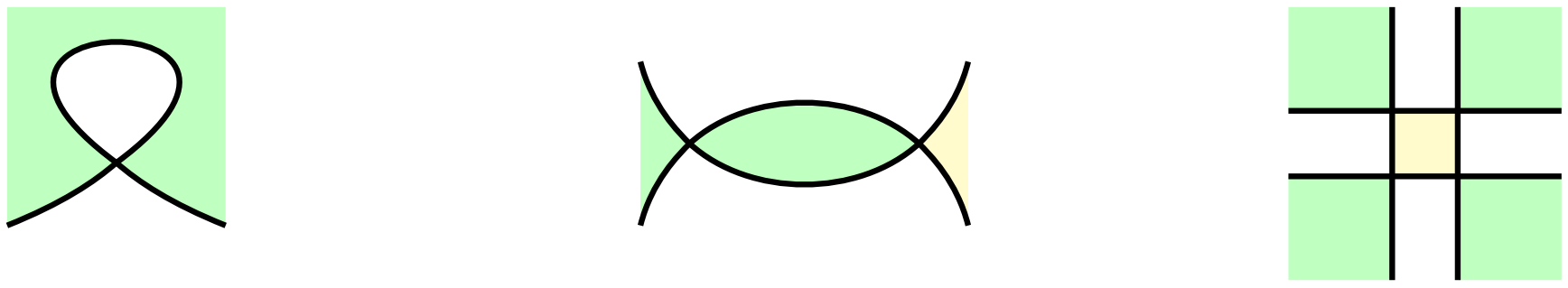

    \centering
    \begin{align*}
        &\tikzfig{Figures/skein/ReidI/ReidI}&&\tikzfig{Figures/skein/vanish/vanishing}&&\tikzfig{Figures/skein/flower/flower1}
    \end{align*}
    \caption{Examples of polygonal regions (a $P/Q$-monogon, an $N$-bigon, and an $M$-$4$-gon)}
\end{figure}

\begin{prop}[The Blow-up Relation]
    Let $n\ge 1$ and suppose we have a $n$-gonal $P/Q$-region whose vertices are all $N-N$ crossings. Then the following holds:
    \begin{equation}
        \tikzfig{Figures/skein/blow_up/blow_up0}=\tikzfig{Figures/skein/blow_up/blow_up1}\ .\label{blow-up}
    \end{equation}
\end{prop}
\begin{proof}
    We use induction on the number $n$ of vertices. The case $n=1$ is the Reidemeister I move \eqref{ReidI}. The case $n=2$ is the $P/Q$-type Reidemeister II move B \eqref{PQReidIIB}. Suppose $n\ge 3$. Note that
    \begin{align*}
        \tikzfig{Figures/skein/blow_up/blow_up0}&=\tikzfig{Figures/skein/blow_up/blow_up2}=\tikzfig{Figures/skein/blow_up/blow_up1}\ .
    \end{align*}
    where we used the $N-N$ reduction \eqref{NNreduction} to one of the edges in the first identity, and used the induction hypothesis in the second identity.
\end{proof}

\begin{prop}[Generalized flower relation]\label{gen_flower}
    Suppose we have a $2n$-gonal $M$-region for $n\ge1$. Then we have
    \begin{align}
        \tikzfig{Figures/skein/gen_flower/gen_flower0}&= \tikzfig{Figures/skein/gen_flower/gen_flower1}\label{flower}
    \end{align}
    For a closed connected diagram, i.e. the union of strings is a connected set, with an unbounded $M$-region we have
    \begin{align}
        \tikzfig{Figures/skein/gen_flower/gen_flower_ubd0}&=\tikzfig{Figures/skein/gen_flower/gen_flower_ubd1}\label{flower_ubd} 
    \end{align}
    where $\overline{T}$ is a diagram obtained by switching the colors $P$ and $Q$ from $T$.
\end{prop}
\begin{proof}
    We use induction on $n$. 
    The case $n=1$ follows from \eqref{NNcrossing1}, \eqref{ReidI} and \eqref{PQReidIIB}.
    The case $n=2$ is just the first flower relation \eqref{flower_basic}. Suppose $n\ge 3$. Then 
    \begin{align*}
        \tikzfig{Figures/skein/gen_flower/gen_flower0}&=\frac{\beta}{\alpha}\cdot\tikzfig{Figures/skein/gen_flower/gen_flower2}=\frac{\beta}{\alpha}\cdot\tikzfig{Figures/skein/gen_flower/gen_flower3}\\
        &=\frac{\beta}{\alpha}\cdot\tikzfig{Figures/skein/gen_flower/gen_flower4}=\tikzfig{Figures/skein/gen_flower/gen_flower1}.
    \end{align*}
    where we used the $N$-type Reidemeister II move \eqref{NReidII} in the first identity, the induction hypothesis and the first flower relation \eqref{flower_basic} in the second, the $N-N$ reduction \eqref{NNreduction} in the third, and the $N$-type Reidemeister II move \eqref{NReidII} in the last.

    Next, we show \eqref{flower_ubd}. First, we replace each $N-N$ crossing in $T$ by a pair of bigons that have $N-N$ crossings as their vertices and share a common vertex. (See Figure \ref{NN_bigons}.) Next, for each $M$-polygons we apply \eqref{flower}. This creates $2n$ new triangular $P/Q$-regions around a $2n$-gonal $M$-region. Now consider all the $P/Q$-regions whose vertices are all $N-N$ crossings, except for the pairs of bigons created in the first step. By applying the blow-up relation \eqref{blow-up} to every such $P/Q$-polygon we obtain the right-hand side of \eqref{flower_ubd}. 
    \begin{figure}[h]
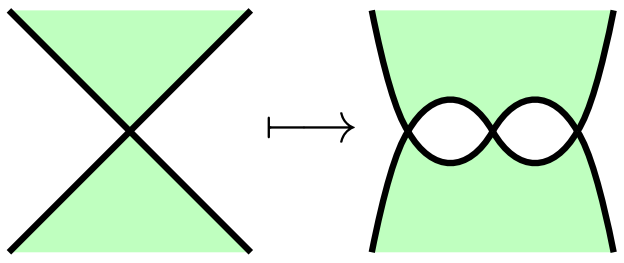

        \centering
        \tikzfig{Figures/skein/gen_flower/crossing_bigons}
        \caption{Replacing an $N-N$ crossing by a pair of bigons}
        \label{NN_bigons}
    \end{figure}
\end{proof}

\begin{cor}
    Let $n\ge 1$. We have the following identity for $\widetilde{\mathcal{M}}$-diagrams with $2n$-gonal regions in the middle:
    \begin{align}
        \tikzfig{Figures/skein/half_flower/half_flower1}&=\tikzfig{Figures/skein/half_flower/half_flower2}\label{flower_half} 
    \end{align}
\end{cor}
\begin{proof}
    This follows from \eqref{flower} and \eqref{PQReidIIB}.
\end{proof}

\begin{lem}\label{transport lem}
    Let $R$ be a square $N$-region such that a pair of opposite vertices is both $N-N$ crossings and the other vertices are $N-M$ crossings. If one of the $M$-region is $2n$-gonal for $n\ge2$ then the following holds:
    \begin{equation}\label{transport}
        \tikzfig{Figures/skein/transport/transport0} = \tikzfig{Figures/skein/transport/transport1}.        
    \end{equation}
\end{lem}
\begin{proof}
    Starting from the left-hand side of \eqref{transport} we have
    $$
    \tikzfig{Figures/skein/transport/transport0}=\tikzfig{Figures/skein/transport/transport2}=\tikzfig{Figures/skein/transport/transport1}.
    $$
    In the first identity, we used the $N-N$ reduction \eqref{NNreduction} backward. In the second, we used the second flower relation \eqref{flower_basic} to the $N$-$4$-gon and used the $P/Q$ type Reidemeister II-A move \eqref{PQReidIIA} to remove bigons. 
\end{proof}

\begin{lem}\label{splitting lem 1}
    We have the following formula:
    $$
    \tikzfig{Figures/skein/splitting1/splitting100}=\frac{\beta^4}{\alpha^5}\cdot\tikzfig{Figures/skein/splitting1/splitting11}+\frac{1}{\beta}\cdot\tikzfig{Figures/skein/splitting1/splitting120}
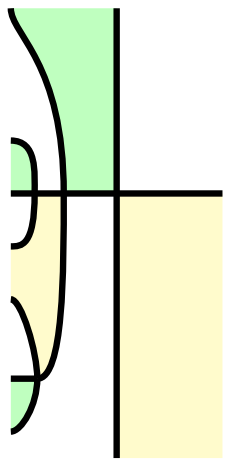
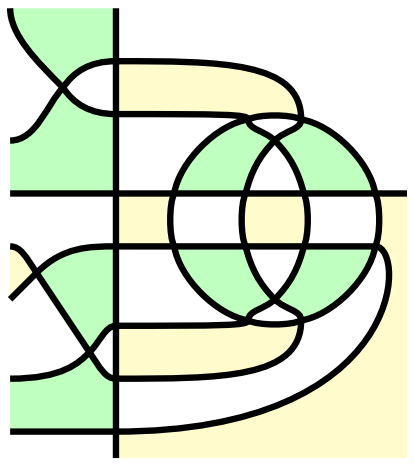
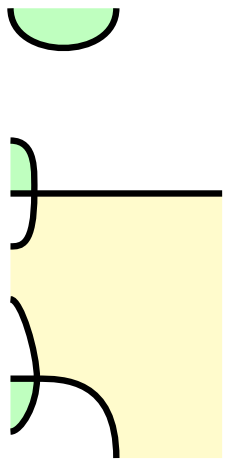
    $$
\end{lem}
\begin{proof}
    We start from the first term of the right-hand side of the above identity, and then simplify it to obtain the other terms.
    \begin{align*}
        &\frac{\beta^4}{\alpha^5}\cdot\tikzfig{Figures/skein/splitting1/splitting11}=\frac{\beta^5}{\alpha^5}\cdot\tikzfig{Figures/skein/splitting1/splitting13}=\frac{\beta^3}{\alpha^3}\cdot\tikzfig{Figures/skein/splitting1/splitting14}
    \end{align*}
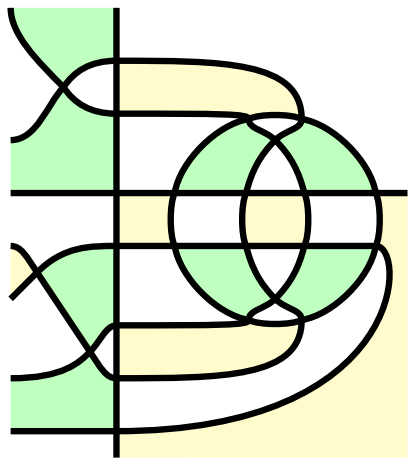
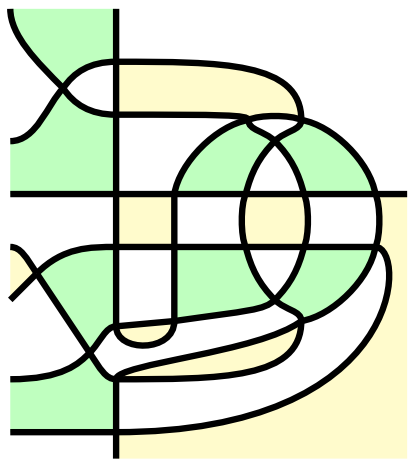
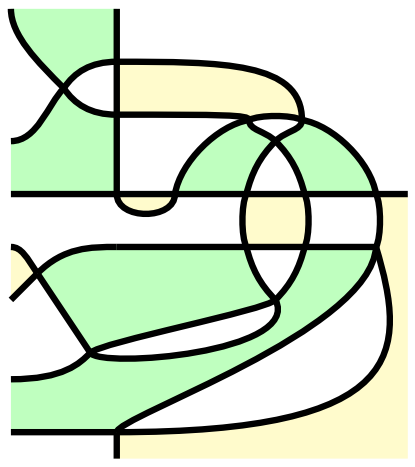
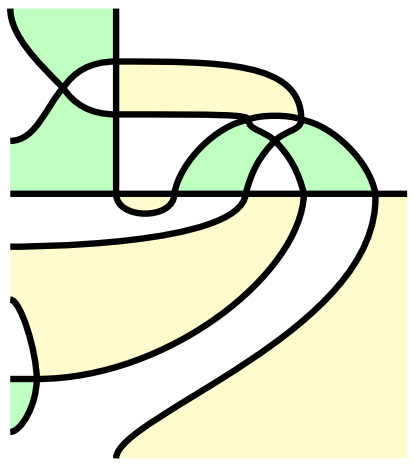
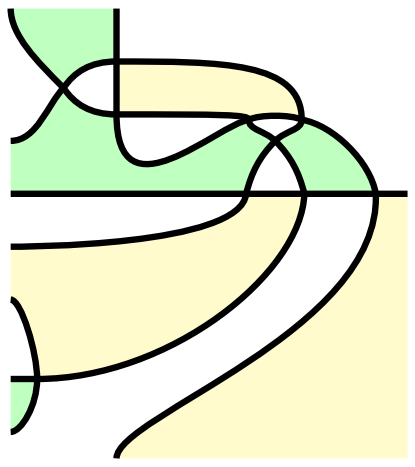
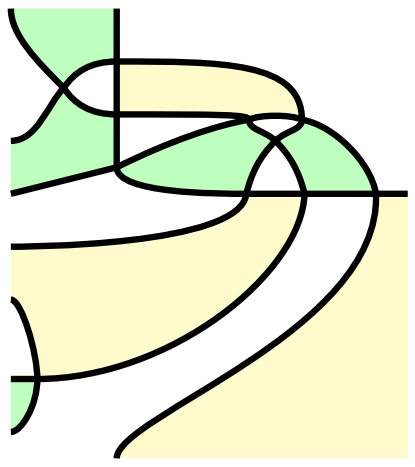
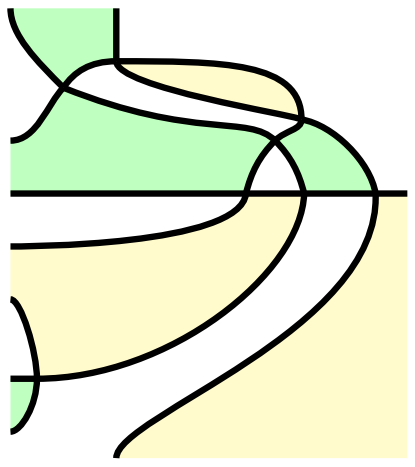
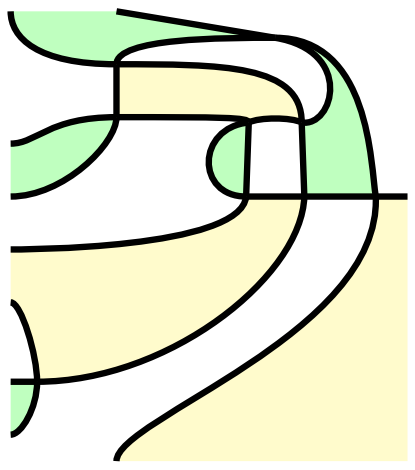
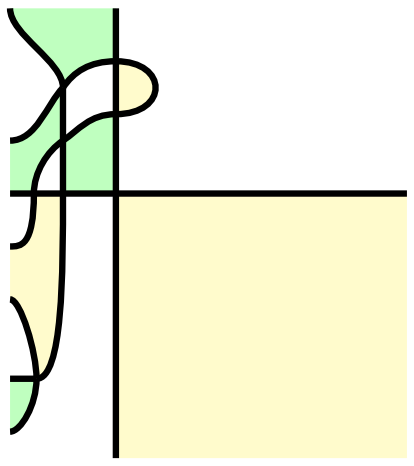
    \begin{align*}
        &=\frac{\beta^2}{\alpha^2}\cdot\tikzfig{Figures/skein/splitting1/splitting15}=\frac{\beta}{\alpha}\cdot\tikzfig{Figures/skein/splitting1/splitting161}-\frac{\beta}{\alpha^2}\cdot\tikzfig{Figures/skein/splitting1/splitting162}
    \end{align*}
    \begin{align*}
        &=\frac{\beta}{\alpha}\cdot\tikzfig{Figures/skein/splitting1/splitting171}-\frac{\beta}{\alpha^2}\cdot\tikzfig{Figures/skein/splitting1/splitting172}=\frac{\beta}{\alpha}\cdot\tikzfig{Figures/skein/splitting1/splitting18}-0.
    \end{align*}
    We used the first popping relation \eqref{popping} in the first identity, Lemma \ref{conditional ReidII} twice in the second, the $P/Q$-type Reidemeister type II moves \eqref{PQReidIIB} and \eqref{PQReidIIA} and the $N$-type Reidemeister type II move \eqref{NReidII} once in the third, the definition of $N-N$ crossing \eqref{NNcrossing1} in the fourth, the $P/Q$-type Reidemeister II-A move \eqref{PQReidIIA} in the first term of the fifth identity and the first flower relation \eqref{flower_basic} to the second term. In the last identity, we isotoped the first term and applied the $N$-type Reidemeister II move \eqref{NReidII}, the $P/Q$-type Reidemeister II-A move \eqref{PQReidIIA}, and the vanishing relation \eqref{vanishing} to the second term. We proceed by simplifying the nonzero term in the last part:
    \begin{align*}
        \frac{\beta}{\alpha}\cdot\tikzfig{Figures/skein/splitting1/splitting180}=\tikzfig{Figures/skein/splitting1/splitting191}-\frac{1}{\alpha}\cdot\tikzfig{Figures/skein/splitting1/splitting192}=\tikzfig{Figures/skein/splitting1/splitting100}-\frac{1}{\beta}\cdot\tikzfig{Figures/skein/splitting1/splitting120}
    \end{align*}
    where we used the definition of $N-N$ crossing \eqref{NNcrossing1} in the first identity, the blow-up relation \eqref{blow-up} to both terms and then the $N$-type Reidemeister II move \eqref{NReidII} to the second term in the second identity.
\end{proof}

\begin{lem}\label{splitting lem 2}
    The following formula holds:
    $$
        \tikzfig{Figures/skein/splitting2/splitting20}=\frac{\beta^4}{\alpha^5}\cdot\tikzfig{Figures/skein/splitting2/splitting211}+\frac{1}{\alpha}\cdot\tikzfig{Figures/skein/splitting2/splitting212}.
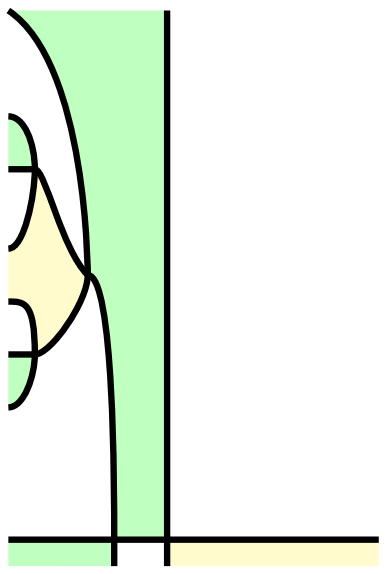
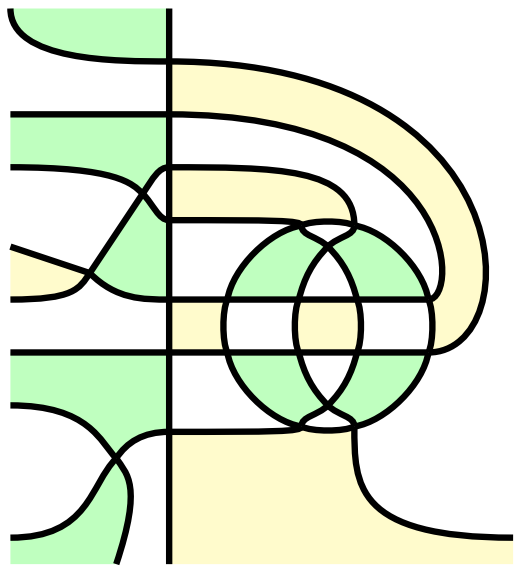
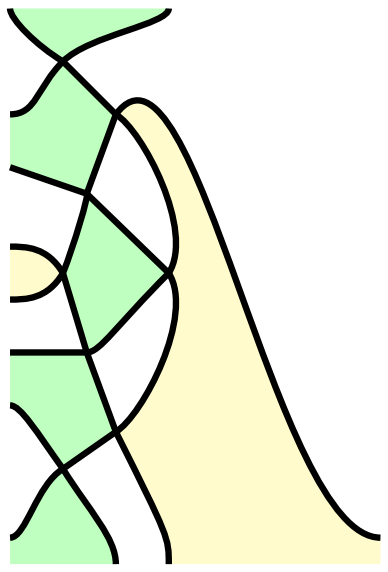
    $$
\end{lem}
\begin{proof}
    We start from the left-hand side of the above equation.
    \begin{align*}
        &\tikzfig{Figures/skein/splitting2/splitting20}=\frac{\beta}{\alpha}\cdot\tikzfig{Figures/skein/splitting2/splitting221}+\frac{1}{\alpha}\cdot\tikzfig{Figures/skein/splitting2/splitting222}\\
        &=\frac{\beta^5}{\alpha^6}\cdot\tikzfig{Figures/skein/splitting2/splitting231}+\frac{1}{\alpha}\cdot\tikzfig{Figures/skein/splitting2/splitting232}+\frac{1}{\alpha}\cdot\tikzfig{Figures/skein/splitting2/splitting222}\\
        &=\frac{\beta^4}{\alpha^5}\cdot\tikzfig{Figures/skein/splitting2/splitting211}+\frac{1}{\alpha}\cdot\tikzfig{Figures/skein/splitting2/splitting212}.
    \end{align*}
    In the first identity, we used the definition of $N-N$ crossing \eqref{NNcrossing1}. In the second, we applied Lemma \ref{splitting lem 1} to the first term. In the third, we used the $N-N$ reduction \eqref{NNreduction} and the $N$-type Reidemeister II move \eqref{NReidII} to the first term, the vanishing relation \eqref{vanishing} to the second term and Lemma \ref{transport lem} to the third term.
\end{proof}

\subsection{Tangle Graphs and Generalization of Skein Relations}\label{tangle graph}
In this subsection, we introduce \textit{tangle graphs} of diagrams. This allows us to employ graph theoretical language to describe diagrams. This will be useful when we prove a generalization of the popping relation and the vanishing relation in the next subsection. 

\begin{figure}[h]
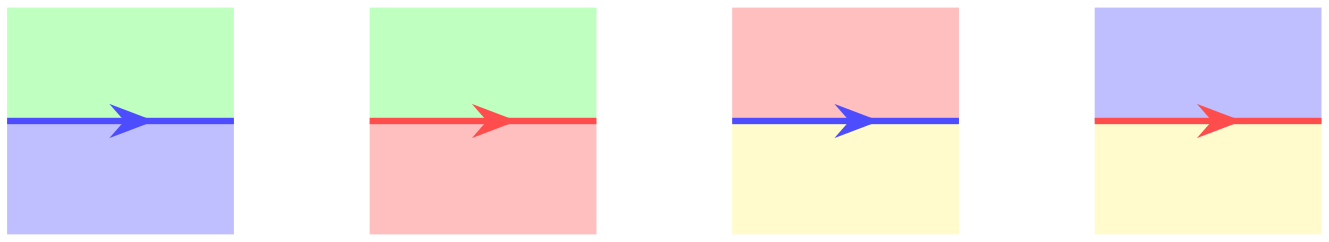

        \centering
        \tikzfig{Figures/tanglegp/orientation/orN_pos}\ \ \ \tikzfig{Figures/tanglegp/orientation/orN_neg}\ \ \ \tikzfig{Figures/tanglegp/orientation/orM_pos}\ \ \ \tikzfig{Figures/tanglegp/orientation/orM_neg}
        \caption{Orientations and signs of strings}
        \label{orientation_sign}
\end{figure}

\begin{defn}
    The \textit{tangle graph} $\Gamma(T)=(V,E,\sgn)$ associated to an $\widetilde{\mathcal{M}}$-diagram $T$ is a signed digraph defined as follows:
    \begin{enumerate}
        \item The vertex set $V$ consists of the crossings and marked points in the boundary of the disks in $T$,
        \item The edge set $E$ consists of the strings $s$ in $T$ and each
        $s$ as an edge is incident on the endpoints of $s$ as a string. Note that loops are not incident on any vertex. However, we include them in $E$, and restrict the source and the range functions to the strings that are not loops.
        \item Any string $s$ is contained in the boundary of either an $N$-region or an $M$-region. 
        The orientation of a string $s$ is determined in the following way: Either
        \begin{enumerate}
            \item the $N$-region is on the left side of $s$, or
            \item the $M$-region is on the right side of $s$.
        \end{enumerate}
        \item Any string $s$ is contained in the boundary of either a $P$-region or a $Q$-region. 
        The sign $\sgn(s)$ of a string $s$ is determined in the following way:
        \begin{enumerate}
            \item $\sgn(s)=+$ if the $P$-region is on the right side of $s$ or the $Q$-region is on the left side of $s$, and
            \item $\sgn(s)=-$ if the $P$-region is on the left side of $s$ or the $Q$-region is on the right side of $s$.
        \end{enumerate}
    \end{enumerate}
    An $\widetilde{\mathcal{M}}$-diagram $T$ is said to be \textit{connected} if its tangle graph $\Gamma(T)$ is connected as an undirected graph.
    A \textit{uniform path} (resp. \textit{alternating path}) of $\Gamma(T)$ is a path in $\Gamma(T)$ such that the signs of the strings are uniform (resp. alternating) along the path. If a uniform (resp. alternating) path is a cycle, then it is called a \textit{uniform cycle} (resp. \textit{alternating cycle}).
\end{defn}
\textit{Throughout, the positive and negative edges will be colored in blue and red, respectively, as in Figure \ref{orientation_sign}. }

\begin{rmk}\label{degree1}
    \begin{enumerate}
        \item Let $\Gamma_+(T)$ and $\Gamma_-(T)$ be the subgraphs of $\Gamma(T)$ with the same vertex sets and the edge sets consist of all positive and negative edges, respectively. Then the in- and out-degrees of an arbitrary vertex in $\Gamma_{\pm}(T)$ is at most $1$.
        \item It is often convenient to regard a loop as a uniform cycle with length $0$.
    \end{enumerate}
\end{rmk}
\begin{cor}\label{uniform_path}
    Let $T$ be an $\widetilde{\mathcal{M}}$-diagram. 
    \begin{enumerate}
        \item \label{uniform_path1}The uniform paths on the tangle graph $\Gamma(T)$ are simple. Thus, by the Jordan curve theorem, the complement of any uniform cycle in a tangle $T$ consists of an unbounded component and a bounded component, i.e. The one that contains the boundary of $T$ and the one that does not. 
        \item Any uniform path of the tangle graph is contained in a unique maximal uniform path. In particular, any edge is contained in a unique maximal uniform path. Thus, the edge set $E$ of $\Gamma(T)$ can be partitioned into maximal uniform paths.
        \item If two uniform paths intersect, then either they are of opposite signs or contained in the same maximal uniform path.
    \end{enumerate}
\end{cor}

\begin{defn}
    Let $\gamma$\  be a cycle in the tangle graph $\Gamma(T)$ of an $\widetilde{\mathcal{M}}$-diagram $T$. Then the component of $T\setminus\gamma$\ \ that contains (resp. does not contain) the boundary of the output disk $\partial D_T$ of $T$ is called the \textit{exterior} (resp. \textit{interior}) of $\gamma$ and is denoted by $\ext\gamma$\ (resp. $\Int \gamma$\ ).
\end{defn}
\begin{prop}\label{alternating}
    An alternating path is contained either in the boundary of an $N$-region or in an $M$-region. Moreover, the boundary of a polygonal $N$-region or an $M$-region is an alternating cycle. 
\end{prop}
\begin{proof}
    Let $s_1$ be a string in an alternating path $\gamma$ and $s_2$ be the string that comes after $s_1$ in $\gamma$. Then $s_1$ is contained either in the boundary of a unique $N$-region or in that of a unique $M$-region, but not both. Denote this $N$- or $M$-region $R$. Then from Figure \ref{cross_ori_sgn}, we can see that $s_2$ is also contained in the boundary of $R$. 

    The second part is also immediate from Figure \ref{cross_ori_sgn}.
    \begin{figure}[h]
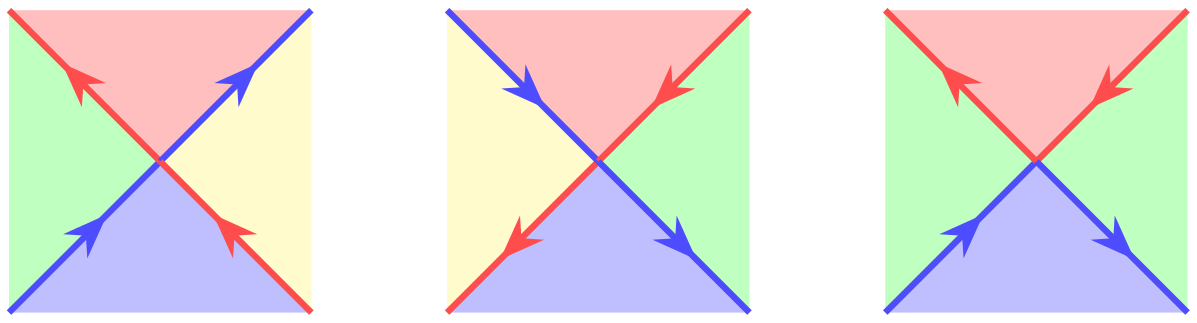

        \centering
        \tikzfig{Figures/tanglegp/cross/NM1}\ \ \ \tikzfig{Figures/tanglegp/cross/NM2}\ \ \ \tikzfig{Figures/tanglegp/cross/NN}
        \caption{Orientations and signs of strings around crossings}
        \label{cross_ori_sgn}
    \end{figure}
\end{proof}

\subsection{Evaluation Algorithm}\label{trace algorithm}
\begin{defn}\label{corner_def}
    Let $T$ be an $\widetilde{\mathcal{M}}$-diagram, and $\gamma$ be a cycle in $\Gamma(T)$. Suppose $\Int\gamma$ intersects with some string and all such strings have endpoints in $\gamma$. A \textit{corner} of $\overline{\Int\gamma}$ is a region in $\Int\gamma$ whose boundary is a union of a path in $\gamma$ and a single string that intersects $\Int\gamma$.
\end{defn}

\begin{prop}\label{two corners}
    Let $\gamma$ be a cycle as in Definition \ref{corner_def}. Then there are at least two corners of $\overline{\Int\gamma}$.
\end{prop}
\begin{proof}
    This is immediate from induction on the number of strings in $\Int\gamma$ and the Jordan curve theorem.
\end{proof}

\begin{defn}
    A \textit{bubble} $B$ is a part of an $\widetilde{\mathcal{M}}$-diagram $T$ given by $\overline{\Int\gamma}$ where $\gamma$ is a uniform cycle that intersects the closure of an $N$-region in $\Int\gamma$. 
    The boundary $\partial B$, the interior $\Int B$, and the exterior $\ext B$ are defined by
    \begin{eqnarray*}
        \partial B=\gamma,&\Int B=\Int\gamma, &\ext B=\ext \gamma.
    \end{eqnarray*}
    The \textit{sign} $\sgn(B)$ of a bubble $B$ is the sign of $\partial B$. A bubble $B$ is said to be \textit{connected} if $B\cap \Gamma(T)$ is connected as an undirected graph. Let $R\subset \ext B$ be an $M$-region (resp. $P/Q$-region) such that $\overline{R}\cap B\ne\varnothing$ (if it exists) and $s\in \partial R\setminus \partial B$ be a string with $\sgn(s)=\sgn(B)$. A pair $(R,s)$ is called an \textit{$M$-popper} (resp. \textit{$N$-popper}) for the bubble $B$. A bubble with an $M$-popper (resp. $N$-popper) is said to be \textit{$M$-poppable} (resp. \textit{$N$-poppable}).

\end{defn}

\begin{figure}[h]
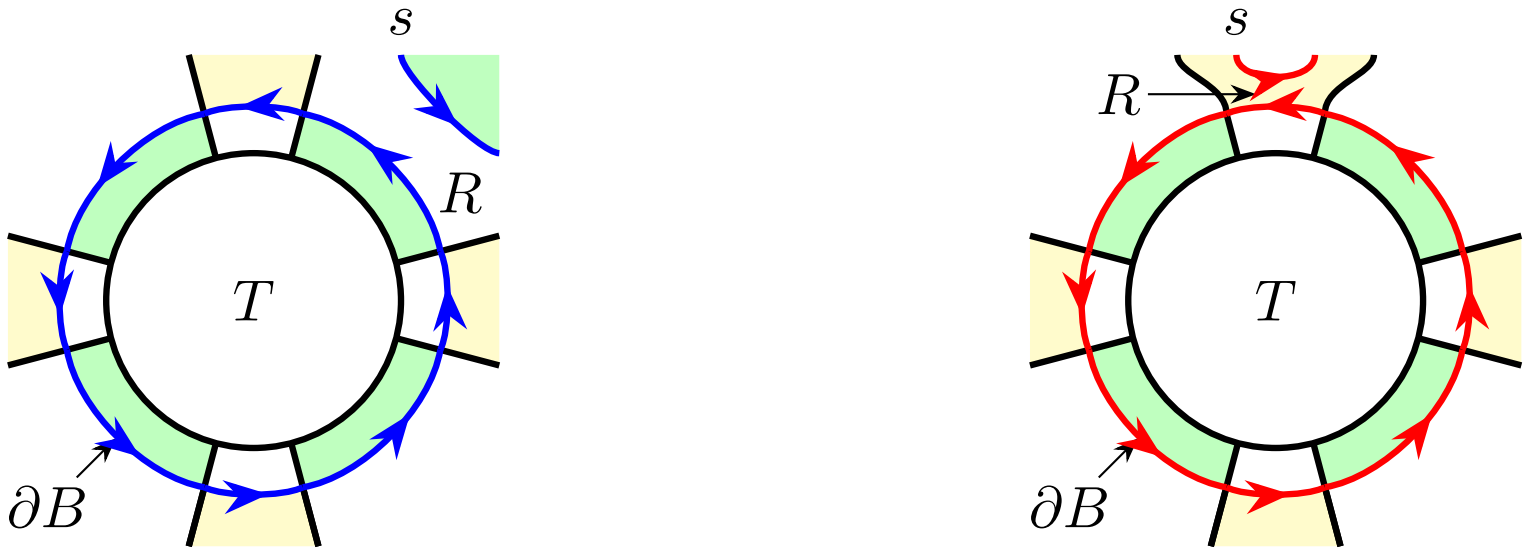

    \centering
    \hfill       \tikzfig{Figures/tanglegp/cycle/bubble_pos}\hfill \tikzfig{Figures/tanglegp/cycle/bubble_neg}\hfill
    {}
    \caption{Bubbles $B$ and poppers $(R,s)$}
    \label{bubble ex}
\end{figure}

\begin{defn}
    Let $\gamma$ be a cycle satisfying the following:
    \begin{enumerate}
        \item The cycle $\gamma$ can be decomposed into a uniform path $\gamma_0$ and a string $s$ with the opposite sign. 
        \item One of the common endpoints of $\gamma_0$ and $s$ is an $N-N$ crossing and the other endpoint is an $N-M$ crossing.
        \item The string $s$ is contained in the closure of an $N$ region in $\Int \gamma$. 
    \end{enumerate}
    The \textit{vanisher} $S$ associated to $\gamma$ is $\overline{\Int\gamma}$.
    The boundary $\partial S$, interior $\Int S$, and exterior $\ext S$ of $S$ are defined as
    $$
    \partial S=\gamma,\ \ \ \Int S=
         \Int\gamma,\ \ \ \ext S=\ext\gamma.
    $$
\end{defn}
\begin{figure}[h]
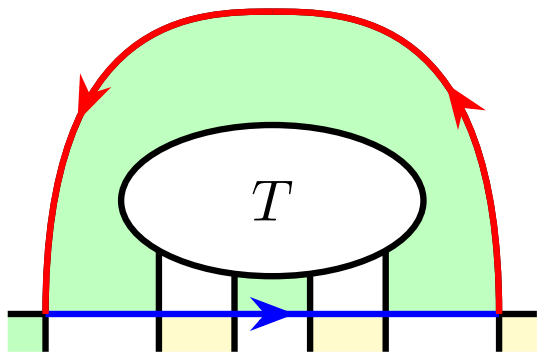

    \centering
       \tikzfig{Figures/tanglegp/cycle/vanisher_pos}
    \caption{A vanisher}
    \label{vanisher ex}
\end{figure}

\begin{defn}\label{garden defn}
    Let $T$ be an $\widetilde{\mathcal{M}}$-diagram and $\gamma$ be a uniform cycle in $T$ that intersects the closure of some $M$-region $R$. Define $\Int F$ as
    $$
    \Int F=\left\{\begin{array}{ll}
         \Int \gamma,& R\subset \Int\gamma, \\
         \ext \gamma,&  R\subset \ext\gamma 
    \end{array}\right..
    $$
    If every string intersecting $\Int F$ has both endpoints in $\gamma$, then $F=\overline{\Int F}$ is called a \textit{garden} associated to $\gamma$. The \textit{sign} $\sgn(F)$ of a garden $F$ is defined by $\sgn(\gamma)$. We define $\partial F$ and $\ext F$ as
    $$
    \partial F=\gamma,\ \ \ \ext F=\left\{\begin{array}{ll}
         \ext \gamma,& R\subset \Int\gamma, \\
         \Int \gamma,&  R\subset \ext\gamma 
    \end{array}\right..
    $$
\end{defn}

\begin{figure}[h]
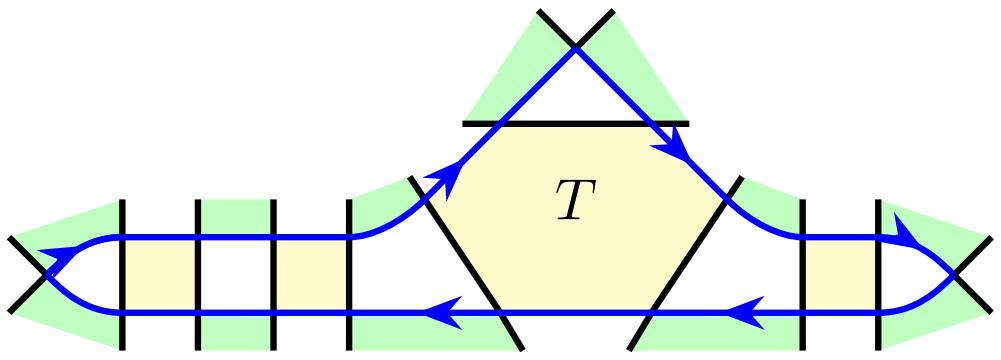

    \centering
       \tikzfig{Figures/tanglegp/cycle/garden_pos}
    \caption{A garden}
    \label{garden ex}
\end{figure}

\begin{prop}\label{garden prop}
    Let $F$ be a garden in a diagram $T$.
    \begin{enumerate}
        \item $F$ is connected. i.e. $F\cap \Gamma(T)$ is connected as an undirected graph.
        \item Any string that intersects $\Int F$ has the opposite sign to $F$.
        \item For any $M$-region $R$ in $\Int F$ every edge of $R$ that has the same sign as $F$ is contained in $\partial F$. 
    \end{enumerate}
\end{prop}
\begin{proof}
    Without loss of generality, $F$ is a positive garden. Let $s$ be an arbitrary string that intersects $\Int F$. Let $v_1$ and $v_2$ be the vertices of $s$, which lie in $\partial F$ by definition.
    \begin{enumerate}
        \item Since $s$ is connected to $\partial F$ and $\partial F$ is connected, $F$ is also connected.
        \item Since $\partial F$ intersects the closure of some $M$-region, it is not a monogon. Thus, there are two strings in $\partial F$ incident on $v_i$ for each $i$. Moreover, each $v_i$ is a crossing, since it lies in a cycle $\partial F$.
        Since each crossing is incident to at most two strings with each sign, any other string that is incident on $v_i$ has to be negative. Hence, $s$ is negative.
        \item By Part 2, any edge of $R$ with positive sign cannot intersect $\Int F$. Hence, it is contained in $\partial F$.\qedhere
    \end{enumerate}
\end{proof}

\begin{lem}\label{garden case}
    Let $T$ be a closed connected $\widetilde{\mathcal{M}}$-diagram without any $M$-poppable bubble. Then every uniform cycle in $\Gamma(T)$ is the boundary of either a garden or a $P/Q$-region (possibly unbounded) whose vertices are all $N-N$ crossings.
\end{lem}
\begin{proof}
    Let $\gamma$ be a uniform cycle. Without loss of generality, $\gamma$ is positive. We consider the case where $\gamma$ intersects the closure of an $M$-region and the case it does not.

    Suppose $\gamma$ intersects the closure of an $M$-region $R_M'$. Define 
    $$
    F=\left\{\begin{array}{ll}
        \overline{\Int \gamma}, &  R_M'\subset\Int\gamma,\\
        \overline{\ext \gamma}, &  R_M'\subset \ext \gamma 
    \end{array}\right..
    $$
    We claim that $F$ is a garden. From the sign assignment of the strings incident to an $N-N$ crossing, one can see that any $N$-region whose closure intersects $\gamma$ is in $T\setminus F$. Hence, any $N-N$ crossing on $\gamma$ is not incident on a string that intersects the topological interior $\Int F$ of $F$. Therefore, any string $s$ that intersects $\Int F$ and is incident on a vertex $v$ on $\gamma$ is an edge of an $M$-region $R_M$. Let $w$ be the other vertex of $s$. Note that $v\ne w$ since $s$ cannot be both be an edge of a monogon and $R_M$.
    
    Since $T$ does not have an $M$-poppable bubble, all the positive edges of $R_M$ should lie in $\gamma$. This implies $s$ is negative. By Proposition \ref{alternating}, the boundary of $R_M$ is an alternating cycle. Thus, $w$ is incident on some positive edge of $R_M$, which is contained in $\gamma$. Thus, for every string that has an endpoint in $\gamma$ and intersects $\Int F$ has both of its endpoints in $\gamma$. This fact and the connectivity of $T$ imply that there is no other vertex in $\Int F$. Therefore, $F$ is a garden.

    Now suppose $\gamma$ does not intersect the closure of any $M$-region. Then all the vertices on $\gamma$ are $N-N$ crossings. Any such uniform cycle in a connected diagram is the boundary of a $P/Q$-region.
\end{proof}

\begin{lem}\label{triangular corner}
    Let $T$ be a primarily reduced, closed, and connected $\widetilde{\mathcal{M}}$-diagram. For a positive garden $F$ of $T$ there is 
    \begin{itemize}
        \item a bounded triangular corner $C$ of $F$ colored by $P$,
        \item a unique $N-N$ crossing $v_0$ that is a vertex of $C$, and
        \item a unique $Q$-region $R_Q$ with $v_0$ as its vertex that is neither a bounded or unbounded monogon or a bigon.
    \end{itemize} 
    The same is true with the sign and the colors $P$ and $Q$ switched. 
\end{lem}
\begin{proof}
    By Proposition \ref{two corners} there are at least two corners of $F$. Choose a corner $C$ that is bounded. If $C$ is an $M$-region, then it has to be a bigon, which contradicts that $T$ is primarily reduced. Thus, $C$ is a $P$-region. The corner $C$ cannot be an $n$-gonal $P$-region for $n\ge 4$, otherwise it has an $N-N-N$ type edge. It cannot be a monogon or bigon since $T$ is primarily reduced. Thus, $C$ is triangular.
    
    Any polygonal $P$-region that only has $N-M$ crossings as vertices is $2n$-gonal for some $n\ge 1$. Thus, $C$ has an $N-N$ crossing $v_0$ as a vertex. The corner $C$ cannot have another $N-N$ crossing as a vertex, since $T$ does not have an $N-N-N$ type edge.

    The unique $Q$-region $R_Q$ that has $v_0$ as a vertex cannot be a bounded monogon or a bounded bigon, since $T$ is primarily reduced. It cannot be an unbounded bigon, since $T$ does not have an $N-N-N$ type edge. If $R_Q$ is an unbounded monogon, replace $C$ with another corner of $F$, which is automatically bounded and triangular with bounded $R_Q$. 
\end{proof}

\begin{defn}
    Let $T$ be a closed $\widetilde{\mathcal{M}}$-diagram. The \textit{$M$-number} $m(T)$ of $T$ is
    \begin{align*}
        m(T)
        =&\frac{\#\{\text{the $N-M$ crossings in }T\}}{2}\ -\ \#\{\text{the bounded $M$-regions in }T\}
        \\&+\#\{\text{loops contained in the closure of the $M$-regions of $T$}\}.
    \end{align*}
    The \textit{garden number} $m_g(T)$ of $T$ is defined by
    \begin{align*}
        m_g(T)&=\max_{F: \text{garden in $T$}}m(F).
    \end{align*}
\end{defn}
\begin{rmk}
    The $M$-number $m(T)$ of a closed 
    $\widetilde{\mathcal{M}}$-diagram $T$ is always a nonnegative integer. 
    It is an integer because the $N-M$ crossings are the vertices of the $M$-regions and each $M$-region has an even number of vertices. It is nonnegative since each boundary component of an bounded $M$-region contributes at least $+1$ to $m(T)$ and the bounded $M$-region itself contributes exactly $-1$.
\end{rmk}

\begin{figure}[h]
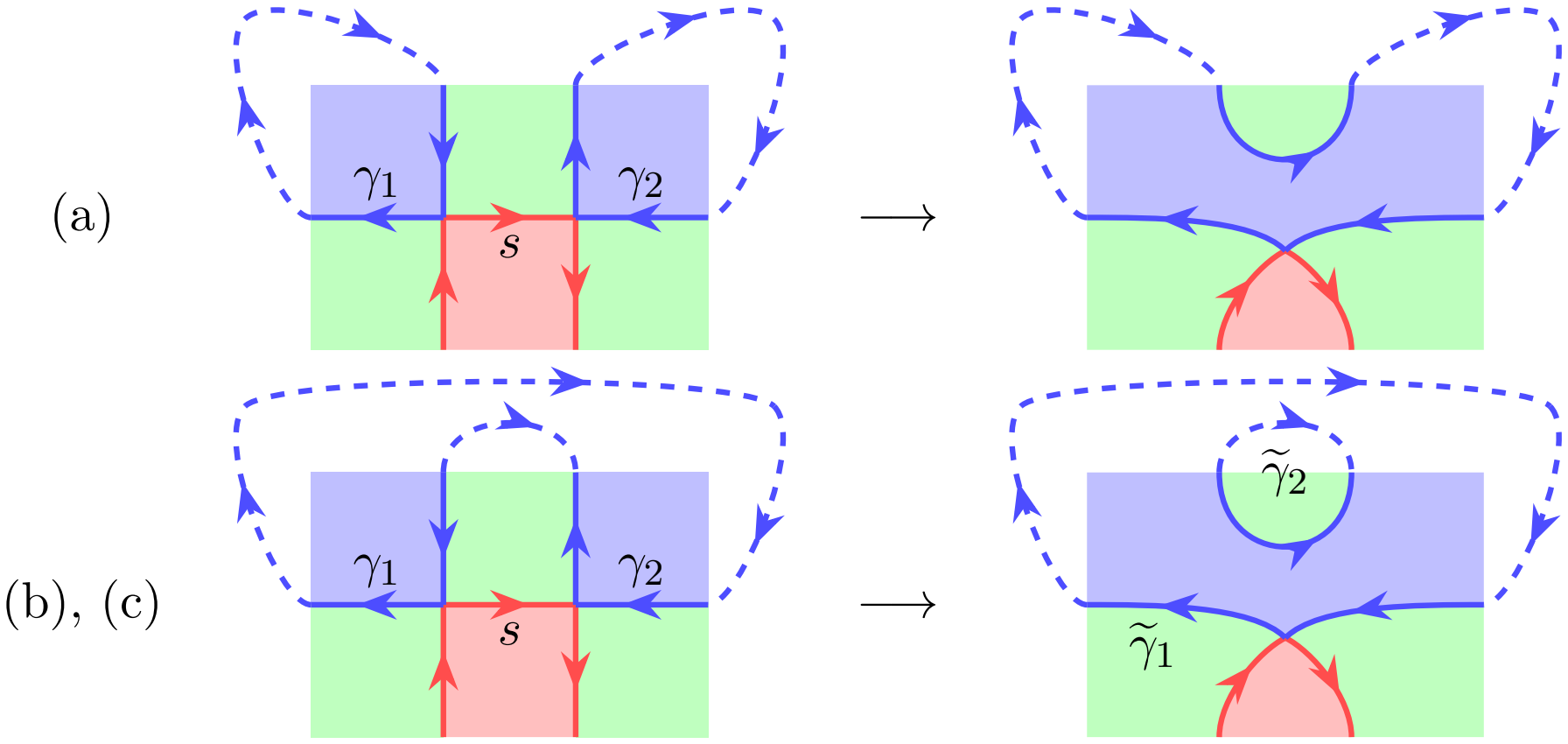

        \centering
        $$
        \begin{array}{cccc}
            \text{(a)}&\tikzfig{Figures/tr_alg/NNN/NNNa0} &\longrightarrow  &\tikzfig{Figures/tr_alg/NNN/NNNa1}\\
            \text{(b), (c)}&\tikzfig{Figures/tr_alg/NNN/NNNbc0} &\longrightarrow  &\tikzfig{Figures/tr_alg/NNN/NNNbc1}
        \end{array}
        $$
        \caption{The effect of applying $N-N$ reduction}
        \label{NNN}
    \end{figure}

\begin{lem}\label{rel_effect}
    Let $T$ be a closed connected $\widetilde{\mathcal{M}}$-diagram without any $M$-poppable bubble. Then the applications of relations have the following effects:
    \begin{enumerate}
        \item The Reidemeister I move \eqref{ReidI} and the collapsing relation \eqref{ReidIIlike}	preserve $m(T)$ and $m_g(T)$.
        \item The $P/Q$-type Reidemeister II-A move \eqref{PQReidIIA} either 
        \begin{enumerate}
            \item disconnects $T$ into two components $T'$ and $T''$ where $T''$ is a loop in the closure of an $M$-region,  $m(T')=m(T)$ and $m_g(T)=m_g(T')$, or
            \item decreases $m(T)$ by $1$ with possibly disconnecting $T$ into two components $T'$ and $T''$ with $m(T')+m(T'')= m(T)-1$.
        \end{enumerate}
        \item The $P/Q$-type Reidemeister II-B move \eqref{PQReidIIB} and the $N-N$ reduction \eqref{NNreduction} preserve $m(T)$ and either 
        \begin{enumerate}
            \item increase or preserve $m_g(T)$,
            \item create an $M$-poppable bubble, or 
            \item disconnect $T$ into two components $T'$ and $T''$ with $m(T')+m(T'')=m(T)$.
        \end{enumerate} 
        \item The definition of $N-N$ crossing \eqref{NNcrossing1} applied to an $M$-bigon replaces $T$ by the linear combination $\frac{\alpha}{\beta}T_1-\frac{1}{\beta}T_2$ of $\widetilde{\mathcal{M}}$-diagrams $T_1$ and $T_2$. The diagrams $T_1$ and $T_2$ satisfy $m(T_1)=m(T_2)=m(T)$ and $m_g(T_1)=m_g(T_2)=m_g(T)$ and $T_1$ can possibly be disconnected with two components $T'$ and $T''$ with $m(T')+m(T'')=m(T)$. 
    \end{enumerate}
    Whenever the relation produces a disconnected diagram, the two components $T'$ and $T''$ satisfy 
    \begin{align*}
        m(T)-1\ \le &\ m(T')+m(T'')\ \le\  m(T),
        &\max\{m_g(T'),m_g(T'')\}\ &\le\  m_g(T).
    \end{align*}
    The equality of the second inequality holds if $m(T')=m(T)$ or $m(T'')=m(T)$.
\end{lem}
\begin{proof}
    We only prove Part 3, as the proof for the other cases are similar. Suppose $T$ has an $N-N-N$ type string $s$. Without loss of generality, $s$ is negative. A small neighborhood of $s$ consists of portions of two positive paths $\gamma_1$ and $\gamma_2$ and a negative path containing $s$. 
    Since $T$ is closed, connected and does not have any $M$-poppable bubble, the maximal cycles containing $\gamma_1$ and $\gamma_2$ are boundaries of a garden or a (possibly unbounded) $P/Q$-polygon whose vertices are all $N-N$ crossings. 
    We consider the following cases (See Figure \ref{NNN}): 
    \begin{enumerate}[(a)]
        \item Paths $\gamma_1$ and $\gamma_2$ are from the boundaries of distinct $P/Q$-polygons or gardens.
        
        Let  $F_1$ and $F_2$ be $P/Q$-polygons or gardens whose boundaries contain $\gamma_1$ and $\gamma_2$, respectively. Applying the $N-N$ reduction to $s$ merges $F_1$ and $F_2$. This either increases or preserves the garden number.        
    \end{enumerate}
    Next, assume that $\gamma_1$ and $\gamma_2$ are from the boundary of the same polygon or garden $F$. Applying the $N-N$ reduction to $s$ splits $\partial F$ into two components $\widetilde{\gamma}_1$ and $\widetilde{\gamma}_2$. 
    \begin{enumerate}[(a)]
    \setcounter{enumi}{1}
        \item There is a string connecting $\widetilde{\gamma}_1$ and $\widetilde{\gamma}_2$.

        This can only happen when $F$ is a garden. Thus, the string connecting $\widetilde{\gamma}_1$ and $\widetilde{\gamma}_2$ is contained in the closure of some $M$-region $R_M$. Since this $M$-region has an edge in $\widetilde{\gamma}_1$ and another edge in $\widetilde{\gamma}_2$. By the Jordan curve theorem there is at least one $i=1,2$ such that $\ext\widetilde{\gamma}_i$ contains $R_M$. Then for such an $i$, $\overline{\Int \widetilde{\gamma}_i}$ is an $M$-poppable bubble.

        \item There is no string connecting $\widetilde{\gamma}_1$ and $\widetilde{\gamma}_2$.

        The resulting diagram after applying the $N-N$ reduction has two components $T'$ and $T''$. Since the $N-N$ reduction does not affect the $M$-number, we have $m(T')+m(T'')=m(T)$. If $F$ was the garden in $T$ with the maximum $M$-number, then in the resulting diagram, some $M$-regions (or none) of $F$ are in $T'$ and the others are in $T''$. Thus, $\max\{m_g(T'),m_g(T'')\}\le m_g(T)$.
        If the garden with the maximum $M$-number stays in either one of $T'$ or $T''$, then $\max\{m_g(T'),m_g(T'')\}=m_g(T)$.

        Now suppose that $m(T')=m(T)$. Then all the $M$-regions of $T$ remain in $T'$ and thus, $m_g(T')=m_g(T)$. A similar result holds for the case, $m(T'')=m(T)$. \qedhere
    \end{enumerate}   
\end{proof}

Now, we show generalizations of the popping relations \eqref{popping} and the vanishing relation \eqref{vanishing} and that closed diagrams are scalars at the same time.

\begin{thm}\label{tracethm}
    \begin{enumerate}
        \item \label{evaluability} (Evaluability) Any closed diagram $T$ is a scalar. 
        \item \label{gen_pop} (Popping Relation) Let $B$ be a bubble with a popper $(R,s)$.
        \begin{enumerate}
            \item ($M$-popping relation) If $(R,s)$ is an $M$-popper then the following identity holds:
            \begin{equation}
                \tikzfig{Figures/skein/gen_bubble/genbubM0}=\beta\cdot\tikzfig{Figures/skein/gen_bubble/genbubM1}\label{bubbleM}
            \end{equation}
    
            \item ($N$-popping relation) If $(R,s)$ is an $N$-popper then the following identity holds:
            \begin{equation}
                \tikzfig{Figures/skein/gen_bubble/genbubN0}=\alpha\cdot\tikzfig{Figures/skein/gen_bubble/genbubN1} \label{bubbleN}
            \end{equation}

        \end{enumerate}

        \item \label{gen_vanishing} (Vanishing Relation) Let $S$ be a vanisher. Then
        \begin{equation}
            S=\tikzfig{Figures/skein/gen_vanish/genvan0}=0\label{gen_van}
        \end{equation}
    \end{enumerate}
\end{thm}
\begin{proof}
    We prove Parts \ref{evaluability}, \ref{gen_pop} and \ref{gen_vanishing} together by induction on the $M$-number $m(T)$. For Part \ref{evaluability}, it suffices to prove for the case where the diagrams $T$ are connected. Indeed, the inner-most component of $T$ has the $M$-number less than or equal to $m(T)$. By replacing the inner-most component one-by-one, we can reduce the entire $T$ to a scalar. For a similar reason, it suffices to prove Parts \ref{gen_pop} and \ref{gen_vanishing} for connected $B$ and $S$ with $m(T)\le n$, once Part \ref{evaluability} is established for $m(T)\le n$.
    Furthermore, by Lemma \ref{prim_red} and \ref{rel_effect}, we can always assume that $T$ is primarily reduced.
    
    \textbf{The initial case}. $m(T)=0$
    \begin{enumerate}
        \item We claim that $T$ is an empty diagram.
        Suppose not. Since $m(T)=0$, $T$ is connected and primarily reduced, $T$ does not have an $M$-region. Thus, all the vertices of $T$ are $N-N$ crossings. In this case, every string $s$ is either a $N-N-N$ type edge or the unique edge of a monogon. Since $T$ is primarily reduced,  $s$ has to be the edge of an unbounded monogon with vertex $v$, then other string $s'$ incident on $v$ is either a $N-N-N$ type edge or the unique edge of the bounded monogon. Thus, we obtaina contradiction.
        
        \item We only prove \eqref{bubbleM} as the proof for \eqref{bubbleN} is similar. Without loss of generality, $B$ is a connected positive bubble. Note that although we do not have a monogon, a bigon, and a $N-N-N$ type strings in $T$, we may still have them in $B$ itself. Moreover, by replacing $B$ with a linear combination of bubbles using the definition of the $N-N$ crossing \eqref{NNcrossing1}, we may further assume that there is no $N-N$ crossing in $\partial B$. This may disconnect $B$, but from Part \ref{evaluability}, we can replace the components not connected to $\partial B$ by scalars by primarily reducing it.

        Since $B$ is positive, the closure of any $P$-region in the interior does not intersect $\partial B$. Such a $B$ does not have a $P$-region in the interior. Indeed, $T$ does not have an $M$-region since $m(T)=0$ and $T$ does not have an $M$-bigon. Therefore, if $B$ has a $P$-region in the interior, then it is either a loop, a monogon or a polygon whose  edges are of $N-N-N$ type, which violates the assumption that $B$ is primarily reduced. However, any crossing is in the closure of some $P$-region. Therefore, $\Int B$ has no crossing. 

        If $\Int B$ does not intersect with any string, then $B$ is a loop and  \eqref{bubbleM} follows from \eqref{loop}.
        Suppose $\Int B$ intersects with a string. Then by Lemma \ref{two corners} $B$ has at least two corners. Recall that $(R,s)$ is the $M$-popper. Choose a corner $C$ such that $\overline{C}\cap \overline{R}$ does not contain a string in $\partial B$. Then by applying Reidemeister II moves \eqref{PQReidIIA}
        or \eqref{NReidII}, to $C$, we can reduce the length of the cycle $\partial B$. We can repeat this process, until $B$ becomes a loop in $R$. Next, we replace $B$ by a scalar $\beta$. Apply the previous sequence of Reidemeister II moves backwards with replacing $\partial B$ by $s$. Then, we obtain \eqref{bubbleM}. Figure \ref{bubpop m0} illustrates how this process works.

        \begin{figure}[h]
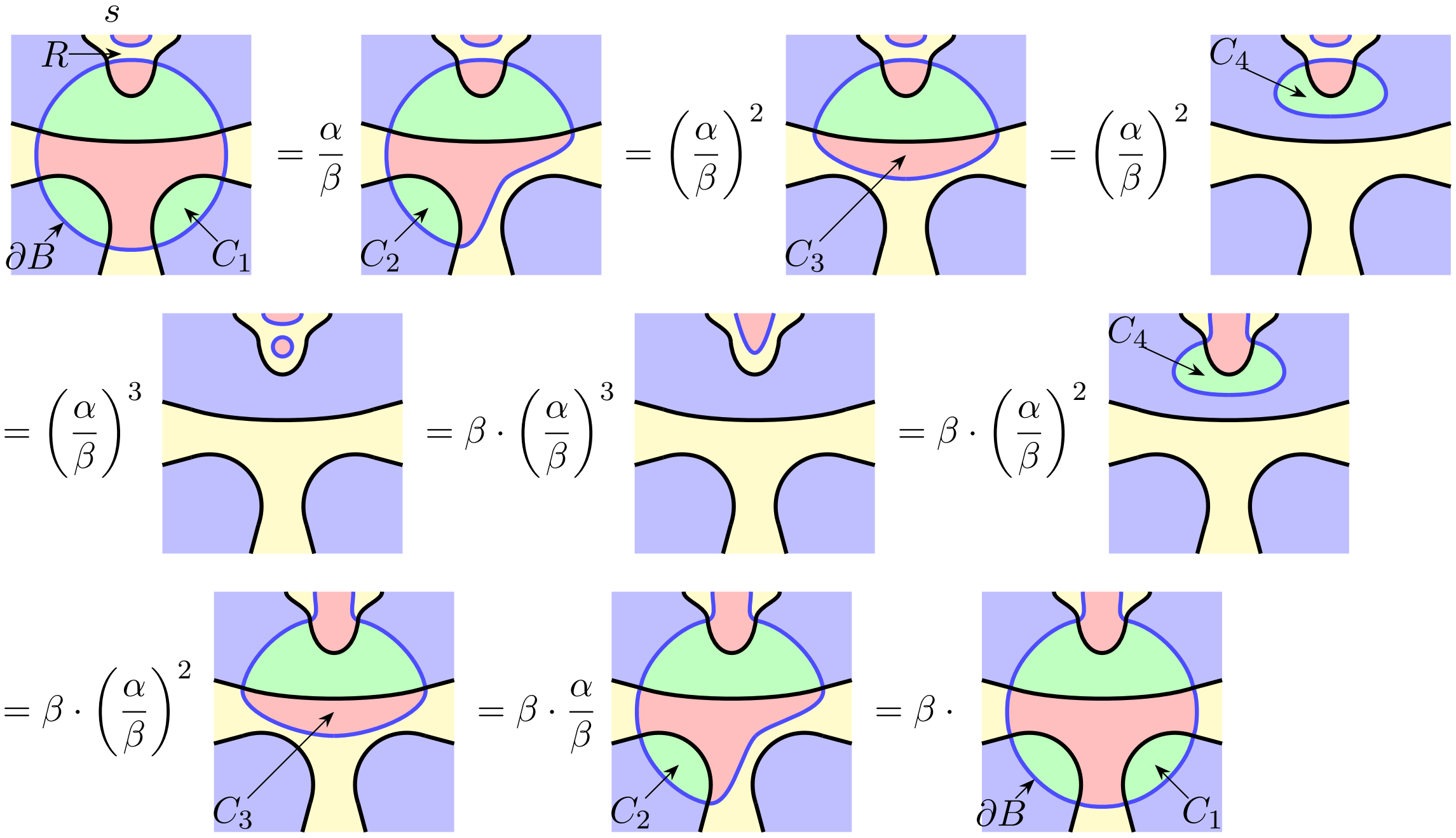

        \centering
        \begin{align*}
            &\tikzfig{Figures/skein/gen_bubble/genbubM001}=\frac{\alpha}{\beta}\tikzfig{Figures/skein/gen_bubble/genbubM002}=\left(\frac{\alpha}{\beta}\right)^2\tikzfig{Figures/skein/gen_bubble/genbubM003}=\left(\frac{\alpha}{\beta}\right)^2\tikzfig{Figures/skein/gen_bubble/genbubM004}\\
            &=\left(\frac{\alpha}{\beta}\right)^3\tikzfig{Figures/skein/gen_bubble/genbubM005}=\beta\cdot\left(\frac{\alpha}{\beta}\right)^3\tikzfig{Figures/skein/gen_bubble/genbubM006}=\beta\cdot\left(\frac{\alpha}{\beta}\right)^2\tikzfig{Figures/skein/gen_bubble/genbubM007}\\
            &=\beta\cdot\left(\frac{\alpha}{\beta}\right)^2\tikzfig{Figures/skein/gen_bubble/genbubM008}=\beta\cdot\frac{\alpha}{\beta}\tikzfig{Figures/skein/gen_bubble/genbubM009}=\beta\cdot\tikzfig{Figures/skein/gen_bubble/genbubM0010}
        \end{align*}
        \caption{Removal and restoration of corners in the proof of bubble popping relation for $m(T)=0$ }
        \label{bubpop m0}
    \end{figure}
        \item This can be shown using the $N$-popping relation \eqref{bubbleN} and the vanishing relation \eqref{vanishing}:
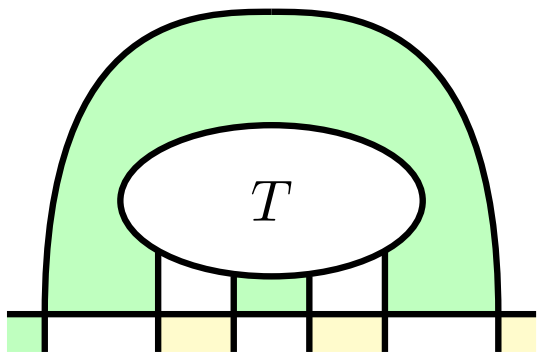
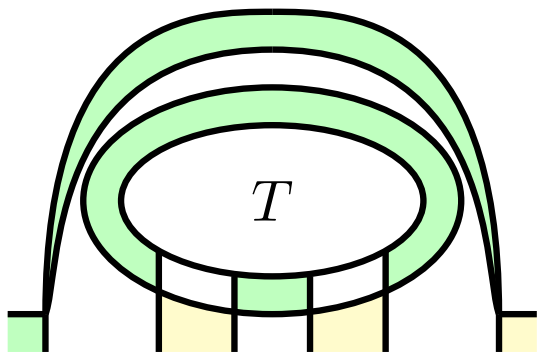
        $$
        \tikzfig{Figures/skein/gen_vanish/genvan0}=\frac{1}{\alpha}\cdot\tikzfig{Figures/skein/gen_vanish/genvan1}=0
        $$
    \end{enumerate}
    
   \textbf{The induction step}. We assume Theorem \ref{tracethm} holds for all the $\widetilde{\mathcal{M}}$-diagrams $T'$ with $m(T')<m(T)$. 
   \begin{enumerate}
       \item We consider the following three cases:
       \begin{enumerate}[label=\textbf{Case \arabic*.}]
            \item \textit{There is a vanisher $S$ in $T$.}

            We claim that $m(S)<m(T)$.
            The cycle $\partial S$ can be decomposed as a uniform path $\gamma$ and a string $s$ with opposite signs. Let us denote the $N-M$ crossing that is the common endpoint of $\gamma$ and $s$ as  $v_M$ and the other endpoint as $v_N$ which is an $N-N$ crossing.
            Let $R_M$ be the $M$-region that has $v_M$ as a vertex. The $M$-region $R_M$ is not a bounded $M$-bigon, since $T$ is primarily reduced. Thus, the closure of $R_M$ contributes a positive number to $m(T)$. Thus, we have $m(\Int S)<m(T)$. Therefore, by Part \ref{gen_vanishing} of the induction hypothesis we have $T=0$.
            
            \item \textit{There is an $M$-poppable bubble $B$ in $T$.}

            Let $(R,s)$ be an $M$-popper for the bubble $B$. Since $R$ is an $M$-region in $\ext B$ and $s$ is a string in $\ext B$ with $\sgn s=\sgn B$, we have $m(\Int B)<m(T)$. Thus, we can apply \eqref{bubbleM} by Part \ref{gen_pop} of the induction hypothesis. This splits $R$ into two $M$-regions whereas preserving the total number of the $N-M$ crossings. Hence, it decreases $m(T)$ by $1$. Thus, $T$ is a scalar by Part \ref{evaluability} of the induction hypothesis. 

            \item \textit{There is no vanisher $S$ nor an $M$-poppable bubble in $T$.}

            By Lemma \ref{garden case} every uniform cycle in $T$ is either the boundary of a garden or its vertices are all $N-N$ crossings. Since $T$ is primarily reduced, the latter can only happen when the uniform cycle is the boundary of an unbounded monogon. Since $m(T)>0$ a garden exists in $T$.
            Choose a garden $F$ such that $m(F)=m_g(T)>0$. Without loss of generality, we assume $\sgn(F)=+$.
            
            Choose a bounded triangular corner $C$ of $F$, a unique $N-N$ crossing vertex $v_0$ of $C$ and a bounded $Q$-region $R_Q$ having $v_0$ as a vertex, as in Lemma \ref{triangular corner}.
            Let $v_1$ and $v_2$ be two vertices connected to $v_0$ via negative strings. The vertices $v_0$, $v_1$ and $v_2$ are mutually distinct, since $R_Q$ is not a monogon, and $T$ does not have an $N-N-N$ type edge. Moreover, $v_1$ and $v_2$ are $N-M$ crossings. We claim that if $m(F)=m_g(T)<m(T)$ then at least one of $v_1$ and $v_2$ are not in $\partial F$. Suppose that one of the vertex, say $v_2$, is in $\partial F$. Then the negative string $s_2$ connecting $v_0$ and $v_2$ and a positive path in $\partial F$ connecting $v_0$ and $v_2$ form a cycle $\gamma_2$. Since $T$ does not have a vanisher, the $N$-region, whose closure contains $s_2$, is in $\ext \gamma_2$. Let $s_1$ be the negative string connecting $v_0$ and $v_1$. Then $s_1$ lies in $\overline{\Int \gamma_2}$. If $v_1\in\partial F$ then $s_1$ together with a positive path in $\partial F$ form a boundary of a vanisher. Thus, $v_1\notin \partial F$. 

            Let $R_M$ be the $M$-region that has $v_1$ as its vertex. For simplicity, we assume that $R_M$ is bounded. The unbounded cases can be handled similarly. Apply the generalized flower relation (c.f. Proposition \ref{gen_flower}) to $R_M$. Then we get an $N-N-N$ type edge incident on $v_0$. Thus, we can apply $N-N$ reduction \eqref{NNreduction} to this edge. By abuse of notation, we call the resulting diagram $T$ as well. The previously applied $N-N$ reduction increases the garden number by $m(R_M)>0$, and the $T$ remains connected. See Figure \ref{enlarging garden} for an example.

            \begin{figure}[h]
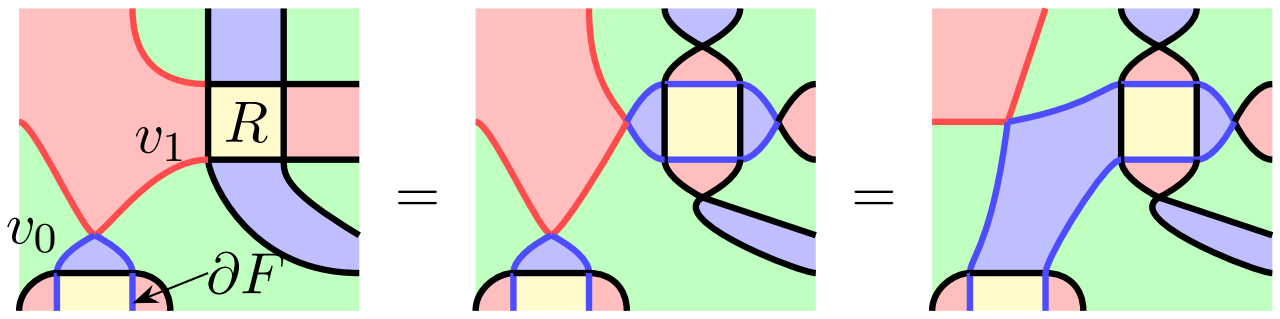

                \centering
                \begin{align*}
                    \tikzfig{Figures/tr_alg/enlarging_garden/gar0}=\tikzfig{Figures/tr_alg/enlarging_garden/gar1}=\tikzfig{Figures/tr_alg/enlarging_garden/gar2}
                \end{align*}
                \caption{Enlarging a garden}
                \label{enlarging garden}
            \end{figure}

            Note that the application of the flower relation Lemma \ref{gen_flower} may create more $N-N-N$ type edges, and thus, the resulting $T$ may not be primarily reduced. Moreover, applying the $N-N$ reduction \eqref{NNreduction} to these edges may create loops, monogons and bigons. We can remove monogons and bigons one at a time by applying the relations in Lemma \ref{rel_effect}. Moreover, we can replace the loops by scalars. Note that by Lemma \ref{rel_effect}, application of these relation may disconnect the diagram.

            If $T$ remains connected, then each application of a relation in the process of primarily reducing $T$, either preserves or increases the garden number while preserving the $M$-number, or creates an $M$-poppable bubble. In the former case, we continue applying the relations to primarily reduce the diagram. The latter case falls into Case 2 and we get a scalar. 

            If $T$ becomes disconnected, then $T$ has two components $T'$ and $T''$ with $m(T')+m(T'')\le m(T)$. If both $m(T'),m(T'')< m(T)$, we can replace the innermost component by a scalar and then replace the other as well by Part \ref{evaluability} of the induction hypothesis. Otherwise, $m(T')=m(T)$ or $m(T'')=m(T)$. Without loss of generality, $m(T')=m(T)$. Then we also have $m_g(T')=m(T)$. 
            If $T'$ encloses $T''$, then $T''$ falls into the initial case, and we can replace it with a scalar. Otherwise, we focus on the component $T'$ instead of entire $T$ and will replace $T'$ with a scalar. Once this is done, we can then replace $T''$  by a scalar as well.

            If we end up getting a connected primarily reduced diagram after applying a sequence of relations, then this has the same $M$-number as $T$, but a strictly larger garden number than $T$.
            
            Suppose that the resulting diagram, also denoted by $T$, does not have a vanisher nor an $M$-poppable bubble. We can repeat this until we have $m(T)=m_g(T)$. Let $F$, $C$, $v_0$, $v_1$, $v_2$, $s_1$, $s_2$ be as above for a new $T$. 
            Then since $T$ is primarily reduced and $m(F)=m_g(T)=m(T)$, both $v_1$ and $v_2$ are $N-M$ crossings in $\partial F$. By arguing as above, one can show that $s_1$ together with a path in $\partial F$ form a cycle that is the boundary of a vanisher, if $s_2$ does not have this property. Since $m_g(T)=m(T)$ the $M$-number of the vanisher is $0$. 
            Thus, in this case, $T=0$ by Part \ref{gen_vanishing} of the induction hypothesis.

        \end{enumerate}
        \item We only prove \eqref{bubbleM} as the proof for \eqref{bubbleN} is similar.
        Without loss of generality, $B$ is positive. As in the initial case, it suffices to show for the bubbles $B$ whose vertices of $\partial B$ are all $N-M$ crossings.
        Since $m(T)>0$ and $B$ is connected, there is an $N$-region $R_N$ whose closure intersects $\partial B$ and at least one vertex $v_0$ is in $T$. Then there is a positive edge $s_0$ of $R_N$ such that $v_0\in s_0\subset \Int B$ by Proposition \ref{alternating} and the positivity of $B$. Since $T$ does not contain an $N-N-N$ type edge, either one of the vertices of $s_0$ has to be an $N-M$ crossing. Therefore, there exists a vertex $v_{\partial B}\in \partial B$ that is connected to an $N-M$ crossing $v_{\Int B}\in \Int B$ via an alternating path $\gamma$. We choose $v_{\partial B}$ with the shortest $\gamma$. By the minimality of the length, we have $\gamma\cap \partial B= \{v_{\partial B}\}$. Note that $\length(\gamma) <3$, since $\Int B$ does not have $N-N-N$ edge. Therefore, $\length(\gamma)=1,2$.

        Suppose $\length(\gamma)=1$. Then we have
        \begin{align*}
            &\tikzfig{Figures/tr_alg/pop/popM10}=\frac{\beta^4}{\alpha^5}\cdot \tikzfig{Figures/tr_alg/pop/popM111}+\frac{1}{\beta}\cdot \tikzfig{Figures/tr_alg/pop/popM112}\\
            &=\frac{\beta^5}{\alpha^5}\cdot \tikzfig{Figures/tr_alg/pop/popM121}+ \tikzfig{Figures/tr_alg/pop/popM122}=\beta\cdot\tikzfig{Figures/tr_alg/pop/popM13}.
        \end{align*}
        In the first identity, we used Lemma \ref{splitting lem 1}. This replaces $B$ by a linear combination of two bubbles with strictly less $M$-numbers. The boundary
        $\partial B$ is not split into two components in the second term of the right-hand side since $v_{\Int B}\in\Int B$.
        The second identity follows from Part \ref{gen_pop} of the induction hypothesis. The third identity again uses Lemma \ref{splitting lem 1}. For the case $\length(\gamma)=2$, we use Lemma \ref{splitting lem 2} instead of Lemma \ref{splitting lem 1} and proceed in a similar way.


       \item To prove \eqref{gen_van} in the general case, we can simply argue as in the initial case.\qedhere
   \end{enumerate}
\end{proof}

Keeping track of the proof of Part \ref{evaluability} of Theorem \ref{tracethm}, we obtain the following corollary:
\begin{cor}\label{laurent}
    Any closed diagram can be expressed as a Laurent polynomial in $\alpha$ and $\beta$.
\end{cor}
\begin{proof}
    In the proof of Part \ref{evaluability} of Theorem \ref{tracethm}, the skein relations we used only have coefficients of the form $\alpha^i \beta^j$ for $i,j\in\mathbb{Z}$. Thus, the resulting scalar must be a Laurent polynomial in $\alpha$ and $\beta$. 
\end{proof}

The uniqueness of the Laurent polynomial expression in Corollary \ref{laurent} up to the relation $\alpha^2=\beta^2+1$ will be shown in Theorem \ref{consistency}.

\begin{defn}
    An $\widetilde{\mathcal{M}}$-diagram $T$ is said to be \textit{boundary connected} if $\partial D_T\cup \Gamma(T)$ is connected. Here, we view $\Gamma(T)$ as the union of its vertices and edges.
\end{defn}

\begin{cor}
    Every $\widetilde{\mathcal{M}}$-diagram is equal to a boundary connected diagram up to a scalar.
\end{cor}

\begin{cor}
    The vector spaces of the elements of the following form are $1$-dimensional.
    $$
    \tikzfig{Figures/tr_alg/irred/irredNM}, \ \ \ \tikzfig{Figures/tr_alg/irred/irredN},\ \ \ \tikzfig{Figures/tr_alg/irred/irredM}.
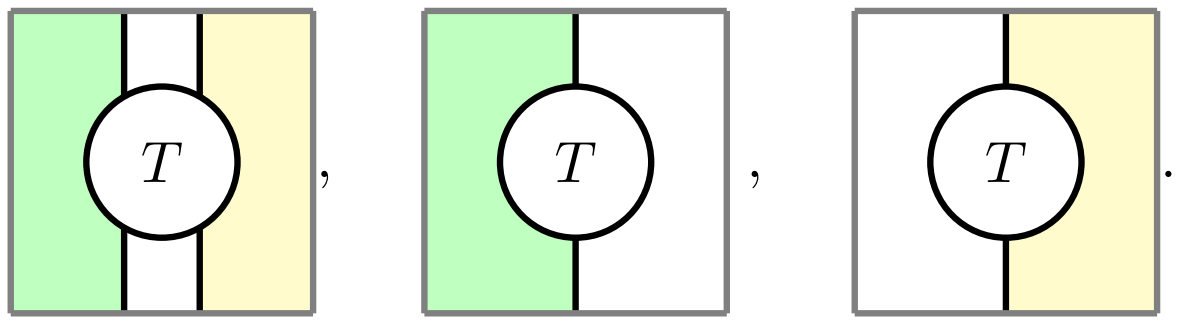
    $$
\end{cor}
\begin{proof}
    We only show that the first vector space is $1$-dimensional. The last two can be shown similarly.
    \begin{align*}
        \tikzfig{Figures/tr_alg/irred/irredNM}&=\frac{1}{\alpha}\cdot\tikzfig{Figures/tr_alg/irred/irredNM1}=\frac{1}{\alpha\beta}\cdot\tikzfig{Figures/tr_alg/irred/irredNM2}
    \end{align*}
    The first identity follows from \eqref{bubbleN} and the second follows from \eqref{bubbleM}. By Part 1 of Theorem \ref{tracethm}, we can replace the component not connected to the parallel strings by a scalar.
\end{proof}

\begin{cor}\label{spherical}
    The planar algebra $\widetilde{\mathcal{M}}$ is spherical.
\end{cor}

\section{Examples}\label{CH6_Examples}

In this section, we construct examples of quadrilaterals satisfying \ref{index condition}-\ref{commuting condition 2}. In Section \ref{group examples}, the examples are constructed from finite groups. In Section \ref{gpa examples}, we give examples that are subalgebras of some graph planar algebras.

\subsection{Group-Subgroup Subfactors}\label{group examples}

Let $n\ge2$ be an integer, $G$ be a group of order $n(n+1)$ and $H,K\le G$ be subgroups of order $n$ such that $H\cap K=1$. 
\begin{ex}
    An easy way to construct groups $G,H,K$ above is to choose a Frobenius group $G$ of order $n(n+1)$ with the Frobenius complement $H$ or order $n$ and its conjugate $K$.
    \begin{enumerate}
        \item $G=S_3$, $H=\langle (1\ 2)\rangle$, $K=\langle (2\ 3)\rangle$. The subgroups $H$ and $K$ can be replaced with any order $2$ subgroups with trivial intersection. 
        \item $G=A_4$, $H=\langle (1\ 2\ 3)\rangle$, $K=\langle (2\ 3\ 4)\rangle$. The subgroups $H$ and $K$ can be replaced with any order $3$ subgroups with trivial intersection.
        \item Let $\mathbb{F}$ be a finite field 
        and $G$ and $H$ be the affine group $\text{Aff}(\mathbb{F})\cong \mathbb{F}\rtimes \mathbb{F}^{\times}$ and the general linear group $\text{GL}(\mathbb{F})\cong \mathbb{F}^{\times}$ of $\mathbb{F}$. We take $K$ as a conjugate of $H$ with $K\ne H$. 
        This example is a generalization of the previous ones. The case $|\mathbf{F}|=3$ is the case $G\cong S_3$ and the case $|\mathbf{F}|=4$ is the case $G\cong A_4$.
    \end{enumerate}
\end{ex}

The groups $G,H,K$ have the following properties. 

\begin{lem}\label{coset}
    Let $G/H$ be the set of left cosets of $H$ in $G$. Then for $k_1,k_2\in K$ with $k_1 \ne k_2$ we have $k_1H\ne k_2H$ and 
    $$
    G/H=\{k_1H: k_1\in K\}\cup\{G\setminus KH\}.
    $$
\end{lem}
\begin{proof}
    Since $H\cap K=1$, we have $k_1H\ne k_2 H$ for $k_1,k_2\in K$ whenever $k_1\ne k_2$. Thus, 
    $\{k_1H: k_1\in K\}$ is a subset of $G/H$ with size $|K|=n$. Since $|G/H|=n+1=|K|+1$, the unique coset that is not of the form $k_1H$ for any $k_1\in K$ is $G\setminus KH$.
\end{proof}

\begin{cor}
    Let $g_0\in G$. Then $|g_1K\cap g_0H|=1$ for $|H|$ left cosets $g_1K\in G/K$ of $K$ and $|g_1K\cap g_0H|=0$ for one coset $g_1K\in G/K$.
\end{cor}
\begin{proof}
    We first consider the case $g_0=1$. Since $H\cap K$, we have $h_1K\cap H=\{h_1\}$ whenever $h_1\in H$. Thus, by Lemma \ref{coset}, $|g_1K\cap H|=1$ for $|H|$ left cosets of $K$ and $|g_1K\cap H|=0$ for one left coset of $K$.
    The general case follows from the fact that the action of $G$ on $G/K$ by the left multiplication permutes the cosets of $K$.
\end{proof}

\begin{cor}\label{count0}
    Let $g_0\in G$. Then $|HK\cap g_0H|$ is either $n$ or $n-1$.
\end{cor}

\begin{lem}
    We have $HKH=G$ as sets.
\end{lem}
\begin{proof}
    We first claim that $HK\setminus KH\ne \varnothing$. Suppose not. Then $HK=KH$ and $HK$ is a subgroup of $G$. Since $H\cap K=1$, we have $|HK|=|KH|=\frac{|H||K|}{|H\cap K|}=n^2$. This contradicts Lagrange's theorem for subgroups.     

    Let $g\in HK\setminus KH$. Since $g\notin KH$,  for any $k_1\in K$ we have $k_1^{-1}g\notin H$, or equivalently, $gH\ne k_1H$. Therefore, by Lemma \ref{coset}, we have $gH=G\setminus KH$. Since $K\cup\{g\}\subset HK$, we have 
    \[
    G=KH\cup (G\setminus KH)=(K\cup\{g\})H\subset (HK)H.\qedhere
    \]    
\end{proof}

\begin{lem}\label{count}
    Let $g_0\in G$. Then the following identity holds:
    $$
    |\{(h_1,k_1,h_2)\in H\times K\times H: h_1k_1h_2=g_0\}|=|HK\cap g_0H|.
    $$
\end{lem}
\begin{proof}
    Since $H\cap K=1$, the map $H\times K\rightarrow HK$ defined by $(h_1,k_1)\mapsto h_1k_1$ is a bijection. Thus, 
    $$
    |\{(h_1,k_1,h_2)\in H\times K\times H: h_1k_1h_2=g_0\}|=|\{(h_1k_1,h_2)\in HK\times H: (h_1k_1)h_2=g_0\}|.
    $$
    Moreover, $(h_1k_1)h_2=g_0$ if and only if $h_1k_1=g_0h_2^{-1}$, and the set of $g_1\in G$ that can be expressed in the forms $g_1=h_1k_1=g_0h_2^{-1}$ for some $h_1k_1\in HK$ and some $h_2\in H$ is $HK\cap g_0H$. Therefore, 
    \[
    |\{(h_1k_1,h_2)\in HK\times H: (h_1k_1)h_2=g_0\}|=|HK\cap g_0H|.\qedhere
    \]
\end{proof}

\begin{lem}\label{HKH}
    Let $g_0\in G$. Then 
    $$
    |\{(h_1,k_1,h_2)\in H\times K\times H: h_1k_1h_2=g_0\}|=\left\{\begin{array}{ll}
         n,&  g_0\in H,\\
         n-1,& \text{otherwise}
    \end{array}\right..
    $$
\end{lem}
\begin{proof}
    Suppose $g_0\in H$. Then by Lemma \ref{count}, 
    $$
    |\{(h_1,k_1,h_2)\in H\times K\times H: h_1k_1h_2=g_0\}|=|HK\cap g_0H|=|H|=n.
    $$
    Now, this implies 
    \begin{align*}
        &n^3-n^2=|\{(h_1,k_1,h_2)\in H\times K\times H: h_1k_1h_2\notin H\}|\\
        &=\sum_{g_0\in G\setminus H} |\{(h_1,k_1,h_2)\in H\times K\times H: h_1k_1h_2=g_0\}|
        =\sum_{g_0\in G\setminus H}|HK\cap g_0H|\\
        &\ge [n(n+1)-n](n-1)=n^3-n^2.
    \end{align*}
    The inequality follows from Corollary \ref{count0} and turns out that the equality must hold. Therefore, for $g_0\in G\setminus H$, 
    \[
    |\{(h_1,k_1,h_2)\in H\times K\times H: h_1k_1h_2=g_0\}|=n-1.\qedhere
    \]
\end{proof}

Now we consider a $\rm{II}_1$ factor $M$ that admits properly outer action $\varphi:G\rightarrow\Aut(M)$ of $G$. Set $N=M^G$, $P=M^H$, and $Q=M^K$. Then we have $\alpha^2=[P:N]=[G:H]=n+1$ and $\beta^2=[M:P]=|H|=n$. The proper outerness of $G$-action implies $N=M^G\subset M$ is irreducible. 
It is clear that the quadrilateral $N\subset P,Q\subset M$ satisfies \ref{index condition}.
We show that it also satisfies \ref{cocommuting square} -\ref{commuting condition 2}.

To see this, we represent $M_3$ on $L^2(M_1)$. Recall that $M_1=M\rtimes G$. Let $x\in M$ and $g_0\in G$. Then the actions of $e_i, p_i,q_i$ for $1\le i\le 3$ are given by 
\begin{align*}
    \begin{array}{lll}
         e_1(xg_0)=\frac{1}{|G|}\sum_{g\in G}\varphi_g(x)gg_0,&  p_1(xg_0)=\frac{1}{|H|}\sum_{g\in H}\varphi_g(x)gg_0,& q_1(xg_0)=\frac{1}{|K|}\sum_{g\in K}\varphi_g(x)gg_0,\\
         e_2(xg_0)=\delta_{g_0=1}\ xg_0,& p_2(xg_0)=\delta_{g_0\in H}\ xg_0, & q_2(xg_0)=\delta_{g_0\in K}\ xg_0, \\
         e_3(xg_0)=\frac{1}{|G|}\sum_{g\in G}xg_0g,&  p_3(xg_0)=\frac{1}{|H|}\sum_{g\in H}xg_0g,& q_3(xg_0)=\frac{1}{|K|}\sum_{g\in K}xg_0g.
    \end{array}
\end{align*}

We first verify \ref{cocommuting square}. Let $x\in M$ and $g_0\in G$. Then 
\begin{align*}
    p_2q_2(xg_0)=p_2(\delta_{g_0\in K}xg_0)=\delta_{g_0\in K}\delta_{g_0\in H}xg_0=\delta_{g_0\in H\cap K}xg_0=\delta_{g_0=1}xg_0=e_2(xg_0).
\end{align*}

Next, we show \ref{lin comb Jones}. Note that $e_1=\frac{1}{n(n+1)}\sum_{g\in G}g$, $p_1=\frac{1}{n}\sum_{h_1\in H}h_1$ and $q_1=\frac{1}{n}\sum_{k_1\in K}k_1$.
\begin{align*}
    p_1q_1p_1=\frac{1}{n^3}\sum_{(h_1,k_1,h_2)\in H\times K\times H}h_1k_1h_2=\frac{1}{n^3}\left(n\sum_{h\in H}h+(n-1)\sum_{g\in G\setminus H}g\right)=\frac{1}{n^2}p_1+\frac{n^2-1}{n^2}e_1.
\end{align*}
The second identity comes from Lemma \ref{HKH}.
By interchanging $H$ and $K$, we have a similar formula for $q_1p_1q_1$.

Next, we show \ref{commuting condition 1}. Note that $P_1Q_1=M(HK)$ and $Q_1P_1=M(KH)$. Let $x\in M$ and $g_0\in G$. Then
$$
e_{P_1Q_1}(xg_0)=\delta_{g_0\in HK}\ xg_0\ \ \ \text{ and }\ \ \ e_{Q_1P_1}(xg_0)=\delta_{g_0\in KH}\ xg_0.
$$
Now $[e_{P_1Q_1}, e_{Q_1P_1}]=0$ follows directly from the above formulas.

Lastly, we show \ref{commuting condition 2}. By Corollary \ref{bubcommcor}, we can check $\beta^4p_1q_2p_3q_3p_2q_1p_1q_2p_3=p_1e_{Q_1P_1}q_3p_2q_1e_{P_1Q_1}p_3$ instead. Let $x\in M$ and $g_0\in G$. Then 
\begin{align}
    &n^2p_1q_2p_3q_3p_2q_1p_1q_2p_3(xg_0)=np_1q_2p_3q_3p_2q_1p_1q_2\left(\sum_{h_1\in H}xg_0h_1\right)\nonumber\\
    &=np_1q_2p_3q_3p_2q_1p_1\left(\sum_{h_1\in H}\delta_{g_0h_1\in K}\ xg_0h_1\right)=\frac{1}{n}p_1q_2p_3q_3p_2\left(\sum_{\substack{h_1,h_2\in H,\\ k_1\in K}}\delta_{g_0h_1\in K}\ \varphi_{k_1h_2}(x)k_1h_2g_0h_1\right)\nonumber\\
    &=\frac{1}{n}p_1q_2p_3q_3\left(\sum_{\substack{h_1,h_2\in H,\\ k_1\in K}}\delta_{g_0h_1\in K}\delta_{k_1h_2g_0h_1\in H}\ \varphi_{k_1h_2}(x)k_1h_2g_0h_1\right)\nonumber\\
    &=\frac{1}{n^3}p_1q_2\left(\sum_{\substack{h_1,h_2,h_3\in H,\\ k_1,k_2\in K}}\delta_{g_0h_1\in K}\delta_{k_1h_2g_0h_1\in H}\ \varphi_{k_1h_2}(x)k_1h_2g_0h_1k_2h_3\right)\nonumber\\
    &=\frac{1}{n^3}p_1\left(\sum_{\substack{h_1,h_2,h_3\in H,\\ k_1,k_2\in K}}\delta_{g_0h_1\in K}\delta_{k_1h_2g_0h_1\in H}\delta_{k_1h_2g_0h_1k_2h_3\in K}\ \varphi_{k_1h_2}(x)k_1h_2g_0h_1k_2h_3\right)\nonumber\\
    &=\frac{1}{n^4}\sum_{\substack{h_1,h_2,h_3,h_4\in H,\\ k_1,k_2\in K}}\delta_{g_0h_1\in K}\delta_{k_1h_2g_0h_1\in H}\delta_{k_1h_2g_0h_1k_2h_3\in K}\ \varphi_{h_4k_1h_2}(x)h_4k_1h_2g_0h_1k_2h_3.\label{group LHS}
\end{align}

\begin{align}
    &p_1e_{Q_1P_1}q_3p_2q_1e_{P_1Q_1}p_3\left(xg_0\right)=\frac{1}{n}p_1e_{Q_1P_1}q_3p_2q_1e_{P_1Q_1}\left(\sum_{h_1\in H}xg_0h_1\right)\nonumber\\
    &=\frac{1}{n}p_1e_{Q_1P_1}q_3p_2q_1\left(\sum_{h_1\in H}\delta_{g_0h_1\in HK}\ xg_0h_1\right)=\frac{1}{n^2}p_1e_{Q_1P_1}q_3p_2\left(\sum_{\substack{h_1\in H,\\k_1\in K}}\delta_{g_0h_1\in HK}\ \varphi_{k_1}(x)k_1g_0h_1\right)\nonumber\\
    &=\frac{1}{n^2}p_1e_{Q_1P_1}q_3\left(\sum_{\substack{h_1\in H,\\k_1\in K}}\delta_{g_0h_1\in HK}\delta_{k_1g_0h_1\in H}\ \varphi_{k_1}(x)k_1g_0h_1\right)\nonumber\\
    &=\frac{1}{n^3}p_1e_{Q_1P_1}\left(\sum_{\substack{h_1\in H,\\k_1,k_2\in K}}\delta_{g_0h_1\in HK}\delta_{k_1g_0h_1\in H}\ \varphi_{k_1}(x)k_1g_0h_1k_2\right)\nonumber\\
    &=\frac{1}{n^3}p_1\left(\sum_{\substack{h_1\in H,\\k_1,k_2\in K}}\delta_{g_0h_1\in HK}\delta_{k_1g_0h_1\in H}\delta_{k_1g_0h_1k_2\in KH}\ \varphi_{k_1}(x)k_1g_0h_1k_2\right)\nonumber\\
    &=\frac{1}{n^4}\sum_{\substack{h_1,h_2\in H,\\k_1,k_2\in K}}\delta_{g_0h_1\in HK}\delta_{k_1g_0h_1\in H}\delta_{k_1g_0h_1k_2\in KH}\ \varphi_{h_2k_1}(x)h_2k_1g_0h_1k_2.\label{group RHS}
\end{align}
If $g_0\notin KH$, then $\delta_{g_0h_1\in K}$ in  \eqref{group LHS} and $\delta_{k_1g_0h_1\in H}$ in \eqref{group RHS} are both $0$. Thus, it suffices to check that \eqref{group LHS} and \eqref{group RHS} are equal whenever $g_0\in KH$.

Let $g_0=k_0h_0$ for $k_0\in K$ and $h_0\in H$. We first simplify $n^4\times$\eqref{group LHS}.
\begin{align*}
    &\sum_{\substack{h_1,h_2,h_3,h_4\in H,\\ k_1,k_2\in K}}\delta_{g_0h_1\in K}\delta_{k_1h_2g_0h_1\in H}\delta_{k_1h_2g_0h_1k_2h_3\in K}\ \varphi_{h_4k_1h_2}(x)h_4k_1h_2g_0h_1k_2h_3\\
    &=\sum_{\substack{h_2,h_3,h_4\in H,\\ k_1,k_2\in K}}\delta_{k_1h_2k_0\in H}\delta_{k_1h_2k_0k_2h_3\in K}\ \varphi_{h_4k_1h_2}(x)h_4k_1h_2k_0k_2h_3&(g_0h_1\in K\Leftrightarrow h_1=h_0^{-1})\\
    &=\sum_{\substack{h_1',h_3,h_4\in H,\\ k_2\in K}}\delta_{h_1'k_0^{-1}\in  KH}\delta_{h_1'k_2h_3\in K}\ \varphi_{h_4h_1'k_0^{-1}}(x)h_4h_1'k_2h_3&(h_1'=k_1h_2k_0)\\
    &=\sum_{\substack{h_1',h_4\in H,\\ k_1'\in K}}\delta_{h_1'k_0^{-1}\in  KH}\delta_{(h_1')^{-1}k_1'\in KH}\ \varphi_{h_4h_1'k_0^{-1}}(x)h_4k_1'&(k_1'=h_1'k_2h_3)\\
    &=\sum_{\substack{h_1',h_2'\in H,\\ k_1'\in K}}\delta_{h_1'k_0^{-1}\in  KH}\delta_{(h_1')^{-1}k_1'\in KH}\ \varphi_{h_2'k_0^{-1}}(x)h_2'(h_1')^{-1}k_1'.&(h_2'=h_4h_1')
\end{align*}
Next, we simplify $n^4\times$\eqref{group RHS}.
\begin{align*}
    &\sum_{\substack{h_1,h_2\in H,\\k_1,k_2\in K}}\delta_{g_0h_1\in HK}\delta_{k_1g_0h_1\in H}\delta_{k_1g_0h_1k_2\in KH}\ \varphi_{h_2k_1}(x)h_2k_1g_0h_1k_2\\
    &=\sum_{\substack{h_1,h_2\in H,\\k_2\in K}}\delta_{k_0h_0h_1\in HK}\delta_{h_0h_1k_2\in KH}\ \varphi_{h_2k_0^{-1}}(x)h_2h_0h_1k_2&(k_1=k_0^{-1})\\
    &=\sum_{\substack{h_1',h_2\in H,\\k_2\in K}}\delta_{k_0(h_1')^{-1}\in HK}\delta_{(h_1')^{-1}k_2\in KH}\ \varphi_{h_2k_0^{-1}}(x)h_2(h_1')^{-1}k_2&(h_1'=(h_0h_1)^{-1})\\
    &=\sum_{\substack{h_1',h_2'\in H,\\k_1'\in K}}\delta_{h_1'k_0^{-1}\in KH}\delta_{(h_1')^{-1}k_1'\in KH}.\ \varphi_{h_2'k_0^{-1}}(x)h_2'(h_1')^{-1}k_1'&(h_2'=h_2,\ k_1'=k_2)
\end{align*}
This shows that \eqref{group LHS} and \eqref{group RHS} are equal.

\subsection{Subalgebras of Graph Planar Algebras}\label{gpa examples}

We introduce planar subalgebras of graph planar algebras satisfying \ref{index condition}-\ref{commuting condition 2} with $\alpha^2\in\mathbb{N}_{\ge3}$. 
Graph planar algebras were introduced in \cite{MR1865703}. In brief, the vector space data of a graph planar algebra are formal linear combinations of cycles, and the tangle action is given by a formula that involves the Perron-Frobenius weight of the vertices.
However, the definition of tangles and their actions vary by literature. The tangle action formula we usea is from \cite{lim26gpa}. We do not provide full details of the definition of the tangle action here, as the only tangle action we will consider is the product.

\begin{figure}[h]
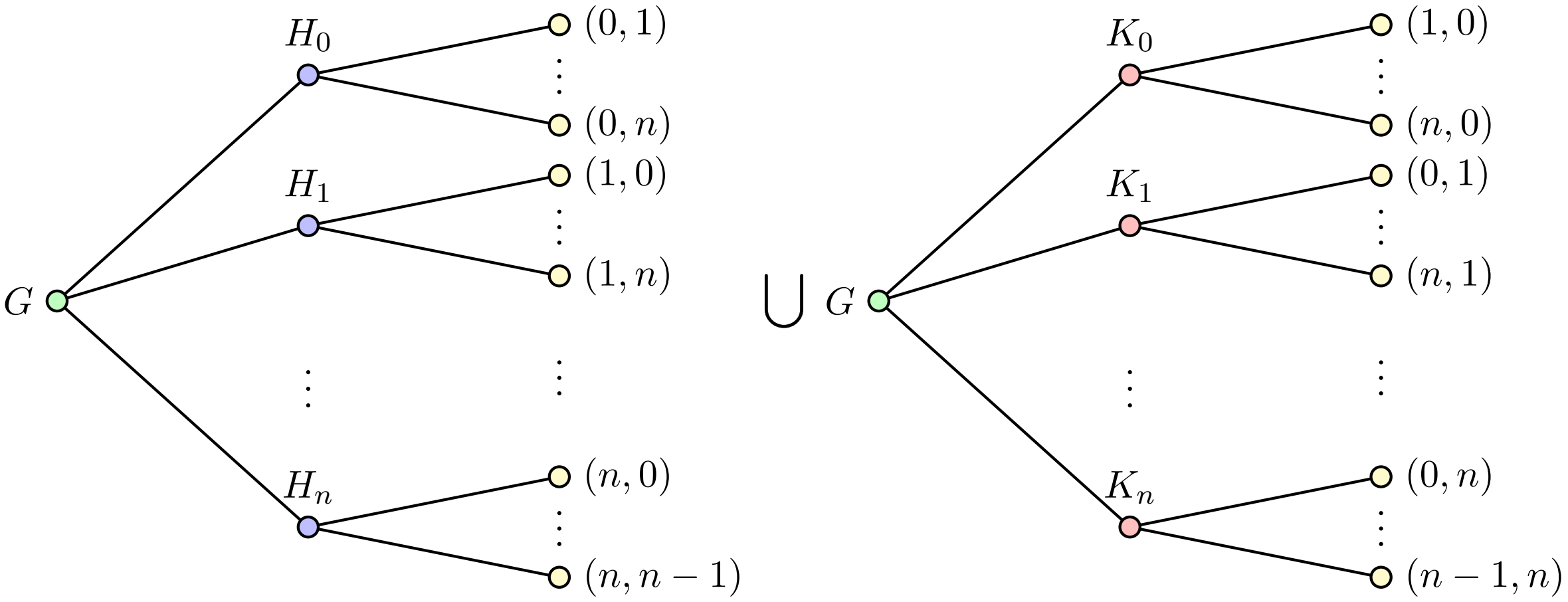

    \centering
    $$
    \tikzfig{Figures/example/gpa_graph} \bigcup\tikzfig{Figures/example/gpa_graph2}
    $$
    \caption{Subgraphs of the graph $\Gamma$}
    \label{gpa_graph}
\end{figure}

Let $n\in \mathbb{Z}_{\ge2}$ and $G=\{(i,j)\in \mathbb{Z}_{\ge 0}^2: 0\le i,j\le n, i\ne j\}$. For each $0\le i_0,j_0\le n$ set $H_{i_0}=\{(i,j)\in G: i=i_0\}$ and $K_{j_0}=\{(i,j)\in G: j=j_0\}$. We define the graph $\Gamma$ as follows:
\begin{description}
    \item[Vertices] The vertex set of $\Gamma$ is $G\cup \{H_i: 0\le i\le n\}\cup \{K_j: 0\le j\le n\}\cup\{G\}$.
    \item[Edges] There is a unique edge between $(i_0,j_0)$ and $H_{i_0}$, $(i_0,j_0)$ and $K_{j_0}$, $H_{i_0}$ and $G$, and $K_{j_0}$ and $G$. There is no edge between any other pairs. (See Figure \ref{gpa_graph}.)
\end{description}

Any state on a tangle assigns $G$, $H_i$, $K_j$, and $(i,j)$ to the green, blue, red, and yellow regions, respectively. Then the Perron-Frobenius dimensions of $G$, $H_i$, $K_j$, and $(i,j)$ are $\sqrt{n(n+1)}$, $\sqrt{n}$, $\sqrt{n}$, and $1$, respectively. Hence, 
$$
\alpha=\frac{1}{\sqrt{n(n+1)}}\sum_{i=0}^n \sqrt{n}=\sqrt{n+1}\ \ \ \text{ and }\ \ \ \beta=\frac{1}{\sqrt{n}}\sum_{\substack{0\le j\le n\\ j\ne i}}1=\sqrt{n}
$$ 
satisfy \ref{index condition}.

Let $\mathcal{G}$ be the graph planar algebra associated to the graph $\Gamma$. In the following, we list the formulas for some $\mathcal{G}$-diagrams. Since $\Gamma$ is a simple graph, any path can be recovered from the vertices it passes through. Thus, whenever we write a path, we omit the edges. Moreover, given that a length-$2$ path from $G$ to $(i_0,j_0)$ passes through some $H_i$, it is clear that $i=i_0$. Thus, we abbreviate the path $G\ H_i\ (i,j)$ by $G\ (i,j)$. Cycles of our interest can be decomposed as $[\gamma_0\overline{\gamma}_1]$ with paths $\gamma_0$ and $\gamma_1$ having the same length. Here, $\overline{\gamma}_1$ is the reverse path of $\gamma_1$.
The product of two cycles $[\gamma_0\overline{\gamma}_1]$ and $[\gamma_1'\overline{\gamma}_2]$ is given by
$$
[\gamma_0\overline{\gamma}_1]\ [\gamma_1'\overline{\gamma}_2] =\delta_{\gamma_1=\gamma_1'}\ [\gamma_0\overline{\gamma}_2].
$$
Define the $N-M$ crossing as
$$
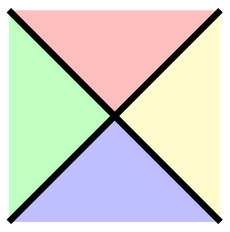
\tikzfig{Figures/crossings/crossingNM}=\sum_{i\ne j}[G\ K_j\ (i,j)\ H_i\ G]
$$
and set 
\begin{align*}
    \sqrt{n(n+1)} e_1 &=\tikzfig{Figures/Jones_projections/e1P},&\sqrt{n} p_1 &=\tikzfig{Figures/Jones_projections/p1},&\sqrt{n} q_1 &=\tikzfig{Figures/Jones_projections/q1},\\
    \sqrt{n(n+1)}e_2&=\tikzfig{Figures/Jones_projections/e2},&\sqrt{n+1} p_2 &=\tikzfig{Figures/Jones_projections/p2},&\sqrt{n+1} q_2 &=\tikzfig{Figures/Jones_projections/q2},\\
    \frac{\sqrt{n+1}}{\sqrt{n}} e_{P_1Q_1} &=\tikzfig{Figures/Jones_projections/eP1Q1},&\frac{\sqrt{n+1}}{\sqrt{n}} e_{Q_1P_1} &=\tikzfig{Figures/Jones_projections/eQ1P1},
\end{align*}
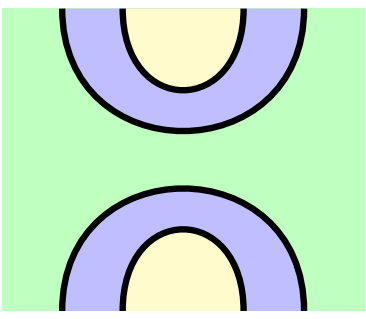
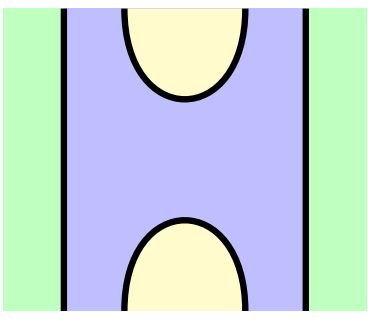
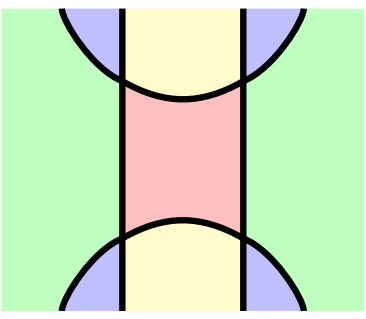
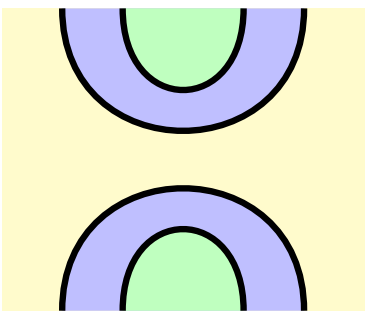
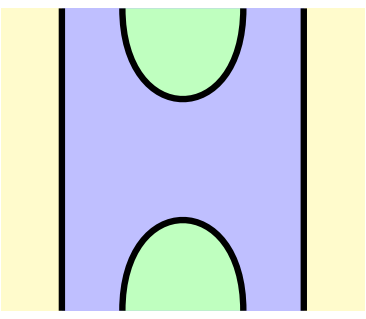
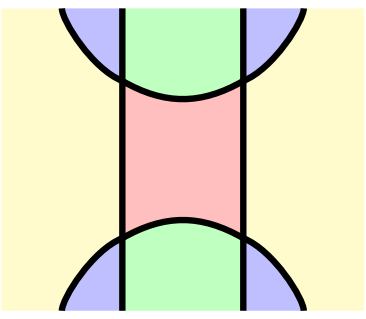
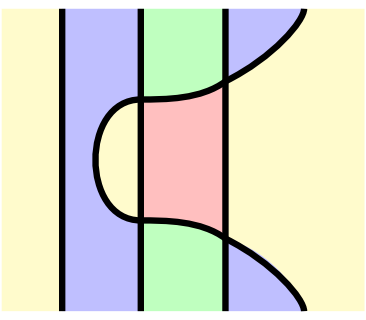
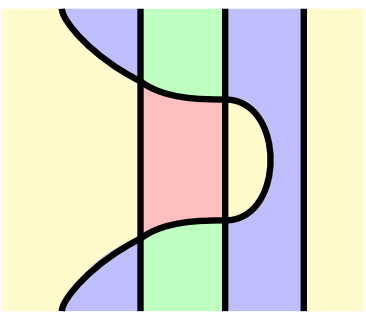
\begin{align*}
    \frac{n+1}{\sqrt{n}}e_{Mp_1q_1p_0p_2q_1M}=&\tikzfig{Figures/skein/bubble/bubble_proj1},&
    \frac{n+1}{\sqrt{n}}e_{Mq_1p_0p_2q_1p_1M}=&\tikzfig{Figures/skein/bubble/bubble_proj2}.
\end{align*}
Then we have 
\begin{align*}
    e_1 &
    =\frac{1}{n(n+1)}\sum_{\substack{i_1\ne j_1,\\ i_2\ne j_2}}[G\ (i_1,j_1)\ G\ (i_2,j_2)\ G],&
    e_2&=\sum_{i_1\ne j_1}[(i_1,j_1)\ G\ (i_1,j_1)\ G\ (i_1,j_1)],\\
    p_1 &
    =\frac{1}{n}\sum_{j_1\ne i_1\ne j_2}[G\ (i_1,j_1)\ G\ (i_1,j_2)\ G],&
    p_2&=\sum_{j_1\ne i_1\ne j_2}[(i_1,j_1)\ G\ (i_1,j_2)\ G\ (i_1,j_1)],\\
    q_1 &
    =\frac{1}{n}\sum_{i_1\ne j_1\ne i_2}[G\ (i_1,j_1)\ G\ (i_2,j_1)\ G],&
    q_2&=\sum_{i_1\ne j_1\ne i_2}[(i_1,j_1)\ G\ (i_2,j_1)\ G\ (i_1,j_1)]\\
    e_{P_1Q_1}&=\sum_{j_1\ne i_1\ne j_2\ne i_2}[(i_1,j_1)\ G\ (i_2,j_2)\  G\ (i_1,j_1)],&e_{Q_1P_1}&=\sum_{i_1\ne j_1\ne i_2\ne j_2}[(i_1,j_1)\ G\ (i_2,j_2)\  G\ (i_1,j_1)].
\end{align*}
\begin{align*}
    e_{Mp_1q_1p_0p_2q_1M}&=\frac{1}{n}\sum_{\substack{j_1\ne i_1\ne j_3,\\ j_2\ne i_2\ne j_4,\\ i_3\ne j_3\ne i_2}}[(i_1,j_1)\  G\  (i_2,j_2)\ G\ (i_3,j_3)\ G\ (i_2,j_4)\ G\ (i_1,j_1)],\\
    e_{Mq_1p_0p_2q_1p_1M}&=\frac{1}{n}\sum_{\substack{j_3\ne i_3\ne j_1,\\ j_2\ne i_2\ne j_4,\\ i_1\ne j_1\ne i_2}}[(i_1,j_1)\  G\  (i_2,j_2)\ G\ (i_3,j_3)\ G\ (i_2,j_4)\ G\ (i_1,j_1)].
\end{align*}

We verify \ref{cocommuting square}-\ref{commuting condition 2}. First, we check \ref{cocommuting square}.
\begin{align*}
    p_2q_2&=\sum_{j_1\ne i_1\ne j_2}[(i_1,j_1)\ G\ (i_1,j_2)\ G\ (i_1,j_1)]\sum_{i_1\ne j_1\ne i_2}[(i_1,j_1)\ G\ (i_2,j_1)\ G\ (i_1,j_1)]\\
    &=\sum_{j_1\ne i_1}[(i_1,j_1)\ G\ (i_1,j_1)\ G\ (i_1,j_1)]=e_2.
\end{align*}

Second, we verify \ref{lin comb Jones}.
\begin{align*}
    p_1q_1p_1
    &=\frac{1}{n^3}\sum_{j_1\ne i_1\ne j_2}[G\ (i_1,j_1)\ G\ (i_1,j_2)\ G]
    \sum_{i_1\ne j_2\ne i_2}[G\ (i_1,j_2)\ G\ (i_2,j_2)\ G]
    \sum_{j_2\ne i_2\ne j_3}[G\ (i_2,j_2)\ G\ (i_2,j_3)\ G]\\
    &=\frac{1}{n^3}\sum_{j_1\ne i_1\ne j_2\ne i_2\ne j_3}[G\ (i_1,j_1)\ G\ (i_2,j_3)\ G]\\
    &=\frac{n}{n^3}\sum_{j_1\ne i_1= i_2\ne j_3}[G\ (i_1,j_1)\ G\ (i_2,j_3)\ G]+\frac{n-1}{n^3}\sum_{j_1\ne i_1\ne i_2\ne j_3}[G\ (i_1,j_1)\ G\ (i_2,j_3)\ G]\\
    &=\frac{1}{n^3}\sum_{j_1\ne i_1\ne j_3}[G\ (i_1,j_1)\ G\ (i_1,j_3)\ G]+\frac{n-1}{n^3}\sum_{\substack{j_1\ne i_1,\\ i_2\ne j_3}}[G\ (i_1,j_1)\ G\ (i_2,j_3)\ G]\\
    &=\frac{1}{n^2}p_1+\frac{n^2-1}{n^2}e_1.
\end{align*}
A similar argument shows $q_1p_1q_1=\frac{1}{n^2}q_1+\frac{n^2-1}{n^2}e_1$. 

Next, we show \ref{commuting condition 1}.
\begin{align*}
    e_{P_1Q_1}e_{Q_1P_1}&=\sum_{j_1\ne i_1\ne j_2\ne i_2}[(i_1,j_1)\ G\ (i_2,j_2)\  G\ (i_1,j_1)]\sum_{i_1\ne j_1\ne i_2\ne j_2}[(i_1,j_1)\ G\ (i_2,j_2)\  G\ (i_1,j_1)]\\
    &=\sum_{j_1\ne i_1\ne j_2\ne i_2\ne j_1}[(i_1,j_1)\ G\ (i_2,j_2)\  G\ (i_1,j_1)],\\
    e_{Q_1P_1}e_{P_1Q_1}&=\sum_{i_1\ne j_1\ne i_2\ne j_2}[(i_1,j_1)\ G\ (i_2,j_2)\  G\ (i_1,j_1)]\sum_{j_1\ne i_1\ne j_2\ne i_2}[(i_1,j_1)\ G\ (i_2,j_2)\  G\ (i_1,j_1)]\\
    &=\sum_{i_1\ne j_1\ne i_2\ne j_2\ne i_1}[(i_1,j_1)\ G\ (i_2,j_2)\  G\ (i_1,j_1)].
\end{align*}
Therefore, $[e_{P_1Q_1},e_{Q_1P_1}]=0$.

Lastly, we show \ref{commuting condition 2}.
\begin{align*}
    e_{Mp_1q_1p_0p_2q_1M}e_{Mq_1p_0p_2q_1p_1M}    =&\frac{1}{n^2}\sum_{\substack{j_1\ne i_1\ne j_3,\\ j_2\ne i_2\ne j_4,\\ i_3\ne j_3\ne i_2}}[(i_1,j_1)\  G\  (i_2,j_2)\ G\ (i_3,j_3)\ G\ (i_2,j_4)\ G\ (i_1,j_1)]\\
    &\times\sum_{\substack{j_3\ne i_3\ne j_1,\\ j_4\ne i_2\ne j_5,\\ i_1\ne j_1\ne i_2}}[(i_1,j_1)\  G\  (i_2,j_4)\ G\ (i_3,j_3)\ G\ (i_2,j_5)\ G\ (i_1,j_1)]\\
    =&\frac{1}{n^2}\sum_{\substack{j_5\ne i_2\ne j_3\ne i_3\ne j_1,\\ i_2\ne j_1\ne i_1\ne j_3,\\ j_2\ne i_2\ne j_4}}[(i_1,j_1)\  G\  (i_2,j_2)\ G\ (i_3,j_3)\ G\ (i_2,j_5)\ G\ (i_1,j_1)]\\
    =&\frac{1}{n}\sum_{\substack{j_5\ne i_2\ne j_3\ne i_3\\ \ne j_1\ne i_1\ne j_3,\\ j_2\ne i_2\ne j_1}}[(i_1,j_1)\  G\  (i_2,j_2)\ G\ (i_3,j_3)\ G\ (i_2,j_5)\ G\ (i_1,j_1)].
\end{align*}
\begin{align*}
    e_{Mq_1p_0p_2q_1p_1M}e_{Mp_1q_1p_0p_2q_1M}=&\frac{1}{n^2}\sum_{\substack{j_3\ne i_3\ne j_1,\\ j_2\ne i_2\ne j_4,\\ i_1\ne j_1\ne i_2}}[(i_1,j_1)\  G\  (i_2,j_2)\ G\ (i_3,j_3)\ G\ (i_2,j_4)\ G\ (i_1,j_1)]\\
    &\times \sum_{\substack{j_1\ne i_1\ne j_3,\\ j_4\ne i_2\ne j_5,\\ i_3\ne j_3\ne i_2}}[(i_1,j_1)\  G\  (i_2,j_4)\ G\ (i_3,j_3)\ G\ (i_2,j_5)\ G\ (i_1,j_1)]\\
    =&\frac{1}{n^2}\sum_{\substack{j_5\ne i_2\ne j_3\ne i_3\ne j_1,\\ j_2\ne i_2\ne j_4,\\ j_3\ne i_1\ne j_1\ne i_2}}[(i_1,j_1)\  G\  (i_2,j_2)\ G\ (i_3,j_3)\ G\ (i_2,j_5)\ G\ (i_1,j_1)]\\
    =&\frac{1}{n}\sum_{\substack{j_5\ne i_2\ne j_3\ne i_3\\
    \ne j_1\ne i_1\ne j_3,\\ j_2\ne i_2\ne j_1}}[(i_1,j_1)\  G\  (i_2,j_2)\ G\ (i_3,j_3)\ G\ (i_2,j_5)\ G\ (i_1,j_1)].
\end{align*}
Therefore, $[e_{Mp_1q_1p_0p_2q_1M},e_{Mq_1p_0p_2q_1p_1M}]=0$. 

Graph planar algebras are C*-planar algebras, and the subalgebra $\mathcal{G}^0$ of the graph planar algebra $\mathcal{G}$ generated by the $N-M$ crossing satisfies \ref{index condition}-\ref{commuting condition 2}. Thus, by Theorem \ref{tracethm} and Corollary \ref{spherical}, $\mathcal{G}^0$ is a quadrilateral planar algebra. 
In Section \ref{CH6_Partition}, we will show that the $2$-category associated to such planar algebras has a $1$-endomorphism category $\End(N)$ equivalent to $\Rep(S_{n+1})$.

From the previous discussion, we have the following embedding theorem:
\begin{thm}\label{embedding}
    Any quadrilateral planar algebra that admits an embedding into the trivial $\Gamma$-planar algebra satisfies the relations in Theorem \ref{fundamental relations}.
\end{thm}

\begin{rmk}
    The quadrilateral planar algebra in Theorem \ref{embedding} generalizes the ones of $M^G\subset M^H,M^K\subset M$ in Section \ref{group examples}. Indeed, the graph $\Gamma$ is the dual principal graph of $M^G\subset M^H,M^K\subset M$. Thus, by the graph planar algebra embedding theorem \cite{MR2812459,MW10,lim26gpa}, its quadrilateral planar algebra has an embedding into $\mathcal{G}$.

    However, not all quadrilateral planar algebras in Theorem \ref{embedding} come from the quadrilaterals of the form $M^G\subset M^H,M^K\subset M$. In the case $n=5$, all groups of order $30=5\cdot (5+1)$ have a unique order $5$ subgroup.
\end{rmk}

\subsection{Consistency of the Skein Relations}

In this section, we show consistency of the skein relations in Theorem \ref{fundamental relations} by using the previous examples.

\begin{thm}\label{consistency}
    Let $\alpha\in (-\infty,-1)\cup (1,\infty)$ and $\beta\in\mathbb{R}\setminus\{0\}$ satisfy $\alpha^2=\beta^2+1$. The scalar value obtained from a closed diagram does not depend on the choice and order of the application of the skein relation in Theorem \ref{fundamental relations}. Moreover, the Laurent polynomial expression in $\alpha,\beta$ of the closed diagram in Corollary \ref{laurent} is unique up to the relation $\alpha^2=\beta^2+1$.
\end{thm}
\begin{proof}
    Suppose we obtained two scalar values $f_1(\alpha,\beta),f_2(\alpha,\beta)$ by applying the skein relations in Theorem \ref{fundamental relations} to the same diagram in possibly different ways. Then $f_1$ and $f_2$ are rational functions in $\alpha$ and $\beta$. We claim that equation $f_1=f_2$ has infinitely many solutions.
    We parametrize $\alpha,\beta$ as $\alpha=\frac{\tau+\tau^{-1}}{2}$ and $\beta=\frac{\tau-\tau^{-1}}{2}$. Note that there is a unique $\tau$ that satisfies these two equations. Now, we view $f_1$ and $f_2$ as rational functions in $\tau$. Multiplying the least common multiple of the denominators on the both side of $f_1=f_2$, we obtain a polynomial equation $f_0(\tau)=0$ in $\tau$. When $\alpha=\sqrt{n+1}$, $\beta=\sqrt{n}$ for $n\in\mathbb{N}_{\ge2}$, we have $\tau=\sqrt{n+1}+\sqrt{n}$. From the examples given in Section \ref{gpa examples}, we see that such values of $\tau$ are solutions to $f_0(\tau)=0$ for all $n\in\mathbb{N}_{\ge 2}$. The only polynomial that has infinitely many roots is the constant $0$. Thus, $f_0(\tau)\equiv 0$ and $f_1\equiv f_2$ as rational functions in $\tau$. This also shows the second part of the theorem. 
\end{proof}

\section{Dimensions, Positivity, and Connection to the Partition Algebras}\label{CH6_Partition}

\subsection{The Partition Graphs of the Diagrams}
Let $\widetilde{\mathcal{P}}$ be the planar subalgebra of $\widetilde{\mathcal{M}}$ in Section \ref{CH5_PBA Alg} that corresponds to the full $2$-subcategory of $\widetilde{\mathcal{M}}$ with two objects $N$ and $P$.
In this section, we introduce a set partition invariant of the $\widetilde{\mathcal{P}}$-diagrams. This allows us to compute the dimension of $\widetilde{\mathcal{P}}_{n,+}$ by introducing one-to-one correspondence between the set partitions and the basis elements.

\begin{defn}
    Let $T$ be a boundary connected $\widetilde{\mathcal{P}}$-diagram in $\widetilde{\mathcal{P}}_{n,+}$. We construct its \textit{partition graph} $\mathfrak{P}(T)$ of $T$ as follows. Figure \ref{partition graph construction} illustrates the construction.
    \begin{enumerate}
        \item Remove the $P/Q$-colorings and replace the $N-N$ crossing by a parallel pair of strings as below:
        $$
        \tikzfig{Figures/crossings/crossingNN}\ \ \ \left(\text{ or }\ \ \ \tikzfig{Figures/crossings/crossingNN_no_PQ}\right) \longrightarrow \tikzfig{Figures/pargp/const/NNremoval}
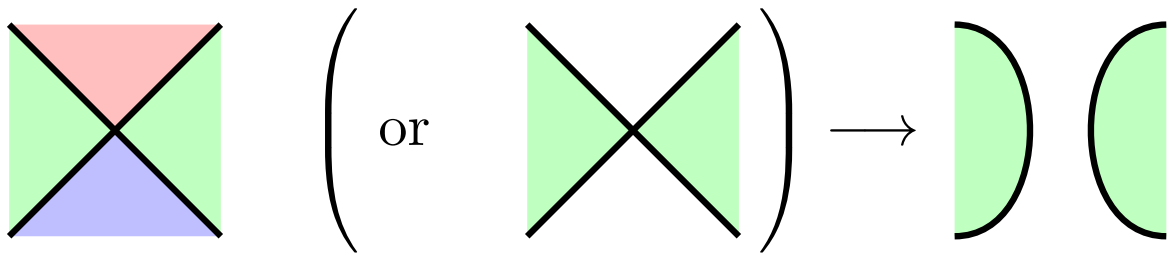
        $$

        \item On each $M$-region, `uncolored' region, and `uncolored' interval on the boundary (which was previously a $P$-colored interval), put a vertex of the shape $\square$, $\fullmoon$, and $\newmoon$, respectively. Starting from the marked interval of $T$, label the vertices of type $\newmoon$ clockwise from $1$ to $n$.
        \item 
        \begin{enumerate}
            \item Every string $s$ that lies in the closure of an $M$-region $R_M$ also lies in the closure of some `uncolored' region $R_P$. Connect the vertices $\square$ and $\fullmoon$ in $R_M$ and $R_P$ with an edge in the way the edge lies in the interior of $R_M\cup R_P\cup s$, and the only string which the edge crosses through is $s$. 
            \item For each `uncolored' interval $I$ there is an `uncolored' region $R_P$ whose closure contains $I$. Connect the vertices $\newmoon$ and $\fullmoon$ in $I$ and $R_P$ with an edge in the way that the interior of the edge lies in $R_P$.
        \end{enumerate}
        Construct a graph as in the above so that the resulting graph is planar. The resulting graph is called the \textit{merged partition graph} $\overline{\mathfrak{P}}(T)$ of the diagram $T$.
        \item In the merged partition graph $\overline{\mathfrak{P}}(T)$, each vertex of the shape $\square$ is incident to $2k$ edges for some $k\in\mathbb{N}$. Temporarily label these edges clockwise from $1$ to $2k$, and then `combinatorially separate' the vertex into two vertices so that one of them is incident to the odd edges and the other is incident to the even ones. In the diagram, the separated vertices remain overlapped. Such a pair $\square$ of overlapped vertices is called a \textit{$\square$-double vertex} and its \textit{degree} is $2k$.
    \end{enumerate}
    The \textit{partition graph} $\mathfrak{P}(T)$ is the resulting graph together with the isotopy class of the embedding of the components into $D_T$. The vertices of the shape $\fullmoon$ and $\newmoon$ are called the \textit{$\fullmoon$-vertex}, and \textit{$\newmoon$-vertex}. A component of $\mathfrak{P}(T)$ is said to be \textit{$\newmoon$-connected} if it contains a $\newmoon$-vertex. A boundary connected $\widetilde{\mathcal{P}}$-diagram $T$ is said to be \textit{$\newmoon$-connected} if every component of $\mathfrak{P}(T)$ is $\newmoon$-connected.

    Define the equivalence relation $\sim_T$ on the set $\{1,2,\cdots, n\}$ by $i\sim_T j$ if and only if the $\newmoon$-vertices labeled by $i$ and $j$ are in the same component of $\mathfrak{P}(T)$. The \textit{(set) partition} $[T]_{\mathfrak{P}}$ associated with $T$ is the partition induced by $\sim_T$. This ends the definition.
\end{defn}

\begin{figure}[h]
    \centering
    $$
    \begin{array}{cccc}
        T=&\tikzfig{Figures/pargp/ex/pargp_diag}
        &\rightarrow 
        &\tikzfig{Figures/pargp/ex/pargp_no_PQ}\\
        \rightarrow &\tikzfig{Figures/pargp/ex/pargp_no_crossing}
        &\rightarrow
        &\tikzfig{Figures/pargp/ex/pargp_vertex}\\
        \rightarrow
        &\tikzfig{Figures/pargp/ex/pargp_edge}
        &\rightarrow
        &\tikzfig{Figures/pargp/ex/pargp_final} 
    \end{array}
    $$
    $[T]_{\mathfrak{P}}=\{\{1,3,4,9\},\{2,11\},\{5,6,7\},\{8,10\},\{12\}\}$
    \caption{Construction of a partition graph  (The edges are colored the same if and only if they are from the same component.)}
    \label{partition graph construction}
\end{figure}

\begin{prop}\label{trigQ}
    Any $\widetilde{\mathcal{P}}$-diagram $T$ is equal to a scalar-multiple of a diagram $T_0$ whose $Q$-regions are triangular with two $N-M$ crossings and one $N-N$ crossing as its vertices. Moreover, if $T$ is boundary connected, then we can choose $T_0$ such that $T=T_0$ as elements in $\widetilde{\mathcal{P}}_{n,\pm}$ and $\mathfrak{P}(T)=\mathfrak{P}(T_0)$.
\end{prop}
\begin{proof}
    By Theorem \ref{tracethm}, we can replace all the components that are not connected to the boundary of $T$ by scalar. Hence, we may assume that all the components of the tangle graph $\Gamma(T)$ are connected to the boundary. Let $R_Q$ be a $Q$ region of $T$. By the assumption, $R_Q$ is simply connected. Let $\{s_i\}_{i=1}^k$ be the set of edges of $R_Q$ that are also edges of some $N$-regions. Applying the blow-up relation \eqref{blow-up} backward to $\bigcup_{i=1}^k s_i$ replaces $R_Q$ with a $k$-gonal $P$-region and triangular and bigonal $Q$-regions around it. The bigonal $Q$-regions can be removed by applying the $P/Q$-type  Reidemeister II-B move \eqref{PQReidIIB}. Applying this process to all the $Q$-regions gives $T_0$.

\begin{figure}[h]
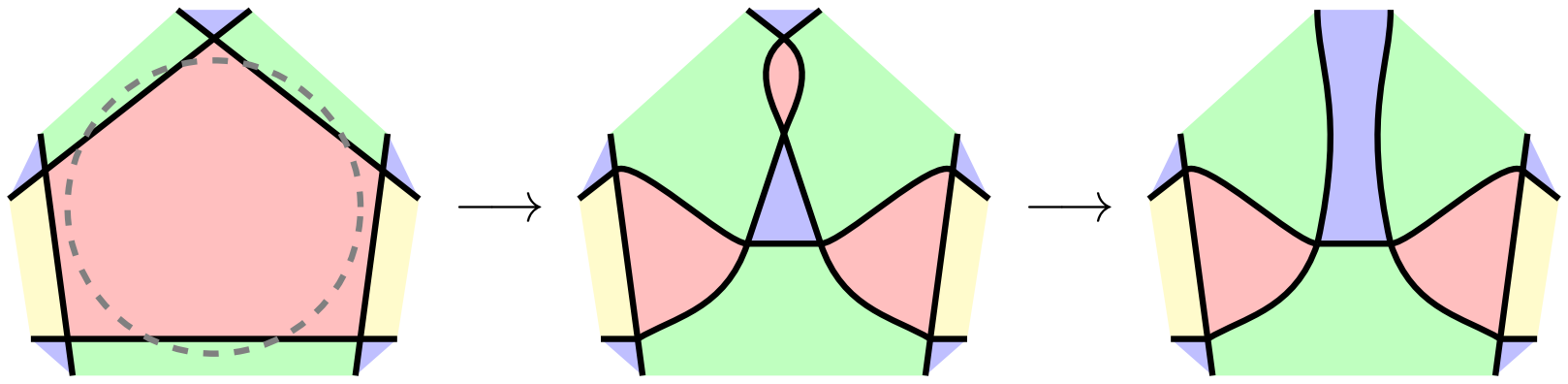

    \centering
    $$
\tikzfig{Figures/pargp/triQ/polyQ}\longrightarrow \tikzfig{Figures/pargp/triQ/tridiQ}\longrightarrow \tikzfig{Figures/pargp/triQ/triQ}
$$
    \caption{Illustration of the proof of Proposition \ref{trigQ} (The blow-up relation is applied to the interior of the dashed circle)}
\end{figure}

    Suppose $T$ is boundary connected. In the above construction of $T_0$, we only used the blow-up relation \eqref{blow-up} and the $P/Q$-type  Reidemeister II-B move \eqref{PQReidIIB}. In the proof of the blow-up relation we used the Reidemeister type I move \eqref{ReidI}, the $P/Q$-type Reidemeister II-B move \eqref{PQReidIIB}, and the $N-N$ reduction \eqref{NNreduction}. These relations preserve the partition graph. Thus, $\mathfrak{P}(T)=\mathfrak{P}(T_0)$.
\end{proof}

\begin{prop}\label{restoration}
    Let $T$ be a boundary connected $\widetilde{\mathcal{P}}$-diagram. The vector that $T$ represents can be recovered from the partition graph $\mathfrak{P}(T)$.
\end{prop}
\begin{proof}
    By Proposition \ref{trigQ}, we may assume that the $Q$-regions of $T$ are all triangular.
    Now, given $\mathfrak{P}(T)$ we replace the vertices as follows:
    \begin{align*}
        \tikzfig{Figures/pargp/gp_diag/gp_P}&\longmapsto\tikzfig{Figures/pargp/gp_diag/diag_P},
        & \tikzfig{Figures/pargp/gp_diag/gp_int}&\longmapsto\tikzfig{Figures/pargp/gp_diag/diag_int},
        & \tikzfig{Figures/pargp/gp_diag/gp_M}&\longmapsto\tikzfig{Figures/pargp/gp_diag/diag_M1}=\tikzfig{Figures/pargp/gp_diag/diag_M2}.
    \end{align*}
    Here, $\fullmoon$-vertex can have any positive degree, and $\square$-double vertex can have any positive even degree. 
    Applying \eqref{flower_half} to some of the $M$-regions to the resulting diagram yields $T$. Thus, even if we skip the last step, we obtain a diagram that represents the same vector as $T$.    
\end{proof}

\subsection{The Equivalence of Partition Graphs}
Proposition \ref{restoration} says that the partition graph $\mathfrak{P}(T)$ of a $\widetilde{\mathcal{P}}$-diagram $T$ has the essential information about $T$. However, some diagrams with different partition graphs may be equivalent up to the fundamental relations in Theorem \ref{fundamental relations}. In this subsection, we describe how a weaker, but still useful, notion of equivalence can be expressed in terms of partition graphs. 
This equivalence is called \textit{partition equivalence}. We identify when a modification of partition graphs yields a partition equivalent diagram. The first part of this subsection is dedicated to proving some lemmas required to establish partition equivalence.

\begin{lem}\label{PartReidII0n}
    For $n\ge1$ the following identity holds:
    \begin{align*}
        \tikzfig{Figures/part/moves/II0n/II0n0}=\left(\frac{\alpha}{\beta}\right)^{n} \tikzfig{Figures/part/moves/II0n/II0n41}-\frac{\alpha^{n-1}}{\beta^{n}}\cdot \tikzfig{Figures/part/moves/II0n/II0n42}
    \end{align*}
\end{lem}
\begin{proof}
    The proof follows from skein relations in Theorem \ref{fundamental relations}:
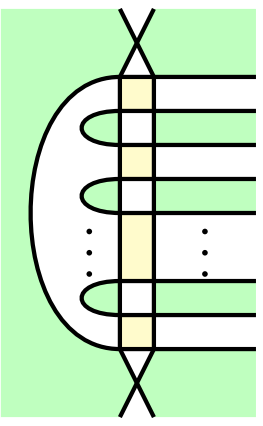
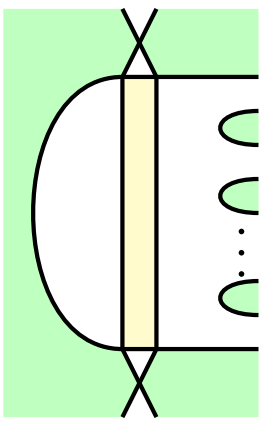
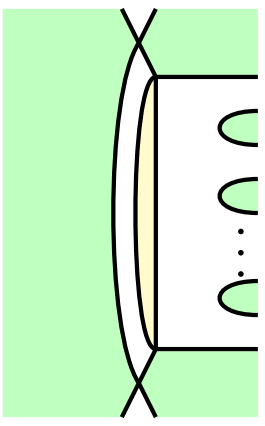
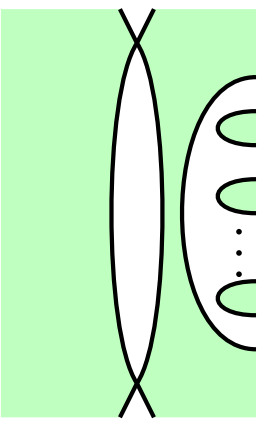
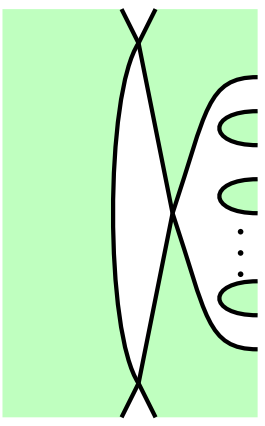
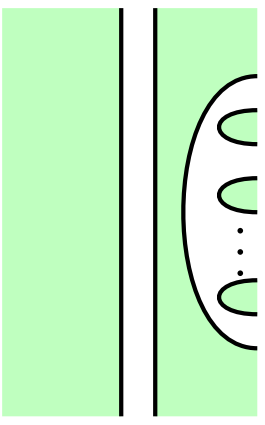
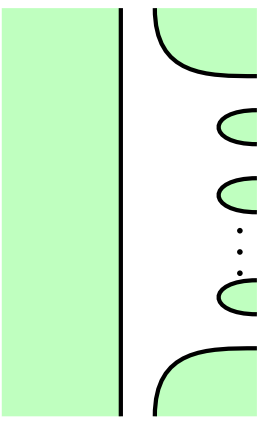
    \begin{align*}
        &\tikzfig{Figures/part/moves/II0n/II0n00}=\left(\frac{\alpha}{\beta}\right)^{n-1} \tikzfig{Figures/part/moves/II0n/II0n1}=\left(\frac{\alpha}{\beta}\right)^{n-1} \tikzfig{Figures/part/moves/II0n/II0n2}\\
        &=\left(\frac{\alpha}{\beta}\right)^{n} \tikzfig{Figures/part/moves/II0n/II0n31}-\frac{\alpha^{n-1}}{\beta^{n}}\cdot \tikzfig{Figures/part/moves/II0n/II0n32}=\left(\frac{\alpha}{\beta}\right)^{n} \tikzfig{Figures/part/moves/II0n/II0n41}-\frac{\alpha^{n-1}}{\beta^{n}}\cdot \tikzfig{Figures/part/moves/II0n/II0n42}
    \end{align*}
    where we used the $N$-type Reidemeister II move \eqref{NReidII} $n-1$ times in the first identity, the $P/Q$-type Reidemeister II-A move \eqref{PQReidIIA} in the second, the definition of the $N-N$ crossing \eqref{NNcrossing1} in the third, and the blow up relation \eqref{blow-up} to each term in the last. 
\end{proof}

\begin{lem}\label{PartReidIImn}
    Let $m,n\ge1$. Then the following identity holds:
    \begin{align*}
        \tikzfig{Figures/part/moves/IImn/IImn0}=\left(\frac{\alpha}{\beta}\right)^{n-m} \tikzfig{Figures/part/moves/IImn/IImn2}.
    \end{align*}
\end{lem}
\begin{proof}
    The proof uses the $N$-type Reidemeister move \eqref{NReidII} $(n-1)+(m-1)$ times:
    \[
        \tikzfig{Figures/part/moves/IImn/IImn00}=\left(\frac{\alpha}{\beta}\right)^{n-1} \tikzfig{Figures/part/moves/IImn/IImn1}=\left(\frac{\alpha}{\beta}\right)^{n-m} \tikzfig{Figures/part/moves/IImn/IImn2}.
        \qedhere
    \]
\end{proof}

\begin{lem}\label{ReidII around flower}
    Let $n\ge 1$. Then 
    \begin{align*}
        \tikzfig{Figures/part/moves/IIIlem1/IIIlem1_1_0}&= \frac{\alpha}{\beta}\cdot \tikzfig{Figures/part/moves/IIIlem1/IIIlem1_1_1}, & \tikzfig{Figures/part/moves/IIIlem1/IIIlem1_2_0}&= \frac{\alpha}{\beta}\cdot\tikzfig{Figures/part/moves/IIIlem1/IIIlem1_2_1}.
    \end{align*}
\end{lem}
\begin{proof}
    The first identity follows from Lemma \ref{conditional ReidII} and the $P/Q$-type Reidemeister move II-A \eqref{PQReidIIA}. The second identity can be obtained by applying \eqref{flower_half} to the first identity.
\end{proof}

\begin{lem}\label{PartReidIII0n}
    Let $n\ge 1$. Then we have
    \begin{align*}
        &\tikzfig{Figures/part/moves/III0n/III0n_0}
        =\left(\frac{\alpha}{\beta}\right)^{2n}\tikzfig{Figures/part/moves/III0n/III0n_1}
        -\frac{\alpha^{2n-1}}{\beta^{2n}}\tikzfig{Figures/part/moves/III0n/III0n_2}
        -\frac{\alpha^{2n-1}}{\beta^{2n}}\tikzfig{Figures/part/moves/III0n/III0n_3}.
    \end{align*}
\end{lem}
\begin{proof}
    Starting with the left-hand side, we see that
    \begin{align*}
        &\tikzfig{Figures/part/moves/III0n/III0n_0}
        =\frac{1}{\alpha}\tikzfig{Figures/part/moves/III0n/III0n_4}=\frac{1}{\alpha}\tikzfig{Figures/part/moves/III0n/III0n_5}\\
        &=\frac{\beta}{\alpha}\tikzfig{Figures/part/moves/III0n/III0n_6}
        =\left(\frac{\alpha}{\beta}\right)^{2n-2}\tikzfig{Figures/part/moves/III0n/III0n_7}\\
        &=\left(\frac{\alpha}{\beta}\right)^{2n}\tikzfig{Figures/part/moves/III0n/III0n_1}
        -\frac{\alpha^{2n-1}}{\beta^{2n}}\tikzfig{Figures/part/moves/III0n/III0n_2}
        -\frac{\alpha^{2n-1}}{\beta^{2n}}\tikzfig{Figures/part/moves/III0n/III0n_3}+0
    \end{align*}
    where we used the $N$-popping relation \eqref{bubbleN} in the first identity, the $N-N$ reduction \eqref{NNreduction} in the second, the $M$-popping relation \eqref{bubbleM} in the third, Lemma \ref{ReidII around flower} $2n-1$ times in the fourth. In the last inequality, first, we used the definition of the $N-N$ crossing \eqref{NNcrossing1} to the two $M$-bigons, and then to simplify each term, we used the Reidemeister I move \eqref{ReidI} to the first term, the $P/Q$-type Reidemeister II-B move \eqref{PQReidIIB} to the second and the third, and the blow-up relation \eqref{blow-up} and the vanishing \eqref{vanishing} to the last.
\end{proof}

\begin{lem}\label{ReidII around flower 2}
    Let $n\ge 1$. Then we have
    $$
    \tikzfig{Figures/part/moves/IIIlem2/IIIlem2_0} 
    = \frac{\alpha^2}{\beta^2}\tikzfig{Figures/part/moves/IIIlem2/IIIlem2_1}
    -\frac{\alpha^2}{\beta^3}\tikzfig{Figures/part/moves/IIIlem2/IIIlem2_2}.
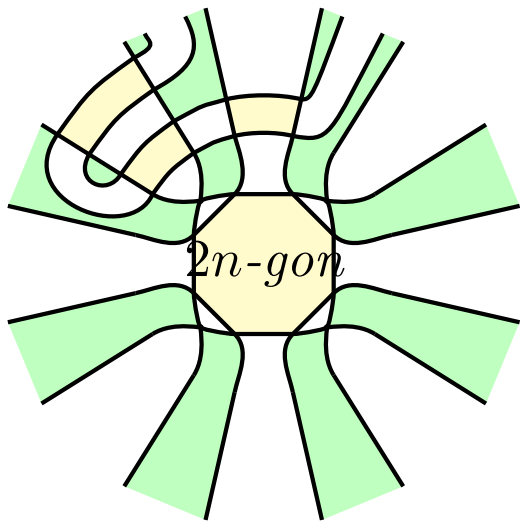
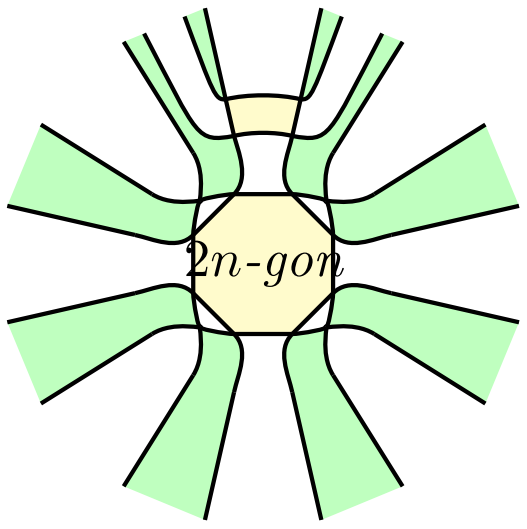
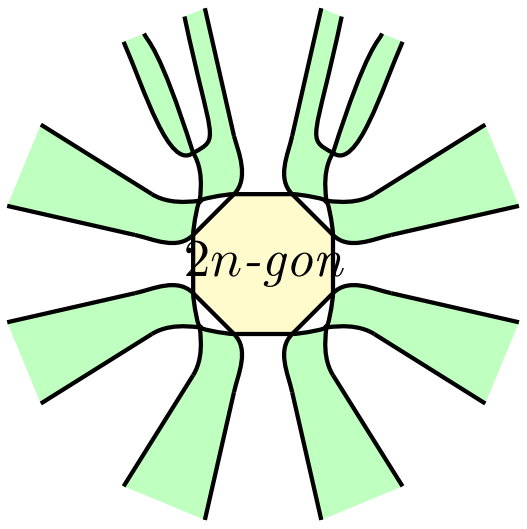
    $$
\end{lem}
\begin{proof}
    We first consider the case $n\ge 2$.
    \begin{align*}
        &\tikzfig{Figures/part/moves/IIIlem2/IIIlem2_0}
        =\frac{\alpha}{\beta} \tikzfig{Figures/part/moves/IIIlem2/IIIlem2_3}
        =\frac{\alpha}{\beta} \tikzfig{Figures/part/moves/IIIlem2/IIIlem2_4}\\
        &=\frac{\alpha^2}{\beta^2}\tikzfig{Figures/part/moves/IIIlem2/IIIlem2_1}
        -\frac{\alpha}{\beta^2}\tikzfig{Figures/part/moves/IIIlem2/IIIlem2_5}
    \end{align*}
    where we used the $N$-type Reidemeister II move \eqref{NReidII} in the first identity, the $P/Q$-type Reidemeister II-A move \eqref{PQReidIIA} in the second, and the definition of the $N-N$ crossing \eqref{NNcrossing1} in the last. Next, we modify the second term in the result. 
    \begin{align*}
        \tikzfig{Figures/part/moves/IIIlem2/IIIlem2_5}
        =\frac{\alpha}{\beta} \tikzfig{Figures/part/moves/IIIlem2/IIIlem2_6}=\frac{\alpha}{\beta} \tikzfig{Figures/part/moves/IIIlem2/IIIlem2_2}.
    \end{align*}
    In the first identity, we used the $N-N$ reduction \eqref{NNreduction}, the $N$-type Reidemeister II move \eqref{NReidII} and the $P/Q$-type Reidemeister II-A move \eqref{PQReidIIA}. In the second identity, we used the $N-N$ reduction \eqref{NNreduction} twice backward. 
    
    The case $n=1$ can be proved similarly. However, in this case, the two $N-N$ crossing to which we apply the $N-N$ reduction \eqref{NNreduction} coincide, so we have to apply an $N-N$ reduction backward to the unique $N-N$ crossing, and then apply the next $N-N$ reduction backward once again to a new $N-N$ crossing. 
\end{proof}

\begin{cor}\label{ReidII around flower 3}
    For $n\ge1$ we have
    $$
    \tikzfig{Figures/part/moves/IIIcor/IIIcor_0}
    =\frac{\alpha^2}{\beta^2}\tikzfig{Figures/part/moves/IIIcor/IIIcor_1}.
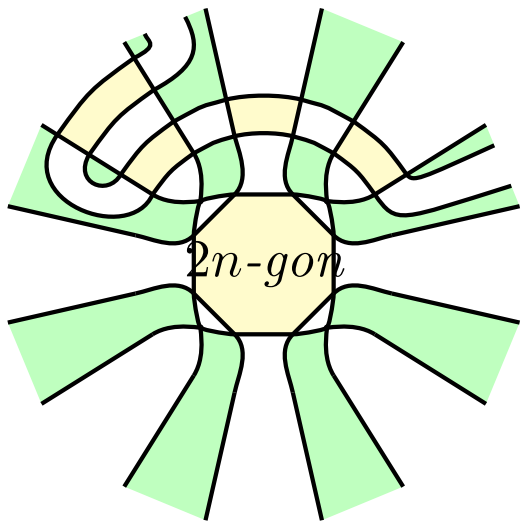
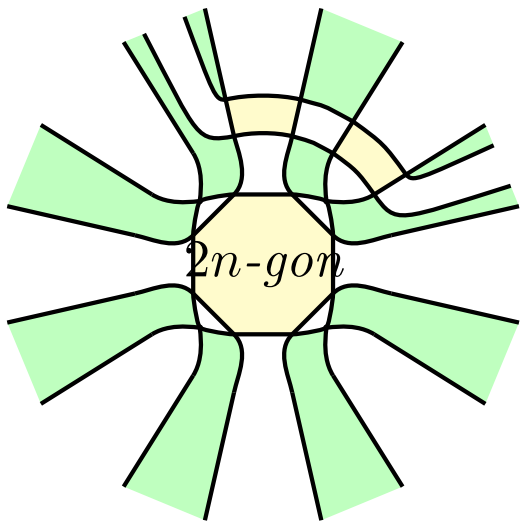
    $$    
\end{cor}
\begin{proof}
    We only prove the case $n\ge 2$. The case $n=1$ can be proved similarly. By Lemma \ref{ReidII around flower 2} we have
    \begin{align*}
        \tikzfig{Figures/part/moves/IIIcor/IIIcor_0}
        &=\frac{\alpha^2}{\beta^2}\tikzfig{Figures/part/moves/IIIcor/IIIcor_1}
        -\frac{\alpha^2}{\beta^3}\tikzfig{Figures/part/moves/IIIcor/IIIcor_2}.
    \end{align*}
    The last term is $0$ by the vanishing relation \eqref{vanishing}.
\end{proof}

\begin{lem}\label{PartReidIII1n}
    The following holds:
    $$
    \tikzfig{Figures/part/moves/III1n_1/III11_21}
    =\tikzfig{Figures/part/moves/III1n_1/III11_11}
    -\frac{1}{\beta}\tikzfig{Figures/part/moves/III1n_1/III11_22}
    +\frac{1}{\beta}\tikzfig{Figures/part/moves/III1n_1/III11_12}.
    $$
    Moreover, for $n\ge 2$ we have
    $$
    \tikzfig{Figures/part/moves/III1n_1/III1n_1_4}=\left(\frac{\alpha}{\beta}\right)^{2n-2} \tikzfig{Figures/part/moves/III1n_1/III1n_1_0}
    -\frac{\alpha^{2n-2}}{\beta^{2n-1}}
    \tikzfig{Figures/part/moves/III1n_1/III1n_1_6}.
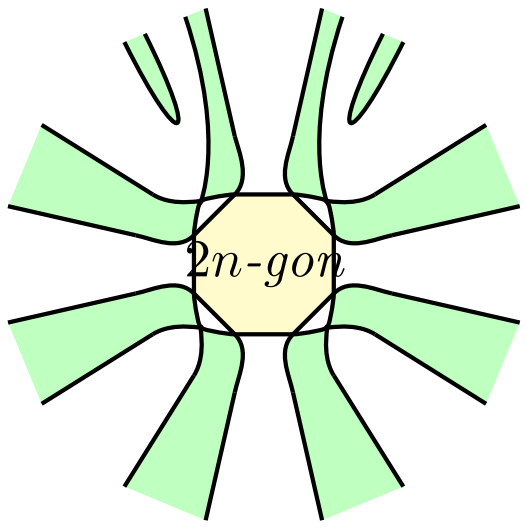
    $$
\end{lem}
\begin{proof}
    We first prove the second identity:
    \begin{align*}
        &\tikzfig{Figures/part/moves/III1n_1/III1n_1_4}
        =\frac{\beta^2}{\alpha^2} 
        \tikzfig{Figures/part/moves/III1n_1/III1n_1_1} \\
        &=\left(\frac{\alpha}{\beta}\right)^{2n-2} \tikzfig{Figures/part/moves/III1n_1/III1n_1_0}
        -\frac{\alpha^{2n-3}}{\beta^{2n-2}}
        \tikzfig{Figures/part/moves/III1n_1/III1n_1_2} 
        -\frac{\alpha^{2n-3}}{\beta^{2n-2}}
        \tikzfig{Figures/part/moves/III1n_1/III1n_1_3}\\
        &=\left(\frac{\alpha}{\beta}\right)^{2n-2} \tikzfig{Figures/part/moves/III1n_1/III1n_1_0}
        -\frac{\alpha^{2n-2}}{\beta^{2n-1}}
        \tikzfig{Figures/part/moves/III1n_1/III1n_1_5}-0\\
        &=\left(\frac{\alpha}{\beta}\right)^{2n-2} \tikzfig{Figures/part/moves/III1n_1/III1n_1_0}
        -\frac{\alpha^{2n-2}}{\beta^{2n-1}}
        \tikzfig{Figures/part/moves/III1n_1/III1n_1_6}
    \end{align*}
    where we used Corollary \ref{ReidII around flower 3} in the first identity,\footnote{The identity fails to hold for $n=1$, due to lack of $M$-4-gons.} Lemma \ref{PartReidIII0n} in the second, the $N-N$ reduction \eqref{NNreduction}, the $N$-type Reidemeister II move \eqref{NReidII}, and the $P/Q$-type Reidemeister II-A move \eqref{PQReidIIA} to the second term in the third identity, the vanishing relation \eqref{vanishing} to the third term, and the $N-N$ reduction \eqref{NNreduction} to the second term in the last identity. 

    The proof of the first identity is similar. We use Lemma \ref{ReidII around flower 2} in instead of Corollary \ref{ReidII around flower 3}. This creates an additional term. Simplifying it using the $P/Q$-type Reidemeister II-B move \eqref{PQReidIIB} and \eqref{flower_half} gives the desired identity.
\end{proof}

\begin{lem}\label{PartReidIIImn}
    For $n\ge 2$ and $2\le k\le 2n-2$
    \begin{align*}
        \tikzfig{Figures/part/moves/IIIkn_k/IIIkn_k_0}
        =\left(\frac{\alpha}{\beta}\right)^{2n-2k}
        \tikzfig{Figures/part/moves/IIIkn_k/IIIkn_k_2}
    \end{align*}
    where the left- and the right-hand side have $2n-k$ and $k$ square $M$-regions around the $2n$-gonal $M$-region, respectively. 
\end{lem}
\begin{proof}
    We use induction on $k$. Suppose that $k=2$.
    \begin{align*}
        &\tikzfig{Figures/part/moves/IIIkn_k/IIIkn_k_0}
        =\frac{\beta^2}{\alpha^2} \tikzfig{Figures/part/moves/IIIkn_k/IIIkn_k_1}\\
        &=\left(\frac{\alpha}{\beta}\right)^{2n-4}
        \tikzfig{Figures/part/moves/IIIkn_k/IIIkn_k_2}
        -\frac{\alpha^{2n-4}}{\beta^{2n-3}}\tikzfig{Figures/part/moves/IIIkn_k/IIIkn_k_3}.
    \end{align*}
    Here, we used Corollary \ref{ReidII around flower 3} in the first identity, and Lemma \ref{PartReidIII1n} in the second. The last term is $0$ by the vanishing relation \eqref{vanishing}.
    The general case can be proved in a similar way. We use the induction hypothesis in the place of Lemma \ref{PartReidIII1n}.
\end{proof}

\begin{lem}\label{splitting double vertices lemma}
    For $n\ge2$, we have
    \begin{align*}
        \tikzfig{Figures/part/moves/split/split_cross0}=\left(\frac{\alpha}{\beta}\right)^{\frac{(n-2)(n+1)}{2}}\tikzfig{Figures/part/moves/split/split_cross4}.
    \end{align*}
\end{lem}
\begin{proof}
    The proof uses the $N-N$ reduction \eqref{NNreduction} and the $N$-type Reidemeister II move \eqref{NReidII}: 
    \begin{align*}
        &\tikzfig{Figures/part/moves/split/split_cross0}=\tikzfig{Figures/part/moves/split/split_cross1}\\
        &=\left(\frac{\alpha}{\beta}\right)^{n-2}\tikzfig{Figures/part/moves/split/split_cross2}=\cdots = \left(\frac{\alpha}{\beta}\right)^{\frac{(n-2)(n-1)}{2}}\tikzfig{Figures/part/moves/split/split_cross3}\\
        &= \left(\frac{\alpha}{\beta}\right)^{\frac{(n-2)(n+1)}{2}}\tikzfig{Figures/part/moves/split/split_cross4}.\qedhere
    \end{align*}
\end{proof}

\begin{cor}\label{splitting double vertices}
    For $n\ge 2$ the following identities hold:
    \begin{align*}
        &\left(\frac{\alpha}{\beta}\right)^{\frac{(n-2)(n+1)}{2}}\tikzfig{Figures/part/moves/whirl/whirl0}
        =\tikzfig{Figures/part/moves/whirl/whirl1}
        =\left(\frac{\alpha}{\beta}\right)^{\sum_{i=1}^1 (n-2i)}\tikzfig{Figures/part/moves/whirl/whirl2}\\
        &=\left(\frac{\alpha}{\beta}\right)^{\sum_{i=1}^2 (n-2i)}\tikzfig{Figures/part/moves/whirl/whirl3}
        =\hspace{5pt} \cdots\hspace{5pt} 
        =\left(\frac{\alpha}{\beta}\right)^{\sum_{i=1}^{n-1} (n-2i)}\tikzfig{Figures/part/moves/whirl/whirl4}.
    \end{align*}
\end{cor}
\begin{proof}
    The first identity is just Lemma \ref{splitting double vertices lemma}. The rest follows from Lemma \ref{PartReidIImn}.
\end{proof}

\begin{defn}
    For $n\ge0$ and $1\le k\le n$, let $\widetilde{\mathcal{P}}_{n,k}$ be the vector space spanned by the $\widetilde{\mathcal{P}}$-diagrams $T$ in $\widetilde{\mathcal{P}}_{n,+}$ with $\left|[T]_{\mathfrak{P}}\right|\le k$, i.e. $[T]_{\mathfrak{P}}$ has less than or equal to $k$ blocks. Define the vector space $\widetilde{\mathcal{V}}_{n,k}=\widetilde{\mathcal{P}}_{n,k}/\widetilde{\mathcal{P}}_{n,k-1}$ where we identify $\widetilde{\mathcal{P}}_{n,0}$ with $0$ for $n\ge 1$. Two $\widetilde{\mathcal{P}}$-diagrams $T_1$ and $T_2$ in $\widetilde{\mathcal{P}}_{n,+}$ are said to be \textit{partition equivalent} and denoted by $T_1\simeq_{\mathfrak{P}}T_2$ if 
    \begin{enumerate}
        \item $\left|[T_1]_{\mathfrak{P}}\right|=\left|[T_2]_{\mathfrak{P}}\right|=k$ for some $0\le k\le n$, and
        \item The image of $T_1$ and $T_2$ in $\widetilde{\mathcal{V}}_{n,k}$ are nonzero scalar multiples of each other.
    \end{enumerate}
    Let $T$ and $T'$ be $\widetilde{\mathcal{P}}$-diagrams in $\widetilde{\mathcal{P}}_{n,k}$ such that $T\simeq_{\mathfrak{P}}T'$ and some nonzero scalar $c$, $T-cT'=\sum_i c_i T_i$ for some $\widetilde{\mathcal{P}}$-diagrams in $\widetilde{\mathcal{P}}_{n,k-1}$. The $\widetilde{\mathcal{P}}$-diagrams $T_i$'s are called the \textit{error terms}.
\end{defn}

Next, we introduce skein relations for the partition graphs. We modify the illustration of some vertices so that the skein relations resemble the Reidemeister moves in knot theory. \textit{Throughout, the $\fullmoon$-vertices with degree greater than or equal to $2$ will be omitted in the illustration of the partition graphs.} 
The $\fullmoon$-vertices with degree $2$ will look like an edge in the figure, but the distinction between such vertices and edges will be clear from the bipartite structure of the partition graph.
\textit{In addition, the degree-$4$ $\square$-double vertices will be drawn as crossings.} There are two ways to cross (topological) strings, but we will not distinguish them. 
\begin{figure}[h]
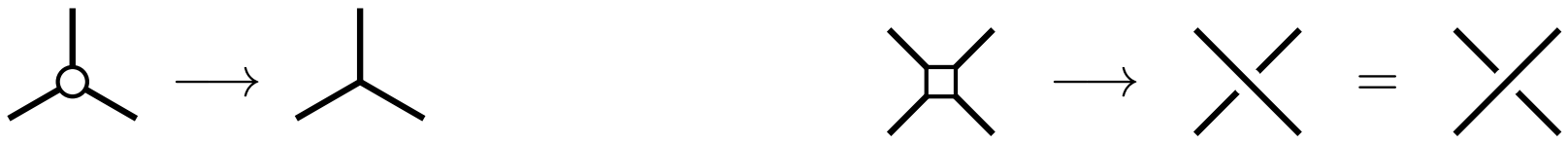

    \centering
    \begin{align*}
    \tikzfig{Figures/pargp/gp_diag/gp_P} &\longrightarrow\tikzfig{Figures/pargp/Reid/vertex/vertP}
    &\tikzfig{Figures/pargp/Reid/vertex/vertM0}&\longrightarrow \tikzfig{Figures/pargp/Reid/vertex/vertM1}=\tikzfig{Figures/pargp/Reid/vertex/vertM2}
    \end{align*}
    \caption{New illustration for the $\fullmoon$-vertex and the degree-$4$ $\square$-double vertex}
\end{figure}

For visual clarity, we color some edges of the partition graph (other than in black). \textit{A pair of edges will be colored the same if and only if they belong to the same component. If edges are colored in black, then this means either the relations hold regardless of which components they belong to, or their connection to the other colored edges is specified in text.} Let $\hat{T}_1$ and $\hat{T}_2$ be \textit{local structures} of some graphs, that is, the intersection of an open ball with a planar embedding of a graph such that the vertices have types $\fullmoon$, $\newmoon$, and $\square$,  edges are possibly colored. Here, the graph is not necessarily a partition graph of a diagram. Then we write $\hat{T}_1\simeq_{\mathfrak{P}} \hat{T}_2$ if $T_1\simeq_{\mathfrak{P}}T_2$ holds for any pair of boundary connected $\widetilde{\mathcal{P}}$-diagrams $T_1$ and $T_2$ such that 
\begin{enumerate}
    \item by creating some degree-$0$ $\fullmoon$-vertices and replacing some $\fullmoon$-vertices (including some of the old ones) with pairs of $\fullmoon$-vertices connected by (multi)edges in $\mathfrak{P}(T_i)$ as in \eqref{create and collapse}, one can construct a graph $\mathfrak{P}(T_i)'$ that has $\hat{T}_i$ as a local structure, and
    \begin{equation}\label{create and collapse}
        \tikzfig{Figures/pargp/Reid/clps/clps1}\longleftrightarrow  \tikzfig{Figures/pargp/Reid/clps/clps2}
    \end{equation}
    \item replacing $\hat{T}_1$ in $\mathfrak{P}(T_1)'$ by $\hat{T}_2$ yields $\mathfrak{P}(T_2)'$ and vice versa.
\end{enumerate}
Moreover, we write $\hat{T}_1\sim_{\mathfrak{P}}\hat{T}_2$ if the same holds only when the colored edges of $\hat{T}_1$ and $\hat{T}_2$ belong to $\newmoon$-connected components.
The creation and removal of $\fullmoon$-vertices and the operation \eqref{create and collapse} can be viewed as adding or removing loops bounding $P/Q$-regions in $N$-regions and $N$-regions in a $P/Q$-regions, respectively. These multiply a vector by a nonzero scalar, and hence yields a partition equivalent diagram.

\begin{prop}\label{Reidemeister moves for partition graph}
    Let $T$ be a boundary connected $\widetilde{\mathcal{P}}$-diagram.
    \begin{enumerate}
        \item Let the $\square$-double vertex has degree $2n$ for some $n\ge 1$ and $\fullmoon$-vertex has degree $1$. Then
        \begin{align}
            \tikzfig{Figures/pargp/Reid/deg1/deg120} &\ \ \ \simeq_{\mathfrak{P}}\ \ \  \tikzfig{Figures/pargp/Reid/deg1/deg121},& n=1,\label{deg1 removal1}\\
            \tikzfig{Figures/pargp/Reid/deg1/deg10} &\ \ \ \simeq_{\mathfrak{P}}\ \ \  \tikzfig{Figures/pargp/Reid/deg1/deg11},& n\ge2.\label{deg1 removal2}
        \end{align}
        \item Let $n\ge 1$. Suppose $T$ has a $\square$-double vertex of degree $2n$ such that the pair of vertices constituting it are from the same component. Then $T=0$.
        \begin{equation}\label{PartReidI}
            T\text{ has }\tikzfig{Figures/pargp/Reid/In/In}\Rightarrow T=0.
        \end{equation}
        \item Let $v$ be a $\square$-double vertex that consists of vertices $v_1$ and $v_2$ that are not in the same component of the partition graph. Suppose there is a cycle $\gamma$ based at $v_1$ (violet). If there is a pair of edges (orange) incident to $v_2$ such that one intersects the interior of $\gamma$ and the other intersects the exterior, then we have the following:
        \begin{equation}\label{cycle cut}
            \tikzfig{Figures/pargp/Reid/CycRmv/cyc0}\ \ \ \simeq_{\mathfrak{P}}\ \ \  \tikzfig{Figures/pargp/Reid/CycRmv/cyc1}
        \end{equation}
        \item Let $m,n\ge 0$ .
        \begin{equation}\label{PartReidII}
            \tikzfig{Figures/pargp/Reid/IImn/pReidII1}\ \ \ \sim_{\mathfrak{P}}\ \ \ \tikzfig{Figures/pargp/Reid/IImn/pReidII2}
        \end{equation}
        We have $\simeq_{\mathfrak{P}}$ in the place of $\sim_{\mathfrak{P}}$ if $m,n\ge1$.
        \item Let $n\ge 1$ and $0\le k\le 2n$. Suppose $\square$ below is a double vertex of degree $2n$.
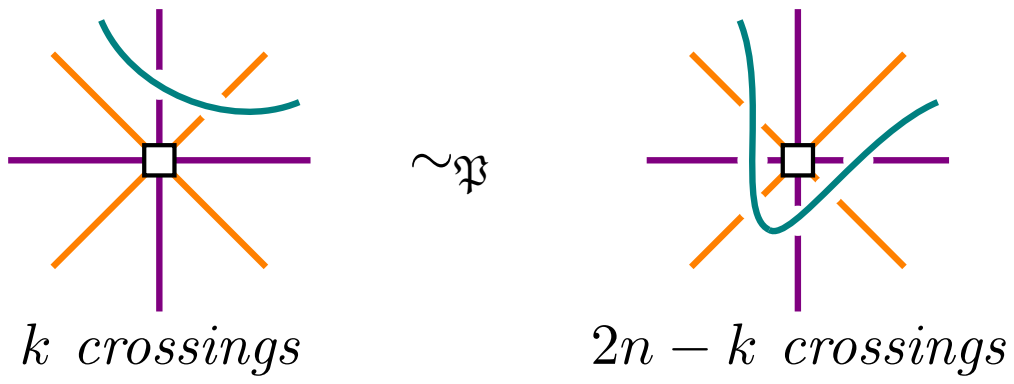
        \begin{equation}\label{PartReidIII}
            \tikzfig{Figures/pargp/Reid/IIImn/pReidIII1}\ \ \ \sim_{\mathfrak{P}}\ \ \ \tikzfig{Figures/pargp/Reid/IIImn/pReidIII2}
        \end{equation}
        We have $\simeq_{\mathfrak{P}}$ in the place of $\sim_{\mathfrak{P}}$ if $2\le k\le 2n-2$.
        \item Let $n\ge 1$. Suppose $\square$ below is a double vertex of degree $2n$. If $n\ge 2$ then
        \begin{align}
            &\tikzfig{Figures/pargp/Reid/split/split0} \ \ \ \simeq_{\mathfrak{P}}\ \ \  \tikzfig{Figures/pargp/Reid/split/split1} \ \ \ \simeq_{\mathfrak{P}}\ \ \  \tikzfig{Figures/pargp/Reid/split/split2} \nonumber\\
            & \ \ \ \simeq_{\mathfrak{P}}\ \ \  \tikzfig{Figures/pargp/Reid/split/split3}\ \ \ \simeq_{\mathfrak{P}}\ \ \ \ \ \  \cdots \ \ \  \ \ \ \simeq_{\mathfrak{P}}\ \ \  \tikzfig{Figures/pargp/Reid/split/split4}.\label{split}
        \end{align}
        If $n=1$ then
        \begin{align}
            \tikzfig{Figures/pargp/Reid/split/split20} \ \ \ \sim_{\mathfrak{P}}\ \ \  \tikzfig{Figures/pargp/Reid/split/split21}.\label{split2}
        \end{align}
    \end{enumerate}
\end{prop}
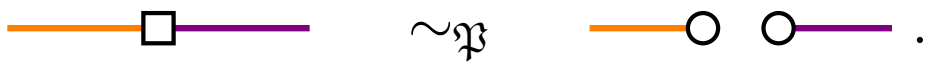
\begin{proof}
    \begin{enumerate}
        \item This follows from the $P/Q$-type Reidemeister II-A move \eqref{PQReidIIA}.
        \item Suppose that we have a $\square$-double vertex $v$ such that the pair of vertices $v_1$ and $v_2$ in $v$ are in the same component of $\mathfrak{P}(T)$. Then there is a simple path $\gamma$ in $\mathfrak{P}(T)$ connecting $v_1$ and $v_2$. If the image of $\gamma$ in $\overline{\mathfrak{P}}(T)$ is not simple, we replace $v$ with another $\square$-double vertex in $\gamma$, and $\gamma$ with a shorter path connecting the two vertices of that $\square$-double vertex. Hence, we may assume that the image of $\gamma$ in $\overline{\mathfrak{P}}(T)$ is a simple cycle.
        
        We construct a diagram as in Proposition \ref{restoration}, but in such a way that every edge of $\gamma$ passes through a triangular $Q$-region coming from the incident $\square$-double vertex. Moreover, for each $\fullmoon$-vertex $w$ on $\gamma$ and an edge $s$ incident to $w$ that is not in $\gamma$, apply the $P/Q$-type Reidemeister II-B move \eqref{PQReidIIB} to construct a $Q$-bigon so that $s$ passes through the vertices of this $Q$-bigon. (See Figure \ref{FigPartReidIn}.) Do the same for the edge in $\gamma$ incident to the endpoint $v_2$. Once this is done for all such edges, apply the blow-up relation \eqref{blow-up} to the $P$-region containing the type $\fullmoon$-vertices of $\gamma$. Then we obtain a vanisher and the resulting diagram is $0$ by Part 3 of Theorem \ref{tracethm}.

\begin{figure}[h]
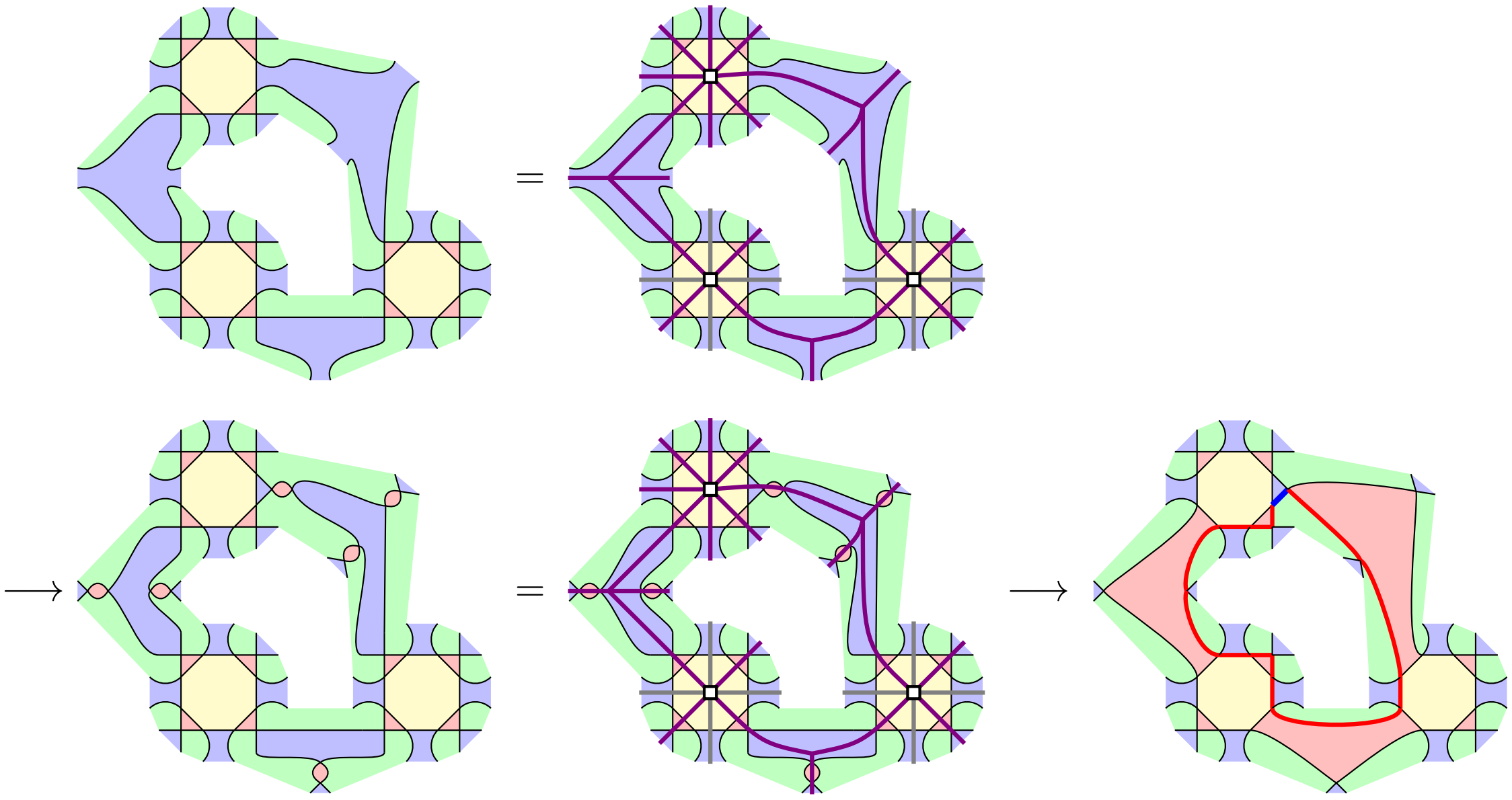

    \centering
    \begin{align*}
            &\tikzfig{Figures/pargp/Reid/In/InEx00}= \tikzfig{Figures/pargp/Reid/In/InEx0}\\
            \longrightarrow&\tikzfig{Figures/pargp/Reid/In/InEx10}=\tikzfig{Figures/pargp/Reid/In/InEx1}\longrightarrow
            \tikzfig{Figures/pargp/Reid/In/InEx2}
        \end{align*}
    \caption{Illustration of the proof of \eqref{PartReidI}}
    \label{FigPartReidIn}
\end{figure}

        \item We modify the diagram as in the proof of \eqref{PartReidI}, without creating a $Q$-bigon for the edge incident to $v_2$. (See Figure \ref{FigPartCycRmv}.) Then the resulting diagram has a bubble. Applying the popping relation transforms the partition graph as in \eqref{cycle cut}.
\begin{figure}[h!]
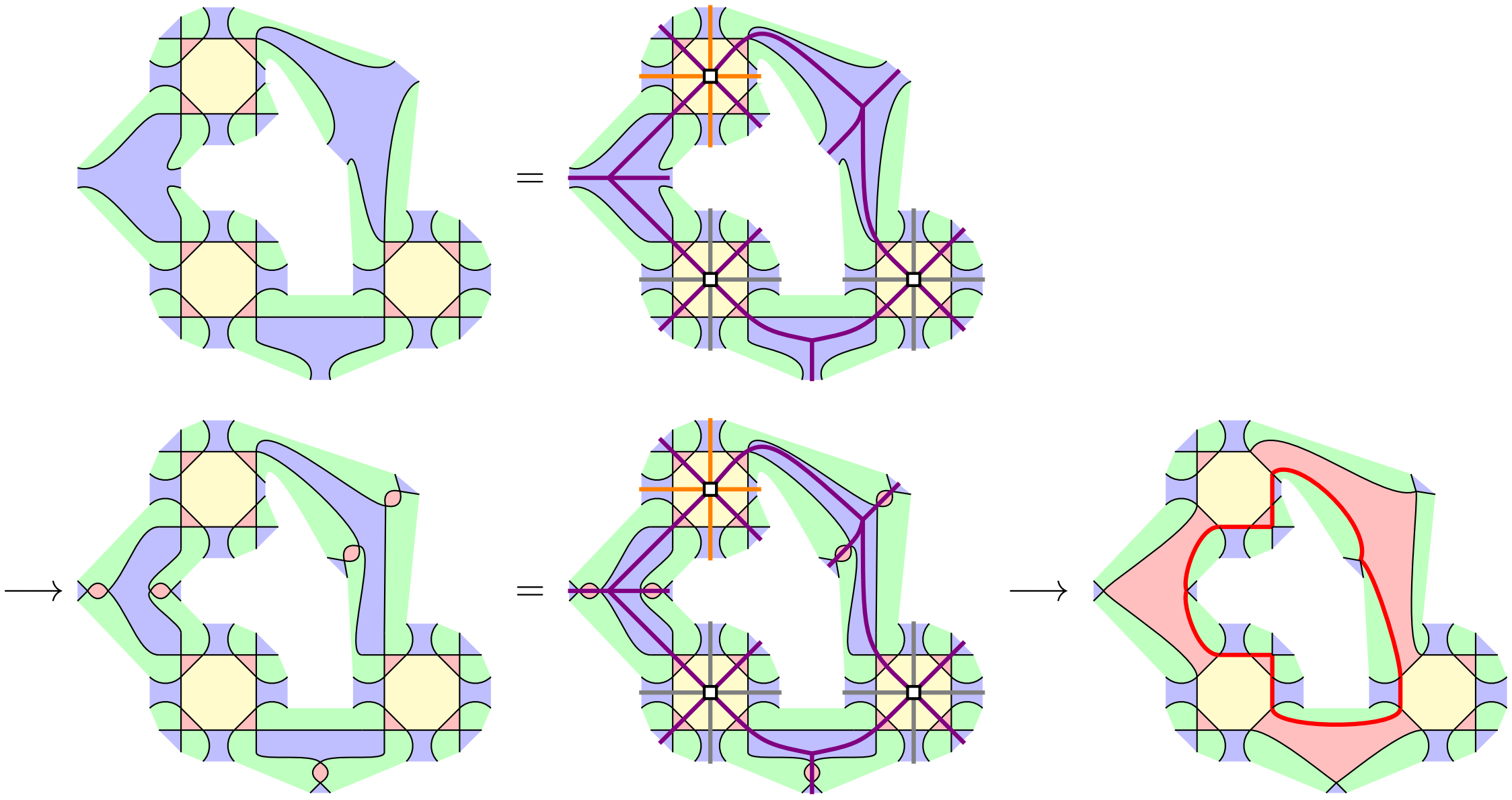

    \centering
    \begin{align*}
            &\tikzfig{Figures/pargp/Reid/CycRmv/cycEx00}= \tikzfig{Figures/pargp/Reid/CycRmv/cycEx0}\\
            \longrightarrow&\tikzfig{Figures/pargp/Reid/CycRmv/cycEx10}=\tikzfig{Figures/pargp/Reid/CycRmv/cycEx1}\longrightarrow
            \tikzfig{Figures/pargp/Reid/CycRmv/cycEx2}
        \end{align*}
    \caption{Illustration of the proof of \eqref{cycle cut}}
    \label{FigPartCycRmv}
\end{figure}

        \item This follows from Lemma \ref{PartReidII0n} and \ref{PartReidIImn}.
        \item This follows from Lemma \ref{PartReidIII0n}, \ref{PartReidIII1n} and \ref{PartReidIIImn}.
        \item This follows from Corollary \ref{splitting double vertices} and the definition of the $N-N$ crossing \eqref{NNcrossing1}.\qedhere
    \end{enumerate}
\end{proof}

We call a $\square$-double vertex of the form in \eqref{PartReidI} a \textit{self-intersection}

\begin{cor}\label{vertex transfer}
    Let $T$ be a boundary connected $\widetilde{\mathcal{P}}$-diagram.
    \begin{enumerate}
        \item  Let $\gamma$ (orange) be a simple path in $\mathfrak{P}(T)$ connecting two $\fullmoon$-vertices. If $\gamma$ only passes through $\fullmoon$-vertices of degree $2$ and $\square$-double vertices of degree $4$ that are not self-intersection, then the following hold.
        \begin{align*}
            \tikzfig{Figures/pargp/vert_transfer/transfer10} \ \ \ \simeq_{\mathfrak{P}}\ \ \  \tikzfig{Figures/pargp/vert_transfer/transfer11}
        \end{align*}
        \item Let $\gamma:[0,1]\rightarrow \Int D_T$ (dashed line) be a topological path that starts from a $\fullmoon$-vertex $v$, crosses through edges that are not in the same component as $v$, and ends at a point in a region. Then we have
        \begin{align*}
            \tikzfig{Figures/pargp/vert_transfer/transfer20} \ \ \ \sim_{\mathfrak{P}}\ \ \  \tikzfig{Figures/pargp/vert_transfer/transfer21}
        \end{align*}
        if every edge in the above belongs to a $\newmoon$-connected component.
        \item  Let $\gamma$ (orange) be a simple path in $\mathfrak{P}(T)$ connecting a $\fullmoon$-vertex and a $\square$-double vertex of degree $4$ that is not a self-intersection. Suppose that $\gamma$ only passes through $\fullmoon$-vertices of degree $2$ and $\square$-double vertices of degree $4$. Then we have
        \begin{align*}
            \tikzfig{Figures/pargp/vert_transfer/transfer30} \ \ \ \sim_{\mathfrak{P}}\ \ \  \tikzfig{Figures/pargp/vert_transfer/transfer31}
        \end{align*}
        if every edge in the above belongs to $\newmoon$-connected component, and green edges and orange edges are not connected to any of the black edges in $\mathfrak{P}(T)$.
    \end{enumerate}
\end{cor}

\begin{prop}\label{newmoon connected}
    Any boundary connected $\widetilde{\mathcal{P}}$-diagram can be expressed as a linear combination of $\newmoon$-connected diagrams.
\end{prop}
\begin{proof}
    Let $T$ be a nonzero boundary connected $\widetilde{\mathcal{P}}$-diagram. We may assume that 
    \begin{enumerate}[i)] 
        \item all the components of $\mathfrak{P}(T)$ are trees by applying \eqref{cycle cut},
        \item all the $\square$-double vertices have degree $2$ or $4$ by applying \eqref{split},
        \item every $\fullmoon$-vertex in $\mathfrak{P}(T)$ has degree greater than $1$, unless it is connected to a $\newmoon$-vertex by an edge, by applying \eqref{deg1 removal1} and \eqref{deg1 removal2} to remove degree-$1$ $\fullmoon$-vertices.
    \end{enumerate}
    Note that the skein relation we have used to simplify the partition graph so far turns a diagram into a scalar multiple of a single diagram. Next, to remove a degree $2$ $\square$-double vertex, which corresponds to an $M$-bigon, we apply the definition of the $N-N$ crossing \eqref{NNcrossing1}. This replaces $T$ with a linear combination of two diagrams $T_1$ and $T_2$, in which the $M$-bigon is replaced by parallel strings and an $N-N$ crossing, respectively. The diagram $T_1$ is either not boundary connected or $\mathfrak{P}(T_1)$ is obtained by removing the $\square$-double vertex and the edges incident to it. The component not connected to the boundary of $D_{T_1}$ can be replaced by the scalar by Part \ref{evaluability} of Theorem \ref{tracethm}.
    In the partition graph $\mathfrak{P}(T_2)$ of $T_2$, the two components in $\mathfrak{P}(T)$ sharing the $\square$-double vertex are merged. Apply \eqref{PartReidI} to $T_2$ if possible.
    
    Iterate iii) and the removal of degree-$2$ $\square$-double vertex to every term until we can express $T$ as a linear combination of $\widetilde{\mathcal{P}}$-diagrams without degree-$2$ $\square$-double vertex. This process must terminate as it decreases the number of the $N-M$ crossings. Then the terms in the linear combination do not have $\square$-double vertex or $\fullmoon$-vertex as a leaf of a tree component, unless the tree is an edge connecting a $\fullmoon$-vertex and a $\newmoon$-vertex. Thus, every component must have a $\newmoon$-vertex as a leaf. Hence, every term is $\newmoon$-connected.
\end{proof}

\begin{figure}[h]
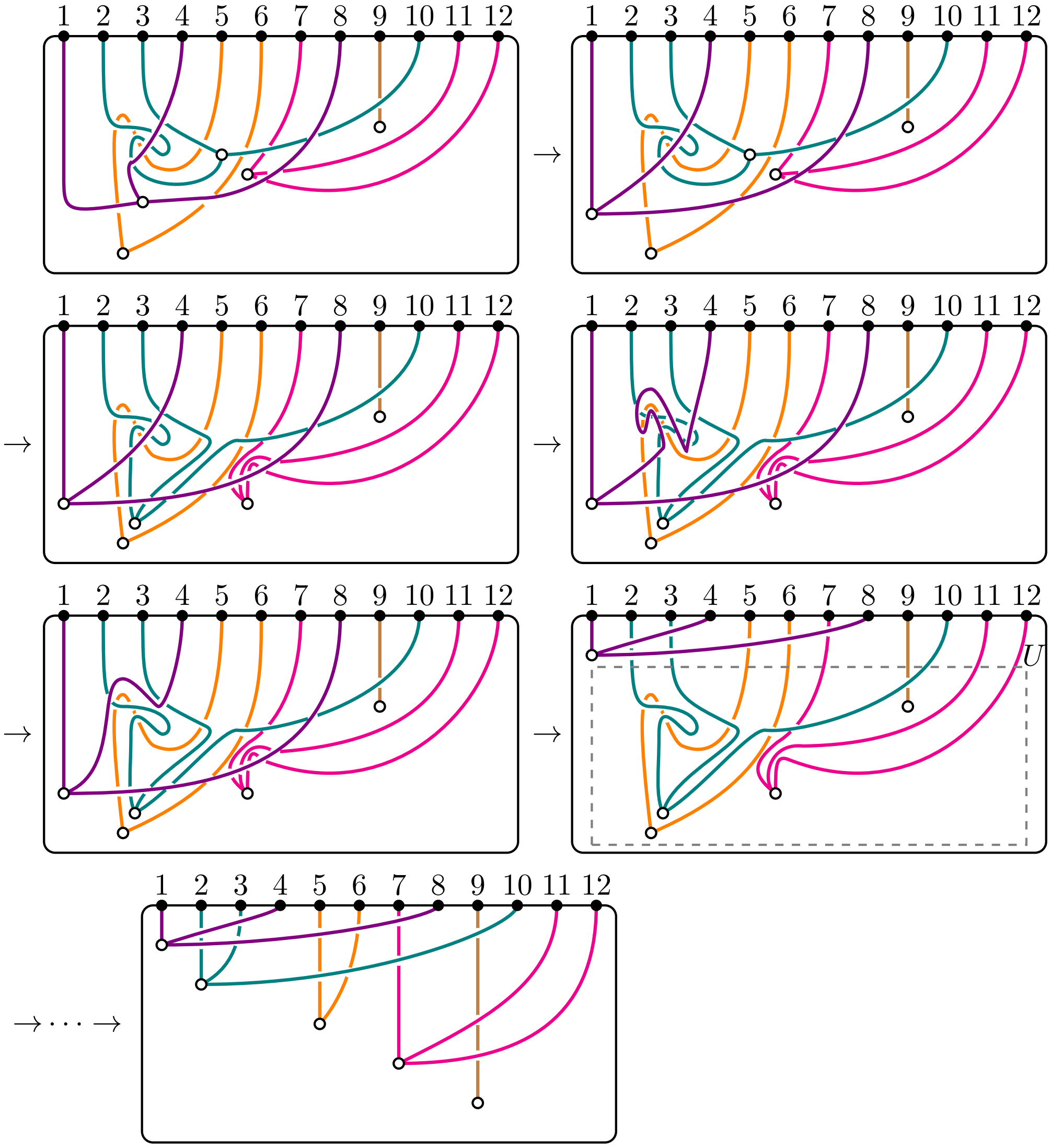

    \centering
    \begin{align*}
        &\tikzfig{Figures/pargp/deform/deform0}
        \rightarrow \tikzfig{Figures/pargp/deform/deform1}\\
        \rightarrow\ &\tikzfig{Figures/pargp/deform/deform2}
        \rightarrow \tikzfig{Figures/pargp/deform/deform3}\\
        \rightarrow\ &\tikzfig{Figures/pargp/deform/deform4}\rightarrow\tikzfig{Figures/pargp/deform/deform5}\\
        \rightarrow&\cdots \rightarrow\  \tikzfig{Figures/pargp/deform/deform6}
    \end{align*}
\caption{An illustration of the proof of Lemma \ref{partition equivalence lem}}
    \label{partition equivalence illustration}
\end{figure}

\begin{lem}\label{partition equivalence lem}
    If two $\newmoon$-connected $\widetilde{\mathcal{P}}$-diagrams in $\widetilde{\mathcal{P}}_{n,+}$ have the same partition, and do not have a self-intersection, then they are partition equivalent. 
    In particular, for two $\widetilde{\mathcal{P}}$-diagrams $T_1$ and $T_2$ such that $\left|[T_1]_{\mathfrak{P}}\right|=\left|[T_2]_{\mathfrak{P}}\right|=k$ and the image of $T_1$ and $T_2$ are nonzero in $\widetilde{\mathcal{V}}_{n,k}$, we have $T_1\simeq_{\mathfrak{P}}T_2$ if they have the same partition. Thus, $\dim \widetilde{\mathcal{P}}_{n,+}\le B(n)$ where $B(n)$ is the $n$-th Bell number.
\end{lem}
\begin{proof}
    Let $T$ be a $\newmoon$-connected $\widetilde{\mathcal{P}}$-diagram in $\widetilde{\mathcal{P}}_{n,+}$ that has no self-intersection. We claim that any such $T$ is partition equivalent to a certain diagram that is determined by a set partition, in particular, $[T]_{\mathfrak{P}}$. See Figure \ref{partition equivalence illustration} for illustration of the proof.
    We may assume that 
    \begin{enumerate}[i)] 
        \item all components of $\mathfrak{P}(T)$ are trees by applying \eqref{cycle cut},
        \item all the $\square$-double vertices have degree $4$ by applying \eqref{split} and \eqref{split2},
        \item all trees are \textit{starlike}, that is, all but at most one vertex, called a \textit{root}, have degree less than or equal to $2$, by applying Part 1 of Corollary \ref{vertex transfer}, and 
        \item every $\fullmoon$-vertex in $\mathfrak{P}(T)$ has degree greater than $1$, unless it is connected to a $\newmoon$-vertex by an edge, by applying \eqref{deg1 removal1} and \eqref{deg1 removal2} to remove degree-$1$ $\fullmoon$-vertices.
    \end{enumerate}
    These operations do not separate the components of $\mathfrak{P}(T)$, hence $T$ remains $\newmoon$-connected. Let us denote a component by $\Gamma_i$ if $i$ is the label of a $\newmoon$-vertices in that component. If a component contains both $\newmoon$-vertices labeled $i$ and $j$ then both $\Gamma_i$ and $\Gamma_j$ denote this component.
    In addition, a root $\mu_i$ can be chosen for each component $\Gamma_i$ so that all leaves are $\newmoon$-vertices. In particular, $\mu_i=\mu_j$ if $\Gamma_i=\Gamma_j$.
    Denote the unique simple path from the $\newmoon$-vertex labeled $i$ and $\mu_i$ by $\gamma_i$. 

    Let $v_1$ be the $\fullmoon$-vertex connected to the $\newmoon$-vertex with label $1$ by an edge. By applying Part 1 of Corollary \ref{vertex transfer} to the simple path connecting $v_1$ and $\mu_1$, we can merge $v_1$ and $\mu_1$ so that the path $\gamma_1$ becomes an edge in the resulting partition graph.

    Let $R_i$ be the component of $\Int(D_T)\setminus\Gamma_i$ whose closure contains the marked interval of $D_T$. For each component $\Gamma_i\ne \Gamma_1$, take a simple topological path in $R_i\cup\{\mu_i\}$ from $\mu_i$ to a point in $R_1\cap R_i\setminus \bigcup_{j=1}^n \Gamma_j$ that does not cross the path $\gamma_1$ or any vertex of $\mathfrak{P}(T)$. Apply Part 2 of Corollary \ref{vertex transfer} to these path to obtain a partition graph with $\mu_i\in R_1$ for all $\mu_i\ne \mu_1$. 

    Next, we will modify the partition graph so that for all $1\le i\le n$ with $\Gamma_i=\Gamma_1$ and for all $1\le j\le n$ with $\Gamma_j\ne \Gamma_1$, $\gamma_i$ crosses $\gamma_j$ exactly once if $j<i$, and $\gamma_i\cap \gamma_j=\varnothing$ if $j>i$.
    First, we rename such $i$'s as $i_0=1, i_1, \cdots, i_k$ in increasing order. Let $R_{l}'$ be the region enclosed by $\gamma_{i_{l-1}}, \gamma_{i_l}$ and the segment in $\partial D_T$ connecting $i_{l-1}$ and $i_l$. The $\square$-double vertices in $R_1'$ are connected by a path in $R_1'$ to a $\square$-double vertex on the path $\gamma_{i_1}$. Indeed, for all $j$ such that $\Gamma_1\ne \Gamma_j$, $\mu_j$ are outside of $R_1'$ and $\gamma_j$ does not intersect $\gamma_1$. 
    Thus, by applying Part 3 of Corollary \ref{vertex transfer} to $\gamma_{i_1}$, we can pull out a $\square$-double vertex in $R_1'$ to $R_2'$. We repeat this until there is no $\square$-double vertex in $R_1'$. 

    Then every edge intersecting $R_1'$ has at least one of its endpoints on $\gamma_{i_1}$. The other endpoint is either on $\gamma_{i_1}$ or the interval in $\partial D_T$ between $\newmoon$-vertices $i_0=1$ and $i_1$. Choose an edge $s$ intersecting $R_1'$ whose endpoints are in $\gamma_{i_1}$ and an edge $s'$ in $\gamma_{i_1}$ such that there is no other edge in the interior of $s\cup s'$, if they exist. By applying \eqref{PartReidII} to $s$ and $s'$, we can remove $s$ from $R_1'$. We repeat this until there is no edge in $R_1'$  whose endpoints are both in $\gamma_{i_1}$. 
    
    Now for every vertex in $\gamma_{i_1}$, that is not an endpoint of $\gamma_{i_1}$, cannot be connected to the $\newmoon$-vertices between $i_1$ and $i_2$ by a path in $R_2'$, since for every $j$ such that $\Gamma_j\ne \Gamma_1$, the component $\Gamma_j$ is a starlike tree, and the root $\mu_j$ is outside of $R_2'$. Thus, any maximal path all of whose edges intersect $R_2'$ must have at least one endpoint on $\gamma_{i_2}$.
    Thus, we can apply a similar argument to $\gamma_{i_2}$ to pull out all the $\square$-double vertices and remove bigons from $R_2'$. By induction on $1\le l\le k$, we get a desired partition graph.
    
    Lastly, take an annular neighborhood $U$ of $\partial D_T$ that contains $\Gamma_1$ and for each $1\le j\le n$ with $\Gamma_j\ne \Gamma_1$, $\overline{U}\cap \gamma_i$ only contains a single segment containing the $\newmoon$-vertex $i$, hence does not contain $\mu_i$. Then if we regard the points in $(\partial U\setminus \partial D_T)\cap \mathfrak{P}(T)$ as $\newmoon$-vertices, $(D_T\setminus U)\cap \mathfrak{P}(T)$ becomes a partition graph for another $\widetilde{\mathcal{P}}$-diagram in $\widetilde{\mathcal{P}}_{n',+}$ for some $n'<n$ with one less components. Thus, we can repeat the previous modification to this new partition graph. Iterating these steps results to a partition graph satisfying the following:
    \begin{enumerate}
        \item Every component is a starlike tree and its leaves are all $\newmoon$-vertices.
        \item For each $1\le i\le n$, let $1\le k_i\le n$ be the minimum among the those satisfying $\Gamma_i=\Gamma_{k_i}$. Then for every pair $1\le i, j\le n$ with $\Gamma_i\ne \Gamma_j$ and $k_i<k_j$,
        \begin{enumerate}
            \item $\gamma_i\cap\gamma_j=\varnothing$ if $i<j$, and
            \item $\gamma_i$ and $\gamma_j$ cross exactly once if $i>j$.
        \end{enumerate}
    \end{enumerate}
    Such a partition graph is uniquely determined by $[T]_{\mathfrak{P}}$.
\end{proof}

The partition graph given at the end of the above proof will be called the \textit{standard form}.

\begin{cor}\label{partition spanning set}
    Let $n, k$ be integers such that $1\le k\le n$ or $n=k=0$. For each partition $\mathfrak{p}$ of $\{1,2,\cdots, n\}$ with $\left|\mathfrak{p}\right|=k$, choose $\newmoon$-connected a $\widetilde{\mathcal{P}}$-diagram $T_{\mathfrak{p}}$ whose partition graph $\mathfrak{P}(T_{\mathfrak{p}})$ has no self-intersection and $[T_{\mathfrak{p}}]_{\mathfrak{P}}=\mathfrak{p}$. Then the image of the set $\{T_{\mathfrak{p}}\}_{\mathfrak{p}}$ under the quotient map $\widetilde{\mathcal{P}}_{n,k} \twoheadrightarrow \widetilde{\mathcal{V}}_{n,k}$ spans $\widetilde{\mathcal{V}}_{n,k}$.
\end{cor}

\subsection{Isomorphism to Partition Algebras and the Dimension}

\begin{defn}\label{partition algebra}
    Let $\mathcal{A}_n(t)$ be the $\mathbb{C}$-vector space of formal linear combinations of the set partitions of $\{1,2,\cdots, n\}\cup\{ 1',2',\cdots, ,n'\}$. A partition $\mathfrak{p}$ can be drawn as a figure with $n$ points at the top and the bottom labeled from $1$ to $n$ and from $1'$ to $n'$ from left to right, respectively, and a pair of points are connected by a path if and only if they are in the same block of $\mathfrak{p}$.
    The shape of the path components and how distinct components overlap do not matter here. The $n$th \textit{partition algebra} is $\mathcal{A}_n(t)$ together with the product defined as follows:
    The product of two partitions $\mathfrak{p}_1$ and $\mathfrak{p}_2$ are defined by first stacking the diagram of $\mathfrak{p}_1$ on the top of the diagram of $\mathfrak{p}_2$ in such a way that $i'$ of $\mathfrak{p}_1$ and $i$ of $\mathfrak{p}_2$ coincide for all $1\le i\le n$, then removing the component that are not connected to the top nor the bottom, and lastly, multiplying by a factor of $t$ for each removed component. The product is extended to $\mathcal{A}_n(t)\times\mathcal{A}_n(t)$ by bilinearity.
\end{defn}

\begin{figure}[htbp]
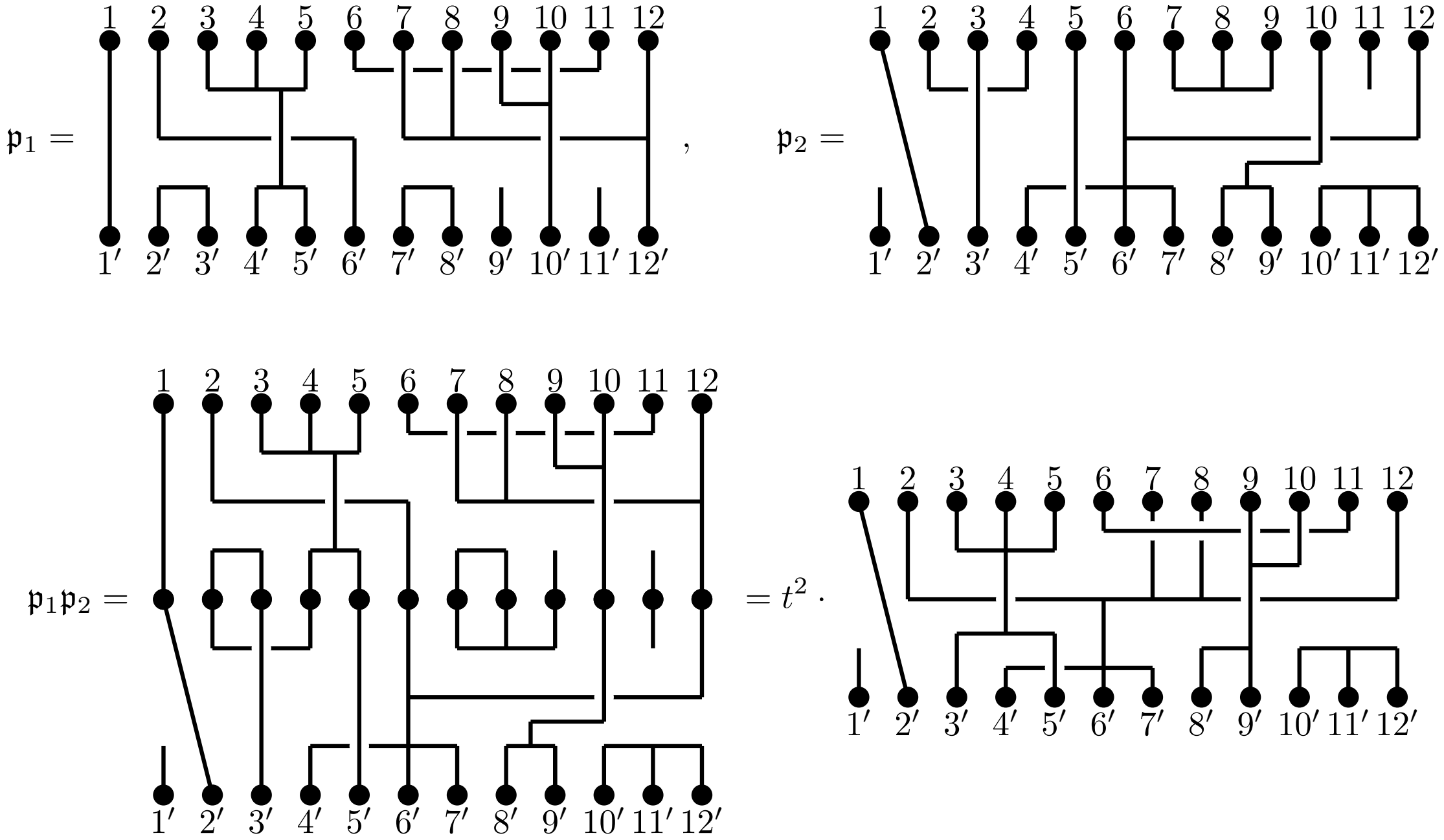

    \centering
    \small{
    \begin{align*}
        \mathfrak{p}_1 &=\left\{ \{1,1'\}, \{2,6'\}, \{3,4,5,4',5'\}, \{6,11\}, \{7,8,12,12'\}, \{9,10,10'\}, \{2',3'\}, \{7',8'\}, \{9'\}, \{11'\} \right\},\\
        \mathfrak{p}_2 &=\left\{ \{1,2'\}, \{2,4\}, \{3,3'\}, \{5,5'\}, \{6,12,4',6',7'\}, \{7,8,9\}, \{10,8',9'\}, \{11\}, \{1'\}, \{10',11',12'\} \right\}
    \end{align*}}
    \begin{align*}
        \mathfrak{p}_1 &=\tikzfig{Figures/part/alg/ex_part1},
        & \mathfrak{p}_2 &=\tikzfig{Figures/part/alg/ex_part2}
    \end{align*}
    \begin{align*}
        \mathfrak{p}_1\mathfrak{p}_2
        =\tikzfig{Figures/part/alg/ex_part12}
        =t^2\cdot\tikzfig{Figures/part/alg/ex_part3}
    \end{align*}
    \caption{Partition diagrams and their product}
\end{figure}

\begin{rmk}
    If $t\in\mathbb{R}$, the partition algebra $\mathcal{A}_n(t)$ has a $*$-algebra structure with the antilinear involution $*$ defined by reflecting a diagram upside down.
\end{rmk}

The partition algebra $\mathcal{A}_n(t)$ has the following generators:
\begin{align*}
    \pi_i&=\tikzfig{Figures/part/alg/gen/pii},&
    \pi_{i+\frac{1}{2}}&=\tikzfig{Figures/part/alg/gen/pii_half},\\
    \sigma_i&=\tikzfig{Figures/part/alg/gen/sigmai}.
\end{align*}

\begin{thm}[{\cite[Theorem 1.11, Section 2]{MR2143201}}]\label{part alg relation}
    The $n$-th partition algebra $\mathcal{A}_n(t)$ is presented by the generators $\pi_1,\pi_{\frac{3}{2}}, \pi_2, \pi_{\frac{5}{2}},\cdots, \pi_n$ and $\sigma_1,\sigma_2,\cdots, \sigma_{n-1}$ and the relations
    \begin{align*}
        &\pi_{i}^2=\left\{
        \begin{array}{cc}
            t\pi_i, &i\in\mathbb{N},  \\
            \pi_i, & i\in \frac{1}{2}+\mathbb{N} 
        \end{array}\right.,
        && \pi_i\pi_{i\pm\frac{1}{2}}\pi_i=\pi_i, 
        && \pi_i\pi_j=\pi_j\pi_i\  \text{ for }|i-j|>\frac{1}{2},\\
        &\sigma_i^2=1,
        && \sigma_i\sigma_{i+1}\sigma_i=\sigma_{i+1}\sigma_i\sigma_{i+1},
        &&\sigma_i\sigma_j=\sigma_j\sigma_i\   \text{ for }|i-j|>1,\\
        &\sigma_i\pi_i\pi_{i+1}=\pi_i\pi_{i+1}\sigma_i=\pi_i\pi_{i+1},
        &&\sigma_i\pi_{i+\frac{1}{2}}=\pi_{i+\frac{1}{2}}\sigma_i=\pi_{i+\frac{1}{2}}, &&\sigma_i\pi_i=\pi_{i+1}\sigma_i,\\
        &\sigma_i\sigma_{i+1}\pi_{i+\frac{1}{2}}=\pi_{i+\frac{3}{2}}\sigma_i\sigma_{i+1}, 
        && \sigma_i\pi_j=\pi_j\sigma_i\  \text{ for }\left|j-\left(i+\frac{1}{2}\right)\right|>1.
    \end{align*}
\end{thm}

\begin{lem}\label{part alg surj}
    There is a surjective associative algebra homomorphism $\Phi:\mathcal{A}_n(\alpha^2)\rightarrow \widetilde{\mathcal{P}}_{2n,+}$ from the $n$-th partition algebra $\mathcal{A}_n(\alpha^2)$ to $\widetilde{\mathcal{P}}_{2n,+}$. 
\end{lem}
\begin{proof}
    Consider the map $\Phi:\mathcal{A}_n\rightarrow \widetilde{\mathcal{P}}_{2n,+}$ defined on the generators by
    \begin{align}
        \tikzfig{Figures/part/alg/jp_plus0}
        & \longmapsto 
        \alpha\cdot \tikzfig{Figures/part/alg/jp_plus1},&
        \tikzfig{Figures/part/alg/jp_minus0}
        & \longmapsto
        \frac{1}{\alpha} \cdot \tikzfig{Figures/part/alg/transposition2},&
        \tikzfig{Figures/part/alg/transposition0}
        & \longmapsto
        \frac{\beta}{\alpha} \cdot \tikzfig{Figures/part/alg/transposition1} 
        +\frac{1}{\alpha} \cdot \tikzfig{Figures/part/alg/transposition2}. \label{homomorphism}
    \end{align}
    Then the image of the generators satisfy the relations in Theorem \ref{part alg relation}. The details are left to the reader.

    We claim that $\Phi$ is surjective. Let $\mathfrak{p}$ be a partition of $\{1,2,\cdots, 2n\}$. Choose an element $\Sigma_1\Pi\Sigma_2\in \mathcal{A}_{n}$ that represents the partition $\mathfrak{p}$ where $\Pi$ is a noncrossing partition whose top and the bottom blocks are intervals, and $\Sigma_1$ and $\Sigma_2$ are permutations that are increasing on each top and bottom block, respectively. We express $\Sigma_j$ for $j=1,2$ as
    \begin{align*}
        \Sigma_j&=\prod_{l=1}^n \left[\sigma_{l-1}\sigma_{l-2}\cdots \sigma_{i_l}\right]=\prod_{l=1}^n \left[(l\ l-1)(l-1\ l-2)\cdots (i_l+1\ i_l)\right]\ \left(=\prod_{l=1}^n (l\ l-1\ \cdots \ i_l)\right).
    \end{align*}
    Here, $i_l$ are uniquely determined by $\Sigma_j$. Then we express $\Pi$ as the product of $\pi_i$'s. Then $\Sigma_1\Pi\Sigma_2$ can be expressed as $\omega_1\omega_2\cdots \omega_m$ for $\omega_i\in\{\pi_j: j=1,\frac{3}{2}, 2,\frac{5}{2},\cdots, n\}\cup \{\sigma_j: j=1,2,\cdots, n-1\}$. Since $\Sigma_1$ and $\Sigma_2$ are increasing when restricted to the top and the bottom blocks, respectively, the concatenation of the diagrams for $\omega_1,\omega_2,\cdots, \omega_m$ does not have self-crossing. 
    Define $\omega_i'$ by 
    $$
    \omega_i'=\left\{\begin{array}{cc}
        \omega_i, &  \omega_i=\pi_j \text{ for some }j,\\
        \sigma_j-\pi_{j+\frac{1}{2}}, &  \omega_i=\sigma_j \text{ for some }j
    \end{array}\right..
    $$
    Then the image of $\omega_1'\omega_2'\cdots \omega_m'$ under $\Phi$ is a scalar multiple of a $\widetilde{\mathcal{P}}$-diagram whose partition graph does not have self-intersection. Thus, choosing such a word for each partition $\mathfrak{p}$ and then taking the image under $\Phi$ yields a spanning set of $\widetilde{\mathcal{P}}_{2n,+}$ by Corollary \ref{partition spanning set}. Hence, $\Phi$ is surjective. 
\end{proof}
    Let $\Tr_{\mathcal{A}_n(t)}$ and $\Tr_{\widetilde{\mathcal{P}}_{2n,+}}$ be the diagrammatic trace on $\mathcal{A}_n(t)$ and $\widetilde{\mathcal{P}}_{2n,+}$, respectively.

\begin{cor}\label{trace factors}
    For all $T\in \mathcal{A}_n(\alpha^2)$, we have $\Tr_{\mathcal{A}_n(t)}(T)=\Tr_{\widetilde{\mathcal{P}}_{2n,+}}(\Phi(T))$.
\end{cor}
\begin{proof}
    This is immediate from the following computation:
    \begin{align*}
        &\Tr_{\mathcal{A}_n(t)}(T)\cdot \tikzfig{Figures/part/trace/tr_part0}=\tikzfig{Figures/part/trace/tr_part}\\
        &
        \stackrel{\Phi}{\longmapsto}\tikzfig{Figures/part/trace/tr_pa}=\Tr_{\widetilde{\mathcal{P}}_{2n,+}}(\Phi(T))\cdot \tikzfig{Figures/part/trace/tr_pa0}\qedhere
    \end{align*}
\end{proof}

Given two partitions $\mathfrak{p}$ and $\mathfrak{p'}$ of $\{1,\cdots, n\}\cup \{1',\cdots, n'\}$, we say that $\mathfrak{p}$ is a \textit{refinement} of $\mathfrak{p}'$ and denoted by $\mathfrak{p'}\le \mathfrak{p}$ if each block of $\mathfrak{p}$ can be obtained by taking the union of blocks of $\mathfrak{p'}$.
For each partition $\mathfrak{p}$ of $\{1,\cdots, n\}\cup \{1',\cdots, n'\}$, define an element $x_{\mathfrak{p}}\in\mathcal{A}_n(t)$ by the relation
\begin{align}
\mathfrak{p}&=\sum_{\mathfrak{p'}\le\mathfrak{p}}x_{\mathfrak{p'}}& \text{for all }\mathfrak{p}.\label{partition algebra basis}
\end{align}
Note that $x_{\mathfrak{p}}$ is uniquely determined and the coefficient of $\mathfrak{p'}$ in $x_{\mathfrak{p}}$ is an integer for all partitions $\mathfrak{p}$ and $\mathfrak{p'}$, by the M\"obius inversion formula. 

When $t$ is a positive integer, there is trace-preserving representation $\mathcal{A}_n(t)\rightarrow \End(W^{\otimes n})$ where $W=\mathbb{C}^{\ t}$ is the permutation representation of the symmetric group $S_t$ of degree $t$ \cite[Theorem 3.6]{MR2143201}. This representation is surjective, thus a quotient of $\mathcal{A}_n(t)$ becomes $\End(W^{\otimes n})$. This will yield a simple description of $x_{\mathfrak{p}}$. See for instance, \cite[Section 9.12.1]{MR3242743}.

Let $\mathcal{O}_n$ be the set of functions $o:\{1,\cdots, n\}\cup \{1',\cdots, n'\}\rightarrow \{1,\cdots, t\}$. Then there is a canonical action of $S_t$ on $\mathcal{O}_n$ given by $(\sigma o)(i)=\sigma(o(i))$. Then $o,o'\in\mathcal{O}_n$ are in the same orbit if and only if for all $i_1,i_2\in \{1,\cdots, n\}\cup \{1',\cdots, n'\}$ the relation $o(i_1)=o(i_2)$ holds whenever $o'(i_1)=o'(i_2)$ and vice versa. The orbits $O$ of $S_t\curvearrowright \mathcal{O}_n$ correspond to the partition $\mathfrak{q}(O)$ of $\{1,\cdots, n\}\cup \{1',\cdots, n'\}$ in a canonical way: a pair of elements $i_1,i_2\in \{1,\cdots, n\}\cup \{1',\cdots, n'\}$ are contained in the same block of $\mathfrak{q}(O)$ if and only if for all $o\in O$ we have $o(i_1)=o(i_2)$. 

The action of $x_{\mathfrak{p}}$ on $W^{\otimes n}$ is induced by the action $S_t\curvearrowright \mathcal{O}_n$. Let $v_1,v_2,\cdots, v_t$ be the standard basis of $W=\mathbb{C}^t$. Then 
\begin{equation}
x_{\mathfrak{p}}(v_{j_{1'}}\otimes v_{j_{2'}}\otimes \cdots \otimes v_{j_{n'}})=\sum_{\substack{o\in \mathfrak{q}^{-1}(\mathfrak{p})\\ o(i')=j_{i'}\text{ for all }i'\in \{1',\cdots, n'\}}}
     v_{o(1)}\otimes v_{o(2)}\otimes \cdots \otimes v_{o(n)}.\label{xd representation}
\end{equation}
Thus, if $\mathfrak{p}$ has more than $t$ blocks, then the representation of $x_{\mathfrak{p}}$ on $W^{\otimes n}$ is $0$.

We compute $\Tr(x_{\mathfrak{p}}^*x_{\mathfrak{p}'})$ by using \eqref{xd representation}. If $\mathfrak{p}\ne \mathfrak{p}'$ then $\Tr(x_{\mathfrak{p}}^*x_{\mathfrak{p}'})=0$. Indeed, it is impossible to assign distinct $j\in \{1,\cdots, t\}$ to the blocks of $\mathfrak{p}$ and $\mathfrak{p}'$ so that $i\in \{1,\cdots, n\}\cup\{1',\cdots, n'\}$ for $\mathfrak{p}$ and $\mathfrak{p}'$ are assigned with the same $j$. Thus, $\Tr(x_{\mathfrak{p}}^*x_{\mathfrak{p}'})=\delta_{\mathfrak{p}=\mathfrak{p'}}\Tr(x_{\mathfrak{p}}^*x_{\mathfrak{p}})$.

If $\mathfrak{p}=\mathfrak{p}'$ then it is clear that $\Tr(x_{\mathfrak{p}}^*x_{\mathfrak{p}})$ is a polynomial in $t$ with the degree $d=|\mathfrak{p}|$. If $t$ is an integer greater than or equal to $d$, then there are $t(t-1)(t-2)\cdots(t-(d-1))$ ways to assign distinct $j\in \{1,\cdots, t\}$ to the blocks of $\mathfrak{p}$. Since this has degree $d$, we have 
\begin{equation}\label{partition 2-norm}
    \Tr(x_{\mathfrak{p}}^*x_{\mathfrak{p}'})=\delta_{\mathfrak{p}=\mathfrak{p'}}\Tr(x_{\mathfrak{p}}^*x_{\mathfrak{p}})=\delta_{\mathfrak{p}=\mathfrak{p'}}t(t-1)(t-2)\cdots(t-(d-1)).
\end{equation}

\begin{lem}
    Suppose $\alpha^2\notin \mathbb{N}$. Then $\Phi:\mathcal{A}_n(\alpha^2)\rightarrow \widetilde{\mathcal{P}}_{2n,+}$ is an isomorphism.
\end{lem}
\begin{proof}
    The set $\{ \Phi(x_{\mathfrak{p}}) \}_{\mathfrak{p}}$ is linearly independent in $\widetilde{\mathcal{P}}_{2n,+}$. Indeed, $\Tr(\Phi(x_{\mathfrak{p}})^*\Phi(x_{\mathfrak{p}'}))\ne 0$ if and only if $\mathfrak{p}=\mathfrak{p}'$ by Corollary \ref{trace factors} and \eqref{partition 2-norm}. Thus, $\dim\widetilde{\mathcal{P}}_{2n,+}\ge B(2n)$ and from Lemma \ref{partition equivalence lem} it follows that $\Phi$ is an isomorphism. 
\end{proof}

\begin{thm}
    Let $\mathfrak{p}$ be a partition  of $\{1,2,\cdots, n\}\cup\{1',2',\cdots, n'\}$ and $T\in \widetilde{\mathcal{P}}_{2n,+}$ be a $\widetilde{\mathcal{P}}$-diagram. Regard $\alpha$ and $\beta$ as indeterminates satisfying $\alpha^2=\beta^2+1$.
    \begin{enumerate}
        \item The coefficient $\coef_{\mathfrak{p}}[T](\alpha,\beta)$ of $x_{\mathfrak{p}}$ in $\Phi^{-1}(T)$ is a Laurent polynomial in $\alpha$ and $\beta$. The Laurent polynomial expression of $\coef_{\mathfrak{p}}(T)$ is unique up to the relation $\alpha^2=\beta^2+1$.
        \item The linear extension of $\coef_{\mathfrak{p}}$ over the complex rational functions in $\alpha$ and $\beta$ is invariant under the skein relations in Theorem \ref{fundamental relations}.
    \end{enumerate}  
\end{thm}
\begin{proof}
    \begin{enumerate}
        \item We first show that $\coef_{\mathfrak{p}}[T]$ can be expressed as a Laurent polynomial when $\alpha^2\notin \mathbb{N}$.
        Any $\widetilde{\mathcal{P}}$-diagram can be expressed as a scalar multiple of a boundary connected $\widetilde{\mathcal{P}}$-diagram by Part \ref{evaluability} of Theorem \ref{tracethm}. This scalar has the unique Laurent polynomial expression in $\alpha$ and $\beta$ by Theorem \ref{consistency}.

        Any boundary connected $\widetilde{\mathcal{P}}$-diagram can be expressed as a linear combination of $\newmoon$-connected diagrams as in the proof of Proposition \ref{newmoon connected}. In the skein relations we used in the proof, the coefficients of the terms are of the form $\alpha^{i}\beta^{j}$ for some $i,j\in\mathbb{Z}$. Hence, the coefficients are Laurent polynomials in $\alpha$ and $\beta$.
        
        Any $\newmoon$-connected diagram can be expressed as a linear combination of other $\newmoon$-connected diagrams whose partition graphs are of the standard form
        as in the proof of Lemma \ref{partition equivalence lem}. The skein relations involved in this modification are Lemma \ref{PartReidII0n}-Corollary \ref{splitting double vertices}. They only have the terms whose coefficients are of the form $\alpha^{i}\beta^{j}$ for some $i,j\in\mathbb{Z}$. Thus, the coefficients of these new $\newmoon$-connected diagrams are again Laurent polynomials in $\alpha$ and $\beta$. 

        By homotoping the diagrams and applying the inverse of $\Phi$ given in \eqref{homomorphism} with assuming $\alpha^2\notin \mathbb{N}$, we get a linear combination of partition diagrams. The coefficients of the diagrams in the image of the generator under \eqref{homomorphism} are again of the form $\alpha^{i}\beta^{j}$ for some $i,j\in\mathbb{Z}$. Thus, in the inverse image of the diagrams, coefficients of the partition diagrams are again Laurent polynomials. 

        Finally, we can express each partition $\mathfrak{p}$ as a $\mathbb{Z}$-linear combination of $x_{\mathfrak{p}'}$. Thus, we obtain a Laurent polynomial expression of $\coef_{\mathfrak{p}}[T]$ in $\alpha$ and $\beta$.

        To show that this Laurent polynomial expression is unique up to the relation $\alpha^2=\beta^2+1$ among all possible rational function expressions of $\coef_{\mathfrak{p}}[T]$, we substitute $\alpha=\frac{\tau+\tau^{-1}}{2}$ and $\beta=\frac{\tau-\tau^{-1}}{2}$ as in the proof of Theorem \ref{consistency}. Since any two expression agree on infinitely many values, say when $\alpha^2\notin \mathbb{N}$, the rational function expression of $\coef_{\mathfrak{p}}[T]$ in $\tau$ is unique. Thus, $\coef_{\mathfrak{p}}[T]$ is a well-defined Laurent polynomial up to the relation $\alpha^2=\beta^2+1$.

        The Laurent polynomial $\coef_{\mathfrak{p}}[T]$ has unique extension to the case $\alpha\ne0\ne\beta$, since these are the only possible poles. This includes the case $\alpha^2\in\mathbb{N}_{\ge2}$. Thus, it has extension to the entire values of $\alpha,\beta$ with $\alpha^2=\beta^2+1$.

        \item Since the Laurent polynomial $\coef_{\mathfrak{p}}[T]$ is uniquely defined when $\alpha^2\notin \mathbb{N}$, the linear extension of $\coef_{\mathfrak{p}}[T]$ in $T$ over the rational functions in $\alpha$ and $\beta$ is preserved under the skein relations in Theorem \ref{fundamental relations} for the values of $\alpha$ and $\beta$ satisfying $\alpha^2\notin \mathbb{N}$. By the uniqueness of the extension to $\alpha\in (-\infty,-1)\cup(1,\infty)$, the same is true for all such $\alpha$.\qedhere
    \end{enumerate}
\end{proof}

\begin{cor}\label{partition algebra isomorphism}
    The homomorphism $\Phi:\mathcal{A}_n(\alpha^2)\rightarrow \widetilde{\mathcal{P}}_{2n,+}$ given by \eqref{homomorphism} is an isomorphism for all $\alpha\in (-\infty,-1)\cup(1,\infty)$ and $\beta\in\mathbb{R}\setminus\{0\}$ satisfying $\alpha^2=\beta^2+1$. Thus, $\dim \widetilde{\mathcal{P}}_{n,+}= B(n)$ where $B(n)$ is the $n$-th Bell number.
\end{cor}
\begin{proof}
    {\sloppy
    For fixed values of $\alpha$ and $\beta$, $\coef_{\mathfrak{p}}[-](\alpha,\beta)$ is a $\mathbb{C}$-linear functional on $\widetilde{\mathcal{P}}_{2n,+}$. Since $\coef_{\mathfrak{p}}[\Phi(x_{\mathfrak{p'}})](\alpha,\beta)\equiv\delta_{\mathfrak{p}=\mathfrak{p'}}$ when $\alpha^2\notin\mathbb{N}$, this also holds for $\alpha^2\in \mathbb{N}$ by the uniqueness of the extension. Thus, $\dim \widetilde{\mathcal{P}}_{2n,+}=B(2n)$. To see $\dim \widetilde{\mathcal{P}}_{2n-1,+}=B(2n-1)$, we cap one of the $P$-colored intervals of $\widetilde{\mathcal{P}}_{2n,+}$.\par}
\end{proof}

\begin{cor}\label{partition equivalence}
    Two $\newmoon$-connected $\widetilde{\mathcal{P}}$-diagrams in $\widetilde{\mathcal{P}}_{n,+}$ without a self-intersection are partition equivalent if and only if they have the same partition. 
\end{cor}
\begin{proof}
    The first part is clear when $n$ is even. The result for odd $n$ is obtained from that of $n+1$ by capping one of the $P$-colored interval of $\widetilde{\mathcal{P}}_{n+1,+}$. This result implies $\dim \widetilde{\mathcal{P}}_{n,+}= B(n)$.
\end{proof}

\subsection{The Dimension of the Planar Algebra}
\textit{Throughout, we assume $\alpha\in(-\infty,-1)\cup (1,\infty)$ and $\beta\in\mathbb{R}\setminus\{0\}$ that satisfy $\alpha^2=\beta^2+1$.}

Next, we compute the dimension of $\widetilde{\mathcal{M}}_{n,\pm}$.
\begin{lem}\label{isometry}
    The vector $\iota=\sqrt{\frac{\beta}{\alpha}}\cdot \tikzfig{Figures/part/genBell/isometry}$ is an isometry, and
    \begin{align*}
        \iota\iota^*&=\tikzfig{Figures/part/genBell/projection31}
        -\frac{1}{\alpha} \cdot \tikzfig{Figures/part/genBell/projection32}.
    \end{align*}
\end{lem}
\begin{proof}
    The proof follows from Theorem \ref{fundamental relations}:
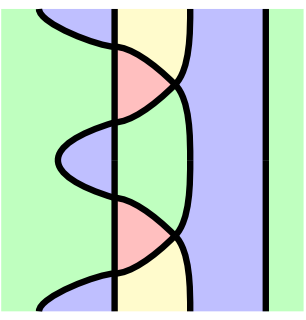
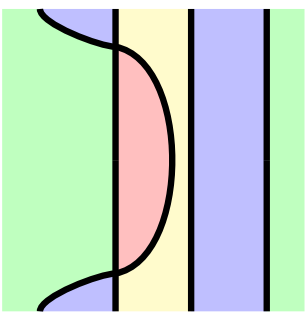
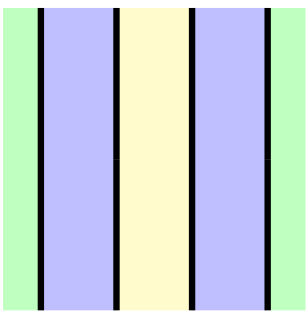
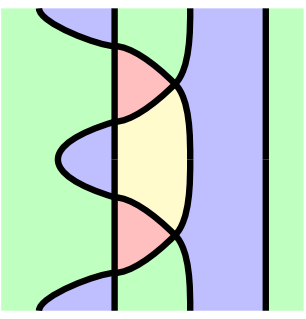
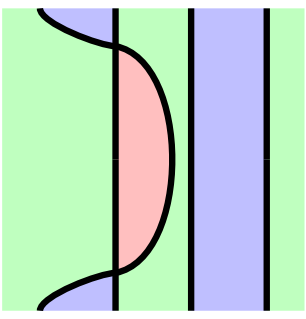
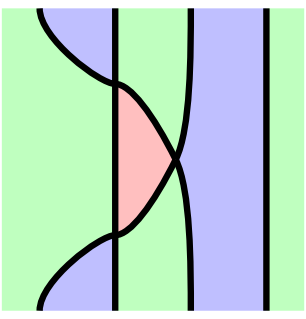
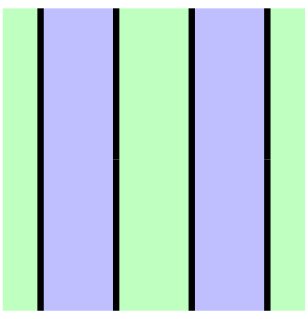
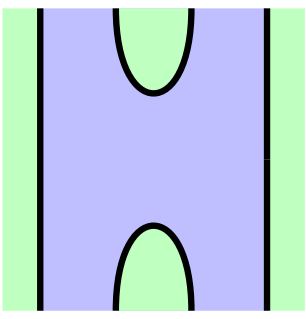
    \begin{align*}
        \iota^*\iota&=\frac{\beta}{\alpha} \cdot \tikzfig{Figures/part/genBell/isometry1}
        = \tikzfig{Figures/part/genBell/isometry2}
        =\tikzfig{Figures/part/genBell/isometry3}.\\
        \iota\iota^*&=\frac{\beta}{\alpha} \cdot \tikzfig{Figures/part/genBell/projection1}
        =\tikzfig{Figures/part/genBell/projection21}
        -\frac{1}{\alpha} \cdot \tikzfig{Figures/part/genBell/projection22}
        = \tikzfig{Figures/part/genBell/projection31}
        -\frac{1}{\alpha} \cdot \tikzfig{Figures/part/genBell/projection32}.\qedhere
    \end{align*}
\end{proof}

We will show that $\dim\widetilde{\mathcal{M}}_{n,\pm}$ form a subset of \textit{generalized Bell numbers} $B_{r_1,r_2}(n)$ in the sense of Blasiak, Penson and Solomon \cite{MR1994571, MR1977771}. In their notation, the ordinary Bell numbers are $B_{1,1}(n)$. Codara, D'Antona and Hell interpreted $B_{r_1.r_2}(n)$ with $r_1=r_2$ as the number of colorings on disjoint union of $n$ copies the complete graphs with $r_1$ vertices \cite[Proposition 2.2]{MR3141626}. We give an equivalent characterization in terms of partitions and take it as our definition of $B_{r,r}(n)$.

\begin{defn}
    The \textit{generalized Bell number} $B_{r,r}(n)$ is the number of partitions $\mathfrak{p}$ of the set $\{1,2,\cdots, rn\}$ such that for every $1\le k\le n$ and for every block of $\mathfrak{p}$ does not contain more than one element from $\{r(k-1)+1, r(k-2)+2,\cdots, rk\}$.
\end{defn}

\begin{cor}
    We have $\dim\widetilde{\mathcal{M}}_{n,\pm}=B_{2,2}(n)$. 
\end{cor}
\begin{proof}
    Let $\widetilde{\mathcal{P}}_{2n,k}^{(2)}$ be the linear subspace of $\widetilde{\mathcal{P}}_{2n,+}$ spanned by the $\widetilde{\mathcal{P}}$-diagrams $T\in \widetilde{\mathcal{P}}_{2n,+}$ such that $\left|[T]_{\mathfrak{P}}\right|\le k$ and
    \begin{equation}
        \text{for all $1\le i\le n$ the components of $2i-1$ and $2i$ in $\mathfrak{P}(T)$ are distinct and share a $\square$-double vertex.}\label{condition-2}
    \end{equation}
    By Lemma \ref{isometry} and \eqref{PartReidI} the map $\Psi:\widetilde{\mathcal{M}}_{n,+}\rightarrow \widetilde{\mathcal{P}}_{2n,2n}^{(2)}$ given by
    $$
    \tikzfig{Figures/pargp/Reid/genBell/genBell0}\ \longmapsto\  \tikzfig{Figures/pargp/Reid/genBell/genBell1}
    $$
    is a linear isomorphism. 
    For each partition $\mathfrak{p}$ such that 
    \begin{equation}
        \text{$2i-1$ and $2i$ are not in the same block for all $1\le i\le n$,}\label{condition-2-part}
    \end{equation} 
    a nonzero diagram $T_{\mathfrak{p}}$ satisfying $[T_{\mathfrak{p}}]_{\mathfrak{P}}=\mathfrak{p}$ and \eqref{condition-2} can be constructed via applying \eqref{split2} to the standard form.
    To compute $\dim\widetilde{\mathcal{M}}_{n,+}$, we show that the set $\mathcal{S}$ of $T_{\mathfrak{p}}$ is a basis of $\widetilde{\mathcal{P}}_{2n,2n}^{(2)}$. By Corollary \ref{partition equivalence}, $\mathcal{S}$ is linearly independent. Thus, it suffices to show that such a set spans $\im\Psi$.

    For any partition equivalent $\widetilde{\mathcal{P}}$-diagrams $T$ and $T_0$ in $\widetilde{\mathcal{P}}_{2n,k}^{(2)}$, there is a nonzero constant $c_0, c_j$ and diagrams $T_j\in \widetilde{\mathcal{P}}_{2n,k-1}$ such that $T=c_0T_0+\sum_j c_jT_j$. Let $\iota$ be the isometry in Lemma \ref{isometry}. Attaching $n$ copies of $\iota\iota^*$ in Lemma \ref{isometry} around the diagrams does not affect $T$ and $T_0$ by \eqref{PartReidI}. Thus, it preserves $\sum_j c_jT_j$ as well. Let $T_j'$ be the image of $T_j$ under this operation. Then if for some $1\le i\le n$ the components of $2i-1$ and $2i$ in $\mathfrak{P}(T_j)$ are the same, then $T_j'=0$ by \eqref{PartReidI}. Otherwise, $T_j'\in \widetilde{\mathcal{P}}_{2n,k-1}^{(2)}$. Thus, $T\simeq_{\mathfrak{P}} T_0$ if and only if $\left|[T]_{\mathfrak{P}}\right|=\left|[T_0]_{\mathfrak{P}}\right|$ and the image of $T$ and $T_0$ in $\widetilde{\mathcal{P}}_{2n,k}^{(2)}/\widetilde{\mathcal{P}}_{2n,k-1}^{(2)}$ are equal up to a nonzero scalar. By using this fact and induction on $k$, one can easily show that $\mathcal{S}\cap \widetilde{\mathcal{P}}_{2n,k}^{(2)}$ spans $\widetilde{\mathcal{P}}_{2n,k}^{(2)}$. In particular, $\spa\mathcal{S}=\widetilde{\mathcal{P}}_{2n,2n}^{(2)}$.
    Thus, $\dim\widetilde{\mathcal{M}}_{n,-}=\dim\widetilde{\mathcal{M}}_{n,+}=B_{2,2}(n)$.
\end{proof}

\subsection{C*-Planar Algebra Condition}

\begin{thm}\label{C* condition}
    Let $\alpha\in (-\infty,-1)\cup(1,\infty)$ and $\widetilde{\mathcal{I}}$ be the ideal of $\widetilde{\mathcal{M}}$ that consists of the element $x$ with $\Tr(x^*x)=0$. Then $\mathcal{M}=\widetilde{\mathcal{M}}/\widetilde{\mathcal{I}}$ is a quadrilateral planar algebra if and only if $\alpha^2\in \mathbb{N}_{\ge 3}$ and $\alpha>0$.
\end{thm}
\begin{proof}
    If $\mathcal{M}$ is a quadrilateral planar algebra then $\alpha>0$. Moreover, if $\alpha^2=2$, then $\beta^2=\alpha^2-1=1$ and we have $P=M=Q$, which do not form a quadrilateral. Thus, we only consider the case where $\alpha^2\in (1,2)\cup (2,\infty)$ with $\alpha>0$.
    
    Suppose $\alpha^2\in (1,\infty)\setminus \mathbb{N}_{\ge 3}$. Set $n=\lceil \alpha^2\rceil+1$. Then $\frac{1}{n!}\sum_{\sigma\in S_n} \sgn(\sigma)\sigma\in\mathcal{A}_{n+1}$ is a projection, where $\sgn:S_{n}\rightarrow\{\pm1\}$ is the sign homomorphism. Now, we have that 
    $$
    \Tr\left(\frac{1}{n!}\sum_{\sigma\in S_n} \sgn(\sigma)\sigma\right)=\sum_{k=1}^n(-1)^{n-k}\genfrac[]{0pt}{}{n}{k}(\alpha^2)^k=\alpha^2(\alpha^2-1)(\alpha^2-2)\cdots (\alpha^2-(n-1))<0.
    $$
    Here $\genfrac[]{0pt}{}{n}{k}$ is the Stirling number of the first kind, which counts the permutations in $S_n$ that have $k$ cycles in the cycle decomposition. The second identity is a well-known property of $\genfrac[]{0pt}{}{n}{k}$. (See for instance, \cite[1.3.7 Proposition]{MR847717}.) Since projections cannot have a negative trace in a subfactor planar algebra, $\mathcal{M}$ is not a planar algebra of a quadrilateral.

    For the case $\alpha^2\in\mathbb{N}_{\ge3}$ the examples of quadrilaterals that induce $\mathcal{M}$ are provided in Section \ref{gpa examples}.
\end{proof}

\subsection{Corresponding Category}
%

\begin{cor}
    The tensor category corresponding to $\widetilde{\mathcal{M}}$ is the Deligne category $\underline{\Rep}(S_t)$ with $t=\alpha^2$.
\end{cor}
\begin{proof}
    By Lemma \ref{isometry},  \tikzfig{Figures/FC/NPMPN} is a subobject of \tikzfig{Figures/FC/NPNPN} and has \tikzfig{Figures/FC/NPN} as a subobject.
    This fact, together with the isomorphism in Corollary \ref{partition algebra isomorphism} implies $\widetilde{\mathcal{M}}$ corresponds to the Deligne category $\underline{\Rep}(S_t)$. 
    For the construction of $\underline{\Rep}(S_t)$, see for instance, \cite{MR2348906, MR2737787, MR3242743}.
\end{proof}

\begin{cor}\label{RepSn}
    For $\alpha>0$ and $\alpha^2\in \mathbb{N}_{\ge3}$, the tensor category that corresponds to $\mathcal{M}$ in Theorem \ref{C* condition} is $\Rep(S_n)$ where $n=\alpha^2$. Thus, the tensor category generated by ${}_NL^2(M)_N$ is $\Rep(S_n)$.
\end{cor}
\begin{proof}
    The first part follows from \cite[Theorem 3.24]{MR2737787}. For the second part, observe that ${}_NL^2(P)_N$ is a subobject of ${}_NL^2(M)_N$. Moreover, ${}_NL^2(M)_N$ is a subobject of ${}_NL^2(P)\otimes_NL^2(P)_N$ by Lemma \ref{isometry}. Thus, the category generated by ${}_NL^2(M)_N$ and the one generated by ${}_NL^2(P)_N$ are equivalent. The category generated by ${}_NL^2(P)_N$ is $\Rep(S_n)$ by the first part. 
\end{proof}

\begin{cor}\label{fixed point algebra}
    For $\alpha^2\in\mathbb{N}_{\ge3}$, the planar algebra $\mathcal{M}$ is the planar algebra of $M^{S_n}\subset M^{S_{n-1}},M^{S_{n-1}^{(n-1\ n)}}\subset M^{S_{n-2}}$ where $S_n=S_{\{1,2,\cdots, n\}}$, $S_{n-1}=S_{\{1,2,\cdots, n-1\}}$, $S_{n-1}^{(n-1\ n)}=(n-1\ n)S_{n-1}(n-1\ n)=S_{\{1,2,\cdots, n-2,n\}}$, and $S_{n-2}=S_{\{1,2,\cdots, n-2\}}$, and $M$ is any $\rm{II}_1$ factor that admits a properly outer $S_n$-action.
\end{cor}
\begin{proof}
    Let $W=\mathbb{C}^n$ be the permutation representation of $S_n$ with the standard orthonormal basis $\{\mathbf{e}_i:1\le i\le n\}$. 
    Since $\iota$ in Lemma \ref{isometry} is an isometry, elements $\iota\iota^*$, $\iota p_1\iota^*$, $\iota q_1 \iota^*$ and $\iota e_1\iota^*$ are projections. Simplifying the projections using the fundamental relations in Theorem \ref{fundamental relations} and then taking the inverse image under $\Phi$ gives the formula in terms of partition diagrams. This allows us to view the $1$-morphisms ${}_N L^2(M)_N$, ${}_N L^2(P)_N$, ${}_N L^2(Q)_N$ and ${}_N L^2(N)_N$ as subrepresentations $W_M$, $W_P$, $W_Q$ and $W_N$ of $W^{\otimes 2}$, respectively. These subrepresentations are given by 
    \begin{align*}
        W_M&=\spa\left\{ \mathbf{e}_i\otimes \mathbf{e}_j: 1\le i,j\le n, i\ne j\right\},&
        W_P&=\spa\left\{ \frac{1}{\sqrt{n-1}}\sum_{k\ne j}\mathbf{e}_k\otimes \mathbf{e}_j: 1\le j\le n\right\},\\
        W_N&=\spa\left\{ \frac{1}{\sqrt{n(n-1)}}\sum_{k\ne l}\mathbf{e}_k\otimes \mathbf{e}_l\right\},&
        W_Q&=\spa\left\{ \frac{1}{\sqrt{n-1}}\sum_{l\ne i}\mathbf{e}_i\otimes \mathbf{e}_l: 1\le i\le n\right\}.
    \end{align*}
    Note that $S_{n-2}$ is the stabilizer of the action $S_n\curvearrowright \{(i,j): 1\le i,j\le n, i\ne j\}$ with respect to the pair $(n-1,n)$.
    For each pair $(i,j)$ with $1\le i,j\le n$ and $i\ne j$, there is a unique coset $g_{i,j}S_{n-2}\in S/S_{n-2}$ such that $(g_{i,j}S_{n-2})\cdot (n-1,n)=(i,j)$. Define the $S_n$-equivariant map $\kappa:W_M\rightarrow \mathbb{C}[S_n]$ from $W_M$ to the left regular representation $\mathbb{C}[S_n]$ given by 
    $$
    \kappa(\mathbf{e}_i\otimes \mathbf{e}_j)=\frac{1}{\sqrt{|S_{n-2}|}}\sum_{h\in g_{i,j}S_{n-2}}h.
    $$
    Then $\kappa$ is an isometry and we have
    \begin{align*}
        \kappa\Phi^{-1}(\iota \iota^*)\kappa^*&=\frac{1}{|S_{n-2}|}\sum_{h\in S_{n-2}}\rho_h,
        &\kappa\Phi^{-1}(\iota p_1\iota^*)\kappa^*&=\frac{1}{|S_{n-1}|}\sum_{h\in S_{n-1}}\rho_h,\\
        \kappa\Phi^{-1}(\iota e_1\iota^*)\kappa^*&=\frac{1}{|S_{n}|}\sum_{h\in S_{n}}\rho_h,
        &\kappa\Phi^{-1}(\iota q_1\iota^*)\kappa^*&=\frac{1}{|S_{n-1}|}\sum_{h\in S_{n-1}^{(n-1\ n)}}\rho_h
    \end{align*}
    where $\rho$ is the right action on $\mathbb{C}[S_n]$ given by $\rho_h\cdot g=gh^{-1}$. Recall that the tensor category generated by ${}_{M^{S_n}}L^2(M)_{M^{S_n}}$ is equivalent to $\Rep(S_n)$ and ${}_{M^{S_n}}L^2(M)_{M^{S_n}}$ is mapped to the left-regular representation under this equivalence. (See for instance,  \cite[Appendix A.4]{MR1473221}.)
    The images of $1$, $p_1$, $q_1$, and $e_1$ under $\kappa \Phi^{-1}(\iota(-)\iota^*)\kappa^{*}$ are the biprojections corresponding to $M^{S_{n-2}}$, $M^{S_{n-1}}$, $M^{S_{n-1}^{(n-1\ n)}}$ and $M^{S_{n}}$. 
\end{proof}

\bibliographystyle{alpha}
\bibliography{References}{}
\end{document}